\documentclass[11pt]{article}
\usepackage[margin=1in]{geometry}
\usepackage{amsmath,amssymb,amsthm,mathtools}
\usepackage{enumitem}
\usepackage{etoolbox}
\usepackage{tikz}
\usetikzlibrary{calc,decorations.pathreplacing}
\usepackage[colorlinks=true,linkcolor=blue!45!black,citecolor=blue!45!black]{hyperref}

\newtheoremstyle{house}{10pt}{10pt}{\upshape}{}{\bfseries}{.}{.5em}{}
\theoremstyle{house}
\newtheorem{theorem}{Theorem}[section]
\newtheorem{lemma}[theorem]{Lemma}
\newtheorem{corollary}[theorem]{Corollary}
\newtheorem{proposition}[theorem]{Proposition}
\newtheorem{observation}[theorem]{Observation}
\AfterEndEnvironment{proof}{\par\addvspace{8pt}}

\newcommand{\bx}{\,\square\,}
\newcommand{\bb}{\mathrm{bb}}
\newcommand{\rev}[1]{\overline{#1}}
\newcommand{\B}[2]{B_{#1,#2}}
\newcommand{\Pone}{\textup{(P1)}}
\newcommand{\Ptwo}{\textup{(P2)}}

\numberwithin{equation}{section}
\newcommand{\case}[1]{\par\null\noindent\textit{CASE #1.}\ }
\newcommand{\para}[1]{\par\medskip\noindent\textbf{#1}\ }

\tikzset{
  hp/.style={cyan, line width=1.3pt},
  removed/.style={orange, line width=1.3pt},
  gedge/.style={gray!50, line width=0.4pt},
  mk/.style={black, densely dashed, line width=0.8pt},
  vtx/.style={circle, fill=black, inner sep=1.3pt},
  wvtx/.style={circle, draw=black, fill=white, line width=0.5pt, inner sep=1.3pt},
  endp/.style={circle, draw=black, fill=white, line width=0.6pt, inner sep=1.6pt},
  ring/.style={circle, draw=black, line width=0.5pt, inner sep=3.2pt},
  outv/.style={draw=black, fill=gray!45, inner sep=2.3pt},
  lab/.style={font=\small}
}

\title{\vspace{-1.6em}Reconfiguration of Hamiltonian paths\\in $d$-dimensional boxes by backbites at one end}
\author{Albi Kazazi\\[2pt]
{\small Department of Mathematics and Statistics, York University, Toronto, Canada}\\
{\small\texttt{ak87@yorku.ca}}}
\date{26 December 2026}

\hypersetup{bookmarksnumbered=true,bookmarksopen=false,
  pdftitle={Reconfiguration of Hamiltonian paths in d-dimensional boxes by backbites at one end},
  pdfauthor={Albi Kazazi}}
\makeatletter
\newcommand{\papercontents}{%
  \par\medskip
  \pdfbookmark[1]{Contents}{readercontents}%
  \begingroup
  \hypersetup{linktoc=all,linkcolor=blue!45!black}%
  \parindent=0pt\parskip=0pt
  {\large\bfseries Contents\par}\smallskip
  \fontsize{10}{12}\selectfont
  \def\@dotsep{5}%
  \setcounter{tocdepth}{1}%
  \renewcommand*\l@section{\@dottedtocline{1}{0em}{2.2em}}%
  \let\contentsref\ref
  \def\ref##1{\contentsref*{##1}}%
  \@starttoc{toc}%
  \endgroup
  \setcounter{tocdepth}{2}%
  \clearpage
  \let\originalplain\ps@plain
  \def\ps@plain{\originalplain
    \def\@oddfoot{\hfil\normalfont\hypersetup{linkcolor=black}\hyperlink{page.1}{\thepage}\hfil}%
    \let\@evenfoot\@oddfoot}%
  \pagestyle{plain}%
}
\makeatother
\begin{document}
\maketitle

\begin{abstract}
A backbite at an endpoint $u$ of a Hamiltonian path $P$ in a graph $G$ adds an edge $uv$ of $G$
that is not in $P$ and deletes the last edge of the subpath of $P$ from $u$ to $v$. The result
is again a Hamiltonian path.

We determine which boxes $P_{a_1}\bx\cdots\bx P_{a_d}$, with $d\ge3$ and all $a_i\ge2$, have the
following property. For every vertex $r$, any two Hamiltonian paths starting at $r$ can be
reconfigured into one another by backbites at the other endpoint. In dimension four and higher,
this holds if and only if the number $N$ of vertices is even. In dimension three, it holds if and
only if $N$ is even and the box is none of $2\times2\times q$, $3\times3\times2h$,
$2\times3\times4$ and $2\times3\times5$, up to the order of the sides. Whenever the property
holds, $O(N^{5/2})$ backbites suffice, with an absolute constant. If a three-dimensional box with
two layers has this property, then so does every graph that contains it as a spanning subgraph.
The proof is computer-assisted.

Cantarella and Nelson (arXiv:2612.39888) independently proved connectivity under backbites at either endpoint for
three-dimensional boxes with one side even and the other two at least six. For two layers in
this range they also proved connectivity with one endpoint fixed.
\end{abstract}
\papercontents

\section{Introduction}\label{sec:intro}
The $2\times3\times3$ box has $16\,880$ Hamiltonian paths, counting a path and its reversal only once.
If we allow backbites at either endpoint, we can pass from any one of these paths to any other
(Appendix~\ref{app:finite}). Now fix the centre $r$ of one of the two $3\times3$ layers.
If we allow backbites only at the other endpoint, the paths starting at $r$ fall into at least
three reconfiguration classes (Proposition~\ref{prop:tubes}(ii)).

\emph{For which boxes can we fix any first vertex $r$ and reconfigure all Hamiltonian paths
starting at $r$ by backbites at the last vertex?}

\begin{figure}[ht]
\centering
\begin{tikzpicture}[x=1cm,y=1cm]
\draw[gedge] (0.00,0.00)--(1.15,0.00);
\draw[gedge] (0.00,0.00)--(0.00,-1.05);
\draw[gedge] (0.00,0.00)--(0.50,0.40);
\draw[gedge] (1.15,0.00)--(2.30,0.00);
\draw[gedge] (1.15,0.00)--(1.15,-1.05);
\draw[gedge] (1.15,0.00)--(1.65,0.40);
\draw[gedge] (2.30,0.00)--(3.45,0.00);
\draw[gedge] (2.30,0.00)--(2.30,-1.05);
\draw[gedge] (2.30,0.00)--(2.80,0.40);
\draw[gedge] (3.45,0.00)--(3.45,-1.05);
\draw[gedge] (3.45,0.00)--(3.95,0.40);
\draw[gedge] (0.00,-1.05)--(1.15,-1.05);
\draw[gedge] (0.00,-1.05)--(0.00,-2.10);
\draw[gedge] (0.00,-1.05)--(0.50,-0.65);
\draw[gedge] (1.15,-1.05)--(2.30,-1.05);
\draw[gedge] (1.15,-1.05)--(1.15,-2.10);
\draw[gedge] (1.15,-1.05)--(1.65,-0.65);
\draw[gedge] (2.30,-1.05)--(3.45,-1.05);
\draw[gedge] (2.30,-1.05)--(2.30,-2.10);
\draw[gedge] (2.30,-1.05)--(2.80,-0.65);
\draw[gedge] (3.45,-1.05)--(3.45,-2.10);
\draw[gedge] (3.45,-1.05)--(3.95,-0.65);
\draw[gedge] (0.00,-2.10)--(1.15,-2.10);
\draw[gedge] (0.00,-2.10)--(0.00,-3.15);
\draw[gedge] (0.00,-2.10)--(0.50,-1.70);
\draw[gedge] (1.15,-2.10)--(2.30,-2.10);
\draw[gedge] (1.15,-2.10)--(1.15,-3.15);
\draw[gedge] (1.15,-2.10)--(1.65,-1.70);
\draw[gedge] (2.30,-2.10)--(3.45,-2.10);
\draw[gedge] (2.30,-2.10)--(2.30,-3.15);
\draw[gedge] (2.30,-2.10)--(2.80,-1.70);
\draw[gedge] (3.45,-2.10)--(3.45,-3.15);
\draw[gedge] (3.45,-2.10)--(3.95,-1.70);
\draw[gedge] (0.00,-3.15)--(1.15,-3.15);
\draw[gedge] (0.00,-3.15)--(0.50,-2.75);
\draw[gedge] (1.15,-3.15)--(2.30,-3.15);
\draw[gedge] (1.15,-3.15)--(1.65,-2.75);
\draw[gedge] (2.30,-3.15)--(3.45,-3.15);
\draw[gedge] (2.30,-3.15)--(2.80,-2.75);
\draw[gedge] (3.45,-3.15)--(3.95,-2.75);
\draw[gedge] (0.50,0.40)--(1.65,0.40);
\draw[gedge] (0.50,0.40)--(0.50,-0.65);
\draw[gedge] (1.65,0.40)--(2.80,0.40);
\draw[gedge] (1.65,0.40)--(1.65,-0.65);
\draw[gedge] (2.80,0.40)--(3.95,0.40);
\draw[gedge] (2.80,0.40)--(2.80,-0.65);
\draw[gedge] (3.95,0.40)--(3.95,-0.65);
\draw[gedge] (0.50,-0.65)--(1.65,-0.65);
\draw[gedge] (0.50,-0.65)--(0.50,-1.70);
\draw[gedge] (1.65,-0.65)--(2.80,-0.65);
\draw[gedge] (1.65,-0.65)--(1.65,-1.70);
\draw[gedge] (2.80,-0.65)--(3.95,-0.65);
\draw[gedge] (2.80,-0.65)--(2.80,-1.70);
\draw[gedge] (3.95,-0.65)--(3.95,-1.70);
\draw[gedge] (0.50,-1.70)--(1.65,-1.70);
\draw[gedge] (0.50,-1.70)--(0.50,-2.75);
\draw[gedge] (1.65,-1.70)--(2.80,-1.70);
\draw[gedge] (1.65,-1.70)--(1.65,-2.75);
\draw[gedge] (2.80,-1.70)--(3.95,-1.70);
\draw[gedge] (2.80,-1.70)--(2.80,-2.75);
\draw[gedge] (3.95,-1.70)--(3.95,-2.75);
\draw[gedge] (0.50,-2.75)--(1.65,-2.75);
\draw[gedge] (1.65,-2.75)--(2.80,-2.75);
\draw[gedge] (2.80,-2.75)--(3.95,-2.75);
\draw[hp] (0.00,0.00)--(1.15,0.00)--(2.30,0.00)--(2.80,0.40)--(1.65,0.40)--(0.50,0.40)--(0.50,-0.65)--(0.50,-1.70)--(0.50,-2.75)--(1.65,-2.75)--(1.65,-1.70)--(1.65,-0.65)--(2.80,-0.65)--(2.80,-1.70)--(2.80,-2.75)--(3.95,-2.75)--(3.95,-1.70)--(3.95,-0.65)--(3.95,0.40)--(3.45,0.00)--(3.45,-1.05);
\draw[hp] (2.30,-1.05)--(1.15,-1.05)--(0.00,-1.05)--(0.00,-2.10)--(0.00,-3.15)--(1.15,-3.15)--(1.15,-2.10)--(2.30,-2.10)--(2.30,-3.15)--(3.45,-3.15)--(3.45,-2.10);
\draw[removed] (3.45,-1.05)--(2.30,-1.05);
\draw[mk] (3.45,-2.10)--(3.45,-1.05);
\node[wvtx] at (0.00,0.00) {};
\node[vtx] at (1.15,0.00) {};
\node[wvtx] at (2.30,0.00) {};
\node[vtx] at (3.45,0.00) {};
\node[vtx] at (0.00,-1.05) {};
\node[wvtx] at (1.15,-1.05) {};
\node[vtx] at (2.30,-1.05) {};
\node[wvtx] at (3.45,-1.05) {};
\node[wvtx] at (0.00,-2.10) {};
\node[vtx] at (1.15,-2.10) {};
\node[wvtx] at (2.30,-2.10) {};
\node[vtx] at (3.45,-2.10) {};
\node[vtx] at (0.00,-3.15) {};
\node[wvtx] at (1.15,-3.15) {};
\node[vtx] at (2.30,-3.15) {};
\node[wvtx] at (3.45,-3.15) {};
\node[vtx] at (0.50,0.40) {};
\node[wvtx] at (1.65,0.40) {};
\node[vtx] at (2.80,0.40) {};
\node[wvtx] at (3.95,0.40) {};
\node[wvtx] at (0.50,-0.65) {};
\node[vtx] at (1.65,-0.65) {};
\node[wvtx] at (2.80,-0.65) {};
\node[vtx] at (3.95,-0.65) {};
\node[vtx] at (0.50,-1.70) {};
\node[wvtx] at (1.65,-1.70) {};
\node[vtx] at (2.80,-1.70) {};
\node[wvtx] at (3.95,-1.70) {};
\node[wvtx] at (0.50,-2.75) {};
\node[vtx] at (1.65,-2.75) {};
\node[wvtx] at (2.80,-2.75) {};
\node[vtx] at (3.95,-2.75) {};
\node[ring] at (0.00,0.00) {};
\node[ring] at (3.45,-2.10) {};
\node[lab,above left=1pt] at (0.00,0.00) {$r$};
\node[lab,below left=1pt] at (3.45,-2.10) {$z$};
\node[lab,below left=0pt] at (3.45,-1.05) {$y$};
\node[lab,below left=0pt] at (2.30,-1.05) {$y^+$};
\draw[gedge] (6.40,0.00)--(7.55,0.00);
\draw[gedge] (6.40,0.00)--(6.40,-1.05);
\draw[gedge] (6.40,0.00)--(6.90,0.40);
\draw[gedge] (7.55,0.00)--(8.70,0.00);
\draw[gedge] (7.55,0.00)--(7.55,-1.05);
\draw[gedge] (7.55,0.00)--(8.05,0.40);
\draw[gedge] (8.70,0.00)--(9.85,0.00);
\draw[gedge] (8.70,0.00)--(8.70,-1.05);
\draw[gedge] (8.70,0.00)--(9.20,0.40);
\draw[gedge] (9.85,0.00)--(9.85,-1.05);
\draw[gedge] (9.85,0.00)--(10.35,0.40);
\draw[gedge] (6.40,-1.05)--(7.55,-1.05);
\draw[gedge] (6.40,-1.05)--(6.40,-2.10);
\draw[gedge] (6.40,-1.05)--(6.90,-0.65);
\draw[gedge] (7.55,-1.05)--(8.70,-1.05);
\draw[gedge] (7.55,-1.05)--(7.55,-2.10);
\draw[gedge] (7.55,-1.05)--(8.05,-0.65);
\draw[gedge] (8.70,-1.05)--(9.85,-1.05);
\draw[gedge] (8.70,-1.05)--(8.70,-2.10);
\draw[gedge] (8.70,-1.05)--(9.20,-0.65);
\draw[gedge] (9.85,-1.05)--(9.85,-2.10);
\draw[gedge] (9.85,-1.05)--(10.35,-0.65);
\draw[gedge] (6.40,-2.10)--(7.55,-2.10);
\draw[gedge] (6.40,-2.10)--(6.40,-3.15);
\draw[gedge] (6.40,-2.10)--(6.90,-1.70);
\draw[gedge] (7.55,-2.10)--(8.70,-2.10);
\draw[gedge] (7.55,-2.10)--(7.55,-3.15);
\draw[gedge] (7.55,-2.10)--(8.05,-1.70);
\draw[gedge] (8.70,-2.10)--(9.85,-2.10);
\draw[gedge] (8.70,-2.10)--(8.70,-3.15);
\draw[gedge] (8.70,-2.10)--(9.20,-1.70);
\draw[gedge] (9.85,-2.10)--(9.85,-3.15);
\draw[gedge] (9.85,-2.10)--(10.35,-1.70);
\draw[gedge] (6.40,-3.15)--(7.55,-3.15);
\draw[gedge] (6.40,-3.15)--(6.90,-2.75);
\draw[gedge] (7.55,-3.15)--(8.70,-3.15);
\draw[gedge] (7.55,-3.15)--(8.05,-2.75);
\draw[gedge] (8.70,-3.15)--(9.85,-3.15);
\draw[gedge] (8.70,-3.15)--(9.20,-2.75);
\draw[gedge] (9.85,-3.15)--(10.35,-2.75);
\draw[gedge] (6.90,0.40)--(8.05,0.40);
\draw[gedge] (6.90,0.40)--(6.90,-0.65);
\draw[gedge] (8.05,0.40)--(9.20,0.40);
\draw[gedge] (8.05,0.40)--(8.05,-0.65);
\draw[gedge] (9.20,0.40)--(10.35,0.40);
\draw[gedge] (9.20,0.40)--(9.20,-0.65);
\draw[gedge] (10.35,0.40)--(10.35,-0.65);
\draw[gedge] (6.90,-0.65)--(8.05,-0.65);
\draw[gedge] (6.90,-0.65)--(6.90,-1.70);
\draw[gedge] (8.05,-0.65)--(9.20,-0.65);
\draw[gedge] (8.05,-0.65)--(8.05,-1.70);
\draw[gedge] (9.20,-0.65)--(10.35,-0.65);
\draw[gedge] (9.20,-0.65)--(9.20,-1.70);
\draw[gedge] (10.35,-0.65)--(10.35,-1.70);
\draw[gedge] (6.90,-1.70)--(8.05,-1.70);
\draw[gedge] (6.90,-1.70)--(6.90,-2.75);
\draw[gedge] (8.05,-1.70)--(9.20,-1.70);
\draw[gedge] (8.05,-1.70)--(8.05,-2.75);
\draw[gedge] (9.20,-1.70)--(10.35,-1.70);
\draw[gedge] (9.20,-1.70)--(9.20,-2.75);
\draw[gedge] (10.35,-1.70)--(10.35,-2.75);
\draw[gedge] (6.90,-2.75)--(8.05,-2.75);
\draw[gedge] (8.05,-2.75)--(9.20,-2.75);
\draw[gedge] (9.20,-2.75)--(10.35,-2.75);
\draw[hp] (6.40,0.00)--(7.55,0.00)--(8.70,0.00)--(9.20,0.40)--(8.05,0.40)--(6.90,0.40)--(6.90,-0.65)--(6.90,-1.70)--(6.90,-2.75)--(8.05,-2.75)--(8.05,-1.70)--(8.05,-0.65)--(9.20,-0.65)--(9.20,-1.70)--(9.20,-2.75)--(10.35,-2.75)--(10.35,-1.70)--(10.35,-0.65)--(10.35,0.40)--(9.85,0.00)--(9.85,-1.05)--(9.85,-2.10)--(9.85,-3.15)--(8.70,-3.15)--(8.70,-2.10)--(7.55,-2.10)--(7.55,-3.15)--(6.40,-3.15)--(6.40,-2.10)--(6.40,-1.05)--(7.55,-1.05)--(8.70,-1.05);
\node[wvtx] at (6.40,0.00) {};
\node[vtx] at (7.55,0.00) {};
\node[wvtx] at (8.70,0.00) {};
\node[vtx] at (9.85,0.00) {};
\node[vtx] at (6.40,-1.05) {};
\node[wvtx] at (7.55,-1.05) {};
\node[vtx] at (8.70,-1.05) {};
\node[wvtx] at (9.85,-1.05) {};
\node[wvtx] at (6.40,-2.10) {};
\node[vtx] at (7.55,-2.10) {};
\node[wvtx] at (8.70,-2.10) {};
\node[vtx] at (9.85,-2.10) {};
\node[vtx] at (6.40,-3.15) {};
\node[wvtx] at (7.55,-3.15) {};
\node[vtx] at (8.70,-3.15) {};
\node[wvtx] at (9.85,-3.15) {};
\node[vtx] at (6.90,0.40) {};
\node[wvtx] at (8.05,0.40) {};
\node[vtx] at (9.20,0.40) {};
\node[wvtx] at (10.35,0.40) {};
\node[wvtx] at (6.90,-0.65) {};
\node[vtx] at (8.05,-0.65) {};
\node[wvtx] at (9.20,-0.65) {};
\node[vtx] at (10.35,-0.65) {};
\node[vtx] at (6.90,-1.70) {};
\node[wvtx] at (8.05,-1.70) {};
\node[vtx] at (9.20,-1.70) {};
\node[wvtx] at (10.35,-1.70) {};
\node[wvtx] at (6.90,-2.75) {};
\node[vtx] at (8.05,-2.75) {};
\node[wvtx] at (9.20,-2.75) {};
\node[vtx] at (10.35,-2.75) {};
\node[ring] at (6.40,0.00) {};
\node[ring] at (8.70,-1.05) {};
\node[lab,above left=1pt] at (6.40,0.00) {$r$};
\node[lab,below left=0pt] at (8.70,-1.05) {$y^+$};
\draw[->,line width=0.7pt] (4.75,-1.4)--(5.75,-1.4);
\end{tikzpicture}
\caption{A backbite in the box $P_2\bx P_4\bx P_4$. The Hamiltonian path on the left has the endpoints $r$
and $z$. The backbite at $z$ adds the dashed edge $\{z,y\}$ and removes the edge $\{y,y^+\}$, drawn in
orange. The result is on the right. It has the endpoints $r$ and $y^+$. Endpoints are circled, and the
two colour classes are drawn filled and hollow.}\label{fig:intro}
\end{figure}
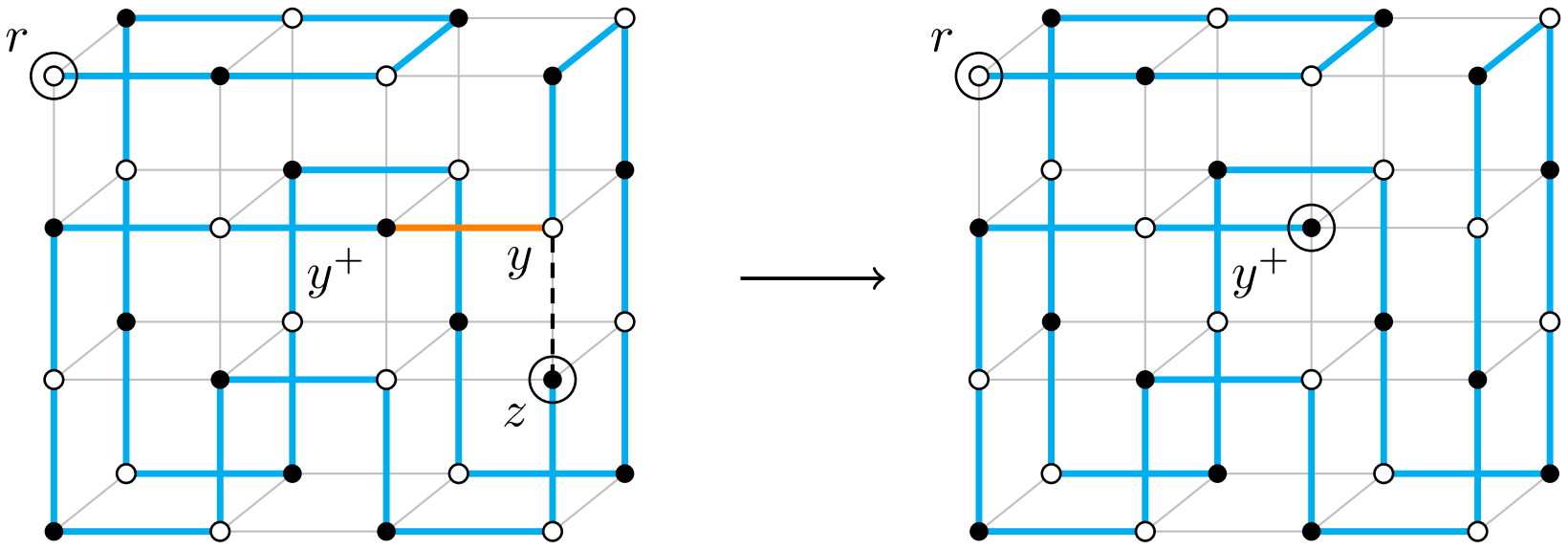

Let $G$ be a graph on at least two vertices and let $P$ be a Hamiltonian path of $G$,
with first vertex $r$ and last vertex $z$.
Choose a neighbour $y$ of $z$ such that $yz$ is not an edge of $P$, and let $y^+$ be the
vertex after $y$ on $P$. A \emph{backbite} at $z$ adds $yz$ and deletes $yy^+$.
This reverses the part of $P$ from $y^+$ to $z$. The new path starts at $r$ and ends at $y^+$.
The choice $y=r$ is allowed. In this case the first edge changes, although the first vertex
stays fixed. Figure~\ref{fig:intro} shows a move with $y\ne r$.

Let $R(G)$ be the graph whose vertices are the Hamiltonian paths of $G$, with two adjacent
when a backbite takes one to the other. Let $R_r(G)$ be the subgraph induced by the paths
with endpoint $r$. Its edges are precisely the moves that keep $r$ fixed, since a backbite
at $r$ makes $r$ an internal vertex. Thus each Hamiltonian path belongs to two of these
subgraphs, one for each endpoint, and each edge of $R(G)$ belongs to exactly one.
In our example $R(G)$ is connected but the induced subgraph $R_r(G)$ is disconnected.

For integers $d\ge1$ and $a_1,\dots,a_d\ge2$, the Cartesian product $P_{a_1}\bx\cdots\bx P_{a_d}$
is a \emph{box} of dimension $d$ with sides $a_1,\dots,a_d$, where $P_k$ is the path on $k$ vertices.
Every box is bipartite. We answer the question in all dimensions $d\ge3$.

\begin{theorem}[Classification, computer-assisted]\label{thm:class}
Let $d\ge3$ be an integer, let $G$ be a box of dimension $d$, and let $N$ be the number of vertices of $G$. The
following two statements are equivalent.
\begin{enumerate}[label=(\alph*),itemsep=1pt,topsep=3pt]
\item For every vertex $r$ of $G$, any two Hamiltonian paths of $G$ with first vertex $r$ can be reconfigured
into one another by backbites at the last vertex.
\item The number $N$ is even, and $G$ is not isomorphic to one of the boxes
\[
 P_2\bx P_2\bx P_q\ \ (q\ge2),\qquad P_3\bx P_3\bx P_{2h}\ \ (h\ge1),\qquad P_2\bx P_3\bx P_4,\qquad
 P_2\bx P_3\bx P_5.
\]
\end{enumerate}
\end{theorem}

The opening example belongs to an infinite family. For
$G=P_{2h}\bx P_3\bx P_3$ and $r$ the centre of an end layer of size $3\times3$,
Proposition~\ref{prop:tubes}(ii) gives at least $2^h+1$ components of $R_r(G)$.

For most boxes of dimension three, Theorem~\ref{thm:class} follows from the next theorem. Its proof is the main
part of this paper. We say that a pair $\{m,n\}$ of integers is \emph{allowed} if $m,n\ge3$ and $\{m,n\}$ is
none of $\{3,3\}$, $\{3,4\}$ and $\{3,5\}$.

\begin{theorem}[Stacks with an allowed pair of sides]\label{thm:main}
Let $h\ge1$ be an integer, let $\{m,n\}$ be an allowed pair, let $G=P_{2h}\bx P_m\bx P_n$, and let
$r$ be a vertex of $G$. Then any two Hamiltonian paths of $G$ with first vertex $r$ can be
reconfigured into one another by backbites at the last vertex.
\end{theorem}

The three excluded pairs are necessary for $h=1$. By Theorem~\ref{thm:class}, the pair $\{3,3\}$ is an
exception for every $h$, and the pairs $\{3,4\}$ and $\{3,5\}$ are exceptions for $h=1$ only.

\begin{corollary}[Prescribing the other end and moving both ends]\label{cor:main}
Let $G$ be a box of dimension at least three that satisfies \textup{(a)} of Theorem~\ref{thm:class}.
\begin{enumerate}[label=(\roman*),itemsep=1pt,topsep=3pt]
\item Let $r$ be a vertex of $G$, let $H$ be a Hamiltonian path of $G$ with first vertex $r$, and let $w$ be a vertex of $G$
that is not in the colour class of $r$. Then backbites at the last vertex reconfigure $H$ into a
Hamiltonian path of $G$ with first vertex $r$ and last vertex $w$.
\item Any two Hamiltonian paths of $G$ can be reconfigured into one another by backbites at either
endpoint.
\end{enumerate}
\end{corollary}

Adding edges to a two-layer box may create new Hamiltonian paths. The
next theorem includes them all.

\begin{theorem}[Adding edges to a two-layer box]\label{thm:edges}
Let $\{m,n\}$ be an allowed pair, let $G$ be a graph that contains $P_2\bx P_m\bx P_n$ as a spanning
subgraph, and let $r$ be a vertex of $G$. Then any two Hamiltonian paths of $G$ with first vertex
$r$ can be reconfigured into one another by backbites at the last vertex.
\end{theorem}

The graph $G$ need not be bipartite. Corollary~\ref{cor:cases} gives applications to two layers
with periodic boundary conditions, two layers of the triangular lattice and certain boxes of the
body-centered cubic lattice.

\begin{theorem}[Number of backbites]\label{thm:moves}
There is a constant $c$ such that the following holds for every allowed pair $\{m,n\}$. Let $s=mn$
and $a=\min(m,n)$.
\begin{enumerate}[label=(\roman*),itemsep=1pt,topsep=3pt]
\item In Theorem~\ref{thm:main}, at most $c\,hs^2a$ backbites are needed. When $h=1$, at most
$c\,sa$ backbites are needed.
\item In Theorem~\ref{thm:edges}, at most $c\,(1+k)\,sa$ backbites are needed, where $k$ is the
number of edges of the two Hamiltonian paths that are not edges of $P_2\bx P_m\bx P_n$. We count a shared extra edge twice.
\item If a box $G$ of dimension $d\ge3$ satisfies \textup{(a)} of Theorem~\ref{thm:class}, then at most
$c\,N^{5/2}$ backbites are needed, where $N$ is the number of vertices of $G$. Here $c$ does not depend on
$d$ or on $G$.
\end{enumerate}
\end{theorem}

The box $P_{2h}\bx P_m\bx P_n$ has $N=2hs$ vertices, and $a\le\sqrt s$. So the bounds of
Theorem~\ref{thm:moves}(i) are at most $cN^{5/2}$ and $cN^{3/2}$, respectively. In (ii) we have that
$k\le 4s$, so the bound is at most a constant times $N^{5/2}$ for a graph with $N$ vertices.

\para{Allowing moves at either end.} The author conjectured in~\cite[Conjecture~6.17]{Kdiss}
that $R(G)$ is connected for every box $G$ of dimension at least three.
Corollary~\ref{cor:main}(ii) proves the conjecture for all boxes satisfying
Theorem~\ref{thm:class}(b). The $2\times3\times3$ box shows why an exception to
Theorem~\ref{thm:class}(a) need not be a counterexample to the conjecture.

Cantarella and Nelson~\cite{CN} gave the first proof of the conjecture for an infinite
family of three-dimensional boxes. They proved that $R(G)$ is connected for
$G=P_{2h}\bx P_m\bx P_n$ with $h\ge1$ and $m,n\ge6$. For $h=1$ they also proved that
$R_r(G)$ is connected for every $r$. They submitted their paper to arXiv on 23~December 2026.
We learned of it on 26~December 2026, after we had written a proof of our results.
We knew their earlier paper~\cite{CNsamc}, which states the question and leaves it open.

In the common range, Theorem~\ref{thm:main} keeps the first vertex fixed for every $h$.
Theorem~\ref{thm:class} also settles the fixed-end question for short sides and in higher
dimensions, and Theorem~\ref{thm:moves} gives a polynomial bound on the diameter of $R_r(G)$
whenever Theorem~\ref{thm:class}(a) holds. Cantarella and Nelson report an unverified argument
of an AI system for the remaining three-dimensional boxes with moves at either end.
They do not present that argument in~\cite{CN}.

Both proofs reduce the number of crossings between parts of a box. Both use two properties of
two-layer boxes. Our property \Pone{} is equivalent to the cut condition of
\cite[Definition~A.3]{CN}, as we show in Section~\ref{sec:restrict}. Our property \Ptwo{}
is connectivity with a fixed first vertex. Lemma~A.14 of~\cite{CN} treats extra edges
between opposite colours. In the common two-layer range, their cut condition and fixed-end
connectivity also give Theorem~\ref{thm:edges} by Lemma~\ref{lem:span}.

The inductions differ. Cantarella and Nelson join tiles, some with edges removed, at chosen
vertices. We delete rows from a two-layer box and use a separate joining lemma for slabs of
even thickness. Both projects used OpenAI's Astra and other AI systems, as described
in~\cite{CN} and in our acknowledgements. The Lean formalization of Cantarella and
Nelson~\cite{CNbundle} derives their Theorem~A.1 from the 33 finite assertions of their
Lemma~A.16.

\para{Prescribing the endpoints.} Itai, Papadimitriou and Szwarcfiter~\cite{Itai}
determined which pairs of vertices of a rectangular grid in the plane are joined by a
Hamiltonian path. For a box $G$ of even order and dimension at least three, Simmons~\cite{Simmons}
proved that every two vertices of opposite colours are joined by a Hamiltonian path.
Equivalently, $R_r(G)$ and $R_w(G)$ intersect whenever $r$ and $w$ have opposite colours.
These intersections connect the union $R(G)$ if each $R_r(G)$ is connected.

\para{Rotations and reconfiguration.} In graph theory a backbite is a rotation of a path.
Knuth~\cite{Knuth} traces the move to Euler's memoir on knight's tours~\cite{Euler}.
P\'osa~\cite{Posa} used rotations to find Hamiltonian cycles in random graphs.

Thomason's algorithm~\cite{Thomason} has a simple description in $R_r(G)$.
Suppose that $G$ is cubic and keep only the paths whose first edge is a prescribed edge $rs$.
At the last vertex there are two possible backbites. A backbite changes the first
edge exactly when it adds an edge to $r$. Thus a path has degree one in this subgraph if its
last vertex is adjacent to $r$, and degree two otherwise. Closing the paths of degree one gives
exactly the Hamiltonian cycles through $rs$, each once. Thomason's algorithm follows a path
component from one such cycle to another. The number of steps can be
exponential~\cite{BrianskiSzady}.

A Hamiltonian path is a spanning tree of maximum degree at most two. For spanning trees of
maximum degree at most $\ell$ under single edge replacements, Bousquet et al.~\cite{Bousquet}
proved that reachability is PSPACE-complete for every fixed $\ell\ge3$. They left $\ell=2$ open.
For background on reconfiguration see~\cite{Heuvel,Ito,Nishimura}.

The graph $R(G)$ is connected if $G$ contains the square of a Hamiltonian path~\cite{Ksq}
or satisfies Ore's condition~\cite{Estereg,Kore}. Neither result applies to the boxes of
Theorem~\ref{thm:main}. They are bipartite, whereas the square of a Hamiltonian path contains
a triangle. Two opposite corners are nonadjacent and have degree sum six, less than the
number of vertices.

\para{Switches on paths and cycles.} In rectangular grids in the plane, Nishat and
Whitesides~\cite{NW} studied local moves on Hamiltonian cycles, and Nishat, Srinivasan
and Whitesides~\cite{NSWcomplex,NSWsimple} studied classes of Hamiltonian paths with
prescribed endpoints. A switch on a unit square replaces two opposite edges by the other
two. Pairs of such switches connect all Hamiltonian cycles of a rectangular
grid~\cite{Kdiss,Kcyc}. For Hamiltonian paths, single switches, pairs of switches and
backbites together suffice~\cite[Theorem~5.9]{Kdiss}.

More generally, a switch of size $k$ replaces $k$ edges of a Hamiltonian cycle by $k$
other edges to give a Hamiltonian cycle. Kleer, Patel and Stroh~\cite{KPS} proved that
switches of size at most ten connect all Hamiltonian cycles of an $n$-vertex graph of
minimum degree at least $n/2+7$. Under Ore's condition, switches of size at most four
suffice~\cite{Kore}. For switches of size two, Takaoka~\cite{Takaoka} proved that
deciding reachability is PSPACE-complete in general.

\para{Sampling compact polymers.} A Hamiltonian path in a box models a compact polymer
that visits every lattice site. Mansfield~\cite{Mansfield,MansfieldU} introduced the
backbite in Monte Carlo sampling. For applications see
Oberdorf et al.~\cite{Oberdorf} on the square lattice and~\cite{BohnHeermann,Jacobsen}
on the cubic lattice. When the moves are all backbites at either end, the graph of possible
transitions is $R(G)$. Corollary~\ref{cor:main}(ii) gives its connectivity on the boxes
of Theorem~\ref{thm:class}(b). For the related question of reachability in the sampling
of self-avoiding walks see~\cite[Chapter~9]{MadrasSlade}.

The sampler of Fornasa, Slongo and Micheletti~\cite{FSM} allows intermediate configurations
with several components, including rings. Cantarella and Nelson~\cite{CNsamc} proved its
ergodicity on three-dimensional boxes of even order.

\para{The idea of the proof.} We keep the first vertex fixed throughout.

\emph{Crossing once.} We split a box with two layers into two parts. We want the path to traverse the part
that contains its first vertex, cross to the other part and traverse it. We read the path only on the part
that contains its last vertex. Each time the path leaves this part and returns, we mark the pair of vertices
that are now consecutive. If a backbite removes such a marked pair, then the same backbite on the whole path
removes a crossing. Therefore we prove two assertions at the same time, one about removing marked pairs and
one about connectivity.

\emph{Deleting rows.} Once the path crosses only once, we reconfigure its last part by induction. We choose a
traversal of this part that allows us to delete the last rows and to work in a smaller box. With this
choice, every move in the smaller box can be followed in the original box, with the deleted vertices still
attached. In this way we remove the marked pairs, and we connect the paths that cross only once.

\emph{Stacking boxes.} We stack two-layer boxes. Every excursion from a set of consecutive
layers leaves and returns through the same outer layer. So it suffices to remove marked pairs
whose vertices lie in the same outer layer. We prove that this property and connectivity pass
from two stacks to their union. For higher dimensions we use the same argument with a bipartite
graph containing a spanning rectangular grid in place of each layer.

\begin{figure}[ht]
\centering
\begin{tikzpicture}[x=1cm,y=1cm]
\tikzset{bx/.style={draw=black!65,align=center,font=\small,inner sep=4pt,
 text width=3.7cm, minimum height=1cm},cbx/.style={bx,fill=gray!12},ar/.style={->,line width=.6pt,black!75}}
\node[cbx] (a) at (0,0) {Small boxes\\Appendix~\ref{app:finite}};
\node[bx] (b) at (5,0) {Induction on rows\\Sections~\ref{sec:main}--\ref{sec:attach}, \ref{sec:prepare}--\ref{sec:width}};
\node[bx] (c) at (10,0) {Two layers\\Theorems~\ref{thm:two} and~\ref{thm:three}};
\node[bx] (e) at (0,-1.7) {Exceptional boxes\\Section~\ref{sec:rest}};
\node[bx] (g) at (5,-1.7) {Joining slabs\\Lemma~\ref{lem:join}};
\node[bx] (h) at (10,-1.7) {Adding edges\\Lemma~\ref{lem:span}};
\node[bx] (j) at (5,-3.4) {Classification\\Theorem~\ref{thm:class}};
\node[bx] (k) at (10,-3.4) {Move bound\\Theorem~\ref{thm:moves}};
\draw[ar](a)--(b);\draw[ar](b)--(c);\draw[ar](c)--(h);
\draw[ar](h)--(g);\draw[ar](c.south west)--(g.north east);
\draw[ar](g)--(j);\draw[ar](a)--(e);\draw[ar](e.south)--(0,-3.4)--(j);
\draw[ar](j)--(k);
\end{tikzpicture}
\caption{The main parts of the proof. For higher dimensions we first add edges within the layers. For
the boxes $P_{2h}\bx P_3\bx P_5$ with $h\ge2$ we use the same joining lemma for boxes with four and six
layers.}\label{fig:roadmap}
\end{figure}
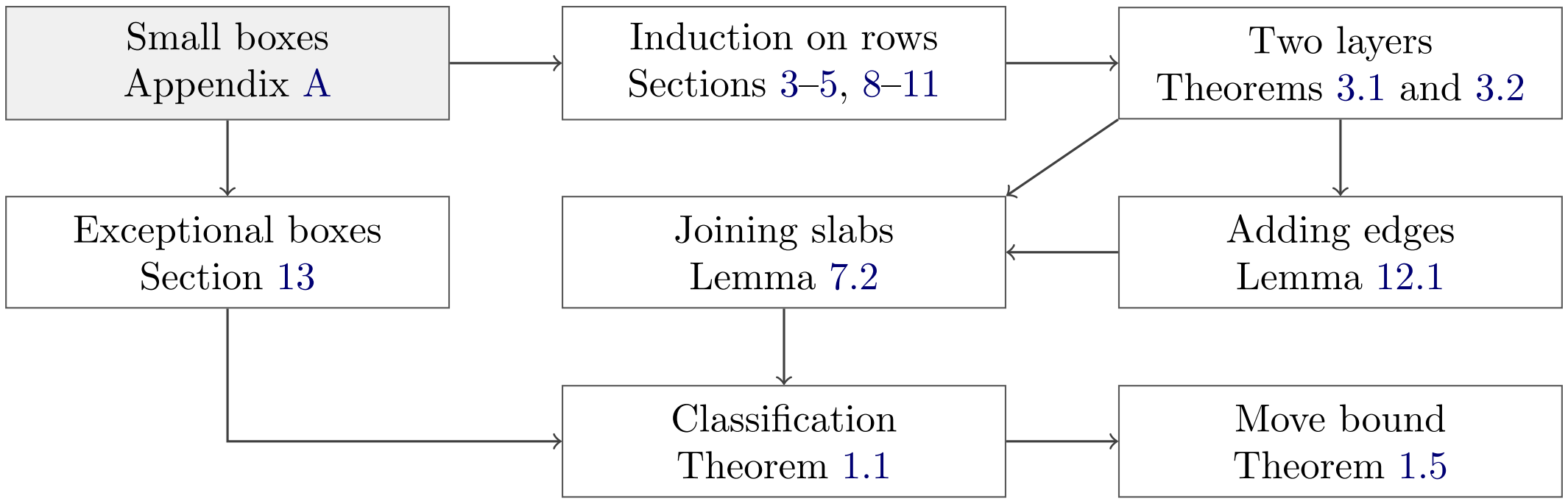

\para{How to read the paper.} Figure~\ref{fig:roadmap} shows how the parts fit together.
Section~\ref{sec:main} gives the induction, and
Sections~\ref{sec:restrict} to~\ref{sec:delete} prove the lemmas that it uses. Together with
the first two rows of Table~\ref{tab:finite} this proves Theorem~\ref{thm:main}
for $m,n\ge4$. Section~\ref{sec:width} treats a side of length three.
Sections~\ref{sec:edges} and~\ref{sec:rest} complete the classification.
The number of moves is bounded separately, in Section~\ref{sec:moves}
and Appendix~\ref{app:count}.

Appendix~\ref{app:finite} states what we check by computer and explains what it shows.
The companion \emph{Verification of the finite cases} proves the reductions
that we use for the check and gives the rules and the results of the searches. The companion, the programs
and the logs are ancillary files of the arXiv version of this paper. Appendix~\ref{app:paths} proves two
lemmas of Section~\ref{sec:layers}. Appendix~\ref{sub:tubesthree} treats the boxes with two sides of length
three.

\section{Definitions and notation}\label{sec:defs}
All graphs are finite and simple. For a graph $G$ and vertices $u$ and $v$ of $G$, we write $u\sim v$
when $u$ and $v$ are adjacent in $G$. For a set $S$ of vertices of $G$, we write $G[S]$ for the
subgraph of $G$ induced by $S$.

\para{Lists.} Let $G$ be a graph with $N\ge2$ vertices. A \emph{list} of $G$ is an ordering
$\lambda=(v_1,\dots,v_N)$ of the vertices of $G$ in which each pair $\{v_i,v_{i+1}\}$ of consecutive
vertices is declared either \emph{ordinary} or \emph{marked}. Every ordinary pair must be an edge of
$G$. A marked pair may be any pair of distinct vertices, and it may be an edge of $G$. We call $v_1$
the \emph{first vertex} and $v_N$ the \emph{last vertex} of $\lambda$. For $i\le N-1$ we say that
$v_i$ \emph{is followed by} $v_{i+1}$. A list with no marked pair is a Hamiltonian path of $G$
together with a choice of its first vertex, and we treat the two as the same object. We also call a marked
pair of $\lambda$ a \emph{mark} of $\lambda$.

We care about lists for the following reason. Let $H$ be a Hamiltonian path of $G$ and let $S$ be a
set of vertices of $G$. The vertices of $S$, taken in the order of $H$, form a list of $G[S]$ once
we mark the pairs between which $H$ leaves $S$. Our aim is always to remove a marked pair by a
move, and the results below say when this is possible.

For a sequence $X$ of vertices, we write $\rev{X}$ for $X$ in the reverse order.

\begin{figure}[ht]
\centering
\begin{tikzpicture}[x=0.85cm,y=0.9cm]
  \foreach \x/\l in {0/{v_1},1.2/{v_j},2.2/{v_{j+1}},3.4/{},4.4/{v_N}} {\node[lab,below=2pt] at (\x,0) {$\l$};}
  \draw[hp] (0,0)--(1.2,0) node[midway,fill=white,inner sep=1.5pt,text=black]{\small$\cdots$};
  \draw[removed] (1.2,0)--(2.2,0);
  \draw[hp] (2.2,0)--(3.4,0) node[midway,fill=white,inner sep=1.5pt,text=black]{\small$\cdots$};
  \draw[hp] (3.4,0)--(4.4,0);
  \draw[hp] (1.2,0) to[bend left=38] (4.4,0);
  \foreach \x in {1.2,2.2,3.4} \node[vtx] at (\x,0) {};
  \node[endp] at (0,0) {}; \node[endp] at (4.4,0) {};
\end{tikzpicture}
\caption{The backbite $\bb(v_N,v_j)$. Pairs of the result are drawn in cyan, and the pair that the
backbite cuts is drawn in orange. The hollow vertices are the first and the last vertex of the list
before the backbite. The last vertex of the result is $v_{j+1}$.}\label{fig:bb}
\end{figure}
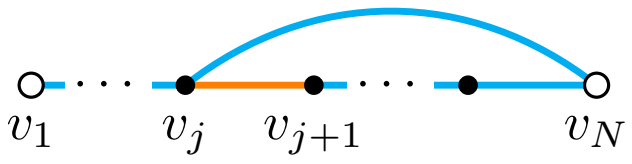

\para{Backbites.} Let $\lambda=(v_1,\dots,v_N)$ be a list of $G$ and let $v_j$ be a neighbour of
$v_N$ in $G$ with $j\le N-1$. We call $v_j$ the \emph{pivot}. The \emph{backbite} $\bb(v_N,v_j)$ is defined as follows. If
$j\le N-2$, its result is the list
\[
 (v_1,\dots,v_j,\,v_N,v_{N-1},\dots,v_{j+1}),
\]
in which the pair $\{v_j,v_N\}$ is ordinary and every other pair keeps the status that it has in
$\lambda$. If $j=N-1$, its result is $\lambda$ with the pair $\{v_{N-1},v_N\}$ declared ordinary.
In both cases we say that the backbite \emph{cuts} the pair $\{v_j,v_{j+1}\}$. We only use the case
$j=N-1$ when the pair $\{v_{N-1},v_N\}$ is marked. See Figure~\ref{fig:bb}. A \emph{move} on a list
is a backbite at its last vertex. There is no other move in this paper, so the first vertex of a
list never changes. The following observation follows from the definitions.

\begin{observation}[Effect of a move]\label{obs:moves}
Let $\lambda$ be a list of a graph $G$ and let $\lambda'$ be the result of a move on $\lambda$.
\begin{enumerate}[label=(\roman*),itemsep=1pt,topsep=3pt]
\item The lists $\lambda$ and $\lambda'$ have the same first vertex.
\item Assume that the move does not cut a marked pair. Then $\lambda$ and $\lambda'$ have the same
marked pairs, and there is a move on $\lambda'$ with result $\lambda$ that does not cut a marked pair.
\item Assume that $G$ is bipartite and that the move does not cut a marked pair. Then the last
vertices of $\lambda$ and $\lambda'$ are in the same colour class of $G$.
\end{enumerate}
\end{observation}

\para{Reachable lists and cuts.} Let $\lambda$ and $\mu$ be lists of a graph $G$. We say that $\mu$
is \emph{reachable} from $\lambda$ if there is a sequence of lists of $G$ that starts with
$\lambda$ and ends with $\mu$, in which every list after the first is the result of a move on the
list before it that does not cut a marked pair. The sequence may consist of $\lambda$ alone. By
Observation~\ref{obs:moves}, if $\mu$ is reachable from $\lambda$, then $\lambda$ is reachable from
$\mu$, and the two lists have the same first vertex and the same marked pairs. We say that a list
$\lambda$ \emph{has a cut} if there is a move that cuts a marked pair on some list reachable from
$\lambda$. So if $\mu$ is reachable from $\lambda$, then $\lambda$ has a cut if and only if $\mu$
has a cut. A list with no marked pair has no cut.

Two Hamiltonian paths of $G$ with the same first vertex can be reconfigured into one another by
backbites at the last vertex if and only if one is reachable from the other.

\para{The two properties.} The following two properties of a graph $G$ are used throughout.
\begin{enumerate}[label=\textup{(P\arabic*)},itemsep=1pt,topsep=3pt]
\item Every list of $G$ with at least one marked pair has a cut.
\item Any two Hamiltonian paths of $G$ with the same first vertex are reachable from one another.
\end{enumerate}
Property \Ptwo{} is what the theorems of Section~\ref{sec:intro} assert. Property \Pone{} is what
allows us to put two parts of a box together. If two graphs are isomorphic and one of them has
\Pone{} or \Ptwo, then so does the other.

\para{Black and white.} Let $G$ be a bipartite graph. Whenever a list of $G$ is given, we call the
vertices in the colour class of its last vertex \emph{black} and the other vertices \emph{white}. By
Observation~\ref{obs:moves}(iii), a list and the lists reachable from it have the same black
vertices. The neighbours of the last vertex are white, so in a backbite $\bb(z,y)$ the vertex $y$
is white.

\para{Plain vertices.} We say that a vertex $v$ is \emph{plain in} a list $\lambda$ if $v$ is not
the first vertex of $\lambda$ and is in no marked pair of $\lambda$. The lists reachable from $\lambda$
have the first vertex and the marked pairs of $\lambda$, so $v$ is then plain in each of them.

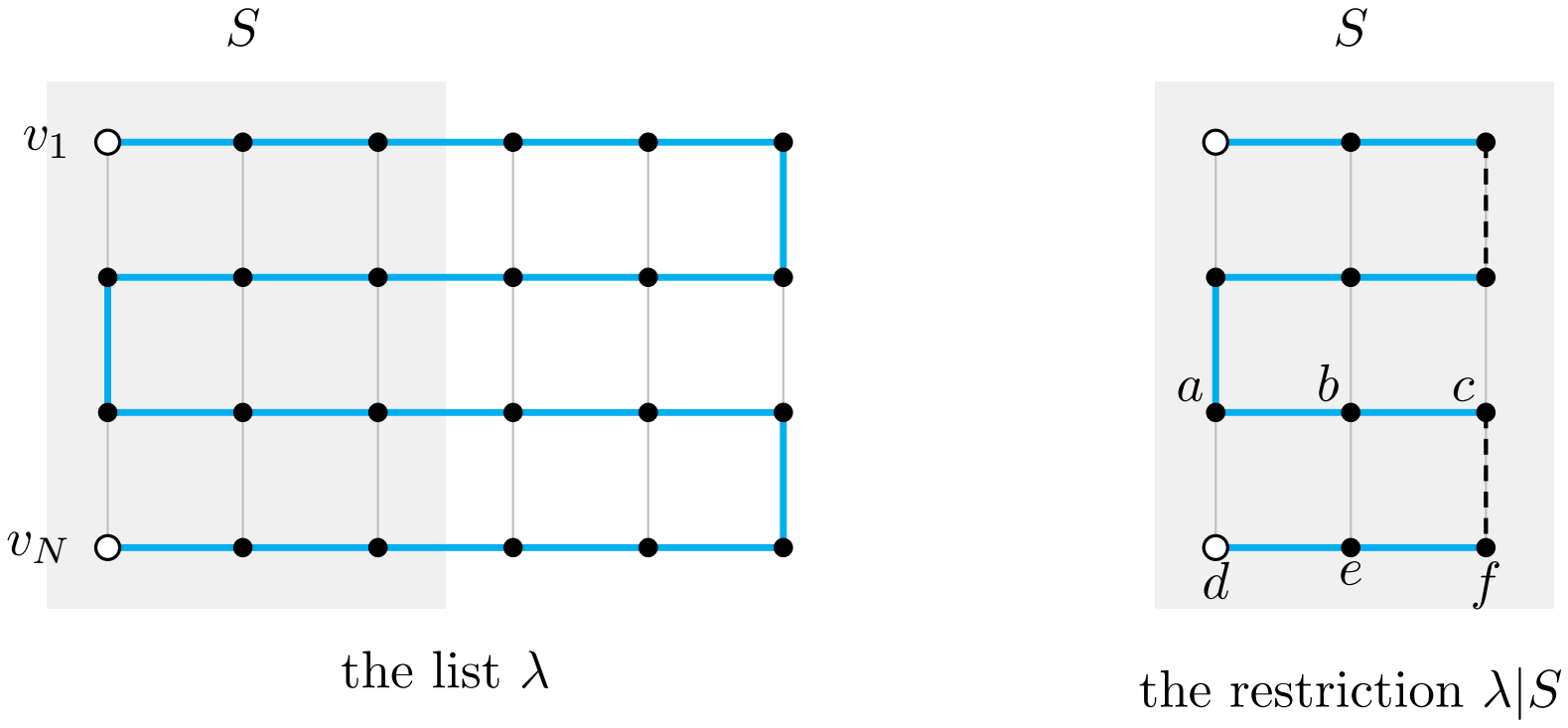
\begin{figure}[ht]
\centering
\begin{tikzpicture}[x=0.9cm,y=0.9cm]
  \begin{scope}
    \fill[gray!12] (0.55,0.55) rectangle (3.5,4.45);
    \foreach \x in {1,...,6} \foreach \y in {1,...,4} {
      \ifnum\x<6 \draw[gedge] (\x,\y)--(\x+1,\y); \fi
      \ifnum\y<4 \draw[gedge] (\x,\y)--(\x,\y+1); \fi }
    \draw[hp] (1,4)--(6,4)--(6,3)--(1,3)--(1,2)--(6,2)--(6,1)--(1,1);
    \foreach \x in {1,...,6} \foreach \y in {1,...,4} \node[vtx] at (\x,\y) {};
    \node[endp] at (1,4) {}; \node[endp] at (1,1) {};
    \node[lab,left=3pt] at (1,4) {$v_1$}; \node[lab,left=3pt] at (1,1) {$v_N$};
    \node[lab] at (2,4.85) {$S$};
    \node[lab] at (3.5,0.1) {the list $\lambda$};
  \end{scope}
  \begin{scope}[shift={(8.2,0)}]
    \fill[gray!12] (0.55,0.55) rectangle (3.5,4.45);
    \foreach \x in {1,...,3} \foreach \y in {1,...,4} {
      \ifnum\x<3 \draw[gedge] (\x,\y)--(\x+1,\y); \fi
      \ifnum\y<4 \draw[gedge] (\x,\y)--(\x,\y+1); \fi }
    \draw[hp] (1,4)--(3,4);
    \draw[hp] (3,3)--(1,3)--(1,2)--(3,2);
    \draw[hp] (3,1)--(1,1);
    \draw[mk] (3,4)--(3,3);
    \draw[mk] (3,2)--(3,1);
    \foreach \x in {1,...,3} \foreach \y in {1,...,4} \node[vtx] at (\x,\y) {};
    \node[endp] at (1,4) {}; \node[endp] at (1,1) {};
    \foreach \xx/\aa/\bbx in {1/a/d,2/b/e,3/c/f}{
       \node[font=\small,anchor=south east,inner sep=2pt] at (\xx,2) {$\aa$};
       \node[font=\small,anchor=north,inner sep=2.5pt] at (\xx,1) {$\bbx$}; }
    \node[lab] at (2,4.85) {$S$};
    \node[lab] at (2,-0.08) {the restriction $\lambda|S$};
  \end{scope}
\end{tikzpicture}
\caption{Left: a Hamiltonian path $\lambda$ of a grid, and a set $S$ of vertices, shaded. With the
partition of the vertex set into $S$ and its complement, the list $\lambda$ has four crossings.
Right: the restriction $\lambda|S$. Its two marked pairs are dashed. Both are edges of the grid, but
their vertices are not consecutive in $\lambda$.}\label{fig:restrict}
\end{figure}

\para{Restriction.} Let $\lambda$ be a list of a graph $G$ and let $S$ be a set of at least two
vertices of $G$. The \emph{restriction} $\lambda|S$ is the list of $G[S]$ in which the vertices of
$S$ appear in the order in which they appear in $\lambda$. A pair of $\lambda|S$ is ordinary if its
two vertices are consecutive in $\lambda$ and form an ordinary pair of $\lambda$, and it is marked
otherwise. See Figure~\ref{fig:restrict}. If two vertices are consecutive in $\lambda|S$ but not in
$\lambda$, we call the part of $\lambda$ between them an \emph{excursion} from $S$. We say that $\lambda$
\emph{ends with a Hamiltonian path
of $G[S]$} if $S$ contains the last vertex of $\lambda$ and $\lambda|S$ has no marked pair. In that
case the vertices of $S$ are the last $|S|$ vertices of $\lambda$, and $\lambda|S$ is a Hamiltonian
path of $G[S]$.

\para{Crossings.} Assume that the vertex set of $G$ is partitioned into sets $S_1,\dots,S_k$. A
\emph{crossing} of a list $\lambda$ of $G$ is an ordinary pair of $\lambda$ whose two vertices are
in different sets of the partition. We write $\kappa(\lambda)$ for the number of crossings of
$\lambda$. The partition will be clear from the context.

\para{What a cut does.} Consider the six labelled vertices in the right-hand drawing of
Figure~\ref{fig:restrict}. The list $\lambda$ ends with $(a,b,c,X,f,e,d)$, where $X$ is the
excursion from $S$ between $c$ and $f$. So the pair $\{c,f\}$ is marked in $\lambda|S$. We make three
backbites, with the pivots $a$, $e$ and $c$ in this order. The following table shows the last part of each
list. A vertical line between two vertices stands for a mark.
\[
\begin{array}{c@{\qquad}l@{\qquad}l}
 \text{pivot}&\text{whole path}&\text{restriction to }S\\[2pt]
  & a\,b\,c\,X\,f\,e\,d & a\,b\,c\mid f\,e\,d\\
 a& a\,d\,e\,f\,\rev X\,c\,b & a\,d\,e\,f\mid c\,b\\
 e& a\,d\,e\,b\,c\,X\,f & a\,d\,e\,b\,c\mid f\\
 c& a\,d\,e\,b\,c\,f\,\rev X & a\,d\,e\,b\,c\,f
\end{array}
\]
The third backbite cuts the mark of the restriction. On the whole path, the same backbite replaces the edge
from $c$ to the first vertex of $X$ by the edge $\{c,f\}$. Then the path has three crossings instead of
four, and its last vertex is outside $S$. In the restriction, the pivot $c$ is the vertex before the last
vertex. This is the case $j=N-1$ in the definition of a backbite.

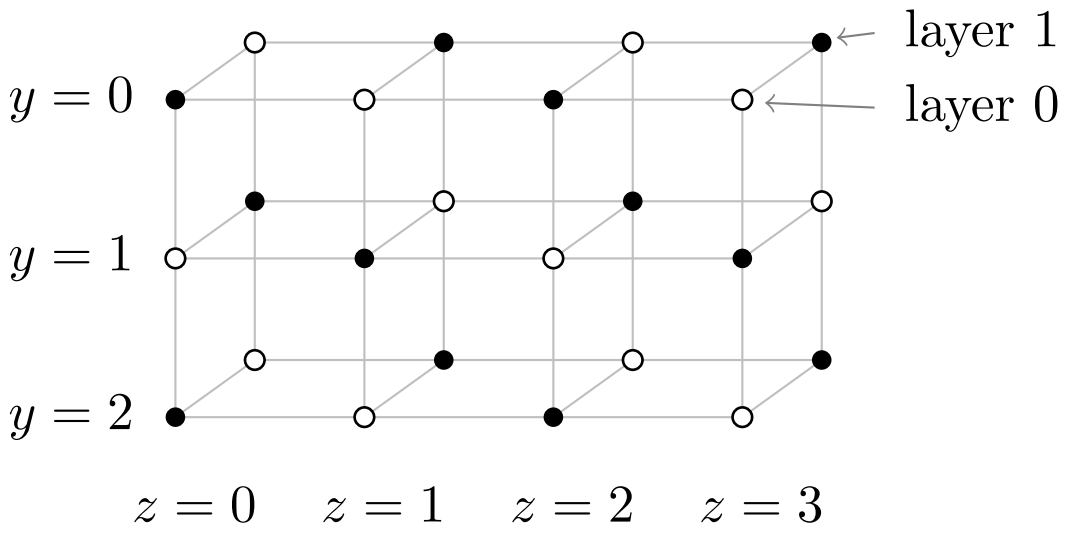
\begin{figure}[ht]
\centering
\begin{tikzpicture}[x=1.25cm,y=1.05cm]
  \def\ox{0.42}\def\oy{0.36}
  \foreach \z in {0,...,3} \foreach \y in {0,...,2} {
    \ifnum\z<3 \draw[gedge] (\z+\ox,-\y+\oy)--(\z+1+\ox,-\y+\oy); \fi
    \ifnum\y<2 \draw[gedge] (\z+\ox,-\y+\oy)--(\z+\ox,-\y-1+\oy); \fi
    \draw[gedge] (\z,-\y)--(\z+\ox,-\y+\oy); }
  \foreach \z in {0,...,3} \foreach \y in {0,...,2} {
    \ifnum\z<3 \draw[gedge] (\z,-\y)--(\z+1,-\y); \fi
    \ifnum\y<2 \draw[gedge] (\z,-\y)--(\z,-\y-1); \fi }
  \foreach \z in {0,...,3} \foreach \y in {0,...,2} {
    \pgfmathtruncatemacro{\prty}{mod(\y+\z,2)}
    \ifnum\prty=0 \node[vtx] at (\z,-\y) {}; \node[wvtx] at (\z+\ox,-\y+\oy) {};
    \else \node[wvtx] at (\z,-\y) {}; \node[vtx] at (\z+\ox,-\y+\oy) {}; \fi }
  \foreach \z in {0,...,3} \node[lab] at (\z+0.1,-2.55) {$z=\z$};
  \foreach \y in {0,...,2} \node[lab,left=4pt] at (0,-\y) {$y=\y$};
  \node[lab,anchor=west] at (3.75,0.42) {layer $1$};
  \node[lab,anchor=west] at (3.75,-0.05) {layer $0$};
  \draw[gray,->] (3.7,0.42)--(3.5,0.39);
  \draw[gray,->] (3.7,-0.05)--(3.12,-0.02);
\end{tikzpicture}
\caption{The box $\B34$. Layer $0$ is drawn in front of layer $1$. The rows are horizontal and the
columns are vertical. The two colour classes are drawn filled and hollow.}\label{fig:box}
\end{figure}

\para{Boxes with two layers.} For integers $m,n\ge2$ we write $\B mn$ for the graph
$P_2\bx P_m\bx P_n$. Its vertices are the triples $(x,y,z)$ of integers with $0\le x\le1$,
$0\le y\le m-1$ and $0\le z\le n-1$. Two vertices are adjacent when they differ by one in exactly
one coordinate and agree in the other two. A reflection reverses any chosen subset of the coordinates. For a fixed value of $x$, of $y$ or of $z$, the set of
vertices with that coordinate is \emph{layer}~$x$, \emph{row}~$y$ or \emph{column}~$z$,
respectively. See Figure~\ref{fig:box}. The graph $\B mn$ is bipartite. The parity of $x+y+z$ gives
its two colour classes, and each of them has $mn$ vertices. A set of $k\ge2$ consecutive rows of
$\B mn$ induces a copy of $\B kn$. The map $(x,y,z)\mapsto(x,z,y)$ is an isomorphism from $\B mn$
to $\B nm$ that exchanges rows and columns. So $\B mn$ has \Pone{} if and only if $\B nm$ has
\Pone, and the same holds for \Ptwo.

For an integer $h\ge1$, the vertices of $P_{2h}\bx P_m\bx P_n$ are the triples $(x,y,z)$ with
$0\le x\le 2h-1$ and with $y$ and $z$ as above. For $1\le i\le h$, layers $2i-2$ and $2i-1$
together induce a copy of $\B mn$.

\section{The induction on the side lengths}\label{sec:main}
Theorem~\ref{thm:main} follows from three results. The first two are for
boxes with two layers, and the third puts copies of such a box on top of one another.

\begin{theorem}[Sides at least four, computer-assisted]\label{thm:two}
Let $m$ and $n$ be integers such that $m,n\ge4$, or such that $\{m,n\}$ is $\{3,6\}$ or $\{3,7\}$.
Then the box $\B mn$ has \Pone{} and \Ptwo.
\end{theorem}

\begin{theorem}[A side of length three, computer-assisted]\label{thm:three}
Let $n\ge3$ be an integer. If $n\ge6$, then the box $\B3n$ has \Pone{} and \Ptwo. If $n\le5$, then
$\B3n$ has neither \Pone{} nor \Ptwo.
\end{theorem}

\begin{lemma}[Stacks]\label{lem:stack}
Let $m,n\ge3$ be integers. If $\B mn$ has \Pone{} and \Ptwo, then
$P_{2h}\bx P_m\bx P_n$ has \Ptwo{} for every $h\ge1$.
\end{lemma}

\begin{proof}[Proof of Theorem~\ref{thm:main}]
Let $h$, $m$, $n$ and $G$ be as in Theorem~\ref{thm:main}. By Theorem~\ref{thm:two} if $m,n\ge4$,
and by Theorem~\ref{thm:three} otherwise, the box $\B mn$ has \Pone{} and \Ptwo. By
Lemma~\ref{lem:stack}, the graph $G$ has \Ptwo. This is the assertion of
Theorem~\ref{thm:main}.
\end{proof}

Corollary~\ref{cor:main} follows from Theorem~\ref{thm:class}, which is proved in Section~\ref{sec:rest}. We give
the argument here.

\begin{proof}[Proof of Corollary~\ref{cor:main}]
By Theorem~\ref{thm:class}, the box $G$ has an even side $2h$. We divide the other sides into two groups, neither
of which is empty, and we let $m$ and $n$ be the products of the sides of the two groups. The product of the paths
of each group has a Hamiltonian path. So $G$ contains a copy $B$ of $P_{2h}\bx P_m\bx P_n$ as a spanning subgraph,
and the two graphs have the same colour classes since $B$ is connected.

\emph{Proof of (i).} By Lemma~\ref{lem:Apaths}(i), there is a Hamiltonian path $K$ of $B$ with first vertex $r$ and
last vertex $w$. By \textup{(a)}, backbites at the last vertex reconfigure $H$ into $K$. \emph{End of proof for (i).}

\emph{Proof of (ii).} Let $H$ and $H'$ be Hamiltonian paths of $G$. Choose an endpoint $x$ of $H$ and the endpoint $y$ of $H'$ of the other
colour. There is exactly one such endpoint because $G$ is bipartite and has even order.
By (i), keeping $x$ fixed, we can give $H$ the other endpoint $y$. Read the resulting path
and $H'$ from $y$. By \textup{(a)} we can reconfigure one into the other, keeping $y$ fixed.
This is also the two-endpoint argument of~\cite{CN}. \emph{End of proof for (ii).}
\end{proof}

It remains to prove Theorems~\ref{thm:two} and~\ref{thm:three} and Lemma~\ref{lem:stack}.
Lemma~\ref{lem:stack} is proved in Section~\ref{sec:stack}, and Theorem~\ref{thm:three} in
Section~\ref{sec:width}. In the rest of this section we prove Theorem~\ref{thm:two} from the
results that we state now.

\para{Restriction.} The first result says how the moves on the restriction of a list to a set $S$
act on the list itself.

\begin{lemma}[Restriction]\label{lem:restrict}
Let $\lambda$ be a list of a graph $G$ with last vertex $z$, let $S$ be a set of at least two
vertices of $G$ with $z\in S$, and let $\mu=\lambda|S$.
\begin{enumerate}[label=(\roman*),itemsep=1pt,topsep=3pt]
\item Consider a move on $\mu$ that does not cut a marked pair of $\mu$, and let $\mu_1$ be its
result. Then the same backbite is a move on $\lambda$ that does not cut a marked pair of $\lambda$.
Its result $\lambda_1$ satisfies $\lambda_1|S=\mu_1$. The lists $\lambda$ and $\lambda_1$ have the
same ordinary pairs with at least one vertex outside $S$.
For each marked pair of $\mu$, the segment of $\lambda$ from one of its vertices to the
other is kept in $\lambda_1$, possibly reversed, with the status of each pair unchanged.
\item Consider a backbite $\bb(z,y)$ on $\mu$ that cuts a marked pair of $\mu$. Then $\bb(z,y)$ is
a move on $\lambda$, and one of the following holds.
\begin{enumerate}[label=\textup{(\alph*)},itemsep=1pt,topsep=2pt]
\item The move $\bb(z,y)$ on $\lambda$ cuts a marked pair of $\lambda$.
\item The move $\bb(z,y)$ on $\lambda$ cuts an ordinary pair $\{y,y'\}$ of $\lambda$ with
$y'\notin S$. Every other ordinary pair of $\lambda$ with at least one vertex outside $S$ is an
ordinary pair of its result, and the result has no further ordinary pair with a vertex outside $S$.
\end{enumerate}
\end{enumerate}
\end{lemma}

\begin{corollary}[Fewest crossings]\label{cor:min}
Let $G$ be a graph whose vertex set is partitioned into sets $S_1,\dots,S_k$ with at least two
vertices each. Let $\lambda$ be a list of $G$ that has no cut. Among the lists reachable from
$\lambda$, let $\lambda'$ be one with the fewest crossings, and let $S$ be the set of the partition
that contains the last vertex of $\lambda'$.
\begin{enumerate}[label=(\roman*),itemsep=1pt,topsep=3pt]
\item The restriction $\lambda'|S$ has no cut.
\item Assume that $G[S]$ has \Pone. Then $\lambda'$ ends with a Hamiltonian path of $G[S]$.
\end{enumerate}
\end{corollary}

Lemma~\ref{lem:restrict} and Corollary~\ref{cor:min} are proved in Section~\ref{sec:restrict}.

\para{Deleting and adding rows.} The next two lemmas are about a box $\B tq$ and the set $S$ of its
rows from some row on. In both, the last $d$ rows of the box are set aside, and what is left is a
copy of $\B{t-d}q$. We take $d=2$ when $q\ge4$ and $d=3$ when $q=3$. Only the case $d=2$ is used for
Theorem~\ref{thm:two}. The first lemma finds a cut for a list that ends with a Hamiltonian path of
$G[S]$. The second shows that the Hamiltonian paths that end in this way are reachable from one
another. They use the same construction, with a finite check for three columns.

\begin{lemma}[Deleting rows]\label{lem:delete}
Let $q\ge3$ be an integer, and let $d=2$ if $q\ge4$ and $d=3$ if $q=3$. Let $t\ge d+2$ be an integer
and let $G=\B tq$. Let $k$ be an integer with $1\le k\le t-d-1$, and let $S$ be the set of vertices
of $G$ in rows $k,\dots,t-1$. Let $\lambda$ be a list of $G$ with at least one marked pair that ends
with a Hamiltonian path of $G[S]$. Assume that $G[S]$ has \Ptwo{} and that $\B{t-d}q$ has \Pone.
Then $\lambda$ has a cut.
\end{lemma}

\begin{lemma}[Adding rows]\label{lem:add}
Let $q$, $d$, $t$, $G$, $k$ and $S$ be as in Lemma~\ref{lem:delete}, and let $r$ be a vertex of $G$
in one of the rows $0,\dots,k-1$. Assume that $G[S]$ and $\B{t-d}q$ have \Ptwo. Then all Hamiltonian
paths of $G$ with first vertex $r$ that end with a Hamiltonian path of $G[S]$ are reachable from one
another.
\end{lemma}

\begin{figure}[ht]
\centering
\begin{tikzpicture}[x=.92cm,y=.92cm]
\foreach \s in {0,5,10}{
 \begin{scope}[shift={(\s,0)}]
    \draw[gray!45] (0,0) rectangle (2.5,-2.75);
    \foreach \k in {1,2,4} \draw[gray!45] (0,-.55*\k)--(2.5,-.55*\k);
    \ifnum\s=10
      \draw[gray!60,densely dotted] (0,-2.75) rectangle (2.5,-3.85);
      \draw[gray!60,densely dotted] (0,-3.30)--(2.5,-3.30);
    \else
      \draw[gray!45] (0,-2.75) rectangle (2.5,-3.85);
      \draw[gray!45] (0,-3.30)--(2.5,-3.30);
    \fi
    \draw[line width=.8pt] (-.11,-1.65)--(2.61,-1.65);
    \draw[mk] (.35,-1.35)--(.35,-1.95);
    \node[vtx] at (.35,-1.35) {}; \node[vtx] at (.35,-1.95) {};
    \ifnum\s=0
     \draw[hp] (.35,-.25)--(.35,-1.35);
     \draw[hp] (.35,-1.95) .. controls (.35,-3.76) and (.87,-3.82) .. (.87,-1.65)
       .. controls (.87,-.14) and (1.35,-.12) .. (1.35,-1.65)
       .. controls (1.35,-4.20) and (1.82,-4.20) .. (1.82,-1.65)
       .. controls (1.82,-.15) and (2.23,-.20) .. (2.23,-1.65) --(2.23,-3.50);
     \node[endp] at (2.23,-3.50) {};
    \else
     \draw[hp] (.35,-.25) --(1.95,-.25)
       .. controls (2.38,-.25) and (2.38,-.8) .. (1.95,-.8)--(.82,-.8)
       .. controls (.38,-.8) and (.35,-.96) .. (.35,-1.35);
     \draw[hp] (.35,-1.95)--(1.95,-1.95)
       .. controls (2.38,-1.95) and (2.38,-2.47) .. (1.95,-2.47)--(.58,-2.47);
     \ifnum\s=5
       \draw[hp] (.58,-2.47) .. controls (.13,-2.47) and (.13,-3.02) .. (.58,-3.02)--(1.95,-3.02)
       .. controls (2.38,-3.02) and (2.38,-3.57) .. (1.95,-3.57)--(.35,-3.57);
       \node[endp] at (.35,-3.57) {};
     \else \node[endp] at (.58,-2.47) {}; \fi
    \fi
    \node[endp] at (.35,-.25) {}; \node[font=\small,anchor=east] at (-.05,-.25) {$r$};
 \end{scope}}
\node[lab,anchor=east] at (-.16,-.88) {$u$ rows};
\node[lab,anchor=east] at (-.16,-2.75) {$v$ rows};
\node[lab,anchor=west] at (12.5,-3.30) {$d$ rows};
\draw[->] (2.74,-1.65)--(4.76,-1.65) node[midway,above,lab]{Cor.~\ref{cor:min}};
\draw[->] (7.74,-1.65)--(9.76,-1.65) node[midway,above,lab]{Lemma~\ref{lem:delete}};
\node[lab] at (1.25,-4.22) {$\B tq$, $t=u+v$};
\node[lab] at (6.25,-4.22) {fewest crossings};
\node[lab] at (11.25,-4.22) {$\B{t-d}q$};
\end{tikzpicture}
\caption{The proof of \Pone{} in Proposition~\ref{prop:rule}. The dashed pair is marked in all three lists.
It is not a crossing, because a crossing is an ordinary pair. The list in the middle has the fewest
crossings. The list on the right is obtained by deleting the last $d$ rows. If it has a cut, then the list
in the middle has a cut.}\label{fig:induct}
\end{figure}
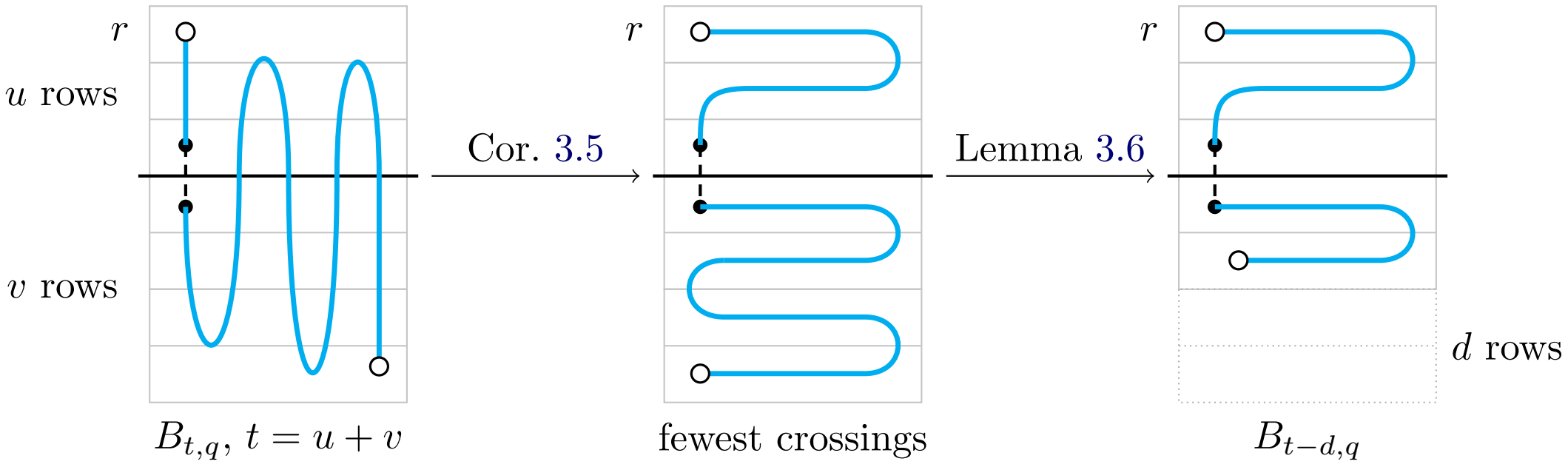

Lemmas~\ref{lem:delete} and~\ref{lem:add} are proved in Sections~\ref{sec:delete} and~\ref{sec:addrows}, respectively. Together with
Corollary~\ref{cor:min} they show the following rule, which carries the induction. See Figure~\ref{fig:induct}.

\begin{proposition}[The induction step]\label{prop:rule}
Let $q$ and $d$ be as in Lemma~\ref{lem:delete}, and let $u$ and $v$ be integers with $u,v\ge d+1$.
Assume that $\B uq$, $\B vq$ and $\B{u+v-d}q$ have \Pone{} and \Ptwo. Then $\B{u+v}q$ has \Pone{} and
\Ptwo.
\end{proposition}

\begin{proof}
Let $t=u+v$ and $G=\B tq$, and let $r$ be a vertex of $G$. Let $S_1$ be the set of the vertices in the first
$u$ rows of $G$, and let $S_2$ be the set of the vertices in the last $v$ rows. By reversing the order of the
rows and exchanging $u$ and $v$ if necessary, we may assume that $r\in S_1$.

Consider the lists of $G$ with first vertex $r$ that have no cut. We put two of them into the same class if
they are reachable from one another. In each class we choose a list with the fewest crossings between $S_1$
and $S_2$. Both $G[S_1]$ and $G[S_2]$ have \Pone. By Corollary~\ref{cor:min}(ii), each chosen list ends with
a Hamiltonian path of $G[S_1]$ or of $G[S_2]$. It is $G[S_2]$, since $r\in S_1$ and $S_2$ is nonempty.

We apply Lemmas~\ref{lem:delete} and~\ref{lem:add} with $k=u$. This is possible, because $u\le t-d-1$, the
box $G[S_2]$ has \Ptwo, and $\B{t-d}q$ has both properties. By Lemma~\ref{lem:delete}, a chosen list with a
mark has a cut. So no chosen list has a mark. Lists that are reachable from one another have the same marks.
So no list with first vertex $r$ and without a cut has a mark. This proves \Pone.

Thus the chosen lists are Hamiltonian paths. By Lemma~\ref{lem:add}, they are reachable from one another. A
Hamiltonian path with first vertex $r$ has no cut, so it is in one of the classes. So there is only one
class, and it contains all Hamiltonian paths with first vertex $r$. This proves \Ptwo.
\end{proof}

\para{The nine boxes.} The induction starts from the following five boxes and four more below.

\begin{proposition}[Five initial boxes, computer-assisted]\label{prop:base}
The boxes $\B44$, $\B54$, $\B55$, $\B36$ and $\B37$ have \Pone{} and \Ptwo.
\end{proposition}

For the other four boxes the rule would require a part with three rows.
The boxes $\B34$ and $\B35$ do not have \Pone, so we take the following cases separately.

\begin{proposition}[Four further boxes, computer-assisted]\label{prop:four}
The boxes $\B64$, $\B65$, $\B74$ and $\B75$ have \Pone{} and \Ptwo.
\end{proposition}

These two propositions are the first two rows of Table~\ref{tab:finite} in Appendix~\ref{app:finite}.

\begin{proof}[Proof of Theorem~\ref{thm:two}]
Proposition~\ref{prop:base} covers $\B36$ and $\B37$.
For the other boxes we order the sides so that $4\le q\le t$
and use induction on $t+q$. In each application of
Proposition~\ref{prop:rule} we have $d=2$.

Assume first that $t\ge8$. We use Proposition~\ref{prop:rule} with $u=4$ and $v=t-4$. The three boxes in its
hypothesis have $4$, $t-4$ and $t-2$ rows and $q$ columns. These numbers are at least four, and in each case
the sum of the numbers of rows and columns is smaller than $t+q$. By the induction hypothesis, the three
boxes have \Pone{} and \Ptwo.

Assume now that $t\le7$. If $q\le5$, then the box is one of the boxes of Propositions~\ref{prop:base}
and~\ref{prop:four}. It remains to consider $6\le q\le t\le7$. We use Proposition~\ref{prop:rule} with $u=3$
and $v=t-3$. The numbers $3$, $t-3$ and $t-2$ are in $\{3,4,5\}$, and $q$ is $6$ or $7$. After exchanging rows
and columns, the three boxes are boxes of Propositions~\ref{prop:base} and~\ref{prop:four}, so they have
\Pone{} and \Ptwo.
\end{proof}

It remains to prove the results on restrictions and on rows, and Lemma~\ref{lem:stack}.
Section~\ref{sec:restrict} treats restrictions. In Section~\ref{sec:attach} we attach a set of vertices to a
list. We use this for stacks in Sections~\ref{sec:layers} and~\ref{sec:stack}, and for changing the number of
rows in Sections~\ref{sec:prepare} to~\ref{sec:delete}.

\section{Restrictions}\label{sec:restrict}
In this section we prove Lemma~\ref{lem:restrict} and Corollary~\ref{cor:min}.

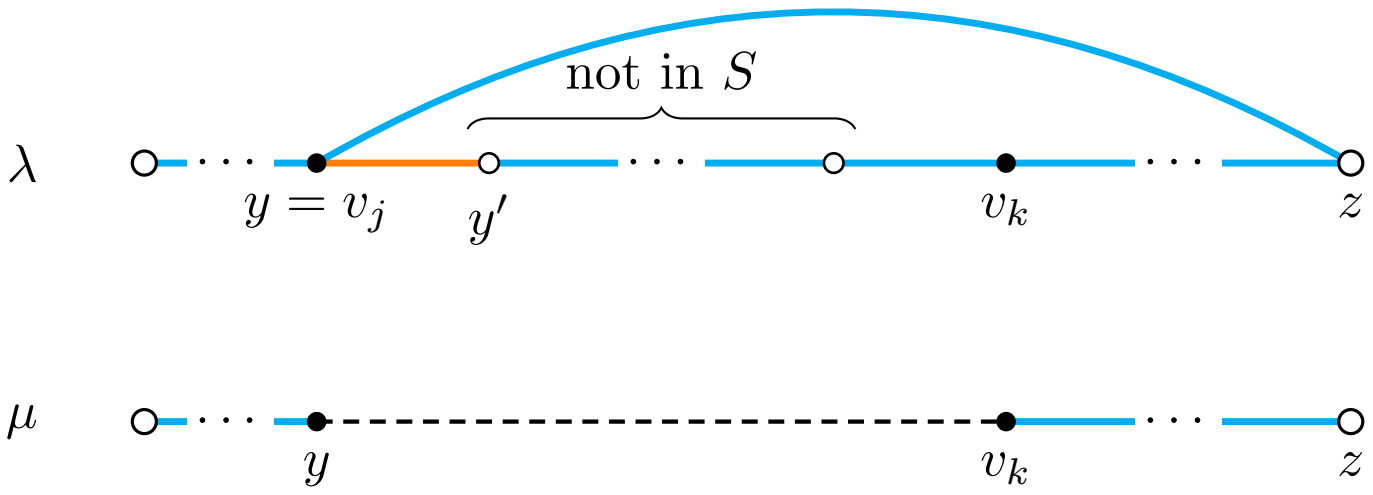
\begin{figure}[ht]
\centering
\begin{tikzpicture}[x=0.95cm,y=0.9cm]
  \node[lab,anchor=east] at (-0.6,0) {$\lambda$};
  \draw[hp] (0,0)--(1.2,0) node[midway,fill=white,inner sep=1.5pt,text=black]{\small$\cdots$};
  \draw[removed] (1.2,0)--(2.4,0);
  \draw[hp] (2.4,0)--(4.8,0) node[midway,fill=white,inner sep=1.5pt,text=black]{\small$\cdots$};
  \draw[hp] (4.8,0)--(6.0,0);
  \draw[hp] (6.0,0)--(8.4,0) node[midway,fill=white,inner sep=1.5pt,text=black]{\small$\cdots$};
  \draw[hp] (1.2,0) to[bend left=30] (8.4,0);
  \node[vtx] at (1.2,0) {}; \node[wvtx] at (2.4,0) {}; \node[wvtx] at (4.8,0) {}; \node[vtx] at (6.0,0) {};
  \node[endp] at (0,0) {}; \node[endp] at (8.4,0) {};
  \node[lab,below=2pt] at (1.2,0) {$y=v_j$};
  \node[lab,below=2pt] at (2.4,0) {$y'$};
  \node[lab,below=2pt] at (6.0,0) {$v_k$};
  \node[lab,below=2pt] at (8.4,0) {$z$};
  \draw[decorate,decoration={brace,amplitude=4pt}] (2.25,0.25)--(4.95,0.25);
  \node[lab] at (3.6,0.68) {not in $S$};
  \begin{scope}[shift={(0,-1.9)}]
  \node[lab,anchor=east] at (-0.6,0) {$\mu$};
  \draw[hp] (0,0)--(1.2,0) node[midway,fill=white,inner sep=1.5pt,text=black]{\small$\cdots$};
  \draw[mk] (1.2,0)--(6.0,0);
  \draw[hp] (6.0,0)--(8.4,0) node[midway,fill=white,inner sep=1.5pt,text=black]{\small$\cdots$};
  \node[vtx] at (1.2,0) {}; \node[vtx] at (6.0,0) {};
  \node[endp] at (0,0) {}; \node[endp] at (8.4,0) {};
  \node[lab,below=2pt] at (1.2,0) {$y$};
  \node[lab,below=2pt] at (6.0,0) {$v_k$};
  \node[lab,below=2pt] at (8.4,0) {$z$};
  \end{scope}
\end{tikzpicture}
\caption{Lemma~\ref{lem:restrict}(ii)(b). The filled vertices are in $S$ and the two hollow vertices
between $y$ and $v_k$ are not. In $\mu$ the pair $\{y,v_k\}$ is marked. The backbite $\bb(z,y)$ on
$\lambda$ cuts the ordinary pair $\{y,y'\}$, drawn in orange, and adds the pair $\{y,z\}$. Its
result has one ordinary pair fewer with a vertex outside $S$.}\label{fig:lift}
\end{figure}

\begin{proof}[Proof of Lemma~\ref{lem:restrict}]
We write $\lambda=(v_1,\dots,v_N)$, so that $z=v_N$. Consider a backbite $\bb(z,y)$ on $\mu$. Then
$y$ is a vertex of $S$ other than $z$ with $y\sim z$. Let $y=v_j$, and let $v_k$ be the vertex that
follows $y$ in $\mu$. Then $j<k$, and none of the vertices $v_{j+1},\dots,v_{k-1}$ is in $S$. By
the definition of the restriction, the pair $\{y,v_k\}$ of $\mu$ is ordinary if and only if $k=j+1$
and $\{v_j,v_{j+1}\}$ is an ordinary pair of $\lambda$. See Figure~\ref{fig:lift}.

\emph{Proof of (i).} Assume that the backbite $\bb(z,y)$ on $\mu$ does not cut a marked pair of
$\mu$. It cuts the pair $\{y,v_k\}$ of $\mu$, so this pair is ordinary. Then $k=j+1$, and
$\{v_j,v_{j+1}\}$ is an ordinary pair of $\lambda$. We use a backbite at the vertex before the last
vertex only when it cuts a marked pair, so $v_k\ne z$ and $j\le N-2$. So $\bb(z,y)$ is a move on
$\lambda$ that cuts the ordinary pair $\{v_j,v_{j+1}\}$. Its result is
\[
 \lambda_1=(v_1,\dots,v_j,\,v_N,v_{N-1},\dots,v_{j+1}).
\]
The pairs of $\lambda_1$ are the pairs of $\lambda$, with the same status, except that
$\{v_j,v_{j+1}\}$ is replaced by the ordinary pair $\{v_j,v_N\}$. Both of these pairs have their two
vertices in $S$. So $\lambda$ and $\lambda_1$ have the same ordinary pairs with at least one vertex
outside $S$. The move reverses the part of $\lambda$ after $v_j$, which starts with the next vertex of $S$. So it also
reverses the part of $\mu$ after $v_j$. The segment of $\lambda$
between the vertices of any marked pair of $\mu$ lies entirely before or entirely after the
cut, so it is kept in one direction or the other, with the status of each pair unchanged.
Therefore $\lambda_1|S=\mu_1$.
\emph{End of proof for (i).}

\emph{Proof of (ii).} Assume that the backbite $\bb(z,y)$ on $\mu$ cuts a marked pair of $\mu$. Then
the pair $\{y,v_k\}$ of $\mu$ is marked. Assume first that $k=j+1$. Then $\{v_j,v_{j+1}\}$ is not an
ordinary pair of $\lambda$, so it is a marked pair of $\lambda$. The backbite $\bb(z,y)$ is a move
on $\lambda$ that cuts this marked pair, and (a) holds. This includes the case $j=N-1$. Assume now
that $k>j+1$, and let $y'=v_{j+1}$. Then $y'\notin S$ and $j\le N-2$. The backbite $\bb(z,y)$ is a
move on $\lambda$ that cuts the pair $\{y,y'\}$. If this pair is marked in $\lambda$, then (a)
holds. Assume that it is ordinary in $\lambda$. The pairs of the result are the pairs of $\lambda$,
with the same status, except that $\{y,y'\}$ is replaced by the ordinary pair $\{y,z\}$, whose two
vertices are in $S$. So (b) holds. \emph{End of proof for (ii).}
\end{proof}

\begin{proof}[Proof of Corollary~\ref{cor:min}]
Let $\mu=\lambda'|S$.

\emph{Proof of (i).} Assume for a contradiction that $\mu$ has a cut. Then there are a list $\mu''$
of $G[S]$ that is reachable from $\mu$ and a backbite $\bb(z,y)$ on $\mu''$ that cuts a marked pair
of $\mu''$. We apply Lemma~\ref{lem:restrict}(i) to each move of a sequence from $\mu$ to $\mu''$
in turn. The same backbites form a sequence of moves from $\lambda'$, none of which cuts a marked
pair. Let $\lambda''$ be its last list. Then $\lambda''|S=\mu''$, and $\lambda''$ has the same
ordinary pairs with a vertex outside $S$ as $\lambda'$. A crossing has a vertex outside $S$ or has
both vertices in $S$, and no ordinary pair with both vertices in $S$ is a crossing. So
$\kappa(\lambda'')=\kappa(\lambda')$. The list $\lambda''$ is reachable from $\lambda$. By
Lemma~\ref{lem:restrict}(ii), the backbite $\bb(z,y)$ is a move on $\lambda''$, and (a) or (b)
holds. If (a) holds, then the move cuts a marked pair of $\lambda''$, so $\lambda$ has a cut. This
contradicts the hypothesis. If (b) holds, then the move cuts an ordinary pair $\{y,y'\}$ with
$y\in S$ and $y'\notin S$, which is a crossing. Its result is reachable from $\lambda$, and its
crossings are the crossings of $\lambda''$ other than $\{y,y'\}$. So it has
$\kappa(\lambda')-1$ crossings. This contradicts the choice of $\lambda'$. \emph{End of proof for
(i).}

\emph{Proof of (ii).} By (i), the list $\mu$ of $G[S]$ has no cut. Since $G[S]$ has \Pone, the list
$\mu$ has no marked pair. The set $S$ contains the last vertex of $\lambda'$, so $\lambda'$ ends
with a Hamiltonian path of $G[S]$. \emph{End of proof for (ii).}
\end{proof}

A Hamiltonian path has no marked pair, so it has no cut, and Corollary~\ref{cor:min} applies to it.
The lists reachable from a Hamiltonian path are Hamiltonian paths.

\para{The cut condition of Cantarella and Nelson.} Let $B$ be a box with two layers. The cut condition
of~\cite[Definition~A.3]{CN}, for all vertices and both colours, is the following statement about $B$. Let
$G$ be a graph that contains $B$ as an induced subgraph, and let $H$ be a Hamiltonian path of $G$ whose last
vertex is in $B$. Assume that more than one edge of $H$ has exactly one vertex in $B$. Then some sequence of
backbites at the last vertex with pivots in $B$ reduces the number of these edges. We show that this
statement holds if and only if $B$ has \Pone.

Assume first that $B$ has \Pone, and let $G$ and $H$ be as above. Let $S$ be the vertex set of $B$. The path
$H$ returns to $S$ after leaving it, so $H|S$ has a mark. Then $H|S$ has a cut. By Lemma~\ref{lem:restrict},
the same backbites are moves on $H$. Their pivots are in $S$. The last of them removes an edge with exactly
one vertex in $S$, and the others keep all edges of this kind. So the statement holds.

Assume now that the statement holds, and let $\mu$ be a list of $B$ with at least one mark. For each mark
$\{u,v\}$ of $\mu$ we add a new vertex to $B$, adjacent to $u$ and $v$ only, and we insert it between $u$ and
$v$. We obtain a graph $G$ that contains $B$ as an induced subgraph, and a Hamiltonian path $H$ of $G$ with
$H|S=\mu$. Two edges of $H$ at each new vertex have exactly one vertex in $B$. By the statement, some sequence
of backbites with pivots in $S$ reduces the number of these edges. We consider its moves up to the first one
that removes such an edge. Every earlier move removes an edge of $B$. So it is also a move on the
restriction to $S$, and it keeps all marks there. The first move that removes an edge at a new vertex cuts a
mark of the restriction. So $\mu$ has a cut, and $B$ has \Pone.

\section{Attaching a set of vertices}\label{sec:attach}
In the proofs of Lemmas~\ref{lem:stack}, \ref{lem:delete} and~\ref{lem:add}, a graph is made of two
parts $A$ and $T$, and the lists in question are lists of the part $A$ to which a Hamiltonian path
of the part $T$ has been attached. In this section we show that such a list follows the moves of
the list of $A$ from which it is made. This is Lemma~\ref{lem:follow}.

\para{Two parts.} Until the end of this section, $G$ is a bipartite graph whose vertex set is
partitioned into two sets $A$ and $T$, and $x$ is a vertex of $A$. We consider the following three
conditions on $x$.
\begin{enumerate}[label=\textup{(J\arabic*)},itemsep=1pt,topsep=3pt]
\item There are a set $F$ of vertices of $A$ with $x\in F$ and an injective map $u\mapsto u'$ from
$F$ into $T$ such that $u\sim u'$ for every $u\in F$.
\item The vertex $x$ has at most one neighbour in $A$ that is not in $F$.
\item There is a nonempty set $\mathcal W$ of Hamiltonian paths of $G[T]$ with first vertex $x'$
such that any two paths of $\mathcal W$ are reachable from one another, and such that for every
neighbour $t$ of $x$ in $F$ some path of $\mathcal W$ has last vertex $t'$.
\end{enumerate}
We call $u'$ the \emph{twin} of $u$. Whenever a list $\kappa$ of $G[A]$ is given, the vertices of
$G$ in the colour class of the last vertex of $\kappa$ are \emph{black} and the other vertices of
$G$ are \emph{white}. For the vertices of $A$ this agrees with Section~\ref{sec:defs}.

\begin{figure}[ht]
\centering
\begin{tikzpicture}[x=1cm,y=1cm]
  \foreach \sh/\ttl in {0/{appended at $x$},7.6/{inserted at $x$, between $x$ and $t$}} {
  \begin{scope}[shift={(\sh,0)}]
    \draw[gray!60] (0,0) rectangle (2.6,2.4); \draw[gray!60] (3.2,0) rectangle (5.8,2.4);
    \node[lab] at (1.3,2.7) {$A$}; \node[lab] at (4.5,2.7) {$T$};
    \node[lab] at (2.9,-0.45) {\ttl};
  \end{scope}}
  \draw[hp] (0.4,2.0) .. controls (1.6,2.2) and (0.3,1.0) .. (1.3,0.9) .. controls (2.0,0.8) and (1.9,1.6) .. (2.6,1.6);
  \draw[hp] (2.6,1.6)--(3.2,1.6);
  \draw[hp] (3.2,1.6) .. controls (4.6,2.2) and (5.6,1.4) .. (4.6,1.1) .. controls (3.6,0.8) and (4.4,0.3) .. (5.3,0.4);
  \node[endp] at (0.4,2.0) {}; \node[lab,left=2pt] at (0.4,2.0) {};
  \node[vtx] at (2.6,1.6) {}; \node[lab,above left=0pt] at (2.6,1.6) {$x$};
  \node[wvtx] at (3.2,1.6) {}; \node[lab,above right=0pt] at (3.2,1.6) {$x'$};
  \node[endp] at (5.3,0.4) {};
  \node[lab] at (1.2,0.45) {$\kappa$}; \node[lab] at (5.25,1.25) {$W$};
  \begin{scope}[shift={(7.6,0)}]
  \draw[hp] (0.4,2.0) .. controls (1.4,2.3) and (1.6,1.7) .. (2.6,1.7);
  \draw[hp] (2.6,1.7)--(3.2,1.7);
  \draw[hp] (3.2,1.7) .. controls (4.4,2.2) and (5.7,1.9) .. (5.0,1.2) .. controls (4.5,0.7) and (4.0,0.9) .. (3.2,0.9);
  \draw[hp] (3.2,0.9)--(2.6,0.9);
  \draw[hp] (2.6,0.9) .. controls (1.6,0.9) and (1.5,0.3) .. (0.6,0.4);
  \draw[removed] (2.6,1.7)--(2.6,0.9);
  \node[endp] at (0.4,2.0) {}; \node[lab,left=2pt] at (0.4,2.0) {};
  \node[vtx] at (2.6,1.7) {}; \node[lab,above left=0pt] at (2.6,1.7) {$x$};
  \node[wvtx] at (2.6,0.9) {}; \node[lab,below left=0pt] at (2.6,0.9) {$t$};
  \node[wvtx] at (3.2,1.7) {}; \node[lab,above right=0pt] at (3.2,1.7) {$x'$};
  \node[vtx] at (3.2,0.9) {}; \node[lab,below right=0pt] at (3.2,0.9) {$t'$};
  \node[endp] at (0.6,0.4) {};
  \node[lab] at (4.3,1.45) {$W$};
  \end{scope}
\end{tikzpicture}
\caption{The two ways to attach $T$ to a list $\kappa$ of $G[A]$ at the vertex $x$, drawn for a
Hamiltonian path $\kappa$. On the right, the pair $\{x,t\}$ of $\kappa$, drawn in orange, is replaced by a path
$W$ of $\mathcal W$ with last vertex $t'$. Black vertices are filled and white vertices are
hollow.}\label{fig:attach}
\end{figure}
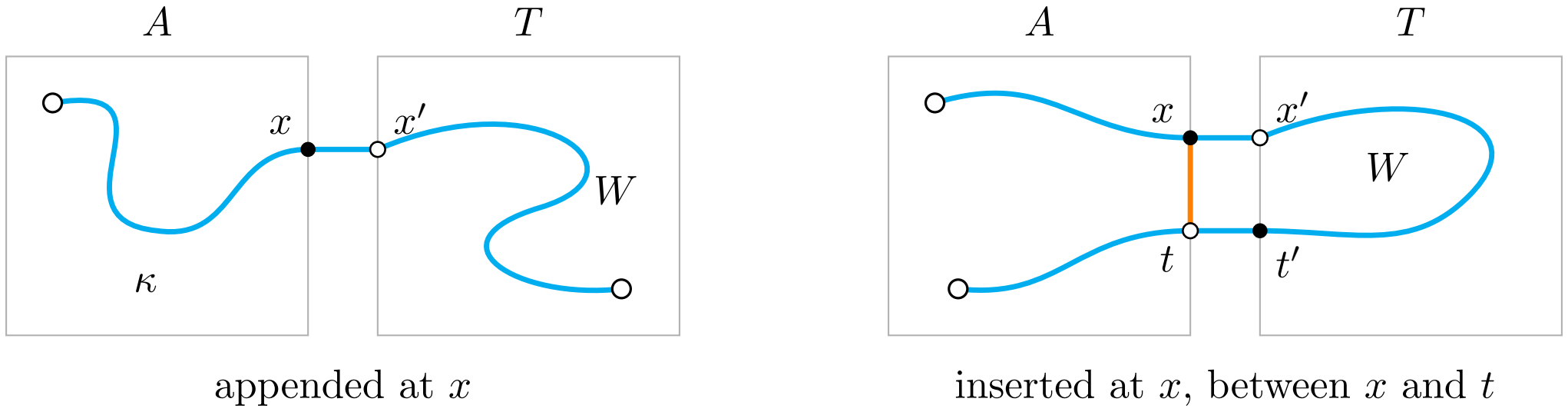

\para{Attaching $T$.} Assume \textup{(J1)} and \textup{(J3)}. Let $\kappa$ be a list of $G[A]$ in
which $x$ is plain. There are two ways to obtain a list of $G$ from $\kappa$. In both, the pairs
of $\kappa$ that remain keep their status and all other pairs are ordinary. See
Figure~\ref{fig:attach}.
\begin{itemize}[itemsep=1pt,topsep=3pt]
\item Assume that $x$ is the last vertex of $\kappa$, and let $W$ be a path of $\mathcal W$. Then
the sequence $(\kappa,W)$ is a list of $G$. We say that it is $\kappa$ with $T$ \emph{appended at
$x$}.
\item Assume that $x$ and a vertex $t$ of $F$ are consecutive in $\kappa$, and let $W$ be a path of
$\mathcal W$ with last vertex $t'$. If $\kappa=(\kappa_1,x,t,\kappa_2)$, then
$(\kappa_1,x,W,t,\kappa_2)$ is a list of $G$. If $\kappa=(\kappa_1,t,x,\kappa_2)$, then
$(\kappa_1,t,\rev W,x,\kappa_2)$ is a list of $G$. We say that it is $\kappa$ with $T$
\emph{inserted at $x$, between $x$ and $t$}.
\end{itemize}
In both cases we say that the list is $\kappa$ with $T$ \emph{attached at $x$}. The pair $\{x,t\}$
of the second case is ordinary, because $x$ is plain in $\kappa$. A list with $T$ attached at $x$
has the marked pairs of $\kappa$ and no others. If $T$ is inserted, its last vertex is the last
vertex of $\kappa$.

\begin{figure}[ht]
\centering
\begin{tikzpicture}[x=1cm,y=1cm]
\begin{scope}[shift={(0.00,0.00)}]\draw[gray!60] (0,0) rectangle (2.6,2.4); \draw[gray!60] (3.2,0) rectangle (5.4,2.4);\draw[hp] (0.3,1.9) .. controls (1.2,2.2) and (1.6,1.7) .. (2.6,1.7)--(3.2,1.7) .. controls (4.4,2.2) and (5.3,1.9) .. (4.8,1.2) .. controls (4.5,0.7) and (4.0,0.9) .. (3.2,0.9);\draw[hp] (2.6,0.9) .. controls (1.6,0.9) and (0.4,1.5) .. (0.4,0.8) .. controls (0.4,0.2) and (1.0,0.3) .. (1.5,0.35);\draw[removed] (2.6,1.7)--(3.2,1.7); \draw[mk] (1.5,0.35) .. controls (1.9,0.6) and (1.8,1.3) .. (2.6,1.7);\node[endp] at (0.3,1.9) {}; \node[wvtx] at (2.6,1.7) {}; \node[vtx] at (3.2,1.7) {}; \node[vtx] at (2.6,0.9) {}; \node[wvtx] at (3.2,0.9) {}; \node[vtx] at (1.5,0.35) {}; \node[ring] at (1.5,0.35) {};\node[lab,above left=-1pt] at (2.6,1.7) {$t$}; \node[lab,above right=-1pt] at (3.2,1.7) {$t'$}; \node[lab,below left=-1pt] at (2.6,0.9) {$x$}; \node[lab,below right=-1pt] at (3.2,0.9) {$x'$}; \node[lab,below=1pt] at (1.62,0.35) {$z$};\node[lab] at (1.3,2.7) {$A$}; \node[lab] at (4.3,2.7) {$T$};\end{scope}
\begin{scope}[shift={(7.20,0.00)}]\draw[gray!60] (0,0) rectangle (2.6,2.4); \draw[gray!60] (3.2,0) rectangle (5.4,2.4);\draw[hp] (0.3,1.9) .. controls (1.2,2.2) and (1.6,1.7) .. (2.6,1.7);\draw[hp] (2.6,1.7) .. controls (1.8,1.3) and (1.9,0.6) .. (1.5,0.35) .. controls (1.0,0.3) and (0.4,0.2) .. (0.4,0.8) .. controls (0.4,1.5) and (1.6,0.9) .. (2.6,0.9)--(3.2,0.9) .. controls (4.0,0.9) and (4.5,0.7) .. (4.8,1.2) .. controls (5.3,1.9) and (4.4,2.2) .. (3.2,1.7);\node[endp] at (0.3,1.9) {}; \node[wvtx] at (2.6,1.7) {}; \node[vtx] at (3.2,1.7) {}; \node[ring] at (3.2,1.7) {}; \node[vtx] at (2.6,0.9) {}; \node[wvtx] at (3.2,0.9) {}; \node[vtx] at (1.5,0.35) {};\node[lab,above left=-1pt] at (2.6,1.7) {$t$}; \node[lab,above right=1pt] at (3.2,1.7) {$t'$}; \node[lab,below left=-1pt] at (2.6,0.9) {$x$}; \node[lab,below right=-1pt] at (3.2,0.9) {$x'$}; \node[lab,below=1pt] at (1.62,0.35) {$z$};\node[lab] at (1.3,2.7) {$A$}; \node[lab] at (4.3,2.7) {$T$};\end{scope}
\begin{scope}[shift={(0.00,-3.20)}]\draw[gray!60] (0,0) rectangle (2.6,2.4); \draw[gray!60] (3.2,0) rectangle (5.4,2.4);\draw[hp] (0.3,1.9) .. controls (1.2,2.2) and (1.6,1.7) .. (2.6,1.7) .. controls (2.0,1.3) and (1.9,0.5) .. (1.3,0.4) .. controls (0.4,0.2) and (0.2,1.4) .. (1.0,1.2) .. controls (1.6,1.0) and (1.8,0.9) .. (2.6,0.9)--(3.2,0.9) .. controls (4.0,0.9) and (4.5,0.7) .. (4.8,1.2) .. controls (5.3,1.9) and (4.4,2.2) .. (3.2,1.7);\draw[removed] (2.6,1.7) .. controls (2.4,1.57) and (2.25,1.38) .. (2.12,1.15); \draw[mk] (3.2,1.7)--(2.6,1.7);\node[endp] at (0.3,1.9) {}; \node[wvtx] at (2.6,1.7) {}; \node[vtx] at (2.12,1.15) {}; \node[vtx] at (3.2,1.7) {}; \node[ring] at (3.2,1.7) {}; \node[vtx] at (2.6,0.9) {}; \node[wvtx] at (3.2,0.9) {};\node[lab,above left=-1pt] at (2.6,1.7) {$y$}; \node[lab,above right=1pt] at (3.2,1.7) {$y'$}; \node[lab,below left=-1pt] at (2.6,0.9) {$x$}; \node[lab,below right=-1pt] at (3.2,0.9) {$x'$}; \node[lab] at (2.42,1.02) {}; \node[lab,left=1pt] at (2.12,1.2) {$y^+$};\end{scope}
\begin{scope}[shift={(7.20,-3.20)}]\draw[gray!60] (0,0) rectangle (2.6,2.4); \draw[gray!60] (3.2,0) rectangle (5.4,2.4);\draw[hp] (0.3,1.9) .. controls (1.2,2.2) and (1.6,1.7) .. (2.6,1.7)--(3.2,1.7) .. controls (4.4,2.2) and (5.3,1.9) .. (4.8,1.2) .. controls (4.5,0.7) and (4.0,0.9) .. (3.2,0.9)--(2.6,0.9) .. controls (1.8,0.9) and (1.6,1.0) .. (1.0,1.2) .. controls (0.2,1.4) and (0.4,0.2) .. (1.3,0.4) .. controls (1.65,0.45) and (1.85,0.75) .. (2.12,1.15);\node[endp] at (0.3,1.9) {}; \node[wvtx] at (2.6,1.7) {}; \node[vtx] at (2.12,1.15) {}; \node[ring] at (2.12,1.15) {}; \node[vtx] at (3.2,1.7) {}; \node[vtx] at (2.6,0.9) {}; \node[wvtx] at (3.2,0.9) {};\node[lab,above left=-1pt] at (2.6,1.7) {$y$}; \node[lab,above right=-1pt] at (3.2,1.7) {$y'$}; \node[lab,below left=-1pt] at (2.6,0.9) {$x$}; \node[lab,below right=-1pt] at (3.2,0.9) {$x'$}; \node[lab,left=3pt] at (2.12,1.2) {$y^+$};\end{scope}
\draw[->,line width=0.7pt] (5.75,1.2)--(6.85,1.2); \draw[->,line width=0.7pt] (5.75,-2.0)--(6.85,-2.0); \node[lab,anchor=east] at (-0.2,1.2) {(a)}; \node[lab,anchor=east] at (-0.2,-2.0) {(b)};
\end{tikzpicture}
\caption{Two steps in the proof of Lemma~\ref{lem:follow}, drawn for Hamiltonian paths. In (a), the part
$T$ is inserted between $x$ and $t$, and the backbite $\bb(z,t)$ appends it at $x$. In (b), the part $T$
is appended at $x$, and the backbite $\bb(y',y)$ inserts it between $x$ and $y$. The backbite adds the
dashed edge and removes the orange edge. The last vertex is circled. Black vertices are filled and white
vertices are hollow.}\label{fig:follow}
\end{figure}
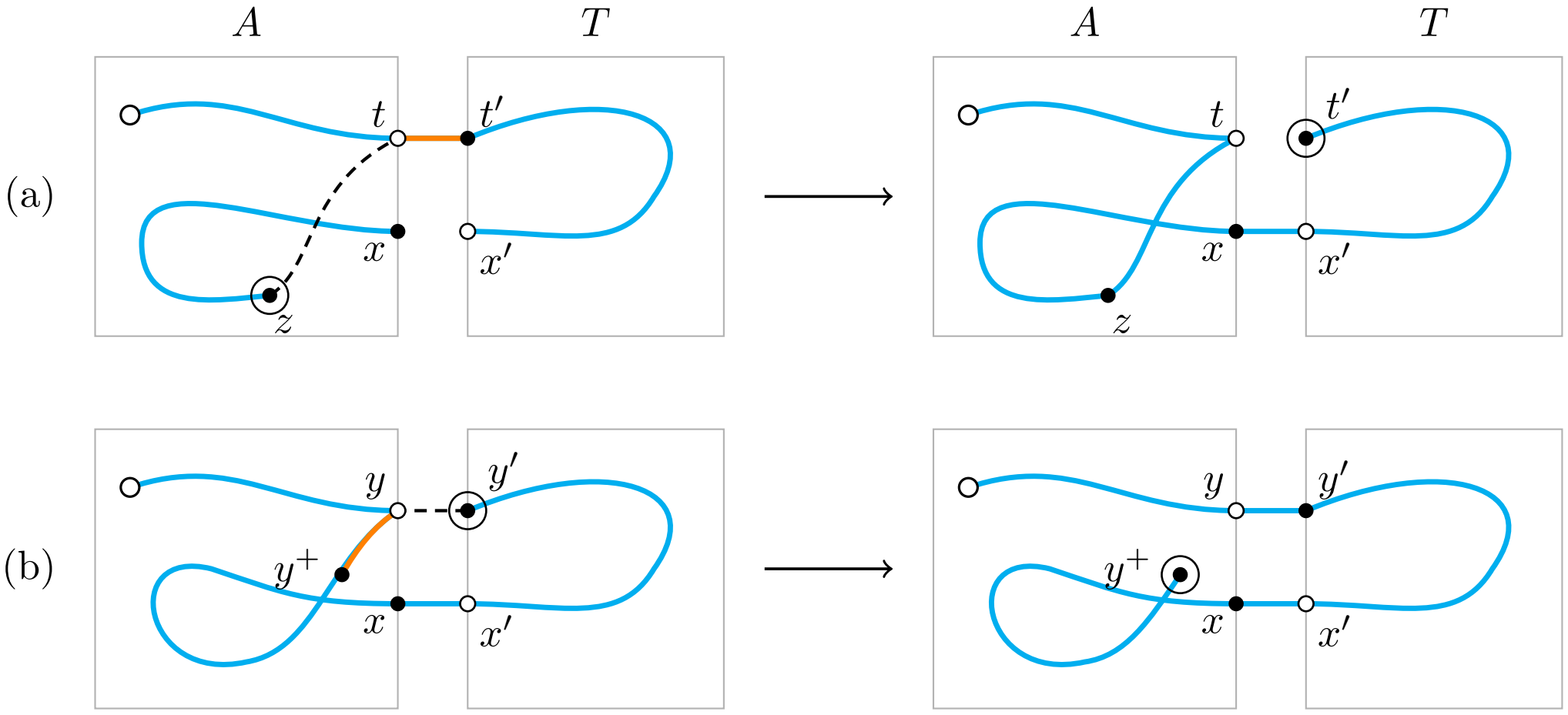

The following lemma is the main result of this section. Figure~\ref{fig:follow} shows the two steps of
its proof in which $T$ changes from inserted to appended or back.

\begin{lemma}[Following a move]\label{lem:follow}
Assume \textup{(J1)}, \textup{(J2)} and \textup{(J3)}. Let $\kappa$ be a list of $G[A]$ in which
$x$ is plain and black, and let $\lambda$ be $\kappa$ with $T$ attached at $x$. Consider a move on
$\kappa$, and let $\kappa_1$ be its result.
\begin{enumerate}[label=(\roman*),itemsep=1pt,topsep=3pt]
\item Assume that the move does not cut a marked pair. Then some list of $G$ that is reachable from
$\lambda$ is $\kappa_1$ with $T$ attached at $x$.
\item Assume that the move cuts a marked pair. Then $\lambda$ has a cut.
\end{enumerate}
\end{lemma}

\begin{proof}
Let $z$ be the last vertex of $\kappa$ and let the move be the backbite $\bb(z,y)$. Let $y^+$ be the
vertex that follows $y$ in $\kappa$. The vertex $y$ is white. In case (i) the vertex $x$ is plain
in $\kappa_1$, so $T$ can be attached to $\kappa_1$ at $x$.

\case{1} \textit{In $\lambda$, the part $T$ is inserted at $x$, between $x$ and a vertex $t$.} Then
$z$ is the last vertex of $\lambda$. Assume first that $\{y,y^+\}\ne\{x,t\}$. Then $y$ is followed
by $y^+$ in $\lambda$, and the pair $\{y,y^+\}$ has the same status in $\kappa$ and in $\lambda$.
So $\bb(z,y)$ is a move on $\lambda$ that cuts this pair. If the pair is marked, then $\lambda$ has
a cut, and (ii) holds. Assume that it is ordinary. The backbite $\bb(z,y)$ on $\lambda$ reverses
the part of $\lambda$ after $y$, and this part contains all of the inserted path or none of it. So
the result is $\kappa_1$ with $T$ inserted at $x$, between $x$ and $t$, and (i) holds. Assume now
that $\{y,y^+\}=\{x,t\}$. This pair is ordinary. Since $y$ is white and $x$ is black, we have that
$y=t$ and $y^+=x$. So $\kappa=(\kappa_1',t,x,\kappa_2')$ and
$\lambda=(\kappa_1',t,\rev W,x,\kappa_2')$ for a path $W$ of $\mathcal W$ with last vertex $t'$.
The backbite $\bb(z,t)$ on $\lambda$ cuts the ordinary pair $\{t,t'\}$, and its result is
$(\kappa_1',t,\rev{\kappa_2'},x,W)$. We have that $\kappa_1=(\kappa_1',t,\rev{\kappa_2'},x)$. So the
result is $\kappa_1$ with $T$ appended at $x$, and (i) holds. \emph{End of Case~1.}

\case{2} \textit{In $\lambda$, the part $T$ is appended at $x$.} Then $z=x$ and
$\lambda=(\kappa,W)$ for a path $W$ of $\mathcal W$. The restriction $\lambda|T$ is $W$. Let $W_1$
be a path of $\mathcal W$. By \textup{(J3)}, the path $W_1$ is reachable from $W$. By
Lemma~\ref{lem:restrict}(i), the same moves lead from $\lambda$ to $(\kappa,W_1)$. So
$(\kappa,W_1)$ is reachable from $\lambda$ for every path $W_1$ of $\mathcal W$.

Let $p$ be the vertex that is followed by $x$ in $\kappa$. The pair $\{p,x\}$ is ordinary, because
$x$ is plain in $\kappa$. We have that $p\ne y$, because a backbite at the vertex before the last
vertex is used only when it cuts a marked pair.

Assume first that $y\in F$. By \textup{(J3)}, there is a path $W_1$ of $\mathcal W$ with last vertex
$y'$. We write $\kappa=(\kappa_1',y,\kappa_2')$, where $\kappa_2'$ has first vertex $y^+$ and last
vertex $x$. The last vertex of $(\kappa,W_1)$ is $y'$, which is adjacent to $y$. The backbite
$\bb(y',y)$ on $(\kappa,W_1)$ cuts the pair $\{y,y^+\}$. If this pair is marked, then $\lambda$ has
a cut, and (ii) holds. Assume that it is ordinary. The result of the backbite is
$(\kappa_1',y,\rev{W_1},\rev{\kappa_2'})$. We have that $\kappa_1=(\kappa_1',y,\rev{\kappa_2'})$,
and $\rev{\kappa_2'}$ has first vertex $x$. So the result is $\kappa_1$ with $T$ inserted at $x$,
between $x$ and $y$, and (i) holds.

Assume now that $y\notin F$. The vertices $p$ and $y$ are distinct neighbours of $x$ in $A$. By
\textup{(J2)}, we have that $p\in F$. By \textup{(J3)}, there is a path $W_1$ of $\mathcal W$ with
last vertex $p'$. We write $\kappa=(\kappa',p,x)$. The backbite $\bb(p',p)$ on $(\kappa,W_1)$ cuts
the ordinary pair $\{p,x\}$, and its result is $(\kappa',p,\rev{W_1},x)$. This is $\kappa$ with $T$
inserted at $x$, between $x$ and $p$, and it is reachable from $\lambda$. Since $y\ne p$, the pair
$\{y,y^+\}$ is not $\{x,p\}$. By Case~1 for this list, (i) or (ii) holds. \emph{End of Case~2.}
\end{proof}

\begin{corollary}[One site]\label{cor:onesite}
Assume \textup{(J1)}, \textup{(J2)} and \textup{(J3)}. Let $\mathcal K$ be the set of all lists of
$G[A]$ that are reachable from a given list of $G[A]$ in which $x$ is plain and black. Assume that
$x$ is the last vertex of some list of $\mathcal K$. Then all lists of $G$ that are a list of
$\mathcal K$ with $T$ attached at $x$ are reachable from one another.
\end{corollary}

\begin{proof}
Let $\kappa_0$ be a list of $\mathcal K$ with last vertex $x$, and let $W_0$ be a path of
$\mathcal W$. We show that $(\kappa_0,W_0)$ is reachable from every list $\lambda$ that is a list
$\kappa$ of $\mathcal K$ with $T$ attached at $x$. There is a sequence of moves from $\kappa$ to
$\kappa_0$, none of which cuts a marked pair. We apply Lemma~\ref{lem:follow}(i) to each of these
moves in turn. So some list $\lambda_0$ reachable from $\lambda$ is $\kappa_0$ with $T$ attached at
$x$. Assume that $T$ is inserted in $\lambda_0$, between $x$ and a vertex $t$. Since $x$ is the last
vertex of $\kappa_0$, we have that $\kappa_0=(\kappa',t,x)$ and $\lambda_0=(\kappa',t,\rev W,x)$ for
a path $W$ of $\mathcal W$. The backbite $\bb(x,t)$ on $\lambda_0$ has the result $(\kappa',t,x,W)$,
which is $\kappa_0$ with $T$ appended at $x$. So in every case a list $(\kappa_0,W)$ with
$W\in\mathcal W$ is reachable from $\lambda$. As in Case~2 of the proof of Lemma~\ref{lem:follow},
the list $(\kappa_0,W_0)$ is reachable from $(\kappa_0,W)$.
\end{proof}

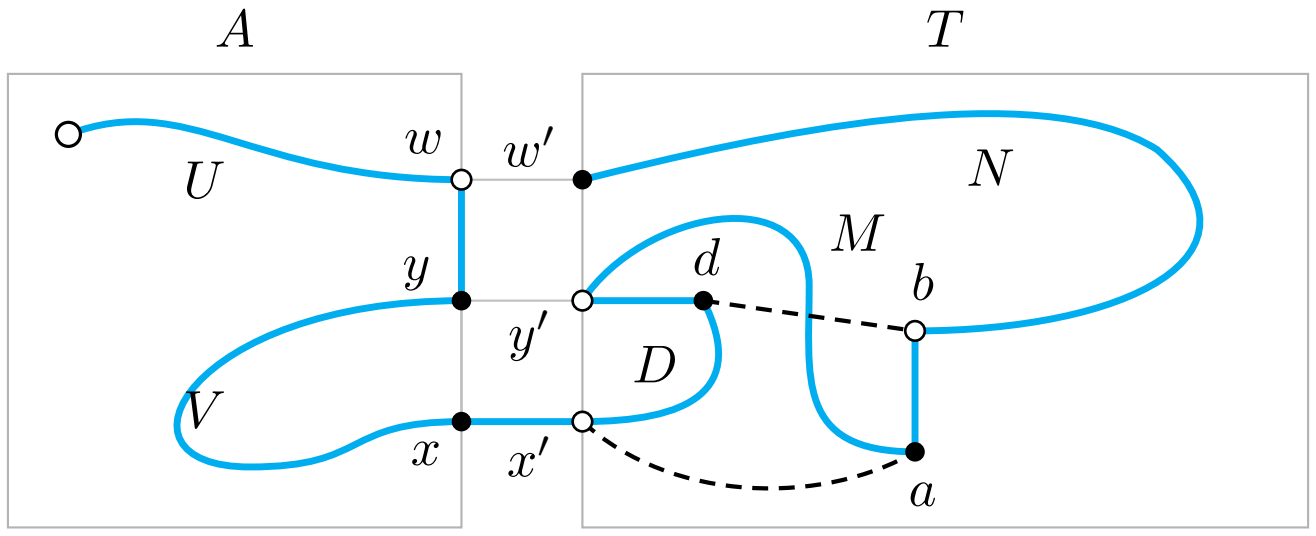
\begin{figure}[ht]
\centering
\begin{tikzpicture}[x=1cm,y=1cm]
  \draw[gray!60] (0,0) rectangle (3.0,3.0); \draw[gray!60] (3.8,0) rectangle (8.6,3.0);
  \node[lab] at (1.5,3.3) {$A$}; \node[lab] at (6.2,3.3) {$T$};
  \draw[hp] (0.4,2.6) .. controls (1.2,2.9) and (1.6,2.3) .. (3.0,2.3);
  \draw[hp] (3.0,2.3)--(3.0,1.5);
  \draw[hp] (3.0,1.5) .. controls (1.2,1.5) and (0.6,0.4) .. (1.6,0.4) .. controls (2.4,0.4) and (2.2,0.7) .. (3.0,0.7);
  \draw[gedge] (3.0,1.5)--(3.0,0.7);
  \draw[gedge] (3.0,2.3)--(3.8,2.3); \draw[gedge] (3.0,1.5)--(3.8,1.5);
  \draw[hp] (3.0,0.7)--(3.8,0.7);
  \draw[hp] (3.8,0.7) .. controls (4.5,0.7) and (4.9,0.9) .. (4.6,1.5); \draw[hp] (4.6,1.5)--(3.8,1.5);
  \draw[hp] (3.8,1.5) .. controls (4.2,2.1) and (5.3,2.3) .. (5.3,1.6) .. controls (5.3,1.0) and (5.2,0.5) .. (6.0,0.5);
  \draw[hp] (6.0,0.5)--(6.0,1.3);
  \draw[hp] (6.0,1.3) .. controls (7.4,1.3) and (8.4,1.8) .. (7.6,2.5) .. controls (6.8,3.0) and (5.0,2.6) .. (3.8,2.3);
  \draw[mk] (3.8,0.7) .. controls (4.4,0.15) and (5.4,0.15) .. (6.0,0.5);
  \draw[mk] (4.6,1.5)--(6.0,1.3);
  \node[endp] at (0.4,2.6) {}; \node[lab,left=2pt] at (0.4,2.6) {};
  \node[wvtx] at (3.0,2.3) {}; \node[lab] at (2.75,2.55) {$w$};
  \node[vtx] at (3.0,1.5) {}; \node[lab,left=2pt] at (3.0,1.68) {$y$};
  \node[vtx] at (3.0,0.7) {}; \node[lab,below left=0pt] at (3.0,0.7) {$x$};
  \node[vtx] at (3.8,2.3) {}; \node[lab] at (3.45,2.52) {$w'$};
  \node[wvtx] at (3.8,1.5) {}; \node[lab] at (3.45,1.27) {$y'$};
  \node[wvtx] at (3.8,0.7) {}; \node[lab] at (3.45,0.47) {$x'$};
  \node[vtx] at (4.6,1.5) {}; \node[lab,above=1pt] at (4.62,1.5) {$d$};
  \node[vtx] at (6.0,0.5) {}; \node[lab,below=2pt] at (6.05,0.5) {$a$};
  \node[wvtx] at (6.0,1.3) {}; \node[lab,above=2pt] at (6.05,1.3) {$b$};
  \node[lab] at (1.3,2.3) {$U$}; \node[lab] at (1.3,0.78) {$V$};
  \node[lab] at (4.28,1.08) {$D$}; \node[lab] at (5.62,1.95) {$M$}; \node[lab] at (6.5,2.38) {$N$};
\end{tikzpicture}
\caption{Lemma~\ref{lem:twosites}. The path $(K,W)$ with $K=(U,w,V)$ and $W=(D,y',M,a,b,N)$ is drawn
in cyan. The two dashed pairs are the edges $\{a,x'\}$ and $\{b,d\}$, where $d$ is the last vertex
of $D$. They are used by the third and the fourth backbite. Black vertices are filled and white vertices
are hollow.}\label{fig:twosites}
\end{figure}

The next lemma changes the vertex at which $T$ is attached.
See Figure~\ref{fig:twosites}.

\begin{lemma}[Two sites]\label{lem:twosites}
Let $G$ be a graph whose vertex set is partitioned into two sets $A$ and $T$. Let $x$, $y$ and $w$
be vertices of $A$ such that $w$ is adjacent to $x$ and to $y$, and let $x'$, $y'$ and $w'$ be
neighbours in $T$ of $x$, $y$ and $w$, respectively. Let $K=(U,w,V)$ be a Hamiltonian path of $G[A]$, in
which $V$ has first vertex $y$ and last vertex $x$. Let $W=(D,y',M,a,b,N)$ be a Hamiltonian path of
$G[T]$ with first vertex $x'$ and last vertex $w'$, in which $a\sim x'$ and $b$ is adjacent to the
last vertex of $D$. The sequences $U$, $M$ and $N$ may be empty. Then the Hamiltonian path
\[
 (U,\,w,\,\rev N,\,b,\,\rev D,\,a,\,\rev M,\,y',\,V)
\]
of $G$ is reachable from $(K,W)$.
\end{lemma}

\begin{proof}
The path $(K,W)$ is $(U,w,V,D,y',M,a,b,N)$, and its last vertex is $w'$. We apply four backbites.
The first is at $w$, which is adjacent to $w'$. The second is at $y'$, which is adjacent to the
last vertex $y$ of the first result. The third is at $b$, which is adjacent to the last vertex of
$D$. The fourth is at $x'$, which is adjacent to $a$ and is the first vertex of $D$. The results are
\[
\begin{array}{l}
 (U,\,w,\,\rev N,\,b,\,a,\,\rev M,\,y',\,\rev D,\,\rev V),\\[2pt]
 (U,\,w,\,\rev N,\,b,\,a,\,\rev M,\,y',\,V,\,D),\\[2pt]
 (U,\,w,\,\rev N,\,b,\,\rev D,\,\rev V,\,y',\,M,\,a),\\[2pt]
 (U,\,w,\,\rev N,\,b,\,\rev D,\,a,\,\rev M,\,y',\,V).
\end{array}
\]
In the last one, the sequence $(\rev N,b,\rev D,a,\rev M,y')$ is a Hamiltonian path of $G[T]$ with
first vertex $w'$ and last vertex $y'$, and it stands between $w$ and $y$.
\end{proof}

\section{Paths in two layers}\label{sec:layers}
We construct the Hamiltonian paths that we will use to join two-layer boxes
and to change the number of rows.

\para{Ladders.} A \emph{ladder} is a copy of $P_2\bx P_s$ with $s\ge2$. Its \emph{rungs} are the $s$
edges that join the two copies of $P_s$, and its \emph{rails} are the other edges. A \emph{column}
of the ladder is the pair of vertices of a rung. The \emph{perimeter} of the ladder is the
Hamiltonian cycle that consists of all rails and of the rungs of the first and the last column. For
$s=2$ the ladder is a $4$-cycle and the perimeter is the ladder itself. Every vertex of a ladder is
on its perimeter, and every edge at a vertex of the first or of the last column is an edge of the
perimeter.

\begin{lemma}[Prescribed ends in a ladder]\label{lem:ladderpath}
Let $c$ and $f$ be vertices of a ladder in different colour classes. Assume that $c$ and $f$ are in
different columns, or that they are the two vertices of the first or of the last column. Then the
ladder has a Hamiltonian path with first vertex $c$ and last vertex $f$.
\end{lemma}
\begin{proof}
Assume first that $c$ and $f$ are the two vertices of the first or of the last column. Then
$\{c,f\}$ is an edge of the perimeter, and the perimeter without this edge is the path. Assume now
that $c$ and $f$ are in different columns.
We number the columns $1,\dots,s$ so that $c$ is in column $i$ and $f$ is in column $j$ with $i<j$.
We start at $c$ and follow its rail to column~$1$, take the rung of column~$1$, and follow the other
rail back to column~$i$. Then we pass through the columns $i+1,\dots,j-1$ one after another, taking
the rung of each. Then we step to column~$j$, follow the rail to column~$s$, take the rung of
column~$s$, and follow the other rail back to column~$j$. This is a Hamiltonian path of the ladder
with first vertex $c$ and last vertex in column~$j$. A ladder has an even number of vertices, so the
last vertex is not in the colour class of $c$. The only such vertex in column~$j$ is $f$.
\end{proof}

\para{Adding a set of vertices on a pair.} Let $P$ be a Hamiltonian path of $G[X]$ for a set $X$ of
vertices of a graph $G$, let $\Lambda$ be a set of vertices disjoint from $X$, and let $\{c,d\}$ be
a pair of $P$. Assume that $c$ has a neighbour $c'$ in $\Lambda$, that $d$ has a neighbour $d'$
in $\Lambda$, and that $R$ is a Hamiltonian path of $G[\Lambda]$ with first vertex $c'$ and last
vertex $d'$. If $P=(P_1,c,d,P_2)$, we replace it by $(P_1,c,R,d,P_2)$. If $P=(P_1,d,c,P_2)$, we
replace it by $(P_1,d,\rev R,c,P_2)$. We say that we \emph{add $\Lambda$ on the pair $\{c,d\}$}. The
new path is a Hamiltonian path of $G[X\cup\Lambda]$. It has the first and the last vertex of $P$ and
all pairs of $P$ other than $\{c,d\}$. When $G[\Lambda]$ is a ladder and $\{c',d'\}$ is an edge of
its perimeter, we always take for $R$ the perimeter without this edge. Then every other edge of the
perimeter of $G[\Lambda]$ is a pair of the new path.

\para{A Hamiltonian path for Lemma~\ref{lem:twosites}.} The next lemma gives the paths $W$ of
Lemma~\ref{lem:twosites} when $T$ is a box with two layers.

\begin{lemma}[A path for changing the attachment site]\label{lem:Tpaths}
Let $m,n\ge3$ and let $T=\B mn$. Let $x'$, $w'$ and $y'$ be three vertices of a $4$-cycle of
layer~$0$ of $T$ such that $w'$ is adjacent to $x'$ and to $y'$.
Then $T$ has a Hamiltonian path $W=(D,y',M,a,b,N)$ with first vertex $x'$ and last vertex $w'$ such
that $a\sim x'$ and $b$ is adjacent to the last vertex of $D$.
\end{lemma}

We prove this lemma in Appendix~\ref{app:paths}. We will use it for the part $T$ that we attach. The next
lemma is for the part to which we attach it.

\para{Hamiltonian paths of two layers.} Let $a,b\ge2$ and let $\Delta$ be the grid $P_a\bx P_b$,
with vertices $(c_1,c_2)$ for $0\le c_1\le a-1$ and $0\le c_2\le b-1$. Let $\Theta=P_2\bx\Delta$,
with vertices $(d,c_1,c_2)$ for $d\in\{0,1\}$. The vertices with $d=0$ are the \emph{front} vertices
and those with $d=1$ are the \emph{rear} vertices of $\Theta$. The vertices $(0,p)$ and $(1,p)$ are
the vertices \emph{over} the vertex $p$ of $\Delta$.

\begin{lemma}[Ending on a prescribed square]\label{lem:twolayers}
Let $Q$ be a $4$-cycle of $\Delta$ and let $e$ be a vertex of $\Theta$. Then $\Theta$ has a
Hamiltonian path with first vertex $e$ of the form $(U,w,V)$ with the following properties. The
vertex $w$, the first vertex $y$ of $V$ and the last vertex $x$ of $V$ are front vertices over
vertices of $Q$, with $x\ne y$. The vertex $w$ is adjacent to $x$ and to $y$, and it is in the colour class of $e$.
\end{lemma}

We prove this lemma in Appendix~\ref{app:paths} as well. It has the following consequence.

\begin{corollary}[Prescribed endpoints]\label{cor:ends}
Let $m,n\ge2$, and let $c$ and $f$ be vertices of $\B mn$ in different colour classes. Then $\B mn$
has a Hamiltonian path with first vertex $c$ and last vertex $f$.
\end{corollary}
\begin{proof}
The box $\B mn$ is the graph $\Theta$ for the grid $\Delta=P_m\bx P_n$. The map that exchanges the
two layers is an automorphism, so we may assume that $f$ is a front vertex. Let $Q$ be a $4$-cycle
of $\Delta$ such that $f$ is over a vertex of $Q$. By Lemma~\ref{lem:twolayers} with $e=c$, there is
a Hamiltonian path $(U,w,V)$ of $\Theta$ with first vertex $c$ as described there. The vertex $w$ is
in the colour class of $c$. The first vertex $y$ and the last vertex $x$ of $V$ are the two front
vertices over $Q$ that are adjacent to $w$, so they are the two front vertices over $Q$ that are not
in the colour class of $c$. So $f$ is $x$ or $y$. If $f=x$, the path $(U,w,V)$ is as required. If
$f=y$, the backbite $\bb(x,w)$ on $(U,w,V)$ has the result $(U,w,\rev V)$, which has first vertex
$c$ and last vertex $y$.
\end{proof}

This corollary is a special case of the theorem of Simmons~\cite{Simmons}. We give a proof because we also need the
form of the path in Lemma~\ref{lem:twolayers}.

\section{Stacks of boxes}\label{sec:stack}
The main result of this section is Lemma~\ref{lem:join}. We use it for stacks of boxes with two layers, for
layers with further edges in Section~\ref{sec:edges}, and for slabs with four and six layers in
Section~\ref{sec:rest}. First we extend the paths of Section~\ref{sec:layers} to more than two layers.

\para{Hamiltonian paths of a stack.} Let $g\ge1$ and $m,n\ge2$, and let
$A=P_{2g}\bx P_m\bx P_n$. For $1\le i\le g$, the \emph{unit} $\Lambda_i$ is the set of vertices of
$A$ in layers $2i-2$ and $2i-1$. Each unit induces a copy of $\B mn$.

\begin{lemma}[Paths of a stack]\label{lem:Apaths}
Let $g$, $m$, $n$ and $A$ be as above, and let $F$ be layer $2g-1$ of $A$.
\begin{enumerate}[label=(\roman*),itemsep=1pt,topsep=3pt]
\item Let $r$ and $f$ be vertices of $A$ in different colour classes. Then $A$ has a Hamiltonian
path with first vertex $r$ and last vertex $f$.
\item Let $r$ be a vertex of $A$ and let $Q$ be a $4$-cycle of $A[F]$. Then $A$ has a Hamiltonian
path with first vertex $r$ of the form $(U,w,V)$, where $w$, the first vertex $y$ of $V$ and the
last vertex $x$ of $V$ are distinct vertices of $Q$, and $w$ is adjacent to $x$ and to $y$ and is in the
colour class of $r$.
\end{enumerate}
\end{lemma}

\begin{proof}
We first show how to add a unit next to a set that is already covered. Let $X$ be the union of the
units $\Lambda_i,\dots,\Lambda_j$ for some $i\le j$, and let $P$ be a Hamiltonian path of $A[X]$.
Let $\Lambda$ be the unit $\Lambda_{i-1}$ or the unit $\Lambda_{j+1}$, and let $\Phi$ be the layer
of $X$ next to $\Lambda$. The graph $A[\Phi]$ is a grid, and it has four vertices with exactly two
neighbours in $\Phi$. Each of them has exactly three neighbours in $X$. At most two of them are the
first or the last vertex of $P$. Let $c$ be one that is neither. Then $c$ is in two pairs of $P$,
and at most one of these joins $c$ to its neighbour outside $\Phi$. So $P$ has a pair $\{c,d\}$ with
$d\in\Phi$. Let $c'$ and $d'$ be the neighbours of $c$ and $d$ in $\Lambda$. They are adjacent. By
Corollary~\ref{cor:ends}, the unit $\Lambda$ has a Hamiltonian path with first vertex $c'$ and last
vertex $d'$. So we can add $\Lambda$ on the pair $\{c,d\}$. Both vertices of this pair are in
$\Phi$.

We now build a path through consecutive units. Let $\Lambda_i$ be the unit that contains $r$, and
let $j\ge i$. We build a path that starts at $r$ and runs through $\Lambda_i,\dots,\Lambda_{j-1}$
in turn. In each of these units it follows a Hamiltonian path of the unit, given by
Corollary~\ref{cor:ends}, from the vertex at which it enters the unit to a vertex in the other
colour class that is in the layer next to the following unit, and then it steps to the neighbour of
this vertex in the following unit. Every unit has an even number of vertices, so the path enters
$\Lambda_j$ at a vertex $e$ in the colour class of $r$. If $j=i$, we let $e=r$.

\emph{Proof of (i).} Let $\Lambda_j$ be the unit that contains $f$. The map that reverses the order
of the layers is an automorphism of $A$, so we may assume that $i\le j$. We build the path above and
let it run through $\Lambda_j$ from $e$ to $f$, by Corollary~\ref{cor:ends}. Then we add the units
$\Lambda_{i-1},\dots,\Lambda_1$ and the units $\Lambda_{j+1},\dots,\Lambda_g$ one at a time, as
shown above. \emph{End of proof for (i).}

\emph{Proof of (ii).} We build the path above with $j=g$. The unit $\Lambda_g$ is a copy of the
graph $\Theta$ for the grid $\Delta=P_m\bx P_n$, with $F$ as its set of front vertices. By
Lemma~\ref{lem:twolayers}, it has a Hamiltonian path with first vertex $e$ of the form $(U_1,w,V)$
with the properties stated there for the $4$-cycle of $\Delta$ under $Q$. We let the path run
through $\Lambda_g$ along it. Then we add the units $\Lambda_{i-1},\dots,\Lambda_1$ one at a time,
as shown above. The pairs on which we add have no vertex in $F$, so the pair $\{w,y\}$ is kept, and
adding keeps the last vertex $x$. The result has the form $(U,w,V)$ with the required
properties. \emph{End of proof for (ii).}
\end{proof}

\para{Joining two slabs.} When we stack boxes, we only need cuts for lists whose marks are in the two outer
layers.
Let $\Delta$ be a bipartite graph containing $P_m\bx P_n$ as a spanning subgraph, where $m,n\ge3$.
We call $P_{2g}\bx\Delta$, for $g\ge1$, a \emph{slab}. Its first and last layers are its
\emph{faces}. We use the following weaker form of \Pone.
\begin{enumerate}[label=\textup{(P1$'$)},itemsep=1pt,topsep=3pt]
\item Every list with at least one marked pair has a cut if the two vertices of each marked pair
lie in a common face.
\end{enumerate}
Different marked pairs may lie in different faces. When we join two slabs, one face of each slab contains
marks of the list, and the other face contains the marks that come from excursions into the other slab.

\begin{lemma}[Joining two slabs]\label{lem:join}
Let $m,n\ge3$ and $g,h\ge1$ be integers, and let $\Delta$ be a bipartite graph that contains $P_m\bx P_n$ as
a spanning subgraph. If $P_{2g}\bx\Delta$ and $P_{2h}\bx\Delta$ each have \textup{(P1$'$)} and \Ptwo,
then so does $G=P_{2(g+h)}\bx\Delta$.
\end{lemma}

\begin{proof}
Let $r$ be a vertex of $G$. All lists of $G$ in this proof have the first vertex $r$. The first $2g$ layers
and the last $2h$ layers of $G$ induce two slabs. Let $A$ be the vertex set of the slab that contains $r$,
and let $T$ be the vertex set of the other slab. Let $F$ be the face of $G[A]$ next to $T$. Each vertex $u$
of $F$ has exactly one neighbour $u'$ in $T$.

We check the conditions of Section~\ref{sec:attach} for every $x\in F$. The map $u\mapsto u'$ shows
\textup{(J1)}. The vertex $x$ has exactly one neighbour in $A$ outside $F$, so \textup{(J2)} holds. For
\textup{(J3)}, let $\mathcal W$ be the set of all Hamiltonian paths of $G[T]$ with first vertex $x'$. They are
reachable from one another by \Ptwo. Let $t$ be a neighbour of $x$ in $F$. The vertices $x'$ and $t'$ are in
different colour classes, also when $\{x,t\}$ is not an edge of the grid. By Lemma~\ref{lem:Apaths}(i), some
path of $\mathcal W$ has last vertex $t'$. Here and below we apply Lemma~\ref{lem:Apaths} to the spanning
box that has the grid $P_m\bx P_n$ in every layer. This box is connected, so it has the same colour classes.

\emph{Proof of \textup{(P1$'$)}.} Consider the lists of $G$ that have no cut and in which the two vertices
of each marked pair lie in a common face of $G$. We put two of them into the same class if they are
reachable from one another. In each class we choose a list $\lambda$ with the fewest crossings between $A$ and
$T$. Let $S$ be the one of the sets $A$ and $T$ that contains the last vertex of $\lambda$. By
Corollary~\ref{cor:min}(i), the restriction $\lambda|S$ has no cut. A mark of $\lambda$ with both vertices in
$S$ lies in the face of $G[S]$ that is a face of $G$. No mark of $\lambda$ joins $A$ and $T$, so every
excursion from $S$ starts and ends with a crossing. So the mark of $\lambda|S$ that comes from an excursion
lies in the other face of $G[S]$. By \textup{(P1$'$)} for $G[S]$, the list $\lambda|S$ has no mark. Thus
$\lambda$ ends with a Hamiltonian path of $G[S]$, and $S=T$ because $r\in A$.

We write $\lambda=(\kappa,W)$, where $W$ is a Hamiltonian path of $G[T]$. The last vertex $x$ of $\kappa$ is
in $F$. It is not $r$, since $A$ has more than one vertex, and all marks of $\kappa$ lie in the other face of
$G[A]$. So $x$ is plain in $\kappa$. It is black, since it is the last vertex of $\kappa$. So $\lambda$ is
$\kappa$ with $T$ appended at $x$. By Lemma~\ref{lem:follow}, if $\kappa$ has a cut, then $\lambda$ has a
cut. So $\kappa$ has no cut, and by \textup{(P1$'$)} for $G[A]$ it has no mark. So no list of the class has a
mark. This proves \textup{(P1$'$)} for $G$. \emph{End of proof for \textup{(P1$'$)}.}

\emph{Proof of \Ptwo.} The Hamiltonian paths of $G$ have no cut, and by the argument above every one of them
reaches a path $(\kappa,W)$ as above. We show that all these paths $(\kappa,W)$ are reachable from one
another. The vertices that are not in the colour class of $r$ are black, since every slab has an even number
of vertices. The Hamiltonian paths of $G[A]$ with first vertex $r$ are reachable from one another by \Ptwo.
Each black vertex $x$ of $F$ is plain in these paths, and by Lemma~\ref{lem:Apaths}(i) it is the last vertex
of one of them. By Corollary~\ref{cor:onesite}, all these paths with $T$ attached at $x$ are reachable from
one another.

It remains to pass from one black vertex of $F$ to another. Let $Q$ be a $4$-cycle of the grid in $F$. We
apply Lemma~\ref{lem:Apaths}(ii) to $G[A]$, with $F$ as the last layer. There is a Hamiltonian path
$K=(U,w,V)$ of $G[A]$ with first vertex $r$, such that $w$ is a white vertex of $Q$, and the first vertex $y$
and the last vertex $x$ of $V$ are the two black vertices of $Q$.

We need a Hamiltonian path of $G[T]$ with first vertex $x'$ and last vertex $w'$ that has the form
$(D,y',M,a,b,N)$ of Lemma~\ref{lem:twosites}. In the two layers of $T$ closest to $F$ we take the path of
Lemma~\ref{lem:Tpaths} for the vertices $x'$, $w'$ and $y'$. If $T$ has more than two layers, we add the
other pairs of layers one after the other, as in the proof of Lemma~\ref{lem:Apaths}. At the first addition,
both endpoints of the path are in the layer next to $F$. So each of the four corners of the second layer is
in a pair of the path with both vertices in this layer. These are four different pairs, because for
$m,n\ge3$ no two corners are adjacent in the grid. We use one of them that is not $\{a,b\}$. The pair of $y'$
and the vertex before it is not used either, since $y'$ is in the layer next to $F$. The later additions do
not change the first two layers. So the path that we obtain has the required form. The four moves of
Lemma~\ref{lem:twosites} lead from $K$ with $T$ appended at $x$ to $K$ with $T$ inserted at $y$, between $w$
and $y$.

So for every $4$-cycle of the grid in $F$, the paths with $T$ attached at one of its black vertices are
reachable from the paths with $T$ attached at the other. Every black vertex of $F$ is in such a $4$-cycle.
Two $4$-cycles that share an edge have a black vertex in common, and any two $4$-cycles are joined by a
sequence in which consecutive ones share an edge. So all the paths $(\kappa,W)$ are reachable from one
another. This proves \Ptwo{} for $G$. \emph{End of proof for \Ptwo.}
\end{proof}

\begin{proof}[Proof of Lemma~\ref{lem:stack}]
Each unit is a copy of $\B mn$, so it has \Pone{} and \Ptwo{} by hypothesis. Then it has \textup{(P1$'$)}
and \Ptwo. We join the units one after the other by Lemma~\ref{lem:join} with $\Delta=P_m\bx P_n$. So
$P_{2h}\bx P_m\bx P_n$ has \Ptwo.
\end{proof}

\section{Preparing an end}\label{sec:prepare}
In this and the next two sections we prove Lemmas~\ref{lem:add} and~\ref{lem:delete}. Both use one Hamiltonian path
of $G[S]$, which we call a prepared path. Its last part runs around a cycle on most of the last $d$
rows. We attach this part to the remaining list as in Section~\ref{sec:attach}.
Restricting that list to the smaller box lets us apply the induction hypothesis. We prove both lemmas first for lists that end with a
prepared path, in Lemmas~\ref{lem:prepadd} and~\ref{lem:prepdel}. These two lemmas do not use
\Ptwo{} on $G[S]$. The companion uses them in this form.

\para{The setting.} Throughout Sections~\ref{sec:prepare} to~\ref{sec:delete}, $q\ge3$ is an integer, and $d=2$ if $q\ge4$ and $d=3$
if $q=3$. The integer $t$ satisfies $t\ge d+2$, we write $G=\B tq$, the integer $k$ satisfies
$1\le k\le t-d-1$, and $S$ is the set of vertices of $G$ in rows $k,\dots,t-1$. We write
$\rho=t-d-1$. Let $G'$ be the subgraph of $G$ induced by the vertices in rows $0,\dots,\rho$. It is
a copy of $\B{t-d}q$. Let $S_0$ be the set of vertices of $G$ in rows $k,\dots,\rho$, and let $R$ be
the set of vertices in rows $\rho+1,\dots,t-1$. So $S=S_0\cup R$, the set $S_0$ contains at least
one row, and at least one row of $G'$ is outside $S$. We call row $\rho+1$ the \emph{front} of $R$.
For a vertex $u$ of row $\rho$, we write $u'$ for its neighbour in the front. Each row of $G$
induces a ladder whose columns are the columns of $G$.

The map that reverses the order of the columns and the map that exchanges the two layers are
automorphisms of $G$ that keep every row. In the next lemma we may have to apply one or both of them
first. We say \emph{up to a reflection} when we allow this.

\begin{lemma}[The cycle $C$, computer-assisted for $q=3$]\label{lem:cycle}
Let $e$ be a vertex of $S$. We call the vertices in the colour class of $e$ white and the others
black, and we let $v'$ be the white vertex of the front in column~$0$. If $e\in S_0$, let $Q$ be the
empty sequence. If $e\in R$, then up to a reflection there is a path $Q$ of $G[R]$ with an even
number of vertices, with first vertex $e$ and with last vertex $f$ in the front.
In either case $Q$ can be chosen so that $G[R\setminus V(Q)]$ has a Hamiltonian cycle $C$
with the following properties.
\begin{enumerate}[label=(\roman*),itemsep=1pt,topsep=3pt]
\item The two neighbours of $v'$ on $C$ are the two neighbours of $v'$ in the front.
\item Assume that $e\in R$. For each of the two directions around $C$, there are vertices $u$ and
$w$ of $C$ other than $v'$ and a Hamiltonian path $Q^\circ$ of $G[V(Q)]$ with first vertex $e$, such
that $u$ is followed by $w$ in this direction, $w$ is adjacent to $e$, $u$ is adjacent to the last
vertex of $Q^\circ$, and $Q^\circ$ is $Q$ or the result of one move on $Q$.
\item If $q=3$ and $e$ is in column~$1$ in one of the first two rows of $R$, the second vertex
of $Q$ is in column~$1$.
\end{enumerate}
\end{lemma}

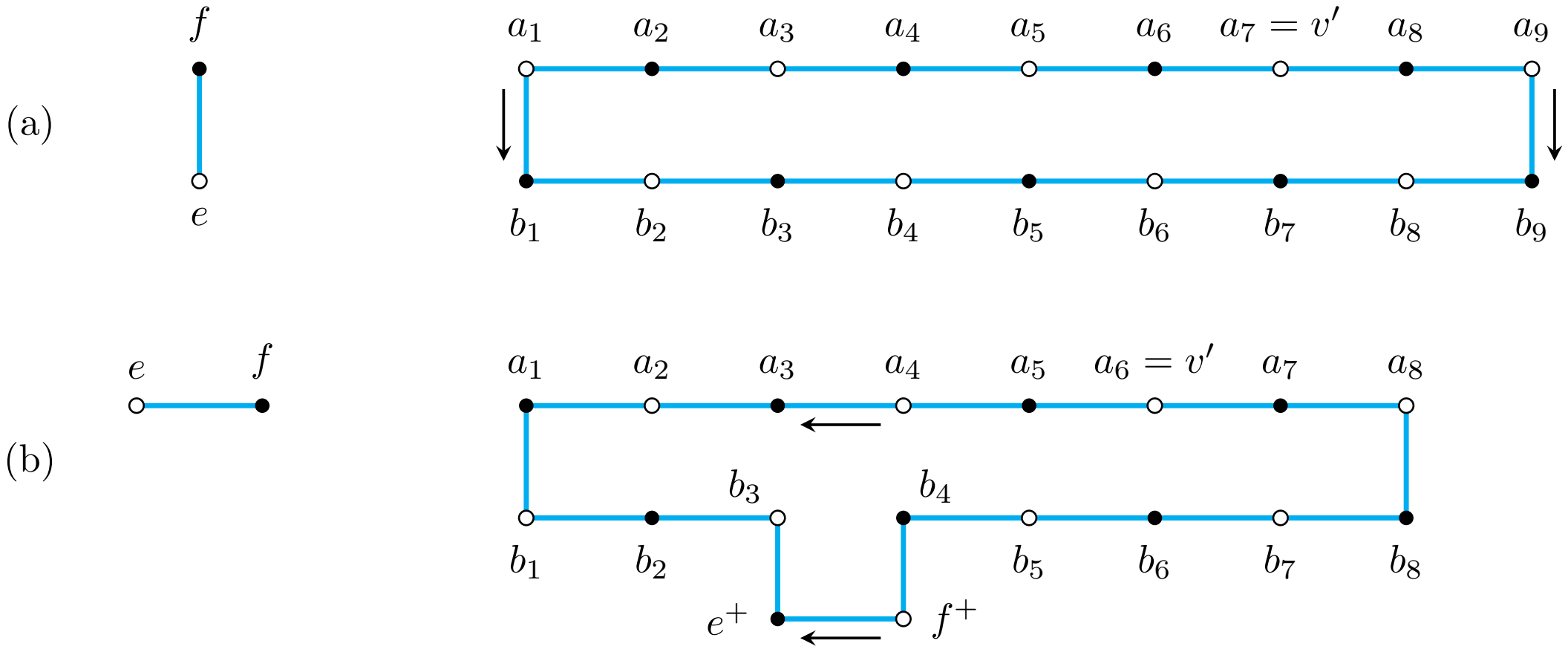
\begin{figure}[ht]
\centering
\begin{tikzpicture}[x=1.12cm,y=1.0cm]
\draw[hp] (3.20,0.00)--(4.20,0.00);
\draw[hp] (3.20,-1.00)--(4.20,-1.00);
\draw[hp] (4.20,0.00)--(5.20,0.00);
\draw[hp] (4.20,-1.00)--(5.20,-1.00);
\draw[hp] (5.20,0.00)--(6.20,0.00);
\draw[hp] (5.20,-1.00)--(6.20,-1.00);
\draw[hp] (6.20,0.00)--(7.20,0.00);
\draw[hp] (6.20,-1.00)--(7.20,-1.00);
\draw[hp] (7.20,0.00)--(8.20,0.00);
\draw[hp] (7.20,-1.00)--(8.20,-1.00);
\draw[hp] (8.20,0.00)--(9.20,0.00);
\draw[hp] (8.20,-1.00)--(9.20,-1.00);
\draw[hp] (9.20,0.00)--(10.20,0.00);
\draw[hp] (9.20,-1.00)--(10.20,-1.00);
\draw[hp] (10.20,0.00)--(11.20,0.00);
\draw[hp] (10.20,-1.00)--(11.20,-1.00);
\draw[hp] (3.20,0.00)--(3.20,-1.00);\draw[hp] (11.20,0.00)--(11.20,-1.00);
\node[wvtx] at (3.20,0.00) {};
\node[vtx] at (3.20,-1.00) {};
\node[lab,above=3pt] at (3.20,0.00) {$a_{1}$};
\node[lab,below=3pt] at (3.20,-1.00) {$b_{1}$};
\node[vtx] at (4.20,0.00) {};
\node[wvtx] at (4.20,-1.00) {};
\node[lab,above=3pt] at (4.20,0.00) {$a_{2}$};
\node[lab,below=3pt] at (4.20,-1.00) {$b_{2}$};
\node[wvtx] at (5.20,0.00) {};
\node[vtx] at (5.20,-1.00) {};
\node[lab,above=3pt] at (5.20,0.00) {$a_{3}$};
\node[lab,below=3pt] at (5.20,-1.00) {$b_{3}$};
\node[vtx] at (6.20,0.00) {};
\node[wvtx] at (6.20,-1.00) {};
\node[lab,above=3pt] at (6.20,0.00) {$a_{4}$};
\node[lab,below=3pt] at (6.20,-1.00) {$b_{4}$};
\node[wvtx] at (7.20,0.00) {};
\node[vtx] at (7.20,-1.00) {};
\node[lab,above=3pt] at (7.20,0.00) {$a_{5}$};
\node[lab,below=3pt] at (7.20,-1.00) {$b_{5}$};
\node[vtx] at (8.20,0.00) {};
\node[wvtx] at (8.20,-1.00) {};
\node[lab,above=3pt] at (8.20,0.00) {$a_{6}$};
\node[lab,below=3pt] at (8.20,-1.00) {$b_{6}$};
\node[wvtx] at (9.20,0.00) {};
\node[vtx] at (9.20,-1.00) {};
\node[lab,above=3pt] at (9.20,0.00) {$a_{7}=v'$};
\node[lab,below=3pt] at (9.20,-1.00) {$b_{7}$};
\node[vtx] at (10.20,0.00) {};
\node[wvtx] at (10.20,-1.00) {};
\node[lab,above=3pt] at (10.20,0.00) {$a_{8}$};
\node[lab,below=3pt] at (10.20,-1.00) {$b_{8}$};
\node[wvtx] at (11.20,0.00) {};
\node[vtx] at (11.20,-1.00) {};
\node[lab,above=3pt] at (11.20,0.00) {$a_{9}$};
\node[lab,below=3pt] at (11.20,-1.00) {$b_{9}$};
\draw[hp] (0.6,0.00)--(0.6,-1.00);
\node[vtx] at (0.60,0.00) {};
\node[wvtx] at (0.60,-1.00) {};
\node[lab,above=3pt] at (0.6,0.00) {$f$};\node[lab,below=3pt] at (0.6,-1.00) {$e$};
\draw[->,>=stealth,black,line width=0.7pt] (3.02,-0.18)--(3.02,-0.82);
\draw[->,>=stealth,black,line width=0.7pt] (11.38,-0.18)--(11.38,-0.82);
\node[lab] at (-0.75,-0.50) {(a)};
\draw[hp] (3.20,-3.00)--(4.20,-3.00);
\draw[hp] (3.20,-4.00)--(4.20,-4.00);
\draw[hp] (4.20,-3.00)--(5.20,-3.00);
\draw[hp] (4.20,-4.00)--(5.20,-4.00);
\draw[hp] (5.20,-3.00)--(6.20,-3.00);
\draw[hp] (5.20,-4.00)--(5.20,-4.90)--(6.20,-4.90)--(6.20,-4.00);
\node[vtx] at (5.20,-4.90) {};
\node[wvtx] at (6.20,-4.90) {};
\node[lab,left=3pt] at (5.20,-4.90) {$e^+$};\node[lab,right=3pt] at (6.20,-4.90) {$f^+$};
\draw[hp] (6.20,-3.00)--(7.20,-3.00);
\draw[hp] (6.20,-4.00)--(7.20,-4.00);
\draw[hp] (7.20,-3.00)--(8.20,-3.00);
\draw[hp] (7.20,-4.00)--(8.20,-4.00);
\draw[hp] (8.20,-3.00)--(9.20,-3.00);
\draw[hp] (8.20,-4.00)--(9.20,-4.00);
\draw[hp] (9.20,-3.00)--(10.20,-3.00);
\draw[hp] (9.20,-4.00)--(10.20,-4.00);
\draw[hp] (3.20,-3.00)--(3.20,-4.00);\draw[hp] (10.20,-3.00)--(10.20,-4.00);
\node[vtx] at (3.20,-3.00) {};
\node[wvtx] at (3.20,-4.00) {};
\node[lab,above=3pt] at (3.20,-3.00) {$a_{1}$};
\node[lab,below=3pt] at (3.20,-4.00) {$b_{1}$};
\node[wvtx] at (4.20,-3.00) {};
\node[vtx] at (4.20,-4.00) {};
\node[lab,above=3pt] at (4.20,-3.00) {$a_{2}$};
\node[lab,below=3pt] at (4.20,-4.00) {$b_{2}$};
\node[vtx] at (5.20,-3.00) {};
\node[wvtx] at (5.20,-4.00) {};
\node[lab,above=3pt] at (5.20,-3.00) {$a_{3}$};
\node[lab,above left=0pt] at (5.20,-4.00) {$b_{3}$};
\node[wvtx] at (6.20,-3.00) {};
\node[vtx] at (6.20,-4.00) {};
\node[lab,above=3pt] at (6.20,-3.00) {$a_{4}$};
\node[lab,above right=0pt] at (6.20,-4.00) {$b_{4}$};
\node[vtx] at (7.20,-3.00) {};
\node[wvtx] at (7.20,-4.00) {};
\node[lab,above=3pt] at (7.20,-3.00) {$a_{5}$};
\node[lab,below=3pt] at (7.20,-4.00) {$b_{5}$};
\node[wvtx] at (8.20,-3.00) {};
\node[vtx] at (8.20,-4.00) {};
\node[lab,above=3pt] at (8.20,-3.00) {$a_{6}=v'$};
\node[lab,below=3pt] at (8.20,-4.00) {$b_{6}$};
\node[vtx] at (9.20,-3.00) {};
\node[wvtx] at (9.20,-4.00) {};
\node[lab,above=3pt] at (9.20,-3.00) {$a_{7}$};
\node[lab,below=3pt] at (9.20,-4.00) {$b_{7}$};
\node[wvtx] at (10.20,-3.00) {};
\node[vtx] at (10.20,-4.00) {};
\node[lab,above=3pt] at (10.20,-3.00) {$a_{8}$};
\node[lab,below=3pt] at (10.20,-4.00) {$b_{8}$};
\draw[hp] (0.1,-3.00)--(1.1,-3.00);
\node[wvtx] at (0.10,-3.00) {};
\node[vtx] at (1.10,-3.00) {};
\node[lab,above=3pt] at (0.1,-3.00) {$e$};\node[lab,above=3pt] at (1.1,-3.00) {$f$};
\draw[->,>=stealth,black,line width=0.7pt] (6.02,-3.17)--(5.38,-3.17);
\draw[->,>=stealth,black,line width=0.7pt] (6.02,-5.07)--(5.38,-5.07);
\node[lab] at (-0.75,-3.50) {(b)};
\end{tikzpicture}
\caption{The path $Q$ and the cycle $C$ of Lemma~\ref{lem:cycle} for $q=5$, when $e$ is in
column~$3$, in row $\rho+2$ in (a) and in the front in (b). In (b) the vertex $f$ is in column~$2$.
The vertices of the front are drawn above their neighbours in row $\rho+2$. The arrows show the pairs $(u,w)$ for the two
directions around $C$. White vertices are hollow and black vertices are filled.}\label{fig:prep}
\end{figure}

\begin{proof}
Let $M$ be the perimeter of the ladder induced by the front.

\case{1} \textit{We have that $q\ge4$ and $e\in S_0$.} Then $d=2$. For a vertex $a$ of the front we
write $a^+$ for its neighbour in row $\rho+2$. Let $(a_1,\dots,a_{2q})$ be the path that is $M$
without the rung of column $q-1$, and let $b_i=a_i^+$. Let $C$ be the cycle
\[
 (a_1,\dots,a_{2q},b_{2q},\dots,b_1).
\]
The vertex $v'$ is in column~$0$, so it is not $a_1$ or $a_{2q}$. Its neighbours on $C$ are its
neighbours on $M$, which are its two neighbours in the front. \emph{End of Case~1.}

\case{2} \textit{We have that $q\ge4$ and $e\in R$.} We use the notation $a^+$ of Case~1. Up to
reversing the order of the columns, the column $c$ of $e$ satisfies $c\ge2$. See
Figure~\ref{fig:prep}.

Assume first that $e$ is in row $\rho+2$. Let $f$ be its neighbour in the front, and let $Q=(e,f)$.
Let $(a_1,\dots,a_s)$ be the path that is $M$ without $f$, and let $b_i=a_i^+$. Then $s=2q-1$, and
the vertices $a_i$ and $b_i$ are the vertices of $R\setminus V(Q)$. Let $C$ be the cycle
$(a_1,\dots,a_s,b_s,\dots,b_1)$. The vertices $a_1$ and $a_s$ are the neighbours of $f$ on $M$, so
$b_1$ and $b_s$ are adjacent to $e$. In the direction in which $a_1$ is followed by $a_2$, the
vertex $a_s$ is followed by $b_s$, and we let $(u,w)=(a_s,b_s)$. In the other direction $a_1$ is
followed by $b_1$, and we let $(u,w)=(a_1,b_1)$. In both cases $u$ is adjacent to $f$ and $w$ is
adjacent to $e$.

Assume now that $e$ is in the front. Let $f$ be the neighbour of $e$ in its layer in column $c-1$ if
$c\ge3$, and in column $3$ if $c=2$. So $f$ is in a column from $2$ on. Let $Q=(e,f)$. Let
$(a_1,\dots,a_s)$ be the path that is $M$ without $e$ and $f$, read so that $a_1$ is the neighbour
of $e$ on $M$, and let $b_i=a_i^+$. Then $s=2q-2$. Let $\bar e$ and $\bar f$ be the neighbours of
$e$ and $f$ in the other layer. The cycle $M$ runs through the columns in one order in the layer of
$e$ and in the opposite order in the other layer. Thus on the part from $e$ to $f$ that
avoids their common edge, $\bar e$ is immediately followed by $\bar f$. This holds also
when $e$ or $f$ is in an extreme column. Let $\bar e=a_i$ and $\bar f=a_{i+1}$. The sequence
$(b_i,e^+,f^+,b_{i+1})$ is a path of $G$. Let $C$ be the cycle
\[
 (a_1,\dots,a_s,b_s,\dots,b_{i+1},f^+,e^+,b_i,\dots,b_1).
\]
It is a Hamiltonian cycle of $G[R\setminus V(Q)]$. In the direction in which it is written we let
$(u,w)=(f^+,e^+)$, and in the other direction we let $(u,w)=(a_{i+1},a_i)$. In both cases $u$ is
adjacent to $f$ and $w$ is adjacent to $e$.

In both cases let $Q^\circ=Q$. The vertices $a_1$ and $a_s$ are neighbours on $M$ of vertices in
columns from $2$ on, so they are in columns from $1$ on. So $v'$ is a vertex $a_j$ with $1<j<s$, and
its neighbours on $C$ are its neighbours on $M$. This shows (i). None of the vertices $u$ and $w$ is
in column~$0$, so neither is $v'$. This shows (ii). \emph{End of Case~2.}

\case{3} \textit{We have that $q=3$.} The set $R$ has $18$ vertices.
For empty $Q$ one cycle was checked for both possible colours of $e$.
For $e\in R$ the exchange of the layers and the reversal of the columns leave six cases,
one for each row and each of columns $1$ and $2$. For each case we checked a path $Q$
and a cycle $C$ satisfying the statement. To check \textup{(ii)} we tried $Q$ and its
one-move images against the consecutive pairs in each direction around $C$.
Appendix~B of the companion gives the six witnesses. Both directions passed in all six cases. \emph{End of Case~3.}
\end{proof}

\para{The prepared path.} Let $e$ be a vertex of $S$, and let $Q$, $C$ and $v'$ be as in
Lemma~\ref{lem:cycle}, after a reflection if necessary. Let $v$ be the neighbour of $v'$ in row
$\rho$. It is black and in column~$0$. If $Q$ is empty, let $z=e$. If $Q$ is not empty, let $z$ be
the neighbour of $f$ in row $\rho$, so that $f=z'$. In this case $Q$ has an even number of vertices, so
$f$ is black. In both cases $z$ is a white vertex of $S_0$. Let $Z$ be a Hamiltonian path of
$G[S_0]$ with first vertex $z$ and last vertex $v$. It exists. If $S_0$ is the single row $\rho$,
then $G[S_0]$ is a ladder, and $z$ and $v$ are in different columns or are the two vertices of
column~$0$. If $S_0$ has at least two rows, then $G[S_0]$ is a copy of $\B{\rho-k+1}q$. In each case
the path exists by Lemma~\ref{lem:ladderpath} or by Corollary~\ref{cor:ends}. Let $P_1$ and $P_2$ be
the two Hamiltonian paths with first vertex $v'$ that are $C$ without one of its two edges at $v'$.
Let $T$ be the vertex set of $C$.

The sets $V(Q)$, $S_0$ and $T$ partition $S$. When $Q$ is nonempty the last vertex $f$ of $Q$ is adjacent to the first
vertex $z$ of $Z$, and the last vertex $v$ of $Z$ is adjacent to the first vertex $v'$ of $P_1$ and
of $P_2$. So $(Q,Z,P_1)$ and $(Q,Z,P_2)$ are Hamiltonian paths of $G[S]$ with first vertex $e$. We
call every path that is obtained in this way, for some choice of $Z$, a \emph{prepared path} with
first vertex $e$. For every $e$ we fix the choice of the reflection and of $Q$ and $C$. If
$e\in S_0$, then we make no reflection, and $C$ and $v'$ depend only on the colour class of $e$.

\section{Adding rows}\label{sec:addrows}
We first check the attachment conditions for a prepared path.

\para{The conditions of Section~\ref{sec:attach}.} Let $e$, $Q$, $T$, $v$, $P_1$ and $P_2$ be as
above. Let $A$ be the union of $V(Q)$ and the vertex set of $G'$. Then the vertex set of $G$ is
partitioned into $A$ and $T$. Let $v_1$ and $v_2$ be the two neighbours of $v$ in row $\rho$, and let
$F=\{v,v_1,v_2\}$. By Lemma~\ref{lem:cycle}(i), the vertices $v'$, $v_1'$ and $v_2'$ are in $T$. So
\textup{(J1)} holds for the vertex $x=v$. The neighbours of $v$ in $A$ are $v_1$, $v_2$ and its
neighbour in row $\rho-1$, so \textup{(J2)} holds. Let $\mathcal W=\{P_1,P_2\}$. By
Lemma~\ref{lem:cycle}(i), the last vertices of $P_1$ and $P_2$ are $v_1'$ and $v_2'$ in some order.
The backbite at $v'$ turns each of the two paths into the other. So \textup{(J3)} holds.

\begin{lemma}[Adding the rows of a prepared path]\label{lem:prepadd}
Let $r$ be a vertex of $G$ in one of the rows $0,\dots,k-1$, and let $\mathcal K$ be a set of
Hamiltonian paths of $G'$ with first vertex $r$, such that any two of them are reachable from one
another and every path reachable from one of them is in $\mathcal K$. Then all Hamiltonian paths of
$G$ of the form $(H_0,Z,P)$, where $(Z,P)$ is a prepared path of $G[S]$ and $(H_0,Z)$ is in
$\mathcal K$, are reachable from one another.
\end{lemma}

\begin{proof}
The vertices in the colour class of $r$ are white and the others are black. Let $H=(H_0,Z,P)$ be as
in the lemma, and let $e$ be the first vertex of $Z$. The path $(Z,P)$ has an even number of
vertices, and so has $H$. So the last vertex of $H$ is black and $e$ is white. So the cycle $C$ and
the vertices $v'$ and $v$ do not depend on $H$. The path $(H_0,Z)$ has last vertex $v$, and $H$ is
this path with $R$ appended at $v$. The vertex $v$ is plain and black in every path of
$\mathcal K$. The conditions \textup{(J1)}, \textup{(J2)} and \textup{(J3)} hold for $v$ with $T=R$.
By Corollary~\ref{cor:onesite}, all Hamiltonian paths of $G$ that are a path of $\mathcal K$ with
$R$ attached at $v$ are reachable from one another.
\end{proof}

\begin{proof}[Proof of Lemma~\ref{lem:add}]
Let $H$ be a Hamiltonian path of $G$ with first vertex $r$ that ends with a Hamiltonian path $K$ of
$G[S]$, and let $e$ be the first vertex of $K$. We write $H=(H_0,K)$. The vertex before $e$ in $H$
is outside $S$ and is adjacent to $e$, so $e$ is in row $k$ and $e\in S_0$. Let $K'=(Z,P)$ be a
prepared path with first vertex $e$. Since $G[S]$ has \Ptwo, the path $K'$ is reachable from $K$. By
Lemma~\ref{lem:restrict}(i), the path $(H_0,Z,P)$ is reachable from $H$. Let $\mathcal K$ be the set
of all Hamiltonian paths of $G'$ with first vertex $r$. Since $G'$ has \Ptwo,
Lemma~\ref{lem:prepadd} applies. So all the paths $(H_0,Z,P)$ that we obtain in this way are
reachable from one another.
\end{proof}

\section{Deleting rows}\label{sec:delete}
We use the same preparation and attachment conditions as in
Sections~\ref{sec:prepare} and~\ref{sec:addrows}.

\begin{figure}[ht]
\centering
\begin{tikzpicture}[x=1cm,y=1cm]
\fill[gray!14] (-0.75,-2.38) rectangle (4.65,-4.30);
\draw[gedge] (0.00,0.00)--(1.15,0.00);
\draw[gedge] (0.00,0.00)--(0.00,-1.00);
\draw[gedge] (0.00,0.00)--(0.50,0.38);
\draw[gedge] (1.15,0.00)--(2.30,0.00);
\draw[gedge] (1.15,0.00)--(1.15,-1.00);
\draw[gedge] (1.15,0.00)--(1.65,0.38);
\draw[gedge] (2.30,0.00)--(3.45,0.00);
\draw[gedge] (2.30,0.00)--(2.30,-1.00);
\draw[gedge] (2.30,0.00)--(2.80,0.38);
\draw[gedge] (3.45,0.00)--(3.45,-1.00);
\draw[gedge] (3.45,0.00)--(3.95,0.38);
\draw[gedge] (0.00,-1.00)--(1.15,-1.00);
\draw[gedge] (0.00,-1.00)--(0.00,-2.00);
\draw[gedge] (0.00,-1.00)--(0.50,-0.62);
\draw[gedge] (1.15,-1.00)--(2.30,-1.00);
\draw[gedge] (1.15,-1.00)--(1.15,-2.00);
\draw[gedge] (1.15,-1.00)--(1.65,-0.62);
\draw[gedge] (2.30,-1.00)--(3.45,-1.00);
\draw[gedge] (2.30,-1.00)--(2.30,-2.00);
\draw[gedge] (2.30,-1.00)--(2.80,-0.62);
\draw[gedge] (3.45,-1.00)--(3.45,-2.00);
\draw[gedge] (3.45,-1.00)--(3.95,-0.62);
\draw[gedge] (0.00,-2.00)--(1.15,-2.00);
\draw[gedge] (0.00,-2.00)--(0.00,-3.00);
\draw[gedge] (0.00,-2.00)--(0.50,-1.62);
\draw[gedge] (1.15,-2.00)--(2.30,-2.00);
\draw[gedge] (1.15,-2.00)--(1.15,-3.00);
\draw[gedge] (1.15,-2.00)--(1.65,-1.62);
\draw[gedge] (2.30,-2.00)--(3.45,-2.00);
\draw[gedge] (2.30,-2.00)--(2.30,-3.00);
\draw[gedge] (2.30,-2.00)--(2.80,-1.62);
\draw[gedge] (3.45,-2.00)--(3.45,-3.00);
\draw[gedge] (3.45,-2.00)--(3.95,-1.62);
\draw[gedge] (0.00,-3.00)--(1.15,-3.00);
\draw[gedge] (0.00,-3.00)--(0.00,-4.00);
\draw[gedge] (0.00,-3.00)--(0.50,-2.62);
\draw[gedge] (1.15,-3.00)--(2.30,-3.00);
\draw[gedge] (1.15,-3.00)--(1.15,-4.00);
\draw[gedge] (1.15,-3.00)--(1.65,-2.62);
\draw[gedge] (2.30,-3.00)--(3.45,-3.00);
\draw[gedge] (2.30,-3.00)--(2.30,-4.00);
\draw[gedge] (2.30,-3.00)--(2.80,-2.62);
\draw[gedge] (3.45,-3.00)--(3.45,-4.00);
\draw[gedge] (3.45,-3.00)--(3.95,-2.62);
\draw[gedge] (0.00,-4.00)--(1.15,-4.00);
\draw[gedge] (0.00,-4.00)--(0.50,-3.62);
\draw[gedge] (1.15,-4.00)--(2.30,-4.00);
\draw[gedge] (1.15,-4.00)--(1.65,-3.62);
\draw[gedge] (2.30,-4.00)--(3.45,-4.00);
\draw[gedge] (2.30,-4.00)--(2.80,-3.62);
\draw[gedge] (3.45,-4.00)--(3.95,-3.62);
\draw[gedge] (0.50,0.38)--(1.65,0.38);
\draw[gedge] (0.50,0.38)--(0.50,-0.62);
\draw[gedge] (1.65,0.38)--(2.80,0.38);
\draw[gedge] (1.65,0.38)--(1.65,-0.62);
\draw[gedge] (2.80,0.38)--(3.95,0.38);
\draw[gedge] (2.80,0.38)--(2.80,-0.62);
\draw[gedge] (3.95,0.38)--(3.95,-0.62);
\draw[gedge] (0.50,-0.62)--(1.65,-0.62);
\draw[gedge] (0.50,-0.62)--(0.50,-1.62);
\draw[gedge] (1.65,-0.62)--(2.80,-0.62);
\draw[gedge] (1.65,-0.62)--(1.65,-1.62);
\draw[gedge] (2.80,-0.62)--(3.95,-0.62);
\draw[gedge] (2.80,-0.62)--(2.80,-1.62);
\draw[gedge] (3.95,-0.62)--(3.95,-1.62);
\draw[gedge] (0.50,-1.62)--(1.65,-1.62);
\draw[gedge] (0.50,-1.62)--(0.50,-2.62);
\draw[gedge] (1.65,-1.62)--(2.80,-1.62);
\draw[gedge] (1.65,-1.62)--(1.65,-2.62);
\draw[gedge] (2.80,-1.62)--(3.95,-1.62);
\draw[gedge] (2.80,-1.62)--(2.80,-2.62);
\draw[gedge] (3.95,-1.62)--(3.95,-2.62);
\draw[gedge] (0.50,-2.62)--(1.65,-2.62);
\draw[gedge] (0.50,-2.62)--(0.50,-3.62);
\draw[gedge] (1.65,-2.62)--(2.80,-2.62);
\draw[gedge] (1.65,-2.62)--(1.65,-3.62);
\draw[gedge] (2.80,-2.62)--(3.95,-2.62);
\draw[gedge] (2.80,-2.62)--(2.80,-3.62);
\draw[gedge] (3.95,-2.62)--(3.95,-3.62);
\draw[gedge] (0.50,-3.62)--(1.65,-3.62);
\draw[gedge] (1.65,-3.62)--(2.80,-3.62);
\draw[gedge] (2.80,-3.62)--(3.95,-3.62);
\draw[hp] (0.00,0.00)--(1.15,0.00)--(2.30,0.00)--(3.45,0.00)--(3.95,0.38)--(2.80,0.38)--(1.65,0.38)--(0.50,0.38);
\draw[hp] (3.45,-4.00)--(3.45,-3.00)--(3.45,-2.00)--(3.45,-1.00)--(2.30,-1.00)--(1.15,-1.00)--(0.00,-1.00)--(0.50,-0.62)--(0.50,-1.62)--(1.65,-1.62)--(1.65,-0.62)--(2.80,-0.62)--(3.95,-0.62)--(3.95,-1.62)--(2.80,-1.62)--(2.30,-2.00)--(1.15,-2.00)--(0.00,-2.00)--(0.00,-3.00)--(0.50,-2.62)--(1.65,-2.62)--(2.80,-2.62)--(3.95,-2.62)--(3.95,-3.62)--(2.80,-3.62)--(1.65,-3.62)--(0.50,-3.62)--(0.00,-4.00)--(1.15,-4.00)--(2.30,-4.00)--(2.30,-3.00)--(1.15,-3.00);
\draw[removed] (0.00,-3.00)--(1.15,-3.00);
\draw[mk] (0.50,0.38) .. controls (-1.6,-1.2) and (-1.6,-5.3) .. (1.6,-4.95) .. controls (2.8,-4.85) .. (3.45,-4.00);
\node[vtx] at (0.00,0.00) {};
\node[wvtx] at (1.15,0.00) {};
\node[vtx] at (2.30,0.00) {};
\node[wvtx] at (3.45,0.00) {};
\node[wvtx] at (0.00,-1.00) {};
\node[vtx] at (1.15,-1.00) {};
\node[wvtx] at (2.30,-1.00) {};
\node[vtx] at (3.45,-1.00) {};
\node[vtx] at (0.00,-2.00) {};
\node[wvtx] at (1.15,-2.00) {};
\node[vtx] at (2.30,-2.00) {};
\node[wvtx] at (3.45,-2.00) {};
\node[wvtx] at (0.00,-3.00) {};
\node[vtx] at (1.15,-3.00) {};
\node[wvtx] at (2.30,-3.00) {};
\node[vtx] at (3.45,-3.00) {};
\node[vtx] at (0.00,-4.00) {};
\node[wvtx] at (1.15,-4.00) {};
\node[vtx] at (2.30,-4.00) {};
\node[wvtx] at (3.45,-4.00) {};
\node[wvtx] at (0.50,0.38) {};
\node[vtx] at (1.65,0.38) {};
\node[wvtx] at (2.80,0.38) {};
\node[vtx] at (3.95,0.38) {};
\node[vtx] at (0.50,-0.62) {};
\node[wvtx] at (1.65,-0.62) {};
\node[vtx] at (2.80,-0.62) {};
\node[wvtx] at (3.95,-0.62) {};
\node[wvtx] at (0.50,-1.62) {};
\node[vtx] at (1.65,-1.62) {};
\node[wvtx] at (2.80,-1.62) {};
\node[vtx] at (3.95,-1.62) {};
\node[vtx] at (0.50,-2.62) {};
\node[wvtx] at (1.65,-2.62) {};
\node[vtx] at (2.80,-2.62) {};
\node[wvtx] at (3.95,-2.62) {};
\node[wvtx] at (0.50,-3.62) {};
\node[vtx] at (1.65,-3.62) {};
\node[wvtx] at (2.80,-3.62) {};
\node[vtx] at (3.95,-3.62) {};
\node[ring] at (0.00,0.00) {};
\node[ring] at (1.15,-3.00) {};
\node[lab,above=2pt] at (0.50,0.38) {$p$};
\node[lab,right=2pt] at (3.45,-4.00) {$e$};
\node[lab,below left=0pt] at (3.45,-3.00) {$f$};
\node[lab,below left=0pt] at (3.45,-2.00) {$z$};
\node[lab,below left=0pt] at (0.00,-2.00) {$v$};
\node[lab,below left=0pt] at (0.00,-3.00) {$v'$};
\node[lab] at (5.05,0.15) {$\lambda_0$};
\node[lab] at (5.05,-1.35) {$S_0$};
\node[lab] at (5.05,-3.35) {$R$};
\draw[gedge] (7.20,0.00)--(8.35,0.00);
\draw[gedge] (7.20,0.00)--(7.20,-1.00);
\draw[gedge] (7.20,0.00)--(7.70,0.38);
\draw[gedge] (8.35,0.00)--(9.50,0.00);
\draw[gedge] (8.35,0.00)--(8.35,-1.00);
\draw[gedge] (8.35,0.00)--(8.85,0.38);
\draw[gedge] (9.50,0.00)--(10.65,0.00);
\draw[gedge] (9.50,0.00)--(9.50,-1.00);
\draw[gedge] (9.50,0.00)--(10.00,0.38);
\draw[gedge] (10.65,0.00)--(10.65,-1.00);
\draw[gedge] (10.65,0.00)--(11.15,0.38);
\draw[gedge] (7.20,-1.00)--(8.35,-1.00);
\draw[gedge] (7.20,-1.00)--(7.20,-2.00);
\draw[gedge] (7.20,-1.00)--(7.70,-0.62);
\draw[gedge] (8.35,-1.00)--(9.50,-1.00);
\draw[gedge] (8.35,-1.00)--(8.35,-2.00);
\draw[gedge] (8.35,-1.00)--(8.85,-0.62);
\draw[gedge] (9.50,-1.00)--(10.65,-1.00);
\draw[gedge] (9.50,-1.00)--(9.50,-2.00);
\draw[gedge] (9.50,-1.00)--(10.00,-0.62);
\draw[gedge] (10.65,-1.00)--(10.65,-2.00);
\draw[gedge] (10.65,-1.00)--(11.15,-0.62);
\draw[gedge] (7.20,-2.00)--(8.35,-2.00);
\draw[gedge] (7.20,-2.00)--(7.70,-1.62);
\draw[gedge] (8.35,-2.00)--(9.50,-2.00);
\draw[gedge] (8.35,-2.00)--(8.85,-1.62);
\draw[gedge] (9.50,-2.00)--(10.65,-2.00);
\draw[gedge] (9.50,-2.00)--(10.00,-1.62);
\draw[gedge] (10.65,-2.00)--(11.15,-1.62);
\draw[gedge] (7.70,0.38)--(8.85,0.38);
\draw[gedge] (7.70,0.38)--(7.70,-0.62);
\draw[gedge] (8.85,0.38)--(10.00,0.38);
\draw[gedge] (8.85,0.38)--(8.85,-0.62);
\draw[gedge] (10.00,0.38)--(11.15,0.38);
\draw[gedge] (10.00,0.38)--(10.00,-0.62);
\draw[gedge] (11.15,0.38)--(11.15,-0.62);
\draw[gedge] (7.70,-0.62)--(8.85,-0.62);
\draw[gedge] (7.70,-0.62)--(7.70,-1.62);
\draw[gedge] (8.85,-0.62)--(10.00,-0.62);
\draw[gedge] (8.85,-0.62)--(8.85,-1.62);
\draw[gedge] (10.00,-0.62)--(11.15,-0.62);
\draw[gedge] (10.00,-0.62)--(10.00,-1.62);
\draw[gedge] (11.15,-0.62)--(11.15,-1.62);
\draw[gedge] (7.70,-1.62)--(8.85,-1.62);
\draw[gedge] (8.85,-1.62)--(10.00,-1.62);
\draw[gedge] (10.00,-1.62)--(11.15,-1.62);
\draw[hp] (7.20,0.00)--(8.35,0.00)--(9.50,0.00)--(10.65,0.00)--(11.15,0.38)--(10.00,0.38)--(8.85,0.38)--(7.70,0.38);
\draw[hp] (10.65,-2.00)--(10.65,-1.00)--(9.50,-1.00)--(8.35,-1.00)--(7.20,-1.00)--(7.70,-0.62)--(7.70,-1.62)--(8.85,-1.62)--(8.85,-0.62)--(10.00,-0.62)--(11.15,-0.62)--(11.15,-1.62)--(10.00,-1.62)--(9.50,-2.00)--(8.35,-2.00)--(7.20,-2.00);
\draw[mk] (7.70,0.38) .. controls (5.5,-1.0) and (5.6,-3.3) .. (8.6,-2.95) .. controls (10.0,-2.85) .. (10.65,-2.00);
\node[vtx] at (7.20,0.00) {};
\node[wvtx] at (8.35,0.00) {};
\node[vtx] at (9.50,0.00) {};
\node[wvtx] at (10.65,0.00) {};
\node[wvtx] at (7.20,-1.00) {};
\node[vtx] at (8.35,-1.00) {};
\node[wvtx] at (9.50,-1.00) {};
\node[vtx] at (10.65,-1.00) {};
\node[vtx] at (7.20,-2.00) {};
\node[wvtx] at (8.35,-2.00) {};
\node[vtx] at (9.50,-2.00) {};
\node[wvtx] at (10.65,-2.00) {};
\node[wvtx] at (7.70,0.38) {};
\node[vtx] at (8.85,0.38) {};
\node[wvtx] at (10.00,0.38) {};
\node[vtx] at (11.15,0.38) {};
\node[vtx] at (7.70,-0.62) {};
\node[wvtx] at (8.85,-0.62) {};
\node[vtx] at (10.00,-0.62) {};
\node[wvtx] at (11.15,-0.62) {};
\node[wvtx] at (7.70,-1.62) {};
\node[vtx] at (8.85,-1.62) {};
\node[wvtx] at (10.00,-1.62) {};
\node[vtx] at (11.15,-1.62) {};
\node[ring] at (7.20,0.00) {};
\node[ring] at (7.20,-2.00) {};
\node[lab,above=2pt] at (7.70,0.38) {$p$};
\node[lab,right=2pt] at (10.65,-2.00) {$z$};
\node[lab,below left=0pt] at (7.20,-2.00) {$v$};
\node[lab] at (2.0,-5.75) {(a)}; \node[lab] at (9.2,-5.75) {(b)};
\end{tikzpicture}
\caption{(a) A list $\lambda=(\lambda_0,Q,Z,P)$ of $\B54$ that ends with a prepared path, for $k=1$. The
rows of $R$ are shaded, and $Q=(e,f)$. The marked pair $\{p,e\}$ is dashed. The edge of the cycle $C$ at
$v'$ that is not in $P$ is drawn in orange. (b) The reduced list $(\lambda_0,Z)$ of $\lambda$. It is a
list of $\B34$ in which $\{p,z\}$ is marked. The first and the last vertex are circled. White vertices
are hollow and black vertices are filled.}\label{fig:preplist}
\end{figure}
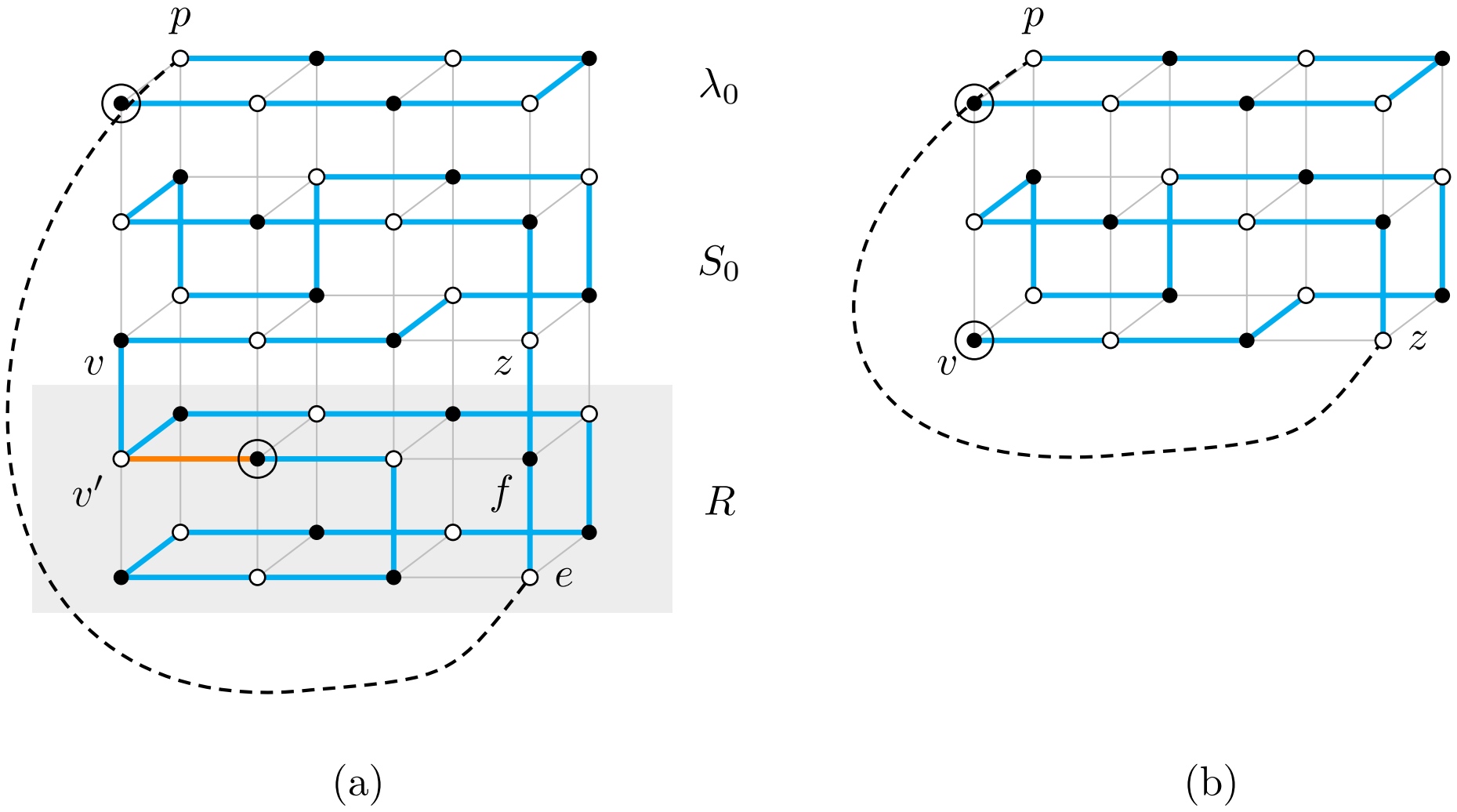

\para{The list of the smaller box.} Let $\lambda=(\lambda_0,Q,Z,P)$ be a list of $G$ that ends with a
prepared path $(Q,Z,P)$ with first vertex $e$. We remove $P$ from $\lambda$ and restrict the remaining list to
the vertices of $G'$. The result is the list
\[
 \mu=(\lambda_0,Q,Z)|V(G')=(\lambda_0,Z)
\]
of $G'$. We call it the \emph{reduced list} of $\lambda$. Let $p$ be the last vertex of $\lambda_0$. If $Q$ is
nonempty, then $p$ is outside $S$ and $e$ is in $R$. There is at least one row between them, so $\{p,e\}$ is
marked in $\lambda$. In $\mu$ it is replaced by the marked pair $\{p,z\}$. All other marks remain. If $Q$ is
empty, then all marks remain. See Figure~\ref{fig:preplist}.

\begin{lemma}[Deleting the rows of a prepared path]\label{lem:prepdel}
Let $\lambda$ be as above.
\begin{enumerate}[label=(\roman*),itemsep=1pt,topsep=3pt]
\item If the reduced list of $\lambda$ has a cut, then $\lambda$ has a cut.
\item Let $\kappa$ be a list of $G[A]$ in which $v$ is plain and in the colour class of the last vertex. If
$Q$ is nonempty, assume that $\kappa$ contains $(p,Q,z)$ or its reverse for a vertex $p$ outside $S$, and that
$\{p,e\}$ is the only marked pair in this part of $\kappa$. Let $\lambda'$ be $\kappa$ with $T$ attached at
$v$ by means of $P_1$ or $P_2$, either appended or inserted. If $\kappa|V(G')$ has a cut, then $\lambda'$ has
a cut.
\end{enumerate}
\end{lemma}

\begin{figure}[ht]
\centering
\begin{tikzpicture}[x=1cm,y=1cm]
\draw[hp] (0.00,0.00)--(3.40,0.00);\draw[removed] (3.40,0.00)--(4.30,0.00);\draw[hp] (4.30,0.00)--(7.40,0.00);\draw[mk] (7.40,0.00)--(8.50,0.00);\draw[hp] (8.50,0.00)--(10.20,0.00);\node[endp] at (0.00,0.00) {};\node[vtx] at (3.40,0.00) {};\node[lab,below=3pt] at (3.40,0.00) {$u$};\node[vtx] at (4.30,0.00) {};\node[lab,below=3pt] at (4.30,0.00) {$w$};\node[vtx] at (7.40,0.00) {};\node[lab,below=3pt] at (7.40,0.00) {$p$};\node[vtx] at (8.50,0.00) {};\node[lab,below=3pt] at (8.50,0.00) {$e$};\node[vtx] at (10.20,0.00) {};\node[lab,below=3pt] at (10.20,0.00) {$f^\circ$};\draw[->,line width=0.6pt] (10.2,0.12) .. controls (9.6,1.25) and (4.0,1.25) .. (3.4,0.12); \node[ring] at (10.2,0) {}; \node[lab] at (1.7,0.3) {$\sigma_1$}; \node[lab] at (5.85,0.3) {$\sigma_2$}; \node[lab] at (9.35,0.3) {$Q^\circ$};
\draw[hp] (0.00,-2.10)--(3.40,-2.10);\draw[hp] (3.40,-2.10)--(4.30,-2.10);\draw[hp] (4.30,-2.10)--(6.00,-2.10);\draw[mk] (6.00,-2.10)--(7.10,-2.10);\draw[hp] (7.10,-2.10)--(10.20,-2.10);\node[endp] at (0.00,-2.10) {};\node[vtx] at (3.40,-2.10) {};\node[lab,below=3pt] at (3.40,-2.10) {$u$};\node[vtx] at (4.30,-2.10) {};\node[lab,below=3pt] at (4.30,-2.10) {$f^\circ$};\node[vtx] at (6.00,-2.10) {};\node[lab,below=3pt] at (6.00,-2.10) {$e$};\node[vtx] at (7.10,-2.10) {};\node[lab,below=3pt] at (7.10,-2.10) {$p$};\node[vtx] at (10.20,-2.10) {};\node[lab,below=3pt] at (10.20,-2.10) {$w$};\draw[->,line width=0.6pt] (10.2,-1.98) .. controls (9.6,-0.95) and (6.6,-0.95) .. (6.0,-1.98); \node[ring] at (10.2,-2.1) {}; \node[lab] at (1.7,-1.8) {$\sigma_1$}; \node[lab] at (5.15,-1.8) {$\overline{Q^\circ}$}; \node[lab] at (8.65,-1.8) {$\overline{\sigma_2}$};
\end{tikzpicture}
\caption{The last two backbites in the proof of Lemma~\ref{lem:prepdel}. Each row is a list,
written from left to right, and its last vertex is circled. The arrow is the edge that the backbite
adds. The first backbite removes the orange pair $\{u,w\}$, and its result is the second row. There the
backbite $\bb(w,e)$ cuts the marked pair $\{e,p\}$.}\label{fig:casethree}
\end{figure}
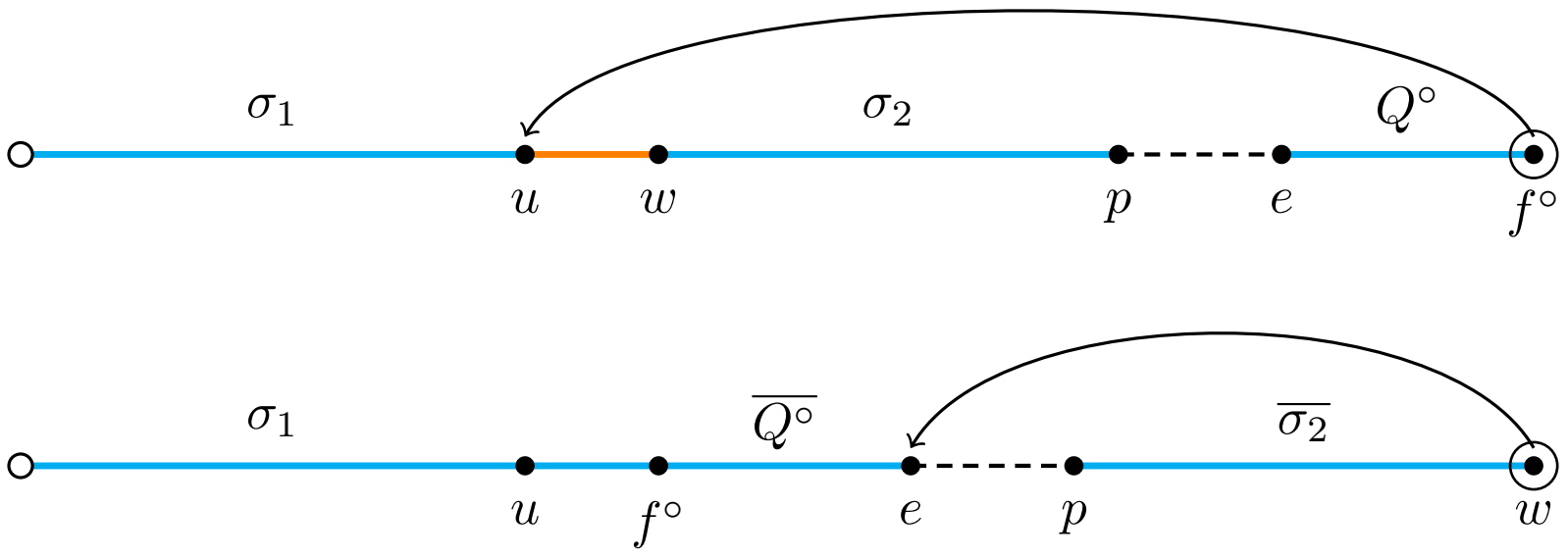

\begin{proof}
Statement (i) follows from (ii) with $\kappa=(\lambda_0,Q,Z)$. In this case $v$ is the last vertex of $Z$, it
is plain in $\kappa$, and $\lambda$ is $\kappa$ with $T$ appended at $v$.

We prove (ii). Assume that $\kappa|V(G')$ has a cut. Take a sequence of moves on this list up to the first
one that cuts a marked pair. The last vertex of $\kappa$ is in $G'$, because if $Q$ is nonempty, it lies
between $p$ and $z$. By Lemma~\ref{lem:restrict}(i), every move before the cut can be made on $\kappa$, and it
keeps $(p,Q,z)$ in one direction or the other when $Q$ is nonempty. The vertex $v$ stays plain and in the
colour class of the last vertex. By Lemma~\ref{lem:follow}(i), we can follow these moves with $T$ attached at
$v$. We write $\kappa$ and $\lambda'$ again for the resulting lists.

We apply Lemma~\ref{lem:restrict}(ii) to the last move. If it cuts a marked pair of $\kappa$, then $\lambda'$
has a cut by Lemma~\ref{lem:follow}(ii). Assume that it does not. Then it cuts an ordinary pair of $\kappa$
with one vertex in $G'$ and the other in $Q$. The pair $\{p,e\}$ is marked, so this ordinary pair is
$\{z,f\}$, and $z$ is followed by $f$. The move on $\kappa$ is
\[
 (\nu_1,z,\rev Q,p,\nu_2)\ \longrightarrow
 (\nu_1,z,\rev{\nu_2},p,Q).
\]
By Lemma~\ref{lem:follow}(i), we reach the list on the right with $T$ attached at $v$. The last vertex of the
list on the right is $f$, and $f\ne v$. So $T$ is inserted, between two vertices of row $\rho$. Neither $p$
nor any vertex of $Q$ is in that row. So the list that we reach is $(\sigma,p,Q)$ for a sequence $\sigma$ that
contains $T$, and $\{p,e\}$ is marked in it.

The sequence $\sigma$ contains $P_1$ or $P_2$ in one direction or the other. We apply
Lemma~\ref{lem:cycle}(ii) to this direction around $C$. Neither $u$ nor $w$ is $v'$, so $u$ is followed by $w$
in $\sigma$. The vertex $w$ is adjacent to $e$, and $u$ is adjacent to the last vertex $f^\circ$ of
$Q^\circ$, where $Q^\circ$ is $Q$ or the result of one move on $Q$. If $Q^\circ$ is not $Q$, we make this move,
by Lemma~\ref{lem:restrict}(i). We write $\sigma=(\sigma_1,u,w,\sigma_2)$. The backbite $\bb(f^\circ,u)$ takes
$(\sigma,p,Q^\circ)$ to
\[
 (\sigma_1,u,\rev{Q^\circ},p,\rev{\sigma_2},w).
\]
Then $\bb(w,e)$ cuts the marked pair $\{e,p\}$. See Figure~\ref{fig:casethree}.
\end{proof}

\begin{proof}[Proof of Lemma~\ref{lem:delete}]
We write $\lambda=(\lambda_0,K)$, where $K$ is a Hamiltonian path of $G[S]$, and we let $e$ be the
first vertex of $K$. The reflections above keep the hypotheses, so we may assume that none is
needed for $e$. Let $K'$ be a prepared path with first vertex $e$. Since $G[S]$ has \Ptwo, the path
$K'$ is reachable from $K$. By Lemma~\ref{lem:restrict}(i), the list $(\lambda_0,K')$ is reachable
from $\lambda$. It has the marked pairs of $\lambda$, so its reduced list has a marked pair. Since
$G'$ has \Pone, the reduced list has a cut. By Lemma~\ref{lem:prepdel}(i), the list $(\lambda_0,K')$
has a cut. So $\lambda$ has a cut.
\end{proof}

\section{A side of length three}\label{sec:width}
We prove Theorem~\ref{thm:three}. By exchanging rows and columns we can
use Proposition~\ref{prop:rule} with $q=d=3$. Besides $\B36$ and $\B37$
we only need the third row of Table~\ref{tab:finite}.

\begin{proposition}[Lengths eight to eleven, computer-assisted]\label{prop:lengths}
The boxes $\B38$, $\B39$, $\B3{10}$ and $\B3{11}$ have \Pone{} and \Ptwo.
\end{proposition}

\begin{proof}[Proof of Theorem~\ref{thm:three} for $n\ge6$]
We show by induction on $n$ that $\B n3$ has \Pone{} and \Ptwo{} for every $n\ge6$. For $n\le11$ this
is Proposition~\ref{prop:base} or Proposition~\ref{prop:lengths}. Let $n\ge12$. The integers $6$,
$n-6$ and $n-3$ are at least $6$ and smaller than $n$. By the induction hypothesis, $\B63$,
$\B{n-6}3$ and $\B{n-3}3$ have \Pone{} and \Ptwo. By Proposition~\ref{prop:rule} with $q=d=3$, $u=6$
and $v=n-6$, the box $\B n3$ has \Pone{} and \Ptwo.
\end{proof}

\subsection{The three exceptions}\label{sub:three}
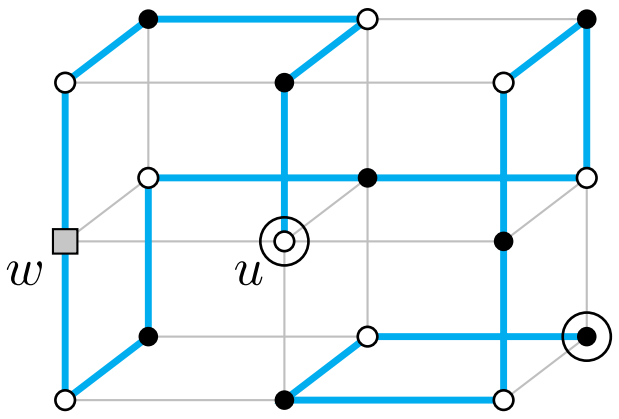
\begin{figure}[ht]
\centering
\begin{tikzpicture}[x=1cm,y=1cm]
\draw[gedge] (0.00,0.00)--(1.45,0.00);
\draw[gedge] (0.00,0.00)--(0.00,-1.05);
\draw[gedge] (0.00,0.00)--(0.55,0.42);
\draw[gedge] (1.45,0.00)--(2.90,0.00);
\draw[gedge] (1.45,0.00)--(1.45,-1.05);
\draw[gedge] (1.45,0.00)--(2.00,0.42);
\draw[gedge] (2.90,0.00)--(2.90,-1.05);
\draw[gedge] (2.90,0.00)--(3.45,0.42);
\draw[gedge] (0.00,-1.05)--(1.45,-1.05);
\draw[gedge] (0.00,-1.05)--(0.00,-2.10);
\draw[gedge] (0.00,-1.05)--(0.55,-0.63);
\draw[gedge] (1.45,-1.05)--(2.90,-1.05);
\draw[gedge] (1.45,-1.05)--(1.45,-2.10);
\draw[gedge] (1.45,-1.05)--(2.00,-0.63);
\draw[gedge] (2.90,-1.05)--(2.90,-2.10);
\draw[gedge] (2.90,-1.05)--(3.45,-0.63);
\draw[gedge] (0.00,-2.10)--(1.45,-2.10);
\draw[gedge] (0.00,-2.10)--(0.55,-1.68);
\draw[gedge] (1.45,-2.10)--(2.90,-2.10);
\draw[gedge] (1.45,-2.10)--(2.00,-1.68);
\draw[gedge] (2.90,-2.10)--(3.45,-1.68);
\draw[gedge] (0.55,0.42)--(2.00,0.42);
\draw[gedge] (0.55,0.42)--(0.55,-0.63);
\draw[gedge] (2.00,0.42)--(3.45,0.42);
\draw[gedge] (2.00,0.42)--(2.00,-0.63);
\draw[gedge] (3.45,0.42)--(3.45,-0.63);
\draw[gedge] (0.55,-0.63)--(2.00,-0.63);
\draw[gedge] (0.55,-0.63)--(0.55,-1.68);
\draw[gedge] (2.00,-0.63)--(3.45,-0.63);
\draw[gedge] (2.00,-0.63)--(2.00,-1.68);
\draw[gedge] (3.45,-0.63)--(3.45,-1.68);
\draw[gedge] (0.55,-1.68)--(2.00,-1.68);
\draw[gedge] (2.00,-1.68)--(3.45,-1.68);
\draw[hp] (1.45,-1.05)--(1.45,0.00)--(2.00,0.42)--(0.55,0.42)--(0.00,0.00)--(0.00,-1.05)--(0.00,-2.10)--(0.55,-1.68)--(0.55,-0.63)--(2.00,-0.63)--(3.45,-0.63)--(3.45,0.42)--(2.90,0.00)--(2.90,-1.05)--(2.90,-2.10)--(1.45,-2.10)--(2.00,-1.68)--(3.45,-1.68);
\node[wvtx] at (0.00,0.00) {};
\node[vtx] at (1.45,0.00) {};
\node[wvtx] at (2.90,0.00) {};
\node[vtx] at (0.00,-1.05) {};
\node[wvtx] at (1.45,-1.05) {};
\node[vtx] at (2.90,-1.05) {};
\node[wvtx] at (0.00,-2.10) {};
\node[vtx] at (1.45,-2.10) {};
\node[wvtx] at (2.90,-2.10) {};
\node[vtx] at (0.55,0.42) {};
\node[wvtx] at (2.00,0.42) {};
\node[vtx] at (3.45,0.42) {};
\node[wvtx] at (0.55,-0.63) {};
\node[vtx] at (2.00,-0.63) {};
\node[wvtx] at (3.45,-0.63) {};
\node[vtx] at (0.55,-1.68) {};
\node[wvtx] at (2.00,-1.68) {};
\node[vtx] at (3.45,-1.68) {};
\node[ring] at (1.45,-1.05) {};
\node[ring] at (3.45,-1.68) {};
\node[lab,below left=0pt] at (1.45,-1.05) {$u$};
\node[lab,below left=0pt] at (0.00,-1.05) {$w$};
\node[outv] at (0.00,-1.05) {};
\end{tikzpicture}
\caption{The path $\Phi_3$ in $\B33$. Its first vertex $u$ and its last vertex are circled. The grey square
is the vertex $w$. No Hamiltonian path that is reachable from $\Phi_3$ has the last vertex $w$.}\label{fig:phithree}
\end{figure}

We write $(x,y,z)$ as the number $x+2y+6z$, and we use $\mathtt a,\dots,\mathtt t$ for $10,\dots,29$.
Consider the following Hamiltonian paths of $\B3n$.
\[
\begin{array}{ll}
\Phi_3=&\mathtt{8671024539fdcegabh}\\
\Phi_4=&\mathtt{8671024539flkmnhbagecdji}\\
\Phi_5=&\mathtt{fdc60179b5324a8ekqrtsmghnljiop}
\end{array}
\]
Let $w=\mathtt2$ for $n\in\{3,4\}$ and $w=\mathtt9$ for $n=5$. Starting
with $\Phi_n$, apply every backbite at the last vertex of each new path until
no new path occurs. There are $24$, $90$ and $244$ paths, respectively, and
none has last vertex $w$. See Figure~\ref{fig:phithree}.

\begin{proof}[Proof of Theorem~\ref{thm:three} for $n\le5$]
Let $n\in\{3,4,5\}$ and let $r$ be the first vertex of $\Phi_n$. The vertex $w$ is not in the colour
class of $r$. By Corollary~\ref{cor:ends}, the box $\B3n$ has a Hamiltonian path with first vertex
$r$ and last vertex $w$. It is not reachable from $\Phi_n$. So $\B3n$ does not have \Ptwo.

Let $p$ be the vertex before $w$ in $\Phi_n$, and let $\mu$ be the list of $\B3n$ that is $\Phi_n$ with
the pair $\{p,w\}$ marked. We show that $\mu$ has no cut. Assume for a contradiction that $\mu$ has
a cut. Then the backbites up to the cut are also moves on Hamiltonian paths that start at $\Phi_n$.
Consider the backbite $\bb(z,y)$ that cuts $\{p,w\}$. The vertex $y$ is white and $w$ is black, so
$y=p$ and $p$ is followed by $w$. If $w$ is already last, we have a contradiction before this move. Otherwise the backbite on the Hamiltonian path gives a
Hamiltonian path with last vertex $w$ that is reachable from $\Phi_n$, a contradiction. So $\mu$ has
a marked pair and no cut, and $\B3n$ does not have \Pone.
\end{proof}

\section{Adding edges and higher dimensions}\label{sec:edges}
In this section we prove Theorem~\ref{thm:edges} and state some of its cases, and we treat the boxes of dimension at
least four. A marked pair may be an edge. We can therefore mark the edges outside a
spanning subgraph and use \Pone{} to remove them. For higher dimensions
we do this in two layers and then use Lemma~\ref{lem:join}.

\subsection{Two layers}

\begin{lemma}[Adding edges]\label{lem:span}
Let $B$ be a spanning subgraph of a graph $G$. If $B$ has \Pone{} and \Ptwo, then $G$ has \Pone{} and
\Ptwo.
\end{lemma}

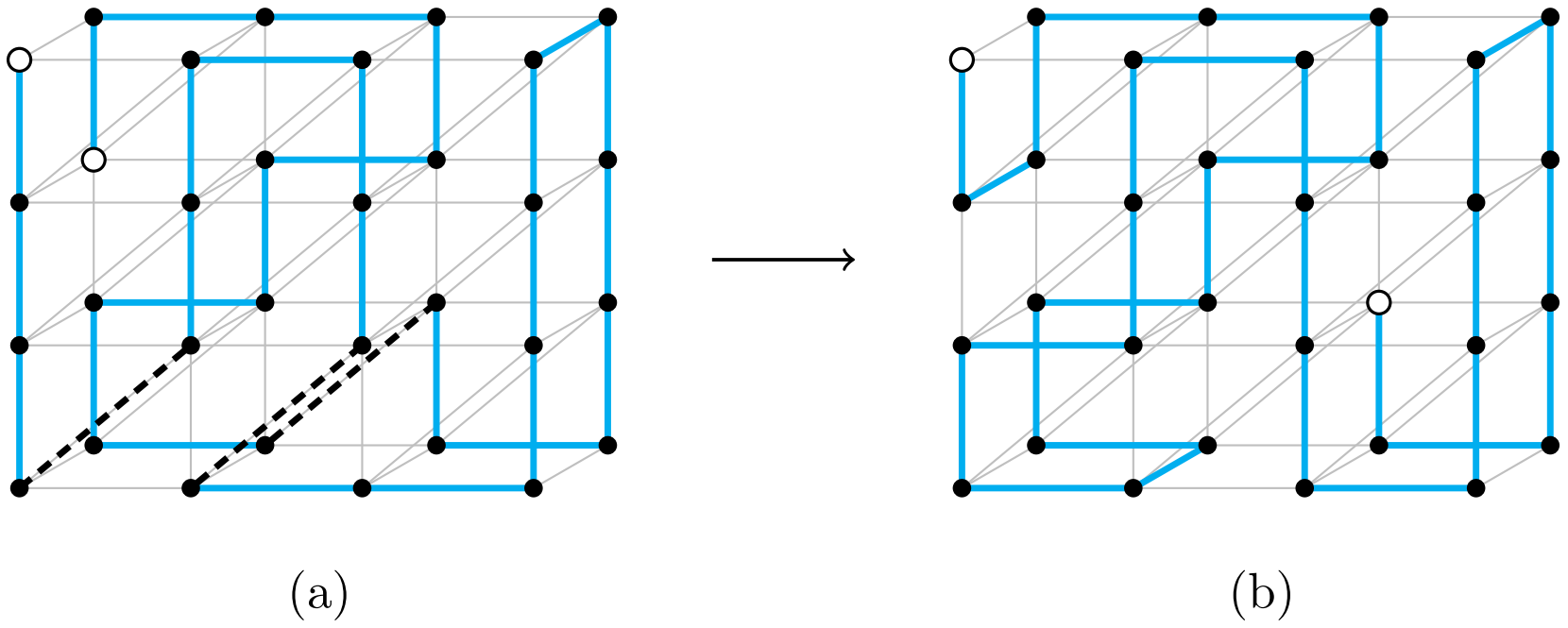
\begin{figure}[ht]
\centering
\begin{tikzpicture}[x=1cm,y=1cm]
\draw[gedge] (0.00,0.00)--(1.20,0.00);
\draw[gedge] (0.00,0.00)--(0.00,-1.00);
\draw[gedge] (0.00,0.00)--(0.52,0.30);
\draw[gedge] (1.20,0.00)--(2.40,0.00);
\draw[gedge] (1.20,0.00)--(0.00,-1.00);
\draw[gedge] (1.20,0.00)--(1.20,-1.00);
\draw[gedge] (1.20,0.00)--(1.72,0.30);
\draw[gedge] (2.40,0.00)--(3.60,0.00);
\draw[gedge] (2.40,0.00)--(1.20,-1.00);
\draw[gedge] (2.40,0.00)--(2.40,-1.00);
\draw[gedge] (2.40,0.00)--(2.92,0.30);
\draw[gedge] (3.60,0.00)--(2.40,-1.00);
\draw[gedge] (3.60,0.00)--(3.60,-1.00);
\draw[gedge] (3.60,0.00)--(4.12,0.30);
\draw[gedge] (0.00,-1.00)--(1.20,-1.00);
\draw[gedge] (0.00,-1.00)--(0.00,-2.00);
\draw[gedge] (0.00,-1.00)--(0.52,-0.70);
\draw[gedge] (1.20,-1.00)--(2.40,-1.00);
\draw[gedge] (1.20,-1.00)--(0.00,-2.00);
\draw[gedge] (1.20,-1.00)--(1.20,-2.00);
\draw[gedge] (1.20,-1.00)--(1.72,-0.70);
\draw[gedge] (2.40,-1.00)--(3.60,-1.00);
\draw[gedge] (2.40,-1.00)--(1.20,-2.00);
\draw[gedge] (2.40,-1.00)--(2.40,-2.00);
\draw[gedge] (2.40,-1.00)--(2.92,-0.70);
\draw[gedge] (3.60,-1.00)--(2.40,-2.00);
\draw[gedge] (3.60,-1.00)--(3.60,-2.00);
\draw[gedge] (3.60,-1.00)--(4.12,-0.70);
\draw[gedge] (0.00,-2.00)--(1.20,-2.00);
\draw[gedge] (0.00,-2.00)--(0.00,-3.00);
\draw[gedge] (0.00,-2.00)--(0.52,-1.70);
\draw[gedge] (1.20,-2.00)--(2.40,-2.00);
\draw[gedge] (1.20,-2.00)--(0.00,-3.00);
\draw[gedge] (1.20,-2.00)--(1.20,-3.00);
\draw[gedge] (1.20,-2.00)--(1.72,-1.70);
\draw[gedge] (2.40,-2.00)--(3.60,-2.00);
\draw[gedge] (2.40,-2.00)--(1.20,-3.00);
\draw[gedge] (2.40,-2.00)--(2.40,-3.00);
\draw[gedge] (2.40,-2.00)--(2.92,-1.70);
\draw[gedge] (3.60,-2.00)--(2.40,-3.00);
\draw[gedge] (3.60,-2.00)--(3.60,-3.00);
\draw[gedge] (3.60,-2.00)--(4.12,-1.70);
\draw[gedge] (0.00,-3.00)--(1.20,-3.00);
\draw[gedge] (0.00,-3.00)--(0.52,-2.70);
\draw[gedge] (1.20,-3.00)--(2.40,-3.00);
\draw[gedge] (1.20,-3.00)--(1.72,-2.70);
\draw[gedge] (2.40,-3.00)--(3.60,-3.00);
\draw[gedge] (2.40,-3.00)--(2.92,-2.70);
\draw[gedge] (3.60,-3.00)--(4.12,-2.70);
\draw[gedge] (0.52,0.30)--(1.72,0.30);
\draw[gedge] (0.52,0.30)--(0.52,-0.70);
\draw[gedge] (1.72,0.30)--(2.92,0.30);
\draw[gedge] (1.72,0.30)--(0.52,-0.70);
\draw[gedge] (1.72,0.30)--(1.72,-0.70);
\draw[gedge] (2.92,0.30)--(4.12,0.30);
\draw[gedge] (2.92,0.30)--(1.72,-0.70);
\draw[gedge] (2.92,0.30)--(2.92,-0.70);
\draw[gedge] (4.12,0.30)--(2.92,-0.70);
\draw[gedge] (4.12,0.30)--(4.12,-0.70);
\draw[gedge] (0.52,-0.70)--(1.72,-0.70);
\draw[gedge] (0.52,-0.70)--(0.52,-1.70);
\draw[gedge] (1.72,-0.70)--(2.92,-0.70);
\draw[gedge] (1.72,-0.70)--(0.52,-1.70);
\draw[gedge] (1.72,-0.70)--(1.72,-1.70);
\draw[gedge] (2.92,-0.70)--(4.12,-0.70);
\draw[gedge] (2.92,-0.70)--(1.72,-1.70);
\draw[gedge] (2.92,-0.70)--(2.92,-1.70);
\draw[gedge] (4.12,-0.70)--(2.92,-1.70);
\draw[gedge] (4.12,-0.70)--(4.12,-1.70);
\draw[gedge] (0.52,-1.70)--(1.72,-1.70);
\draw[gedge] (0.52,-1.70)--(0.52,-2.70);
\draw[gedge] (1.72,-1.70)--(2.92,-1.70);
\draw[gedge] (1.72,-1.70)--(0.52,-2.70);
\draw[gedge] (1.72,-1.70)--(1.72,-2.70);
\draw[gedge] (2.92,-1.70)--(4.12,-1.70);
\draw[gedge] (2.92,-1.70)--(1.72,-2.70);
\draw[gedge] (2.92,-1.70)--(2.92,-2.70);
\draw[gedge] (4.12,-1.70)--(2.92,-2.70);
\draw[gedge] (4.12,-1.70)--(4.12,-2.70);
\draw[gedge] (0.52,-2.70)--(1.72,-2.70);
\draw[gedge] (1.72,-2.70)--(2.92,-2.70);
\draw[gedge] (2.92,-2.70)--(4.12,-2.70);
\draw[hp] (0.00,0.00)--(0.00,-1.00);
\draw[hp] (0.00,-1.00)--(0.00,-2.00);
\draw[hp] (0.00,-2.00)--(0.00,-3.00);
\draw[hp] (1.20,-2.00)--(1.20,-1.00);
\draw[hp] (1.20,-1.00)--(1.20,0.00);
\draw[hp] (1.20,0.00)--(2.40,0.00);
\draw[hp] (2.40,0.00)--(2.40,-1.00);
\draw[hp] (2.40,-1.00)--(2.40,-2.00);
\draw[hp] (1.20,-3.00)--(2.40,-3.00);
\draw[hp] (2.40,-3.00)--(3.60,-3.00);
\draw[hp] (3.60,-3.00)--(3.60,-2.00);
\draw[hp] (3.60,-2.00)--(3.60,-1.00);
\draw[hp] (3.60,-1.00)--(3.60,0.00);
\draw[hp] (3.60,0.00)--(4.12,0.30);
\draw[hp] (4.12,0.30)--(4.12,-0.70);
\draw[hp] (4.12,-0.70)--(4.12,-1.70);
\draw[hp] (4.12,-1.70)--(4.12,-2.70);
\draw[hp] (4.12,-2.70)--(2.92,-2.70);
\draw[hp] (2.92,-2.70)--(2.92,-1.70);
\draw[hp] (1.72,-2.70)--(0.52,-2.70);
\draw[hp] (0.52,-2.70)--(0.52,-1.70);
\draw[hp] (0.52,-1.70)--(1.72,-1.70);
\draw[hp] (1.72,-1.70)--(1.72,-0.70);
\draw[hp] (1.72,-0.70)--(2.92,-0.70);
\draw[hp] (2.92,-0.70)--(2.92,0.30);
\draw[hp] (2.92,0.30)--(1.72,0.30);
\draw[hp] (1.72,0.30)--(0.52,0.30);
\draw[hp] (0.52,0.30)--(0.52,-0.70);
\draw[mk,line width=1.3pt] (0.00,-3.00)--(1.20,-2.00);
\draw[mk,line width=1.3pt] (2.40,-2.00)--(1.20,-3.00);
\draw[mk,line width=1.3pt] (2.92,-1.70)--(1.72,-2.70);
\node[vtx] at (0.00,0.00) {};
\node[vtx] at (1.20,0.00) {};
\node[vtx] at (2.40,0.00) {};
\node[vtx] at (3.60,0.00) {};
\node[vtx] at (0.00,-1.00) {};
\node[vtx] at (1.20,-1.00) {};
\node[vtx] at (2.40,-1.00) {};
\node[vtx] at (3.60,-1.00) {};
\node[vtx] at (0.00,-2.00) {};
\node[vtx] at (1.20,-2.00) {};
\node[vtx] at (2.40,-2.00) {};
\node[vtx] at (3.60,-2.00) {};
\node[vtx] at (0.00,-3.00) {};
\node[vtx] at (1.20,-3.00) {};
\node[vtx] at (2.40,-3.00) {};
\node[vtx] at (3.60,-3.00) {};
\node[vtx] at (0.52,0.30) {};
\node[vtx] at (1.72,0.30) {};
\node[vtx] at (2.92,0.30) {};
\node[vtx] at (4.12,0.30) {};
\node[vtx] at (0.52,-0.70) {};
\node[vtx] at (1.72,-0.70) {};
\node[vtx] at (2.92,-0.70) {};
\node[vtx] at (4.12,-0.70) {};
\node[vtx] at (0.52,-1.70) {};
\node[vtx] at (1.72,-1.70) {};
\node[vtx] at (2.92,-1.70) {};
\node[vtx] at (4.12,-1.70) {};
\node[vtx] at (0.52,-2.70) {};
\node[vtx] at (1.72,-2.70) {};
\node[vtx] at (2.92,-2.70) {};
\node[vtx] at (4.12,-2.70) {};
\node[endp] at (0.00,0.00) {};
\node[endp] at (0.52,-0.70) {};
\node[lab] at (2.10,-3.75) {(a)};
\draw[gedge] (6.60,0.00)--(7.80,0.00);
\draw[gedge] (6.60,0.00)--(6.60,-1.00);
\draw[gedge] (6.60,0.00)--(7.12,0.30);
\draw[gedge] (7.80,0.00)--(9.00,0.00);
\draw[gedge] (7.80,0.00)--(6.60,-1.00);
\draw[gedge] (7.80,0.00)--(7.80,-1.00);
\draw[gedge] (7.80,0.00)--(8.32,0.30);
\draw[gedge] (9.00,0.00)--(10.20,0.00);
\draw[gedge] (9.00,0.00)--(7.80,-1.00);
\draw[gedge] (9.00,0.00)--(9.00,-1.00);
\draw[gedge] (9.00,0.00)--(9.52,0.30);
\draw[gedge] (10.20,0.00)--(9.00,-1.00);
\draw[gedge] (10.20,0.00)--(10.20,-1.00);
\draw[gedge] (10.20,0.00)--(10.72,0.30);
\draw[gedge] (6.60,-1.00)--(7.80,-1.00);
\draw[gedge] (6.60,-1.00)--(6.60,-2.00);
\draw[gedge] (6.60,-1.00)--(7.12,-0.70);
\draw[gedge] (7.80,-1.00)--(9.00,-1.00);
\draw[gedge] (7.80,-1.00)--(6.60,-2.00);
\draw[gedge] (7.80,-1.00)--(7.80,-2.00);
\draw[gedge] (7.80,-1.00)--(8.32,-0.70);
\draw[gedge] (9.00,-1.00)--(10.20,-1.00);
\draw[gedge] (9.00,-1.00)--(7.80,-2.00);
\draw[gedge] (9.00,-1.00)--(9.00,-2.00);
\draw[gedge] (9.00,-1.00)--(9.52,-0.70);
\draw[gedge] (10.20,-1.00)--(9.00,-2.00);
\draw[gedge] (10.20,-1.00)--(10.20,-2.00);
\draw[gedge] (10.20,-1.00)--(10.72,-0.70);
\draw[gedge] (6.60,-2.00)--(7.80,-2.00);
\draw[gedge] (6.60,-2.00)--(6.60,-3.00);
\draw[gedge] (6.60,-2.00)--(7.12,-1.70);
\draw[gedge] (7.80,-2.00)--(9.00,-2.00);
\draw[gedge] (7.80,-2.00)--(6.60,-3.00);
\draw[gedge] (7.80,-2.00)--(7.80,-3.00);
\draw[gedge] (7.80,-2.00)--(8.32,-1.70);
\draw[gedge] (9.00,-2.00)--(10.20,-2.00);
\draw[gedge] (9.00,-2.00)--(7.80,-3.00);
\draw[gedge] (9.00,-2.00)--(9.00,-3.00);
\draw[gedge] (9.00,-2.00)--(9.52,-1.70);
\draw[gedge] (10.20,-2.00)--(9.00,-3.00);
\draw[gedge] (10.20,-2.00)--(10.20,-3.00);
\draw[gedge] (10.20,-2.00)--(10.72,-1.70);
\draw[gedge] (6.60,-3.00)--(7.80,-3.00);
\draw[gedge] (6.60,-3.00)--(7.12,-2.70);
\draw[gedge] (7.80,-3.00)--(9.00,-3.00);
\draw[gedge] (7.80,-3.00)--(8.32,-2.70);
\draw[gedge] (9.00,-3.00)--(10.20,-3.00);
\draw[gedge] (9.00,-3.00)--(9.52,-2.70);
\draw[gedge] (10.20,-3.00)--(10.72,-2.70);
\draw[gedge] (7.12,0.30)--(8.32,0.30);
\draw[gedge] (7.12,0.30)--(7.12,-0.70);
\draw[gedge] (8.32,0.30)--(9.52,0.30);
\draw[gedge] (8.32,0.30)--(7.12,-0.70);
\draw[gedge] (8.32,0.30)--(8.32,-0.70);
\draw[gedge] (9.52,0.30)--(10.72,0.30);
\draw[gedge] (9.52,0.30)--(8.32,-0.70);
\draw[gedge] (9.52,0.30)--(9.52,-0.70);
\draw[gedge] (10.72,0.30)--(9.52,-0.70);
\draw[gedge] (10.72,0.30)--(10.72,-0.70);
\draw[gedge] (7.12,-0.70)--(8.32,-0.70);
\draw[gedge] (7.12,-0.70)--(7.12,-1.70);
\draw[gedge] (8.32,-0.70)--(9.52,-0.70);
\draw[gedge] (8.32,-0.70)--(7.12,-1.70);
\draw[gedge] (8.32,-0.70)--(8.32,-1.70);
\draw[gedge] (9.52,-0.70)--(10.72,-0.70);
\draw[gedge] (9.52,-0.70)--(8.32,-1.70);
\draw[gedge] (9.52,-0.70)--(9.52,-1.70);
\draw[gedge] (10.72,-0.70)--(9.52,-1.70);
\draw[gedge] (10.72,-0.70)--(10.72,-1.70);
\draw[gedge] (7.12,-1.70)--(8.32,-1.70);
\draw[gedge] (7.12,-1.70)--(7.12,-2.70);
\draw[gedge] (8.32,-1.70)--(9.52,-1.70);
\draw[gedge] (8.32,-1.70)--(7.12,-2.70);
\draw[gedge] (8.32,-1.70)--(8.32,-2.70);
\draw[gedge] (9.52,-1.70)--(10.72,-1.70);
\draw[gedge] (9.52,-1.70)--(8.32,-2.70);
\draw[gedge] (9.52,-1.70)--(9.52,-2.70);
\draw[gedge] (10.72,-1.70)--(9.52,-2.70);
\draw[gedge] (10.72,-1.70)--(10.72,-2.70);
\draw[gedge] (7.12,-2.70)--(8.32,-2.70);
\draw[gedge] (8.32,-2.70)--(9.52,-2.70);
\draw[gedge] (9.52,-2.70)--(10.72,-2.70);
\draw[hp] (6.60,0.00)--(6.60,-1.00);
\draw[hp] (6.60,-1.00)--(7.12,-0.70);
\draw[hp] (7.12,-0.70)--(7.12,0.30);
\draw[hp] (7.12,0.30)--(8.32,0.30);
\draw[hp] (8.32,0.30)--(9.52,0.30);
\draw[hp] (9.52,0.30)--(9.52,-0.70);
\draw[hp] (9.52,-0.70)--(8.32,-0.70);
\draw[hp] (8.32,-0.70)--(8.32,-1.70);
\draw[hp] (8.32,-1.70)--(7.12,-1.70);
\draw[hp] (7.12,-1.70)--(7.12,-2.70);
\draw[hp] (7.12,-2.70)--(8.32,-2.70);
\draw[hp] (8.32,-2.70)--(7.80,-3.00);
\draw[hp] (7.80,-3.00)--(6.60,-3.00);
\draw[hp] (6.60,-3.00)--(6.60,-2.00);
\draw[hp] (6.60,-2.00)--(7.80,-2.00);
\draw[hp] (7.80,-2.00)--(7.80,-1.00);
\draw[hp] (7.80,-1.00)--(7.80,0.00);
\draw[hp] (7.80,0.00)--(9.00,0.00);
\draw[hp] (9.00,0.00)--(9.00,-1.00);
\draw[hp] (9.00,-1.00)--(9.00,-2.00);
\draw[hp] (9.00,-2.00)--(9.00,-3.00);
\draw[hp] (9.00,-3.00)--(10.20,-3.00);
\draw[hp] (10.20,-3.00)--(10.20,-2.00);
\draw[hp] (10.20,-2.00)--(10.20,-1.00);
\draw[hp] (10.20,-1.00)--(10.20,0.00);
\draw[hp] (10.20,0.00)--(10.72,0.30);
\draw[hp] (10.72,0.30)--(10.72,-0.70);
\draw[hp] (10.72,-0.70)--(10.72,-1.70);
\draw[hp] (10.72,-1.70)--(10.72,-2.70);
\draw[hp] (10.72,-2.70)--(9.52,-2.70);
\draw[hp] (9.52,-2.70)--(9.52,-1.70);
\node[vtx] at (6.60,0.00) {};
\node[vtx] at (7.80,0.00) {};
\node[vtx] at (9.00,0.00) {};
\node[vtx] at (10.20,0.00) {};
\node[vtx] at (6.60,-1.00) {};
\node[vtx] at (7.80,-1.00) {};
\node[vtx] at (9.00,-1.00) {};
\node[vtx] at (10.20,-1.00) {};
\node[vtx] at (6.60,-2.00) {};
\node[vtx] at (7.80,-2.00) {};
\node[vtx] at (9.00,-2.00) {};
\node[vtx] at (10.20,-2.00) {};
\node[vtx] at (6.60,-3.00) {};
\node[vtx] at (7.80,-3.00) {};
\node[vtx] at (9.00,-3.00) {};
\node[vtx] at (10.20,-3.00) {};
\node[vtx] at (7.12,0.30) {};
\node[vtx] at (8.32,0.30) {};
\node[vtx] at (9.52,0.30) {};
\node[vtx] at (10.72,0.30) {};
\node[vtx] at (7.12,-0.70) {};
\node[vtx] at (8.32,-0.70) {};
\node[vtx] at (9.52,-0.70) {};
\node[vtx] at (10.72,-0.70) {};
\node[vtx] at (7.12,-1.70) {};
\node[vtx] at (8.32,-1.70) {};
\node[vtx] at (9.52,-1.70) {};
\node[vtx] at (10.72,-1.70) {};
\node[vtx] at (7.12,-2.70) {};
\node[vtx] at (8.32,-2.70) {};
\node[vtx] at (9.52,-2.70) {};
\node[vtx] at (10.72,-2.70) {};
\node[endp] at (6.60,0.00) {};
\node[endp] at (9.52,-1.70) {};
\node[lab] at (8.70,-3.75) {(b)};
\draw[->,line width=0.7pt] (4.85,-1.4)--(5.85,-1.4);
\end{tikzpicture}
\caption{Two layers of the triangular lattice. They contain $\B44$ as a spanning subgraph. The Hamiltonian
path in (a) has three edges that are not edges of $\B44$. They are drawn as marked pairs. Five backbites
that add edges of $\B44$ lead to the path in (b), which is a Hamiltonian path of $\B44$. The endpoints are
hollow.}\label{fig:extra}
\end{figure}

\begin{proof}
Let $\lambda$ be a list of $G$. We write $\lambda_B$ for the list of $B$ with the same order of the
vertices, in which a pair is ordinary if it is an ordinary pair of $\lambda$ and an edge of $B$, and
marked otherwise. A move on $\lambda_B$ adds an edge of $B$, so the same backbite is a move on
$\lambda$. If the move on $\lambda_B$ does not cut a marked pair of $\lambda_B$, with result $\mu$,
then the move on $\lambda$ does not cut a marked pair of $\lambda$, and its result $\lambda'$ satisfies
$\lambda'_B=\mu$. If the move on $\lambda_B$ cuts a marked pair of $\lambda_B$, then the move on
$\lambda$ cuts a marked pair of $\lambda$ or an ordinary pair of $\lambda$ that is not an edge of
$B$. In the second case the result has one ordinary pair fewer that is not an edge of $B$.

We show that every list $\lambda$ of $G$ has a cut or reaches a Hamiltonian path of $B$. We use
induction on the number of ordinary pairs of $\lambda$ that are not edges of $B$. If $\lambda_B$ has
no marked pair, then $\lambda$ is a Hamiltonian path of $B$. Otherwise $\lambda_B$ has a cut, because
$B$ has \Pone. See Figure~\ref{fig:extra}. By the first paragraph, $\lambda$ has a cut, or it reaches a list to which the
induction hypothesis applies.

A list with a marked pair does not reach a Hamiltonian path. So $G$ has \Pone. Let $H$ and $H'$ be
Hamiltonian paths of $G$ with the same first vertex. They have no cut, so they reach Hamiltonian
paths $K$ and $K'$ of $B$ with this first vertex. Since $B$ has \Ptwo, the paths $K$ and $K'$ are
reachable from one another in $B$, and so in $G$. Thus $G$ has \Ptwo.
\end{proof}

\begin{proof}[Proof of Theorem~\ref{thm:edges}]
By Theorems~\ref{thm:two} and~\ref{thm:three}, the box $\B mn$ has \Pone{} and \Ptwo. By
Lemma~\ref{lem:span}, the graph $G$ has \Ptwo.
\end{proof}

\begin{corollary}[Periodic boundaries and other lattices]\label{cor:cases}
Let $G$ be one of the following graphs. Then any two Hamiltonian paths of $G$ with the same first
vertex can be reconfigured into one another by backbites at the last vertex.
\begin{enumerate}[label=(\roman*),itemsep=1pt,topsep=3pt]
\item The graphs $P_2\bx C_m\bx C_n$, $P_2\bx C_m\bx P_n$ and $P_2\bx P_m\bx C_n$ for an allowed pair
$\{m,n\}$, where $C_k$ is the cycle with $k$ vertices.
\item The graph $P_2\bx\Delta$ for an allowed pair $\{m,n\}$, where $\Delta$ is a parallelogram of
the triangular lattice with $m$ rows and $n$ vertices in each row.
\item The following graph for integers $m,n,k\ge2$ that are not $2,2,2$ or $2,2,3$ in some order. Its
vertices are the points of the body-centered cubic lattice in $m\times n\times k$ unit cells, with two
points in each cell. These are the points $(x,y,z)$ and
$(x+\tfrac12,y+\tfrac12,z+\tfrac12)$ for integers $0\le x<m$, $0\le y<n$ and $0\le z<k$. Two points are
adjacent if they are nearest or second-nearest neighbours in the lattice.
\end{enumerate}
\end{corollary}

\begin{figure}[ht]
\centering
\begin{tikzpicture}[x=1cm,y=1cm]
\draw[gedge,line width=0.6pt] (0.00,0.00)--(2.10,0.00);
\draw[gedge,line width=0.6pt] (0.00,0.00)--(0.00,-2.10);
\draw[gedge,line width=0.6pt] (0.00,0.00)--(1.00,0.84);
\draw[gedge,line width=0.6pt] (2.10,0.00)--(4.20,0.00);
\draw[gedge,line width=0.6pt] (2.10,0.00)--(2.10,-2.10);
\draw[gedge,line width=0.6pt] (2.10,0.00)--(3.10,0.84);
\draw[gedge,line width=0.6pt] (4.20,0.00)--(6.30,0.00);
\draw[gedge,line width=0.6pt] (4.20,0.00)--(4.20,-2.10);
\draw[gedge,line width=0.6pt] (4.20,0.00)--(5.20,0.84);
\draw[gedge,line width=0.6pt] (6.30,0.00)--(6.30,-2.10);
\draw[gedge,line width=0.6pt] (6.30,0.00)--(7.30,0.84);
\draw[gedge,line width=0.6pt] (0.00,-2.10)--(2.10,-2.10);
\draw[gedge,line width=0.6pt] (0.00,-2.10)--(1.00,-1.26);
\draw[gedge,line width=0.6pt] (2.10,-2.10)--(4.20,-2.10);
\draw[gedge,line width=0.6pt] (2.10,-2.10)--(3.10,-1.26);
\draw[gedge,line width=0.6pt] (4.20,-2.10)--(6.30,-2.10);
\draw[gedge,line width=0.6pt] (4.20,-2.10)--(5.20,-1.26);
\draw[gedge,line width=0.6pt] (6.30,-2.10)--(7.30,-1.26);
\draw[gedge,line width=0.6pt] (1.00,0.84)--(3.10,0.84);
\draw[gedge,line width=0.6pt] (1.00,0.84)--(1.00,-1.26);
\draw[gedge,line width=0.6pt] (3.10,0.84)--(5.20,0.84);
\draw[gedge,line width=0.6pt] (3.10,0.84)--(3.10,-1.26);
\draw[gedge,line width=0.6pt] (5.20,0.84)--(7.30,0.84);
\draw[gedge,line width=0.6pt] (5.20,0.84)--(5.20,-1.26);
\draw[gedge,line width=0.6pt] (7.30,0.84)--(7.30,-1.26);
\draw[gedge,line width=0.6pt] (1.00,-1.26)--(3.10,-1.26);
\draw[gedge,line width=0.6pt] (3.10,-1.26)--(5.20,-1.26);
\draw[gedge,line width=0.6pt] (5.20,-1.26)--(7.30,-1.26);
\draw[gedge,densely dashed,line width=0.6pt] (1.55,-0.63)--(3.65,-0.63);
\draw[gedge,densely dashed,line width=0.6pt] (1.55,-0.63)--(1.55,-2.73);
\draw[gedge,densely dashed,line width=0.6pt] (1.55,-0.63)--(2.55,0.21);
\draw[gedge,densely dashed,line width=0.6pt] (3.65,-0.63)--(5.75,-0.63);
\draw[gedge,densely dashed,line width=0.6pt] (3.65,-0.63)--(3.65,-2.73);
\draw[gedge,densely dashed,line width=0.6pt] (3.65,-0.63)--(4.65,0.21);
\draw[gedge,densely dashed,line width=0.6pt] (5.75,-0.63)--(7.85,-0.63);
\draw[gedge,densely dashed,line width=0.6pt] (5.75,-0.63)--(5.75,-2.73);
\draw[gedge,densely dashed,line width=0.6pt] (5.75,-0.63)--(6.75,0.21);
\draw[gedge,densely dashed,line width=0.6pt] (7.85,-0.63)--(7.85,-2.73);
\draw[gedge,densely dashed,line width=0.6pt] (7.85,-0.63)--(8.85,0.21);
\draw[gedge,densely dashed,line width=0.6pt] (1.55,-2.73)--(3.65,-2.73);
\draw[gedge,densely dashed,line width=0.6pt] (1.55,-2.73)--(2.55,-1.89);
\draw[gedge,densely dashed,line width=0.6pt] (3.65,-2.73)--(5.75,-2.73);
\draw[gedge,densely dashed,line width=0.6pt] (3.65,-2.73)--(4.65,-1.89);
\draw[gedge,densely dashed,line width=0.6pt] (5.75,-2.73)--(7.85,-2.73);
\draw[gedge,densely dashed,line width=0.6pt] (5.75,-2.73)--(6.75,-1.89);
\draw[gedge,densely dashed,line width=0.6pt] (7.85,-2.73)--(8.85,-1.89);
\draw[gedge,densely dashed,line width=0.6pt] (2.55,0.21)--(4.65,0.21);
\draw[gedge,densely dashed,line width=0.6pt] (2.55,0.21)--(2.55,-1.89);
\draw[gedge,densely dashed,line width=0.6pt] (4.65,0.21)--(6.75,0.21);
\draw[gedge,densely dashed,line width=0.6pt] (4.65,0.21)--(4.65,-1.89);
\draw[gedge,densely dashed,line width=0.6pt] (6.75,0.21)--(8.85,0.21);
\draw[gedge,densely dashed,line width=0.6pt] (6.75,0.21)--(6.75,-1.89);
\draw[gedge,densely dashed,line width=0.6pt] (8.85,0.21)--(8.85,-1.89);
\draw[gedge,densely dashed,line width=0.6pt] (2.55,-1.89)--(4.65,-1.89);
\draw[gedge,densely dashed,line width=0.6pt] (4.65,-1.89)--(6.75,-1.89);
\draw[gedge,densely dashed,line width=0.6pt] (6.75,-1.89)--(8.85,-1.89);
\draw[hp] (0.00,0.00)--(1.55,-0.63);
\draw[hp] (2.10,0.00)--(3.65,-0.63);
\draw[hp] (4.20,0.00)--(5.75,-0.63);
\draw[hp] (6.30,0.00)--(7.85,-0.63);
\draw[hp] (0.00,-2.10)--(1.55,-2.73);
\draw[hp] (2.10,-2.10)--(3.65,-2.73);
\draw[hp] (4.20,-2.10)--(5.75,-2.73);
\draw[hp] (6.30,-2.10)--(7.85,-2.73);
\draw[hp] (1.00,0.84)--(2.55,0.21);
\draw[hp] (3.10,0.84)--(4.65,0.21);
\draw[hp] (5.20,0.84)--(6.75,0.21);
\draw[hp] (7.30,0.84)--(8.85,0.21);
\draw[hp] (1.00,-1.26)--(2.55,-1.89);
\draw[hp] (3.10,-1.26)--(4.65,-1.89);
\draw[hp] (5.20,-1.26)--(6.75,-1.89);
\draw[hp] (7.30,-1.26)--(8.85,-1.89);
\node[vtx] at (0.00,0.00) {};
\node[vtx] at (2.10,0.00) {};
\node[vtx] at (4.20,0.00) {};
\node[vtx] at (6.30,0.00) {};
\node[vtx] at (0.00,-2.10) {};
\node[vtx] at (2.10,-2.10) {};
\node[vtx] at (4.20,-2.10) {};
\node[vtx] at (6.30,-2.10) {};
\node[vtx] at (1.00,0.84) {};
\node[vtx] at (3.10,0.84) {};
\node[vtx] at (5.20,0.84) {};
\node[vtx] at (7.30,0.84) {};
\node[vtx] at (1.00,-1.26) {};
\node[vtx] at (3.10,-1.26) {};
\node[vtx] at (5.20,-1.26) {};
\node[vtx] at (7.30,-1.26) {};
\node[wvtx] at (1.55,-0.63) {};
\node[wvtx] at (3.65,-0.63) {};
\node[wvtx] at (5.75,-0.63) {};
\node[wvtx] at (7.85,-0.63) {};
\node[wvtx] at (1.55,-2.73) {};
\node[wvtx] at (3.65,-2.73) {};
\node[wvtx] at (5.75,-2.73) {};
\node[wvtx] at (7.85,-2.73) {};
\node[wvtx] at (2.55,0.21) {};
\node[wvtx] at (4.65,0.21) {};
\node[wvtx] at (6.75,0.21) {};
\node[wvtx] at (8.85,0.21) {};
\node[wvtx] at (2.55,-1.89) {};
\node[wvtx] at (4.65,-1.89) {};
\node[wvtx] at (6.75,-1.89) {};
\node[wvtx] at (8.85,-1.89) {};
\end{tikzpicture}
\caption{The graph of Corollary~\ref{cor:cases}(iii) for $2\times2\times4$ unit cells. The points
$(x,y,z)$ are filled and the other points are hollow. Each of the two sets forms a copy of
$P_2\bx P_2\bx P_4$. The edges in cyan join the two points of each cell. The other edges of the graph are
not drawn.}\label{fig:bcc}
\end{figure}
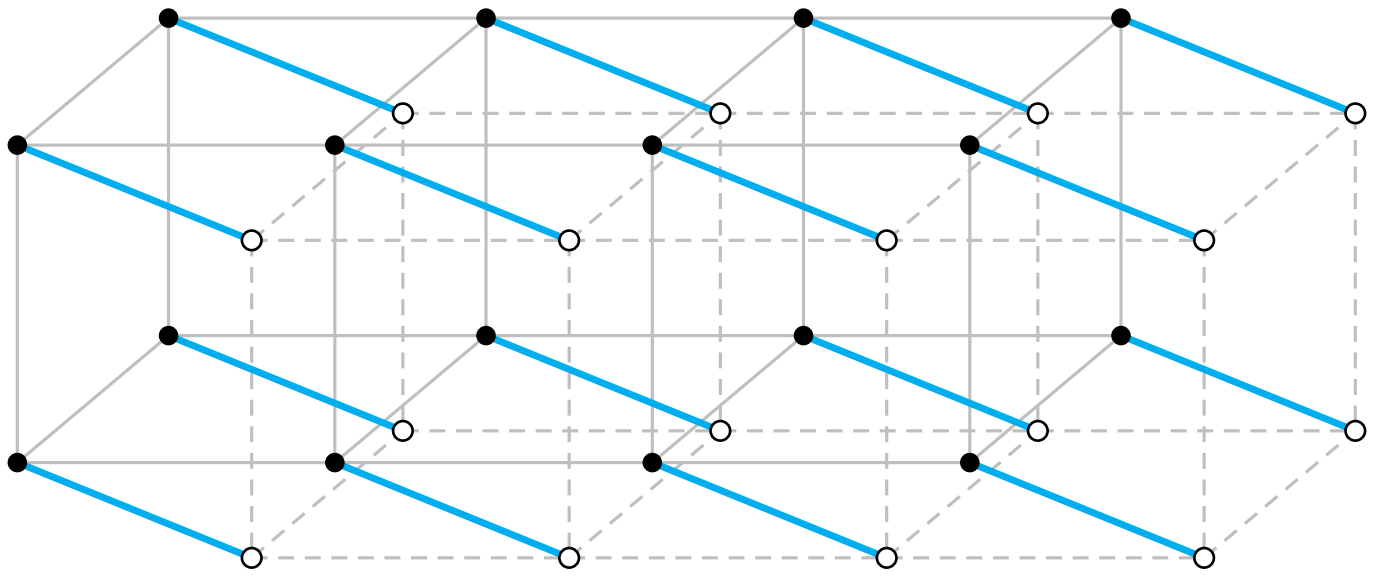

\begin{proof}
In each case we find a spanning subgraph that is a copy of $P_2\bx P_a\bx P_b$ for an allowed pair
$\{a,b\}$, and apply Theorem~\ref{thm:edges}. In (i), we remove one edge of each cycle. In (ii), the edges of $\Delta$ in the two
directions of the sides of the parallelogram form a copy of $P_m\bx P_n$. In (iii), two points at
distance one are second-nearest neighbours. So the points $(x,y,z)$ of the graph form a copy of
$P_m\bx P_n\bx P_k$, and so do the other points. The points $(x,y,z)$ and
$(x+\tfrac12,y+\tfrac12,z+\tfrac12)$ are nearest neighbours. So the graph has a spanning subgraph that is a
copy of $P_2\bx P_m\bx P_n\bx P_k$. See Figure~\ref{fig:bcc}. We may assume that $k$ is the largest of the
three numbers. Since $P_m\bx P_n$ has a Hamiltonian path, we can take $a=mn$ and $b=k$. We have that
$mn\ge4$. So $\{mn,k\}$ is allowed if $k\ge4$. If $k=3$, then $mn$ is $6$ or $9$ by the hypothesis, and
$\{mn,k\}$ is allowed as well.
\end{proof}

\subsection{Higher dimensions}
A \emph{corner} of a box of dimension $d$ is a vertex with $d$ neighbours. The following theorem contains
Theorem~\ref{thm:class} for boxes of dimension at least four.

\begin{theorem}[Dimensions four and higher, computer-assisted]\label{thm:dim}
Let $d\ge4$ be an integer, and let $G$ be a box of dimension $d$.
\begin{enumerate}[label=(\roman*),itemsep=1pt,topsep=3pt]
\item Assume that the number of vertices of $G$ is even. Then $G$ has \Ptwo.
\item Assume that the number of vertices of $G$ is odd, and let $r$ be a corner of $G$. Then some two
Hamiltonian paths of $G$ with first vertex $r$ are not reachable from one another.
\end{enumerate}
\end{theorem}

Theorem~\ref{thm:dim} rests on the following theorem and on a computation for two small boxes.

\begin{theorem}[Stacks over a bipartite spanning grid]\label{thm:base}
Let $h\ge1$ be an integer, let $\{m,n\}$ be an allowed pair, and let $\Delta$ be a bipartite graph
that contains $P_m\bx P_n$ as a spanning subgraph. Then $P_{2h}\bx\Delta$ has \Ptwo.
\end{theorem}

Theorem~\ref{thm:base} also covers $P_{2h}\bx C_m\bx C_n$ for even integers $m,n\ge4$, because the
product of two cycles of even length is bipartite.

\begin{proposition}[Two four-dimensional boxes, computer-assisted]\label{prop:small}
The boxes $P_2\bx P_2\bx P_2\bx P_2$ and $P_2\bx P_2\bx P_2\bx P_3$ have \Ptwo.
\end{proposition}

\begin{proof}
We write the vertices as $(x_1,x_2,x_3,x_4)$ with coordinates counted from zero. By the reflections of
the boxes it suffices to consider the first vertex $(0,0,0,0)$ in the first box, and the first vertices
$(0,0,0,0)$ and $(0,0,0,1)$ in the second box. In each of the three cases all Hamiltonian paths with
this first vertex are listed. Their numbers are $5\,712$, $998\,928$ and $833\,004$. Then the set of
the paths that are reachable from one of them is computed. In each case it has the same number of
elements.
\end{proof}

\begin{lemma}[Dividing the sides]\label{lem:groups}
Let $d\ge4$, and let $G$ be a box of dimension $d$ with at least one even side. Assume that $G$ is not
one of the two boxes of Proposition~\ref{prop:small}. Then $G=P_{2h}\bx\Delta$ for an integer $h\ge1$
and a bipartite graph $\Delta$ that contains $P_m\bx P_n$ as a spanning subgraph for an allowed pair
$\{m,n\}$.
\end{lemma}

\begin{figure}[ht]
\centering
\begin{tikzpicture}[x=1cm,y=1cm]
\draw[gedge] (0.00,0.00)--(1.00,0.00);
\draw[gedge] (0.00,0.00)--(0.00,-1.00);
\draw[gedge] (1.00,0.00)--(2.00,0.00);
\draw[gedge] (1.00,0.00)--(1.00,-1.00);
\draw[gedge] (2.00,0.00)--(2.00,-1.00);
\draw[gedge] (2.00,-1.00)--(1.00,-1.00);
\draw[gedge] (1.00,-1.00)--(0.00,-1.00);
\draw[line width=1pt] (0.00,0.00)--(1.00,0.00)--(2.00,0.00)--(2.00,-1.00)--(1.00,-1.00)--(0.00,-1.00);
\node[vtx] at (0.00,0.00) {}; \node[lab,above=2pt] at (0.00,0.00) {$0$};
\node[vtx] at (1.00,0.00) {}; \node[lab,above=2pt] at (1.00,0.00) {$1$};
\node[vtx] at (2.00,0.00) {}; \node[lab,above=2pt] at (2.00,0.00) {$2$};
\node[vtx] at (2.00,-1.00) {}; \node[lab,below=2pt] at (2.00,-1.00) {$3$};
\node[vtx] at (1.00,-1.00) {}; \node[lab,below=2pt] at (1.00,-1.00) {$4$};
\node[vtx] at (0.00,-1.00) {}; \node[lab,below=2pt] at (0.00,-1.00) {$5$};
\draw[line width=1pt] (4.20,0.45)--(5.45,0.45);
\draw[line width=1pt] (4.20,0.45)--(4.20,-0.70);
\draw[line width=1pt] (5.45,0.45)--(6.70,0.45);
\draw[line width=1pt] (5.45,0.45)--(5.45,-0.70);
\draw[line width=1pt] (6.70,0.45)--(7.95,0.45);
\draw[line width=1pt] (6.70,0.45)--(6.70,-0.70);
\draw[line width=1pt] (7.95,0.45)--(9.20,0.45);
\draw[line width=1pt] (7.95,0.45)--(7.95,-0.70);
\draw[line width=1pt] (9.20,0.45)--(10.45,0.45);
\draw[line width=1pt] (9.20,0.45)--(9.20,-0.70);
\draw[line width=1pt] (10.45,0.45)--(10.45,-0.70);
\draw[gedge,line width=0.7pt] (4.20,0.45) to[bend left=16] (10.45,0.45);
\draw[gedge,line width=0.7pt] (5.45,0.45) to[bend left=18] (9.20,0.45);
\node[vtx] at (4.20,0.45) {};
\node[vtx] at (5.45,0.45) {};
\node[vtx] at (6.70,0.45) {};
\node[vtx] at (7.95,0.45) {};
\node[vtx] at (9.20,0.45) {};
\node[vtx] at (10.45,0.45) {};
\draw[line width=1pt] (4.20,-0.70)--(5.45,-0.70);
\draw[line width=1pt] (4.20,-0.70)--(4.20,-1.85);
\draw[line width=1pt] (5.45,-0.70)--(6.70,-0.70);
\draw[line width=1pt] (5.45,-0.70)--(5.45,-1.85);
\draw[line width=1pt] (6.70,-0.70)--(7.95,-0.70);
\draw[line width=1pt] (6.70,-0.70)--(6.70,-1.85);
\draw[line width=1pt] (7.95,-0.70)--(9.20,-0.70);
\draw[line width=1pt] (7.95,-0.70)--(7.95,-1.85);
\draw[line width=1pt] (9.20,-0.70)--(10.45,-0.70);
\draw[line width=1pt] (9.20,-0.70)--(9.20,-1.85);
\draw[line width=1pt] (10.45,-0.70)--(10.45,-1.85);
\draw[gedge,line width=0.7pt] (4.20,-0.70) to[bend left=16] (10.45,-0.70);
\draw[gedge,line width=0.7pt] (5.45,-0.70) to[bend left=18] (9.20,-0.70);
\node[vtx] at (4.20,-0.70) {};
\node[vtx] at (5.45,-0.70) {};
\node[vtx] at (6.70,-0.70) {};
\node[vtx] at (7.95,-0.70) {};
\node[vtx] at (9.20,-0.70) {};
\node[vtx] at (10.45,-0.70) {};
\draw[line width=1pt] (4.20,-1.85)--(5.45,-1.85);
\draw[line width=1pt] (5.45,-1.85)--(6.70,-1.85);
\draw[line width=1pt] (6.70,-1.85)--(7.95,-1.85);
\draw[line width=1pt] (7.95,-1.85)--(9.20,-1.85);
\draw[line width=1pt] (9.20,-1.85)--(10.45,-1.85);
\draw[gedge,line width=0.7pt] (4.20,-1.85) to[bend left=16] (10.45,-1.85);
\draw[gedge,line width=0.7pt] (5.45,-1.85) to[bend left=18] (9.20,-1.85);
\node[vtx] at (4.20,-1.85) {};
\node[vtx] at (5.45,-1.85) {};
\node[vtx] at (6.70,-1.85) {};
\node[vtx] at (7.95,-1.85) {};
\node[vtx] at (9.20,-1.85) {};
\node[vtx] at (10.45,-1.85) {};
\node[lab,below=2pt] at (4.20,-1.85) {$0$};
\node[lab,below=2pt] at (5.45,-1.85) {$1$};
\node[lab,below=2pt] at (6.70,-1.85) {$2$};
\node[lab,below=2pt] at (7.95,-1.85) {$3$};
\node[lab,below=2pt] at (9.20,-1.85) {$4$};
\node[lab,below=2pt] at (10.45,-1.85) {$5$};
\node[lab] at (1.0,-2.65) {(a)}; \node[lab] at (7.3,-2.65) {(b)};
\end{tikzpicture}
\caption{One layer of the box $P_2\bx P_3\bx P_2\bx P_3$. (a) The product $P_2\bx P_3$ of the last two
paths has a Hamiltonian path, drawn in black. Its vertices are numbered along this path. (b) The layer
$\Delta=P_3\bx P_2\bx P_3$ contains the grid $P_3\bx P_6$, drawn in black. The other edges of $\Delta$ are
grey.}\label{fig:group}
\end{figure}
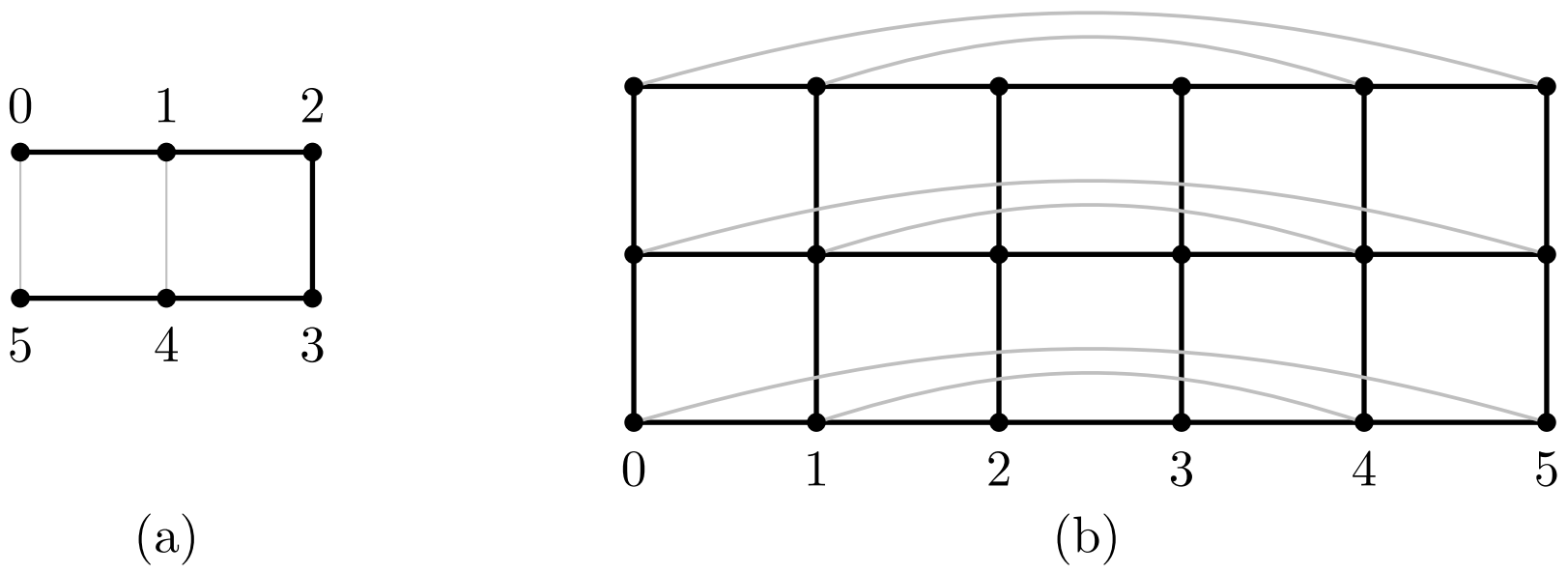

\begin{proof}
We choose an even side $2h$ and let $\Delta$ be the product of the paths for the other sides. It is
bipartite. Assume that the other sides are divided into two groups with products $m$ and $n$. The
product of the paths of each group has a Hamiltonian path. So $\Delta$ contains $P_m\bx P_n$ as a
spanning subgraph. See Figure~\ref{fig:group}. It remains to choose $2h$ and the groups in such a way that $\{m,n\}$ is allowed.

Assume first that all sides are at least three. We let $2h$ be any even side, let $m$ be one of the
other sides, and let $n$ be the product of the remaining sides, of which there are at least two. Then
$m\ge3$ and $n\ge9$. Assume now that some side is two. We take it as $2h$. If $d\ge5$, then there are
at least four other sides, and we divide them into two groups with at least two sides each. Then
$m,n\ge4$. If $d=4$, let $b_1\le b_2\le b_3$ be the other sides. We take $m=b_3$ and $n=b_1b_2$. Then
$n\ge4$, so $\{m,n\}$ is allowed if $b_3\ge4$. If $b_3=3$, then $n$ is $4$, $6$ or $9$, and $\{m,n\}$ is
allowed except when $b_1=b_2=2$. This exception and the case $b_3=2$ are the two boxes of
Proposition~\ref{prop:small}.
\end{proof}

\begin{proof}[Proof of Theorem~\ref{thm:dim}]
For (i) we use Proposition~\ref{prop:small}, Lemma~\ref{lem:groups} and
Theorem~\ref{thm:base}. We prove (ii). All sides of $G$ are odd, so they are at least three, and one
colour class of $G$ has one vertex more than the other. Both endpoints of every Hamiltonian path are in
the larger class. The vertex $r$ is in the larger class, because it is a corner. Let $H$ be a
Hamiltonian path with first vertex $r$. Its last vertex is not adjacent to $r$, so a backbite at the
last vertex does not remove the pair of $r$ and the second vertex of $H$. So all paths that are
reachable from $H$ have the same second vertex. For each of the $d$ neighbours of $r$, some Hamiltonian
path of $G$ starts at $r$ and passes to this neighbour. It runs through the lines of $G$ in this
direction one after the other. So not all Hamiltonian paths with first vertex $r$ are reachable from
one another.
\end{proof}

\begin{proof}[Proof of Theorem~\ref{thm:base}]
The graph $P_2\bx\Delta$ contains $\B mn$ as a spanning subgraph.
By Theorems~\ref{thm:two} and~\ref{thm:three}, $\B mn$ has \Pone{}
and \Ptwo. By Lemma~\ref{lem:span}, the graph $P_2\bx\Delta$ has \Pone{} and \Ptwo. So it has
\textup{(P1$'$)} and \Ptwo. We join $h$ copies of it one after the other by Lemma~\ref{lem:join}. So
$P_{2h}\bx\Delta$ has \Ptwo.
\end{proof}

\section{Completing the classification}\label{sec:rest}
In this section we prove Theorem~\ref{thm:class}. For boxes of dimension at least four it is
Theorem~\ref{thm:dim}. For most boxes of dimension three it follows from Theorem~\ref{thm:main}. There
remain boxes in which two sides are short. Some of them have \Ptwo{} and some do not. We need the
following three results.

\begin{proposition}[The $4\times3\times4$ box, computer-assisted]\label{prop:threefour}
The box $P_4\bx P_3\bx P_4$ has \Pone{} and \Ptwo.
\end{proposition}

\begin{theorem}[Slabs over a three by five grid, computer-assisted]\label{thm:threefive}
For every $h\ge2$, the box $P_{2h}\bx P_3\bx P_5$ has \Ptwo.
For paths with the same first vertex at most $c\,h$ moves suffice,
where $c$ is an absolute constant.
\end{theorem}

\begin{proposition}[Two disconnected families]\label{prop:tubes}
In each family we fix the first vertex as indicated.
\begin{enumerate}[label=(\roman*),itemsep=1pt,topsep=3pt]
\item Let $q\ge2$ be an integer, let $G=P_2\bx P_2\bx P_q$, and let $r$ be a vertex of $G$ whose third
coordinate is $0$. Then some two Hamiltonian paths of $G$ with first vertex $r$ are not reachable from
one another.
\item Let $h\ge1$ be an integer, let $G=P_{2h}\bx P_3\bx P_3$, and let $r=(0,1,1)$. Then $G$ has at least
$2^h+1$ Hamiltonian paths with first vertex $r$, no two of which are reachable from one another.
\end{enumerate}
\end{proposition}

\begin{proof}[Proof of Theorem~\ref{thm:class}]
Let $N$ be the number of vertices of $G$. Statement (a) says that $G$ has \Ptwo. If $d\ge4$, no box
of the list in (b) is isomorphic to $G$, and the theorem is Theorem~\ref{thm:dim}. Let $d=3$.

Assume that (b) does not hold. If $N$ is odd, then all sides of $G$ are odd, and the proof of
Theorem~\ref{thm:dim}(ii) applies to $G$. It shows that $G$ does not have \Ptwo. If $N$ is even, then
$G$ is in the list. By Proposition~\ref{prop:tubes}, the boxes $P_2\bx P_2\bx P_q$ and
$P_{2h}\bx P_3\bx P_3$ do not have \Ptwo. By Theorem~\ref{thm:three}, the boxes $\B34$ and $\B35$ do not
have \Ptwo.

Assume now that (b) holds. Let $2h$ be the smallest even side of $G$, and let $m\le n$ be the other two
sides. If $m=2$, then $2h=2$, and $G$ is in the list of (b). So $m\ge3$. If the pair $\{m,n\}$ is allowed,
then $G$ has \Ptwo{} by Theorem~\ref{thm:main}. By (b), it is not $\{3,3\}$. It remains to consider $\{3,4\}$
and $\{3,5\}$. In both cases $2h\ge4$ by (b). If $\{m,n\}=\{3,4\}$, then $2h\le4$ by the choice of $2h$. So
$G$ is the box of Proposition~\ref{prop:threefour}. If $\{m,n\}=\{3,5\}$, then $G$ has \Ptwo{} by
Theorem~\ref{thm:threefive}.
\end{proof}

Proposition~\ref{prop:threefour} is the fourth row of Table~\ref{tab:finite}.
We prove connectivity in Theorem~\ref{thm:threefive} next.
For Proposition~\ref{prop:tubes} we give the invariant for two sides of
length two below. The construction for two sides of length three is in
Appendix~\ref{sub:tubesthree}.

\subsection{Boxes with sides three, five and an even side}\label{app:threefive}
Let $\Sigma_j=P_{2j}\bx P_3\bx P_5$ for $j\ge1$. By Theorem~\ref{thm:three}, the box $\Sigma_1$ has neither
\Pone{} nor \Ptwo. We use slabs of four and six layers
instead. Their faces are their two outer layers.

\begin{proposition}[Two and three units, computer-assisted]\label{prop:foursix}
The boxes $\Sigma_2$ and $\Sigma_3$ have \textup{(P1$'$)} and \Ptwo.
\end{proposition}
This is the fifth row of Table~\ref{tab:finite}.

\begin{proof}[Proof of connectivity in Theorem~\ref{thm:threefive}]
Every integer $h\ge2$ is a sum of twos and threes. So we can divide $\Sigma_h$
into slabs, each of which is a copy of $\Sigma_2$ or $\Sigma_3$.
By Proposition~\ref{prop:foursix} and repeated application of
Lemma~\ref{lem:join} with $\Delta=P_3\bx P_5$, their union has
\textup{(P1$'$)} and \Ptwo.
\end{proof}
The linear bound follows from Theorem~\ref{thm:stackcount} in
Section~\ref{sec:moves}.

\subsection{Two sides of length two}\label{sub:tubestwo}
In this subsection we prove Proposition~\ref{prop:tubes}(i). Let $q$, $G$ and $r$ be as there. For
$0\le j\le q-1$, let $Q_j$ be the set of the four vertices with third coordinate $j$. It induces a
$4$-cycle. We write $a$, $b$, $c$, $d$ for the vertices of $Q_{q-2}$ in the order of this cycle, and
$v'$ for the neighbour in $Q_{q-1}$ of a vertex $v$ of $Q_{q-2}$. All Hamiltonian paths in this
subsection have the first vertex $r$. We call the vertices in the colour class of $r$ white and the
others black. The last vertex of a Hamiltonian path is black. The two black vertices of $Q_{q-2}$ are
opposite on the $4$-cycle. To every Hamiltonian path $H$ we assign one of them and call it $s(H)$. We
will show that backbites do not change $s(H)$.

\begin{figure}[ht]
\centering
\begin{tikzpicture}[x=1cm,y=1cm]
\draw[gedge] (0,0)--(1.35,0);
\draw[gedge] (0,0)--(0,-1.15);
\draw[gedge] (0,0)--(0.5,0.42);
\draw[gedge] (1.35,0)--(2.7,0);
\draw[gedge] (1.35,0)--(1.35,-1.15);
\draw[gedge] (1.35,0)--(1.85,0.42);
\draw[gedge] (2.7,0)--(2.7,-1.15);
\draw[gedge] (2.7,0)--(3.2,0.42);
\draw[gedge] (0,-1.15)--(1.35,-1.15);
\draw[gedge] (0,-1.15)--(0.5,-0.73);
\draw[gedge] (1.35,-1.15)--(2.7,-1.15);
\draw[gedge] (1.35,-1.15)--(1.85,-0.73);
\draw[gedge] (2.7,-1.15)--(3.2,-0.73);
\draw[gedge] (0.5,0.42)--(1.85,0.42);
\draw[gedge] (0.5,0.42)--(0.5,-0.73);
\draw[gedge] (1.85,0.42)--(3.2,0.42);
\draw[gedge] (1.85,0.42)--(1.85,-0.73);
\draw[gedge] (3.2,0.42)--(3.2,-0.73);
\draw[gedge] (0.5,-0.73)--(1.85,-0.73);
\draw[gedge] (1.85,-0.73)--(3.2,-0.73);
\draw[hp] (0,0)--(0,-1.15)--(0.5,-0.73)--(0.5,0.42)--(1.85,0.42)--(1.35,0)--(1.35,-1.15)--(1.85,-0.73)--(3.2,-0.73)--(2.7,-1.15)--(2.7,0)--(3.2,0.42);
\node[wvtx] at (0,0) {};
\node[vtx] at (1.35,0) {};
\node[wvtx] at (2.7,0) {};
\node[vtx] at (0,-1.15) {};
\node[wvtx] at (1.35,-1.15) {};
\node[vtx] at (2.7,-1.15) {};
\node[vtx] at (0.5,0.42) {};
\node[wvtx] at (1.85,0.42) {};
\node[vtx] at (3.2,0.42) {};
\node[wvtx] at (0.5,-0.73) {};
\node[vtx] at (1.85,-0.73) {};
\node[wvtx] at (3.2,-0.73) {};
\node[lab,left=3pt] at (0,0) {$r$};
\node[ring] at (1.85,-0.73) {};
\node[draw=black,circle,line width=0.5pt,inner sep=2.6pt] at (3.2,0.42) {};
\node[lab] at (1.6,-1.85) {(a)};
\draw[gedge] (4.6,0)--(5.95,0);
\draw[gedge] (4.6,0)--(4.6,-1.15);
\draw[gedge] (4.6,0)--(5.1,0.42);
\draw[gedge] (5.95,0)--(7.3,0);
\draw[gedge] (5.95,0)--(5.95,-1.15);
\draw[gedge] (5.95,0)--(6.45,0.42);
\draw[gedge] (7.3,0)--(7.3,-1.15);
\draw[gedge] (7.3,0)--(7.8,0.42);
\draw[gedge] (4.6,-1.15)--(5.95,-1.15);
\draw[gedge] (4.6,-1.15)--(5.1,-0.73);
\draw[gedge] (5.95,-1.15)--(7.3,-1.15);
\draw[gedge] (5.95,-1.15)--(6.45,-0.73);
\draw[gedge] (7.3,-1.15)--(7.8,-0.73);
\draw[gedge] (5.1,0.42)--(6.45,0.42);
\draw[gedge] (5.1,0.42)--(5.1,-0.73);
\draw[gedge] (6.45,0.42)--(7.8,0.42);
\draw[gedge] (6.45,0.42)--(6.45,-0.73);
\draw[gedge] (7.8,0.42)--(7.8,-0.73);
\draw[gedge] (5.1,-0.73)--(6.45,-0.73);
\draw[gedge] (6.45,-0.73)--(7.8,-0.73);
\draw[hp] (4.6,0)--(4.6,-1.15)--(5.1,-0.73)--(5.1,0.42)--(6.45,0.42)--(6.45,-0.73)--(5.95,-1.15)--(5.95,0)--(7.3,0)--(7.3,-1.15)--(7.8,-0.73)--(7.8,0.42);
\node[wvtx] at (4.6,0) {};
\node[vtx] at (5.95,0) {};
\node[wvtx] at (7.3,0) {};
\node[vtx] at (4.6,-1.15) {};
\node[wvtx] at (5.95,-1.15) {};
\node[vtx] at (7.3,-1.15) {};
\node[vtx] at (5.1,0.42) {};
\node[wvtx] at (6.45,0.42) {};
\node[vtx] at (7.8,0.42) {};
\node[wvtx] at (5.1,-0.73) {};
\node[vtx] at (6.45,-0.73) {};
\node[wvtx] at (7.8,-0.73) {};
\node[lab,left=3pt] at (4.6,0) {$r$};
\node[ring] at (5.95,0) {};
\node[draw=black,circle,line width=0.5pt,inner sep=2.6pt] at (7.8,0.42) {};
\node[lab] at (6.2,-1.85) {(b)};
\draw[gedge] (9.2,0)--(10.55,0);
\draw[gedge] (9.2,0)--(9.2,-1.15);
\draw[gedge] (9.2,0)--(9.7,0.42);
\draw[gedge] (10.55,0)--(11.9,0);
\draw[gedge] (10.55,0)--(10.55,-1.15);
\draw[gedge] (10.55,0)--(11.05,0.42);
\draw[gedge] (11.9,0)--(11.9,-1.15);
\draw[gedge] (11.9,0)--(12.4,0.42);
\draw[gedge] (9.2,-1.15)--(10.55,-1.15);
\draw[gedge] (9.2,-1.15)--(9.7,-0.73);
\draw[gedge] (10.55,-1.15)--(11.9,-1.15);
\draw[gedge] (10.55,-1.15)--(11.05,-0.73);
\draw[gedge] (11.9,-1.15)--(12.4,-0.73);
\draw[gedge] (9.7,0.42)--(11.05,0.42);
\draw[gedge] (9.7,0.42)--(9.7,-0.73);
\draw[gedge] (11.05,0.42)--(12.4,0.42);
\draw[gedge] (11.05,0.42)--(11.05,-0.73);
\draw[gedge] (12.4,0.42)--(12.4,-0.73);
\draw[gedge] (9.7,-0.73)--(11.05,-0.73);
\draw[gedge] (11.05,-0.73)--(12.4,-0.73);
\draw[hp] (9.2,0)--(10.55,0)--(11.9,0)--(11.9,-1.15)--(10.55,-1.15)--(9.2,-1.15)--(9.7,-0.73)--(9.7,0.42)--(11.05,0.42)--(12.4,0.42)--(12.4,-0.73)--(11.05,-0.73);
\node[wvtx] at (9.2,0) {};
\node[vtx] at (10.55,0) {};
\node[wvtx] at (11.9,0) {};
\node[vtx] at (9.2,-1.15) {};
\node[wvtx] at (10.55,-1.15) {};
\node[vtx] at (11.9,-1.15) {};
\node[vtx] at (9.7,0.42) {};
\node[wvtx] at (11.05,0.42) {};
\node[vtx] at (12.4,0.42) {};
\node[wvtx] at (9.7,-0.73) {};
\node[vtx] at (11.05,-0.73) {};
\node[wvtx] at (12.4,-0.73) {};
\node[lab,left=3pt] at (9.2,0) {$r$};
\node[ring] at (10.55,0) {};
\node[draw=black,circle,line width=0.5pt,inner sep=2.6pt] at (11.05,-0.73) {};
\node[lab] at (10.8,-1.85) {(c)};
\end{tikzpicture}
\caption{Hamiltonian paths of $P_2\bx P_2\bx P_3$ with first vertex $r$. The squares $Q_0$, $Q_1$ and
$Q_2$ are drawn from left to right. The last vertex is circled, and the vertex $s(H)$ is in the ring. In
(a) and (b) the path has one visit, at the end of $H$, and the two vertices $s(H)$ are different. In (c)
it has two visits with two vertices each.}\label{fig:visits}
\end{figure}
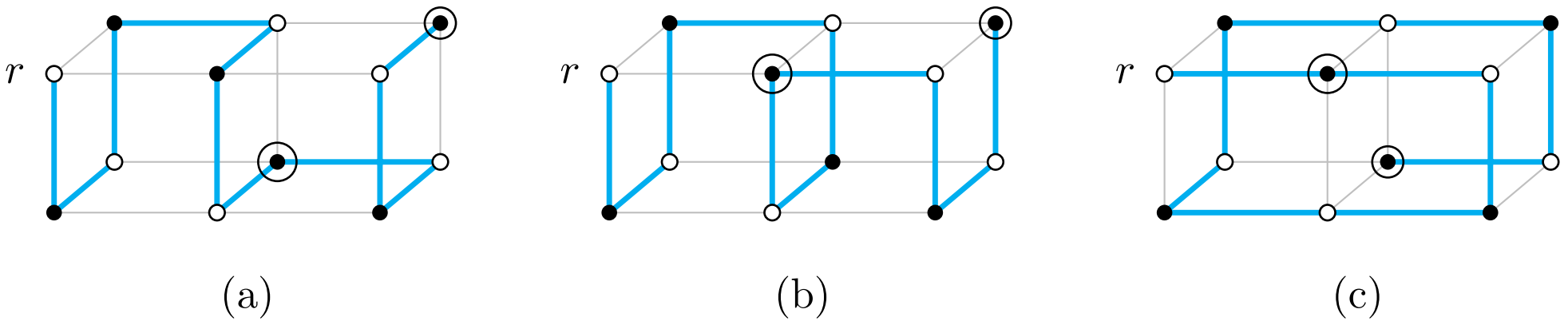

\para{The vertex $s(H)$.} Let $H$ be a Hamiltonian path of $G$ with first vertex $r$. A \emph{visit} of $H$
is a maximal set of consecutive vertices of $H$ in $Q_{q-1}$. Let $v'$ be the first vertex of $Q_{q-1}$ on
$H$. The vertex before it is $v$, because $v$ is the only neighbour of $v'$ outside $Q_{q-1}$. The other
three vertices of $Q_{q-1}$ come later, so $v'$ is followed by a vertex of $Q_{q-1}$. So exactly one of the
two edges of $G[Q_{q-1}]$ at $v'$ is not an edge of $H$. We call it the \emph{missing edge} of $H$. One of its
two vertices is white. We define $s(H)$ to be the neighbour in $Q_{q-2}$ of this white vertex. It is black.
See Figure~\ref{fig:visits}.

\begin{figure}[ht]
\centering
\begin{tikzpicture}[x=1cm,y=1cm]
\draw[gedge] (-0.608,0.45)--(0.608,0.45)--(0.608,-0.45)--(-0.608,-0.45)--cycle;
\draw[gedge] (-1.282,0.95)--(1.282,0.95)--(1.282,-0.95)--(-1.282,-0.95)--cycle;
\draw[gedge] (-1.282,0.95)--(-0.608,0.45);
\draw[gedge] (1.282,0.95)--(0.608,0.45);
\draw[gedge] (1.282,-0.95)--(0.608,-0.45);
\draw[gedge] (-1.282,-0.95)--(-0.608,-0.45);
\draw[gedge] (-2.025,1.5)--(2.025,1.5)--(2.025,-1.5)--(-2.025,-1.5)--cycle;
\draw[gedge] (-2.025,1.5)--(-1.282,0.95);
\draw[gedge] (2.025,1.5)--(1.282,0.95);
\draw[gedge] (2.025,-1.5)--(1.282,-0.95);
\draw[gedge] (-2.025,-1.5)--(-1.282,-0.95);
\draw[gedge] (-2.835,2.1)--(2.835,2.1)--(2.835,-2.1)--(-2.835,-2.1)--cycle;
\draw[gedge] (-2.835,2.1)--(-2.025,1.5);
\draw[gedge] (2.835,2.1)--(2.025,1.5);
\draw[gedge] (2.835,-2.1)--(2.025,-1.5);
\draw[gedge] (-2.835,-2.1)--(-2.025,-1.5);
\draw[hp] (2.835,2.1)--(2.025,1.5)--(1.282,0.95)--(1.282,-0.95)--(-1.282,-0.95)--(-2.025,-1.5)--(-2.835,-2.1);
\draw[hp] (-2.835,2.1)--(-2.025,1.5)--(-1.282,0.95);
\draw[hp] (2.025,-1.5)--(2.835,-2.1);
\draw[mk] (-1.282,0.95)--(2.025,-1.5);
\node[wvtx] at (-0.608,0.45) {};
\node[vtx] at (0.608,0.45) {};
\node[wvtx] at (0.608,-0.45) {};
\node[vtx] at (-0.608,-0.45) {};
\node[vtx] at (-1.282,0.95) {};
\node[wvtx] at (1.282,0.95) {};
\node[vtx] at (1.282,-0.95) {};
\node[wvtx] at (-1.282,-0.95) {};
\node[wvtx] at (-2.025,1.5) {};
\node[vtx] at (2.025,1.5) {};
\node[wvtx] at (2.025,-1.5) {};
\node[vtx] at (-2.025,-1.5) {};
\node[vtx] at (-2.835,2.1) {};
\node[wvtx] at (2.835,2.1) {};
\node[vtx] at (2.835,-2.1) {};
\node[wvtx] at (-2.835,-2.1) {};
\node[lab,above left] at (-2.835,2.1) {$v$};
\node[lab,above right] at (2.835,2.1) {$w$};
\node[lab,below right] at (2.835,-2.1) {$u$};
\node[lab,below left] at (-2.835,-2.1) {$t$};
\node[lab,left=2pt] at (-1.282,0.95) {$y$};
\node[lab,right=2pt] at (2.025,-1.5) {$z$};
\node[lab,text=black,fill=white,inner sep=1pt] at (-0.35,-0.95) {$M$};
\end{tikzpicture}
\caption{The graph $G[U]$ for $q=5$, drawn in the plane. The path from $w$ to $t$ joins two opposite vertices of
the outer square. So a path between the other two, here from $v$ over the dashed edge $\{y,z\}$ to $u$,
would have to cross it.}\label{fig:nested2}
\end{figure}
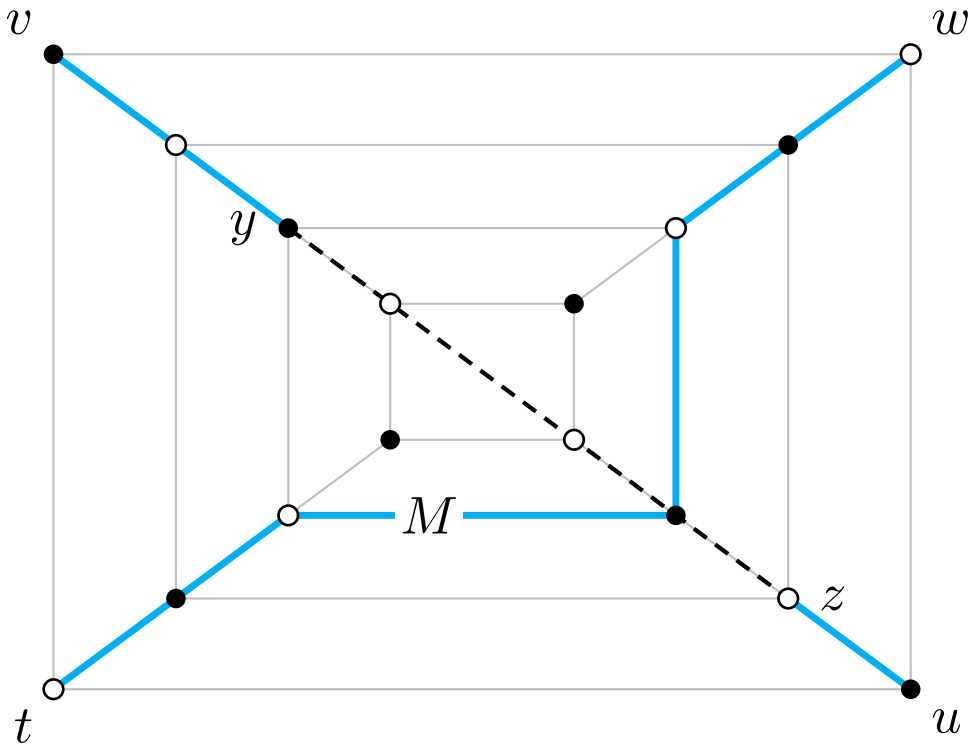

We need one fact about the set $U$ of the vertices outside $Q_{q-1}$.
\begin{enumerate}[label=\textup{($\ddagger$)},itemsep=1pt,topsep=3pt]
\item The graph $G[U]$ does not contain two disjoint paths of which one joins $a$ and $c$ and the other
joins $b$ and $d$.
\end{enumerate}
Indeed, $G[U]$ is drawn in the plane without crossings if $Q_0,\dots,Q_{q-2}$ are drawn as squares inside
one another, with $Q_{q-2}$ outermost. The vertices $a$, $b$, $c$, $d$ are on the boundary of the outer
face in this order. In the plane, two such paths would cross. See Figure~\ref{fig:nested2}.

\begin{lemma}[The invariant at the last square]\label{lem:selected}
Let $H$ be a Hamiltonian path of $G$ with first vertex $r$, and let $H_1$ be the result of a backbite at
the last vertex of $H$. Then $s(H_1)=s(H)$.
\end{lemma}

\begin{proof}
Let the backbite be $\bb(z,y)$, and let $y^+$ be the vertex that follows $y$ in $H$. Then $y$ is white.

Assume first that $y\in Q_{q-1}$. The vertices of $H$ up to $y$ keep their places, so $v'$ is the first vertex
of $Q_{q-1}$ on $H_1$. The backbite adds $\{z,y\}$ and removes $\{y,y^+\}$. The vertex $v'$ is neither $z$ nor
$y^+$. So if $y\ne v'$, then the missing edge does not change. If $y=v'$, then $v'$ is white, so it is the
white vertex of both edges of $G[Q_{q-1}]$ at $v'$. In both cases $s(H_1)=s(H)$.

Assume now that $y\notin Q_{q-1}$. Then $H$ and $H_1$ have the same edges in $G[Q_{q-1}]$. If $y$ comes after
$v'$ on $H$, then $v'$ is the first vertex of $Q_{q-1}$ on $H_1$, and the missing edge does not change. Assume
that $y$ comes before $v'$. Then $H$ and $H_1$ pass through the four vertices of $Q_{q-1}$ in opposite orders.
Let $v',w',t',u'$ be their order on $H$. If $v'$ and $u'$ are adjacent, then $\{v',u'\}$ is not an edge of $H$,
since $v'$ is the first and $u'$ is the fourth of these vertices. So $\{v',u'\}$ is the missing edge of $H$ and
of $H_1$.

It remains to consider the case that $v'$ and $u'$ are opposite on the $4$-cycle. Then $w'$ and $t'$ are also
opposite. The part of $H$ between $w'$ and $t'$ is a path of $G[U]$ from $w$ to $t$. The part of $H$ before
$v'$ is a path of $G[U]$ from $r$ to $v$, and the part of $H_1$ before $u'$ is a path of $G[U]$ from $r$ to
$u$. Neither of them has a vertex in common with the path from $w$ to $t$. Their union contains a path of
$G[U]$ from $v$ to $u$. This contradicts \textup{($\ddagger$)}, so this case does not occur.
\end{proof}

\begin{proof}[Proof of Proposition~\ref{prop:tubes}(i)]
Let $s$ be a black vertex of $Q_{q-2}$. We construct a Hamiltonian path $H$ with first vertex $r$ and
$s(H)=s$. It passes through $Q_0,\dots,Q_{q-1}$ in turn. It enters each of these sets at a white vertex,
and $r$ is white. It passes through the four vertices of the $4$-cycle and ends at one of the two
neighbours of the vertex at which it entered. This neighbour is black, and the path continues to its
neighbour in the next set, which is white. Both black vertices of $Q_{q-2}$ are neighbours of the white
vertex at which $H$ enters $Q_{q-2}$. So we can choose $s$ as the last vertex of $H$ in $Q_{q-2}$. Then
$H$ has one visit, at its end, and $s(H)=s$. The two choices of $s$ give two Hamiltonian paths. By
Lemma~\ref{lem:selected}, they are not reachable from one another.
\end{proof}

\para{Two sides of length three.} We prove Proposition~\ref{prop:tubes}(ii) in
Appendix~\ref{sub:tubesthree}. There we construct Hamiltonian paths two layers at a time. For each pair of
layers there are two choices, and backbites do not change them. This gives $2^h$ paths, no two of which are
reachable from one another. One further path is not reachable from any of them.

\section{The number of moves}\label{sec:moves}
In this section we prove Theorem~\ref{thm:moves}. The argument with the fewest crossings shows which lists are
reachable, but it does not bound the number of moves. There is a second difficulty. One move in a smaller
box may need three moves in the original box. If we delete rows many times, this could multiply the number of
moves by three each time.

We need three estimates. The first is for boxes with two layers, the second is for stacks, and the third allows
extra edges inside the layers. We state them here and derive Theorem~\ref{thm:moves} from them. We prove them in
Appendix~\ref{app:count}.

\para{Two costs.} Let $G$ be a graph with \Pone. For every list of $G$ with at least one mark, consider the
least number of moves up to and including the first one that cuts a mark. We write $\mathsf e(G)$ for the
maximum of these numbers. Now let $G$ be a graph with \Ptwo. For every two Hamiltonian paths of $G$ with the
same first vertex, consider the least number of moves from one to the other. We write $\mathsf d(G)$ for the
maximum of these numbers. Both maxima exist, since $G$ has only finitely many lists. We call $\mathsf e(G)$ the
cost of \Pone{} and $\mathsf d(G)$ the cost of \Ptwo.

In the next three theorems, $\{m,n\}$ is an allowed pair, $s=mn$ and $a=\min(m,n)$. The letter $c$ stands for an
absolute constant, which may be different in each statement.

\begin{theorem}[Two layers]\label{thm:twocount}
Both $\mathsf e(\B mn)$ and $\mathsf d(\B mn)$ are at most $c\,sa$.
\end{theorem}

The proof for $\mathsf d$ divides the longer side into short strips. When a path ends with a Hamiltonian path of
a whole strip, we set this strip aside. It stays attached to the part of the box on which we continue. We
choose the attachment in such a way that a chain of strips of any length can follow a move on the remaining
part within four moves.

The proof for $\mathsf e$ may delete rows many times. We prepare all deletions at one end by reaching a single
path. A move before the cut may be replaced by more than one move. In this case, the last vertices of the lists
at which the new moves are made lie strictly inside the larger set of rows. So these moves are not replaced
again. The cut itself needs a bounded number of further moves for each deletion. In this way we bound both costs
of a long box in terms of the costs of short strips. After exchanging rows and columns, we obtain the estimate
of Theorem~\ref{thm:twocount}.

\begin{theorem}[Stacks of slabs]\label{thm:stackcount}
For $h\ge1$ we have $\mathsf d(P_{2h}\bx P_m\bx P_n)\le c\,hs^2a$.
For $h\ge2$ we also have $\mathsf d(P_{2h}\bx P_3\bx P_5)\le c\,h$.
\end{theorem}

The proof uses the same procedure for a chain of slabs. A slab that is set aside stays attached, and we count
only the crossings of the remaining part of the path. Each of them is removed once, and none is added. For each slab we
reconfigure a bounded number of times inside the slab or inside two consecutive slabs. For slabs with two
layers, at most $2hs$ crossings are removed, with $O(sa)$ moves each. Connecting two paths on two consecutive
slabs needs $O(s^2a)$ moves. So both contributions are $O(hs^2a)$. For the grid with sides three and five we use
the slabs with four and six layers of Section~\ref{app:threefive}. There are only finitely many slabs and pairs
of slabs of this kind, so a constant bounds all their costs.

\begin{theorem}[Extra edges in the layers]\label{thm:basecount}
Let $\Delta$ be bipartite and contain $P_m\bx P_n$ as a spanning subgraph.
For $h\ge1$ we have $\mathsf d(P_{2h}\bx\Delta)\le c\,hs^2a$.
\end{theorem}

In the proof we again consider the part of the path that remains without the attached slabs. We count its edges
outside the spanning box together with its crossings. Each backbite that removes
one of them adds an edge of the box inside a slab. An extra edge can also occur at the vertex at which a slab is
attached. In this case we keep the edge until it is removed. For this we change the attachment at most once, and
we change it back at most once.

\begin{proof}[Proof of Theorem~\ref{thm:moves}]
Part (i) follows from Theorem~\ref{thm:stackcount} and, when $h=1$,
Theorem~\ref{thm:twocount}.

For (ii), let $B=\B mn$. As in the proof of Lemma~\ref{lem:span}, we mark the edges of each of the two paths
that are not edges of $B$. Each cut removes one of these edges and needs at most $\mathsf e(B)$ moves. Once both
paths are paths of $B$, at most $\mathsf d(B)$ moves connect them. Moves are reversible. So by
Theorem~\ref{thm:twocount}, the number of moves is at most
\[
 k\,\mathsf e(B)+\mathsf d(B)\le c(1+k)sa .
\]

For (iii), let first $d\ge4$. By Lemma~\ref{lem:groups}, Theorem~\ref{thm:basecount} applies to $G$ unless $G$ is
one of the two boxes of Proposition~\ref{prop:small}. Now let $d=3$. By the proof of
Theorem~\ref{thm:class}, the box $G$ has the form $P_{2h}\bx P_m\bx P_n$ for an allowed pair $\{m,n\}$, or it is
$P_{2h}\bx P_3\bx P_5$ with $h\ge2$, or it is the box of Proposition~\ref{prop:threefour}. For an allowed pair
in any dimension we have that $N=2hs$ and $a\le\sqrt s$. So
\[
 hs^2a\le hs^{5/2}=\tfrac12 N s^{3/2}\le N^{5/2}.
\]
The second estimate of Theorem~\ref{thm:stackcount} is linear in $N$. For the remaining three boxes we choose
$c$ large enough.
\end{proof}

\clearpage
\appendix
\section{The finite input}\label{app:finite}
One finite statement covers all small boxes for which we prove \Pone, \textup{(P1$'$)} or \Ptwo{} by computer.
Table~\ref{tab:finite} gives the boxes and the pairs that may be marked. In the fifth row, the two vertices of each
marked pair are both in layer $0$ or both in layer $2j-1$ of
$\Sigma_j=P_{2j}\bx P_3\bx P_5$. Different marked pairs may be in different layers. In the last row we give
the side lengths.

\begin{table}[ht]
\centering
\begin{tabular}{@{}llrl@{}}
\hline
Boxes & Pairs allowed & First vertices & Proposition\\
\hline
$\B44,\B54,\B55,\B36,\B37$ & all & 200 & \ref{prop:base}\\
$\B64,\B65,\B74,\B75$ & all & 234 & \ref{prop:four}\\
$\B38,\B39,\B3{10},\B3{11}$ & all & 228 & \ref{prop:lengths}\\
$P_4\bx P_3\bx P_4$ & all & 48 & \ref{prop:threefour}\\
$\Sigma_2,\Sigma_3$ & same outer layer & 150 & \ref{prop:foursix}\\
$(2,2,2,2),\ (2,2,2,3)$ & none & 40 & \ref{prop:small}\\
\hline
\end{tabular}
\caption{The $18$ boxes. The third column gives the number of choices for the first vertex, before any use of
symmetry.}\label{tab:finite}
\end{table}

\para{The statement.} Let $G$ be one of these boxes and let $r$ be a vertex of $G$. Consider the lists of $G$
with first vertex $r$ in which only pairs allowed by the table are marked. An edge of $G$ may be marked if the
table allows it. For each of these lists and each backbite on it, including the backbites that cut a marked
pair, we draw a directed edge from the list to the result. We choose one Hamiltonian path of $G$ with first
vertex $r$. It exists by Corollary~\ref{cor:ends} or Lemma~\ref{lem:Apaths}(i) in dimension three, and by the
enumeration in the proof of Proposition~\ref{prop:small} in dimension four. The statement is that every list has
a directed path to the chosen Hamiltonian path. It holds in all $900$ cases.

\para{Why this suffices.} A backbite never creates a mark. Consider a directed path from a list with a mark to
the chosen Hamiltonian path. The first move on it that removes a mark is a cut. So the list has a cut. All lists
on a directed path from a Hamiltonian path are Hamiltonian paths, and the moves between them are reversible.
Therefore the statement shows \Ptwo{} in every row, \Pone{} in the first four rows and \textup{(P1$'$)} in the
fifth row. Conversely, these properties imply the statement, because we can remove the marks one after the
other and then use \Ptwo.

\para{Verification.} For the first five rows we verify the result without
constructing the whole directed graph. The companion \emph{Verification of the finite cases}
proves the reductions that we use. It describes a list only by the parts that the backbites have reached, it
shows that no list with a mark is without a cut, and it checks the Hamiltonian paths that remain. Section~V1
treats the first row, Sections~V2 and~V3 treat the second, and Sections~V4, V5 and~V6 treat the third, the
fourth and the fifth. The last row is checked in the proof of Proposition~\ref{prop:small}.

\para{Backbites at both endpoints.} In Section~\ref{sec:intro} we said that backbites at both endpoints connect
all Hamiltonian paths of $\B33$. For this we enumerate the paths of $\B33$ by starting at each vertex and
extending the path at its last vertex to every neighbour that is not yet on it. We keep the Hamiltonian paths,
and we do not distinguish a path from its reversal. There are $16\,880$ of them. We start with one of them and
make all backbites at both endpoints of every path that we find. We reach all $16\,880$ paths.

\section{Two path constructions}\label{app:paths}
In this appendix we prove Lemmas~\ref{lem:Tpaths} and~\ref{lem:twolayers}. In both proofs we start with a small
path and add ladders on pairs of the path. We choose the pairs in such a way that the part of the path that the
lemma describes does not change.

\subsection{The path in the slab being attached}
\begin{figure}[ht]
\centering
\begin{tikzpicture}
\draw[gedge] (0.00,0.00)--(0.55,0.42);
\draw[gedge] (0.00,0.00)--(1.50,0.00);
\draw[gedge] (0.00,0.00)--(0.00,-1.25);
\draw[gedge] (0.55,0.42)--(2.05,0.42);
\draw[gedge] (0.55,0.42)--(0.55,-0.83);
\draw[gedge] (1.50,0.00)--(2.05,0.42);
\draw[gedge] (1.50,0.00)--(3.00,0.00);
\draw[gedge] (1.50,0.00)--(1.50,-1.25);
\draw[gedge] (2.05,0.42)--(3.55,0.42);
\draw[gedge] (2.05,0.42)--(2.05,-0.83);
\draw[gedge] (3.00,0.00)--(3.55,0.42);
\draw[gedge] (3.00,0.00)--(3.00,-1.25);
\draw[gedge] (3.55,0.42)--(3.55,-0.83);
\draw[gedge] (0.00,-1.25)--(0.55,-0.83);
\draw[gedge] (0.00,-1.25)--(1.50,-1.25);
\draw[gedge] (0.00,-1.25)--(0.00,-2.50);
\draw[gedge] (0.55,-0.83)--(2.05,-0.83);
\draw[gedge] (0.55,-0.83)--(0.55,-2.08);
\draw[gedge] (1.50,-1.25)--(2.05,-0.83);
\draw[gedge] (1.50,-1.25)--(3.00,-1.25);
\draw[gedge] (1.50,-1.25)--(1.50,-2.50);
\draw[gedge] (2.05,-0.83)--(3.55,-0.83);
\draw[gedge] (2.05,-0.83)--(2.05,-2.08);
\draw[gedge] (3.00,-1.25)--(3.55,-0.83);
\draw[gedge] (3.00,-1.25)--(3.00,-2.50);
\draw[gedge] (3.55,-0.83)--(3.55,-2.08);
\draw[gedge] (0.00,-2.50)--(0.55,-2.08);
\draw[gedge] (0.00,-2.50)--(1.50,-2.50);
\draw[gedge] (0.55,-2.08)--(2.05,-2.08);
\draw[gedge] (1.50,-2.50)--(2.05,-2.08);
\draw[gedge] (1.50,-2.50)--(3.00,-2.50);
\draw[gedge] (2.05,-2.08)--(3.55,-2.08);
\draw[gedge] (3.00,-2.50)--(3.55,-2.08);
\draw[hp] (0.00,0.00)--(0.55,0.42)--(2.05,0.42)--(2.05,-0.83)--(1.50,-1.25)--(3.00,-1.25)--(3.00,-2.50)--(1.50,-2.50)--(0.00,-2.50)--(0.00,-1.25)--(0.55,-0.83)--(0.55,-2.08)--(2.05,-2.08)--(3.55,-2.08)--(3.55,-0.83)--(3.55,0.42)--(3.00,0.00)--(1.50,0.00);
\node[endp] at (0.00,0.00) {};
\node[font=\scriptsize,below left=-1pt] at (0.00,0.00) {$\mathtt{0}$};
\node[vtx] at (0.55,0.42) {};
\node[font=\scriptsize,above right=-1pt] at (0.55,0.42) {$\mathtt{1}$};
\node[endp] at (1.50,0.00) {};
\node[font=\scriptsize,below left=-1pt] at (1.50,0.00) {$\mathtt{2}$};
\node[vtx] at (2.05,0.42) {};
\node[font=\scriptsize,above right=-1pt] at (2.05,0.42) {$\mathtt{3}$};
\node[vtx] at (3.00,0.00) {};
\node[font=\scriptsize,below left=-1pt] at (3.00,0.00) {$\mathtt{4}$};
\node[vtx] at (3.55,0.42) {};
\node[font=\scriptsize,above right=-1pt] at (3.55,0.42) {$\mathtt{5}$};
\node[vtx] at (0.00,-1.25) {};
\node[font=\scriptsize,below left=-1pt] at (0.00,-1.25) {$\mathtt{6}$};
\node[vtx] at (0.55,-0.83) {};
\node[font=\scriptsize,above right=-1pt] at (0.55,-0.83) {$\mathtt{7}$};
\node[vtx] at (1.50,-1.25) {};
\node[font=\scriptsize,below left=-1pt] at (1.50,-1.25) {$\mathtt{8}$};
\node[vtx] at (2.05,-0.83) {};
\node[font=\scriptsize,above right=-1pt] at (2.05,-0.83) {$\mathtt{9}$};
\node[vtx] at (3.00,-1.25) {};
\node[font=\scriptsize,below left=-1pt] at (3.00,-1.25) {$\mathtt{a}$};
\node[vtx] at (3.55,-0.83) {};
\node[font=\scriptsize,above right=-1pt] at (3.55,-0.83) {$\mathtt{b}$};
\node[vtx] at (0.00,-2.50) {};
\node[font=\scriptsize,below left=-1pt] at (0.00,-2.50) {$\mathtt{c}$};
\node[vtx] at (0.55,-2.08) {};
\node[font=\scriptsize,above right=-1pt] at (0.55,-2.08) {$\mathtt{d}$};
\node[vtx] at (1.50,-2.50) {};
\node[font=\scriptsize,below left=-1pt] at (1.50,-2.50) {$\mathtt{e}$};
\node[vtx] at (2.05,-2.08) {};
\node[font=\scriptsize,above right=-1pt] at (2.05,-2.08) {$\mathtt{f}$};
\node[vtx] at (3.00,-2.50) {};
\node[font=\scriptsize,below left=-1pt] at (3.00,-2.50) {$\mathtt{g}$};
\node[vtx] at (3.55,-2.08) {};
\node[font=\scriptsize,above right=-1pt] at (3.55,-2.08) {$\mathtt{h}$};
\node[lab] at (1.9,-3.25) {$i'=0,1,2$ from left to right};
\node[lab,rotate=90] at (-0.75,-1.25) {$j'=0,1,2$ from top to bottom};
\end{tikzpicture}
\caption{The labels of the set $\Pi$ in the proof of Lemma~\ref{lem:Tpaths}. The vertices with $k=0$
are drawn in front and the vertices with $k=1$ behind. The path of the first row of
Table~\ref{tab:patch} is drawn in cyan.}\label{fig:patch}
\end{figure}
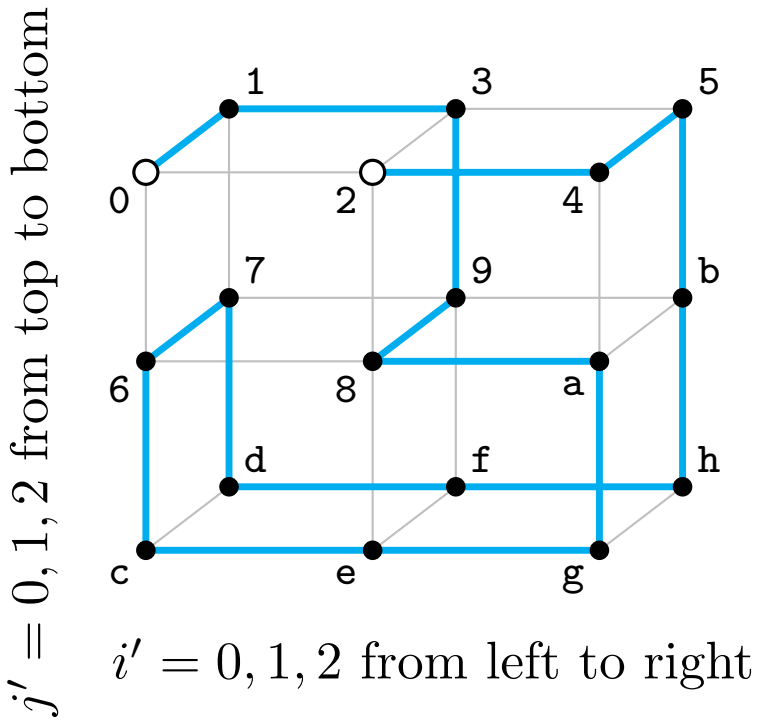

\begin{proof}[Proof of Lemma~\ref{lem:Tpaths}]
We first choose a set $\Pi$ of $18$ vertices of $T$ that contains the $4$-cycle, and we label its
vertices by the numbers $k+2i'+6j'$ with $k\in\{0,1\}$ and $i',j'\in\{0,1,2\}$. We write the numbers
$10$ to $17$ as the letters $\mathtt a$ to $\mathtt h$. Two vertices of $\Pi$ are adjacent if and
only if their labels differ by one in exactly one of $k$, $i'$, $j'$. See Figure~\ref{fig:patch}.

The vertices $x'$ and $w'$ differ in the row or in the column.
We call this coordinate the first coordinate and the other one of the two the second coordinate. So
$w'$ and $y'$ differ in the second coordinate. Since $m,n\ge3$, we can choose three consecutive
values of the first coordinate that include those of $x'$ and $w'$, and three consecutive values of
the second coordinate that include those of $w'$ and $y'$. The set $\Pi$ consists of the vertices of
$T$ with these values, in both layers. In the label of a vertex, $k$ is its layer, $i'$ is the
position of its first coordinate among the three values, counted in the direction from $x'$ to
$w'$, and $j'$ is the position of its second coordinate among the three values, counted in the
direction from $w'$ to $y'$. Then the labels of $x'$, $w'$, $y'$ are one of the triples
$\mathtt{028}$, $\mathtt{24a}$, $\mathtt{68e}$, $\mathtt{8ag}$.

Table~\ref{tab:patch} gives, for each of these four triples, a Hamiltonian path of $T[\Pi]$ with
first vertex $x'$ and last vertex $w'$, as the word of its labels. In each row, $y'$ comes before
the two consecutive vertices $a$ and $b$, the vertex $a$ is adjacent to $x'$, and $b$ is adjacent to
the vertex before $y'$. So the path has the required form in $T[\Pi]$. The last four columns give
four pairs of the path, one for each of the sides $i'=0$, $i'=2$, $j'=0$, $j'=2$ of $\Pi$. The two
vertices of such a pair are on that side. The four pairs are distinct, and none of them is the pair
$\{a,b\}$ or the pair of $y'$ and the vertex before it.

\begin{table}[ht]
\centering
\begin{tabular}{ccccccc}
labels of $x',w',y'$ & path & $a,b$ & $i'=0$ & $i'=2$ & $j'=0$ & $j'=2$\\\hline
$\mathtt{028}$ & $\mathtt{01398agec67dfhb542}$ & $\mathtt{6},\mathtt{7}$ & $\mathtt{01}$ & $\mathtt{ag}$ & $\mathtt{42}$ & $\mathtt{ge}$\\
$\mathtt{24a}$ & $\mathtt{2017dfhbagec689354}$ & $\mathtt{8},\mathtt{9}$ & $\mathtt{01}$ & $\mathtt{hb}$ & $\mathtt{20}$ & $\mathtt{df}$\\
$\mathtt{68e}$ & $\mathtt{6013245baghfecd798}$ & $\mathtt{c},\mathtt{d}$ & $\mathtt{60}$ & $\mathtt{45}$ & $\mathtt{13}$ & $\mathtt{hf}$\\
$\mathtt{8ag}$ & $\mathtt{8206ceghb9fd71354a}$ & $\mathtt{9},\mathtt{f}$ & $\mathtt{06}$ & $\mathtt{gh}$ & $\mathtt{20}$ & $\mathtt{ce}$
\end{tabular}
\caption{Hamiltonian paths of the set $\Pi$ for Lemma~\ref{lem:Tpaths}.}\label{tab:patch}
\end{table}

It remains to extend the path from $\Pi$ to $T$. We add the vertices outside $\Pi$ in sets that
induce ladders, each on a pair of the current path. For each
value of the first coordinate outside the three chosen values, the vertices of $T$ with this value
and with one of the three chosen values of the second coordinate induce a ladder with three
columns, whose rungs join the two layers. We add these ladders one at a time, on each side starting
next to $\Pi$. The first ladder on the side $i'=0$ is added on the pair in column $i'=0$ of the
table, and the first ladder on the side $i'=2$ on the pair in column $i'=2$. Each of these pairs is
an edge of the perimeter of the ladder induced by the vertices of $\Pi$ on that side, so the
neighbours of its two vertices in the new ladder form an edge of the perimeter of the new ladder.
Each further ladder on the same side is added on a pair that is an edge of the perimeter of the
ladder added before it. Now all values of the first coordinate are present. For each value of the
second coordinate outside the three chosen values, the vertices of $T$ with this value induce a
ladder whose rungs join the two layers. We add these ladders in the same way. The first ladder on
the side $j'=0$ is added on the pair in column $j'=0$ of the table, and the first on the side
$j'=2$ on the pair in column $j'=2$. Each of these pairs joins two vertices of the same layer that
differ in the first coordinate, so it is a rail of the ladder on that side, and the neighbours of
its vertices in the new ladder form a rail of the new ladder.

The pairs on which we add are distinct from $\{a,b\}$ and from the pair of $y'$ and
the vertex before it, and adding keeps the first vertex, the last vertex and all other pairs. So
the path of $T$ that we obtain has the form $(D,y',M,a,b,N)$ with the required properties.
\end{proof}

\subsection{The path ending on a prescribed square}
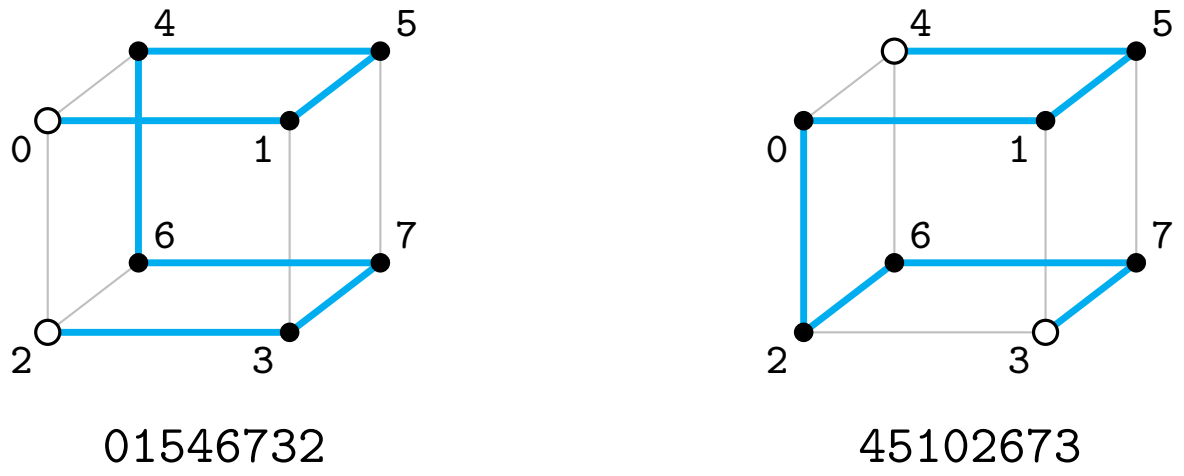
\begin{figure}[ht]
\centering
\begin{tikzpicture}
\draw[gedge] (0.00,0.00)--(1.60,0.00);
\draw[gedge] (0.00,0.00)--(0.00,-1.40);
\draw[gedge] (0.00,0.00)--(0.60,0.46);
\draw[gedge] (1.60,0.00)--(1.60,-1.40);
\draw[gedge] (1.60,0.00)--(2.20,0.46);
\draw[gedge] (0.00,-1.40)--(1.60,-1.40);
\draw[gedge] (0.00,-1.40)--(0.60,-0.94);
\draw[gedge] (1.60,-1.40)--(2.20,-0.94);
\draw[gedge] (0.60,0.46)--(2.20,0.46);
\draw[gedge] (0.60,0.46)--(0.60,-0.94);
\draw[gedge] (2.20,0.46)--(2.20,-0.94);
\draw[gedge] (0.60,-0.94)--(2.20,-0.94);
\draw[hp] (0.00,0.00)--(1.60,0.00)--(2.20,0.46)--(0.60,0.46)--(0.60,-0.94)--(2.20,-0.94)--(1.60,-1.40)--(0.00,-1.40);
\node[endp] at (0.00,0.00) {};
\node[font=\scriptsize,below left=-1pt] at (0.00,0.00) {$\mathtt{0}$};
\node[vtx] at (1.60,0.00) {};
\node[font=\scriptsize,below left=-1pt] at (1.60,0.00) {$\mathtt{1}$};
\node[endp] at (0.00,-1.40) {};
\node[font=\scriptsize,below left=-1pt] at (0.00,-1.40) {$\mathtt{2}$};
\node[vtx] at (1.60,-1.40) {};
\node[font=\scriptsize,below left=-1pt] at (1.60,-1.40) {$\mathtt{3}$};
\node[vtx] at (0.60,0.46) {};
\node[font=\scriptsize,above right=-1pt] at (0.60,0.46) {$\mathtt{4}$};
\node[vtx] at (2.20,0.46) {};
\node[font=\scriptsize,above right=-1pt] at (2.20,0.46) {$\mathtt{5}$};
\node[vtx] at (0.60,-0.94) {};
\node[font=\scriptsize,above right=-1pt] at (0.60,-0.94) {$\mathtt{6}$};
\node[vtx] at (2.20,-0.94) {};
\node[font=\scriptsize,above right=-1pt] at (2.20,-0.94) {$\mathtt{7}$};
\node[lab] at (1.10,-2.15) {$\mathtt{01546732}$};
\draw[gedge] (5.00,0.00)--(6.60,0.00);
\draw[gedge] (5.00,0.00)--(5.00,-1.40);
\draw[gedge] (5.00,0.00)--(5.60,0.46);
\draw[gedge] (6.60,0.00)--(6.60,-1.40);
\draw[gedge] (6.60,0.00)--(7.20,0.46);
\draw[gedge] (5.00,-1.40)--(6.60,-1.40);
\draw[gedge] (5.00,-1.40)--(5.60,-0.94);
\draw[gedge] (6.60,-1.40)--(7.20,-0.94);
\draw[gedge] (5.60,0.46)--(7.20,0.46);
\draw[gedge] (5.60,0.46)--(5.60,-0.94);
\draw[gedge] (7.20,0.46)--(7.20,-0.94);
\draw[gedge] (5.60,-0.94)--(7.20,-0.94);
\draw[hp] (5.60,0.46)--(7.20,0.46)--(6.60,0.00)--(5.00,0.00)--(5.00,-1.40)--(5.60,-0.94)--(7.20,-0.94)--(6.60,-1.40);
\node[vtx] at (5.00,0.00) {};
\node[font=\scriptsize,below left=-1pt] at (5.00,0.00) {$\mathtt{0}$};
\node[vtx] at (6.60,0.00) {};
\node[font=\scriptsize,below left=-1pt] at (6.60,0.00) {$\mathtt{1}$};
\node[vtx] at (5.00,-1.40) {};
\node[font=\scriptsize,below left=-1pt] at (5.00,-1.40) {$\mathtt{2}$};
\node[endp] at (6.60,-1.40) {};
\node[font=\scriptsize,below left=-1pt] at (6.60,-1.40) {$\mathtt{3}$};
\node[endp] at (5.60,0.46) {};
\node[font=\scriptsize,above right=-1pt] at (5.60,0.46) {$\mathtt{4}$};
\node[vtx] at (7.20,0.46) {};
\node[font=\scriptsize,above right=-1pt] at (7.20,0.46) {$\mathtt{5}$};
\node[vtx] at (5.60,-0.94) {};
\node[font=\scriptsize,above right=-1pt] at (5.60,-0.94) {$\mathtt{6}$};
\node[vtx] at (7.20,-0.94) {};
\node[font=\scriptsize,above right=-1pt] at (7.20,-0.94) {$\mathtt{7}$};
\node[lab] at (6.10,-2.15) {$\mathtt{45102673}$};
\end{tikzpicture}
\caption{The two paths of Table~\ref{tab:cube}. The front vertices $\mathtt0,\mathtt1,\mathtt2,
\mathtt3$ are drawn in front. The hollow vertices are the first and the last vertex.}\label{fig:cube}
\end{figure}

\begin{proof}[Proof of Lemma~\ref{lem:twolayers}]
The \emph{cube} is the set of the eight vertices of $\Theta$ over the vertices of $Q$. We label the
vertex $(d,c_1,c_2)$ of the cube by the number $\beta_1+2\beta_2+4d$, where $\beta_1\in\{0,1\}$ says
which of the two values of $c_1$ in $Q$ it has, and $\beta_2\in\{0,1\}$ says the same for $c_2$.
Table~\ref{tab:cube} gives two Hamiltonian paths of the cube. See Figure~\ref{fig:cube}.

\begin{table}[ht]
\centering
\begin{tabular}{cccccc}
path & $w,y,x$ & $\beta_1=0$ & $\beta_1=1$ & $\beta_2=0$ & $\beta_2=1$\\\hline
$\mathtt{01546732}$ & $\mathtt 0,\mathtt 1,\mathtt 2$ & $\mathtt{46}$ & $\mathtt{15}$ & $\mathtt{54}$ & $\mathtt{67}$\\
$\mathtt{45102673}$ & $\mathtt 1,\mathtt 0,\mathtt 3$ & $\mathtt{02}$ & $\mathtt{51}$ & $\mathtt{45}$ & $\mathtt{67}$
\end{tabular}
\caption{Two Hamiltonian paths of the cube for Lemma~\ref{lem:twolayers}, and one pair of each path
on each of four sides of the cube.}\label{tab:cube}
\end{table}

\case{1} \textit{The vertex $e$ is in the cube.} We choose the meaning of $\beta_1$ and $\beta_2$ so
that $e$ has $\beta_1=\beta_2=0$. Then the label of $e$ is $\mathtt 0$ or $\mathtt 4$, and we take
the path of Table~\ref{tab:cube} that starts with this label. In both paths, the vertices $w$, $y$,
$x$ of the table are front vertices, $w$ is followed by $y$, the last vertex is $x$, the vertex $w$
is adjacent to $x$ and to $y$, and $w$ is in the colour class of the first vertex. We extend this
path to $\Theta$ as in the proof of Lemma~\ref{lem:Tpaths}. For each value of $c_1$ outside $Q$, the
four vertices of $\Theta$ with this value of $c_1$ and with a value of $c_2$ in $Q$ induce a
$4$-cycle, which is a ladder with two columns. We add these ladders one at a time, on each side
starting next to the cube. The first one on the side $\beta_1=0$ is added on the pair in column
$\beta_1=0$ of the table, and the first one on the side $\beta_1=1$ on the pair in column
$\beta_1=1$. Each further one is added on a pair that is an edge of the ladder added before it. Then
for each value of $c_2$ outside $Q$, the vertices of $\Theta$ with this value induce a ladder whose
rungs join front and rear vertices. We add these ladders in the same way, the first one on each side
on the pair in column $\beta_2=0$ or $\beta_2=1$ of the table. Each of these two pairs joins two
vertices with the same value of $d$ that differ in $c_1$, so it is a rail of the ladder on that
side. The four pairs of a row of the table are distinct and none of them is $\{w,y\}$. So the path
of $\Theta$ that we obtain has the form $(U,w,V)$ with the required properties. \emph{End of
Case~1.}

\case{2} \textit{The vertex $e$ is not in the cube.} Then the value of $c_1$ or the value of $c_2$
at $e$ is not a value in $Q$. The statement is the same for both coordinates, so we may assume that
this holds for $c_1$. Let $p$ and $p+1$ be the values of $c_1$ in $Q$, and let $g$ be the value of
$c_1$ at $e$. Reversing the order of the values of $c_1$ if necessary, we may assume that $g<p$. For
$0\le i\le p-1$, let $\Lambda_i$ be the set of vertices of $\Theta$ with $c_1=i$. It induces a ladder
with $b$ columns, one for each value of $c_2$, whose rungs join front and rear vertices.

We build a Hamiltonian path of the set of vertices with $c_1\le p-1$ as follows. It starts at $e$.
For $i=g,\dots,p-2$ in turn, it runs through $\Lambda_i$ along the perimeter, from the vertex at
which it enters $\Lambda_i$ to a neighbour of this vertex on the perimeter, and then steps to the
neighbour of that vertex in $\Lambda_{i+1}$. Let $c$ be the vertex at which it enters
$\Lambda_{p-1}$, with $c=e$ if $g=p-1$. Each ladder has an even number of vertices, so $c$ is in the
colour class of $e$. At least one of the two values of $c_2$ in $Q$ is not the value at $c$. Let $f$
be the vertex of $\Lambda_{p-1}$ with this value of $c_2$ that is not in the colour class of $c$.
By Lemma~\ref{lem:ladderpath}, the path can run through $\Lambda_{p-1}$ from $c$ to $f$. Then we add
the sets $\Lambda_{g-1},\dots,\Lambda_0$ one at a time, each on a pair that is an edge of the
perimeter of the ladder next to it. Such a pair exists in $\Lambda_g$, because a Hamiltonian path of
a ladder with $b$ columns has $2b-1$ pairs and at most $b-2$ of them are not on the perimeter.

The neighbour $f'$ of $f$ with $c_1=p$ is in the cube, and it is in the colour class of $e$. The
vertices of $\Theta$ with $c_1\ge p$ induce a copy of $P_2\bx(P_{a-p}\bx P_b)$ with $a-p\ge2$ that
contains the cube. By Case~1, it has a Hamiltonian path with first vertex $f'$ of the form
$(U_1,w,V)$ with the required properties. We append it to the path built above. \emph{End of
Case~2.}
\end{proof}

\section{Protected paths when two sides have length three}\label{sub:tubesthree}
In this appendix we prove Proposition~\ref{prop:tubes}(ii). We construct $2^h$ Hamiltonian paths in
which the centre of the last layer keeps its two edges under all backbites. Each time we add two
layers there are two ways to do so, and backbites do not lead from one way to the other.

\para{Names.} Let $G_h=P_{2h}\bx P_3\bx P_3$ and $r=(0,1,1)$. For $1\le i\le h$, let $\Lambda_i$ be the set
of vertices in layers $2i-2$ and $2i-1$, and let $u_i=(2i-1,1,1)$, which is the centre of the second one
of these layers. We give names to the vertices of layer $2i-1$ as in the grid
\[
\begin{array}{ccc}
1&a&3\\ b&o&c\\ 2&d&4
\end{array}
\]
or in an image of this grid under a symmetry of the square. So there are eight ways to do this, and
$o=u_i$ in each. For a vertex $v$ of layer $2i-1$, let $v'$ be its neighbour in layer $2i-2$. Let
\[
 \begin{aligned}
 U&=(b,1,1',a',3',3,a,o,d,2,2',d',4',4,c),\\
 V&=(b,2,2',d',4',4,d,o,a,1,1',a',3',3,c).
 \end{aligned}
\]
Both are paths from $b$ to $c$ in $G_h$ that contain every vertex of $\Lambda_i$ except $b'$, $c'$ and
$o'$. The symmetry of the grid that exchanges the first and the last row exchanges $U$ and $V$. The
symmetry that exchanges the first and the last column maps $U$ to $\rev V$ and $V$ to $\rev U$.

\begin{figure}[ht]
\centering
\begin{tikzpicture}[x=1cm,y=1cm]
\draw[gedge] (0,-0)--(1.15,-0);
\draw[gedge] (0,-0)--(0,-1.15);
\draw[gedge] (1.15,-0)--(1.15,-1.15);
\draw[gedge] (2.3,-0)--(1.15,-0);
\draw[gedge] (2.3,-0)--(2.3,-1.15);
\draw[gedge] (0,-1.15)--(1.15,-1.15);
\draw[gedge] (2.3,-1.15)--(1.15,-1.15);
\draw[gedge] (0,-2.3)--(0,-1.15);
\draw[gedge] (0,-2.3)--(1.15,-2.3);
\draw[gedge] (1.15,-2.3)--(1.15,-1.15);
\draw[gedge] (2.3,-2.3)--(2.3,-1.15);
\draw[gedge] (2.3,-2.3)--(1.15,-2.3);
\draw[gedge] (3.6,-0)--(4.75,-0);
\draw[gedge] (3.6,-0)--(3.6,-1.15);
\draw[gedge] (4.75,-0)--(4.75,-1.15);
\draw[gedge] (5.9,-0)--(4.75,-0);
\draw[gedge] (5.9,-0)--(5.9,-1.15);
\draw[gedge] (3.6,-1.15)--(4.75,-1.15);
\draw[gedge] (5.9,-1.15)--(4.75,-1.15);
\draw[gedge] (3.6,-2.3)--(3.6,-1.15);
\draw[gedge] (3.6,-2.3)--(4.75,-2.3);
\draw[gedge] (4.75,-2.3)--(4.75,-1.15);
\draw[gedge] (5.9,-2.3)--(5.9,-1.15);
\draw[gedge] (5.9,-2.3)--(4.75,-2.3);
\draw[hp] (1.15,-1.15)--(0,-1.15);
\draw[gray,line width=1pt] (0,-1.15)--(0.2,-0.88); \node[font=\tiny] at (0.3,-0.77) {1};
\draw[gray,line width=1pt] (3.6,-1.15)--(3.8,-0.88); \node[font=\tiny] at (3.9,-0.77) {1};
\draw[hp] (3.6,-1.15)--(3.6,-0);
\draw[gray,line width=1pt] (3.6,-0)--(3.8,0.27); \node[font=\tiny] at (3.9,0.38) {2};
\draw[gray,line width=1pt] (0,-0)--(0.2,0.27); \node[font=\tiny] at (0.3,0.38) {2};
\draw[hp] (0,-0)--(1.15,-0);
\draw[hp] (1.15,-0)--(2.3,-0);
\draw[gray,line width=1pt] (2.3,-0)--(2.5,0.27); \node[font=\tiny] at (2.6,0.38) {3};
\draw[gray,line width=1pt] (5.9,-0)--(6.1,0.27); \node[font=\tiny] at (6.2,0.38) {3};
\draw[hp] (5.9,-0)--(4.75,-0);
\draw[hp] (4.75,-0)--(4.75,-1.15);
\draw[hp] (4.75,-1.15)--(4.75,-2.3);
\draw[hp] (4.75,-2.3)--(3.6,-2.3);
\draw[gray,line width=1pt] (3.6,-2.3)--(3.8,-2.03); \node[font=\tiny] at (3.9,-1.92) {4};
\draw[gray,line width=1pt] (0,-2.3)--(0.2,-2.03); \node[font=\tiny] at (0.3,-1.92) {4};
\draw[hp] (0,-2.3)--(1.15,-2.3);
\draw[hp] (1.15,-2.3)--(2.3,-2.3);
\draw[gray,line width=1pt] (2.3,-2.3)--(2.5,-2.03); \node[font=\tiny] at (2.6,-1.92) {5};
\draw[gray,line width=1pt] (5.9,-2.3)--(6.1,-2.03); \node[font=\tiny] at (6.2,-1.92) {5};
\draw[hp] (5.9,-2.3)--(5.9,-1.15);
\draw[gray,line width=1pt] (5.9,-1.15)--(6.1,-0.88); \node[font=\tiny] at (6.2,-0.77) {6};
\draw[gray,line width=1pt] (2.3,-1.15)--(2.5,-0.88); \node[font=\tiny] at (2.6,-0.77) {6};
\node[wvtx] at (1.15,-1.15) {};
\node[lab] at (0.91,-1.39) {$r$};
\node[vtx] at (0,-1.15) {};
\node[lab] at (-0.24,-1.39) {$b'$};
\node[wvtx] at (3.6,-1.15) {};
\node[lab] at (3.36,-1.39) {$b$};
\node[vtx] at (3.6,-0) {};
\node[lab] at (3.36,-0.24) {$1$};
\node[wvtx] at (0,-0) {};
\node[lab] at (-0.24,-0.24) {$1'$};
\node[vtx] at (1.15,-0) {};
\node[lab] at (0.91,-0.24) {$a'$};
\node[wvtx] at (2.3,-0) {};
\node[lab] at (2.06,-0.24) {$3'$};
\node[vtx] at (5.9,-0) {};
\node[lab] at (5.66,-0.24) {$3$};
\node[wvtx] at (4.75,-0) {};
\node[lab] at (4.51,-0.24) {$a$};
\node[vtx] at (4.75,-1.15) {};
\node[lab] at (4.51,-1.39) {$o$};
\node[wvtx] at (4.75,-2.3) {};
\node[lab] at (4.51,-2.54) {$d$};
\node[vtx] at (3.6,-2.3) {};
\node[lab] at (3.36,-2.54) {$2$};
\node[wvtx] at (0,-2.3) {};
\node[lab] at (-0.24,-2.54) {$2'$};
\node[vtx] at (1.15,-2.3) {};
\node[lab] at (0.91,-2.54) {$d'$};
\node[wvtx] at (2.3,-2.3) {};
\node[lab] at (2.06,-2.54) {$4'$};
\node[vtx] at (5.9,-2.3) {};
\node[lab] at (5.66,-2.54) {$4$};
\node[wvtx] at (5.9,-1.15) {};
\node[lab] at (5.66,-1.39) {$c$};
\node[vtx] at (2.3,-1.15) {};
\node[lab] at (2.06,-1.39) {$c'$};
\node[draw=black,circle,line width=0.5pt,inner sep=2.8pt] at (1.15,-1.15) {}; \node[draw=black,circle,line width=0.5pt,inner sep=2.8pt] at (2.3,-1.15) {};
\node[lab] at (1.15,-3.05) {layer $0$};
\node[lab] at (4.75,-3.05) {layer $1$};
\node[wvtx] at (7.6,-0.45) {}; \node[lab] at (7.6,-0.81) {$p$};
\draw[hp] (7.6,-0.45)--(8.35,-0.45);
\draw[fill=gray!18,line width=0.5pt] (8.35,-0.69) rectangle (9.85,-0.21); \node[lab] at (9.1,-0.45) {$b',U,c'$};
\draw[hp] (9.85,-0.45)--(10.4,-0.45);
\node[wvtx] at (10.4,-0.45) {}; \node[lab] at (10.4,-0.81) {$o'$};
\draw[hp] (10.4,-0.45)--(11.15,-0.45);
\node[vtx] at (11.15,-0.45) {}; \node[lab] at (11.15,-0.81) {$u_{h-1}$};
\draw[hp] (11.15,-0.45)--(11.9,-0.45);
\node[wvtx] at (11.9,-0.45) {}; \node[lab] at (11.9,-0.81) {$q$};
\node[lab] at (9.5,0.1) {(Xa)};
\node[wvtx] at (7.6,-2.05) {}; \node[lab] at (7.6,-2.41) {$p$};
\draw[hp] (7.6,-2.05)--(8.35,-2.05);
\node[vtx] at (8.35,-2.05) {}; \node[lab] at (8.35,-2.41) {$u_{h-1}$};
\draw[hp] (8.35,-2.05)--(9.1,-2.05);
\node[wvtx] at (9.1,-2.05) {}; \node[lab] at (9.1,-2.41) {$o'$};
\draw[hp] (9.1,-2.05)--(9.85,-2.05);
\draw[fill=gray!18,line width=0.5pt] (9.85,-2.29) rectangle (11.35,-1.81); \node[lab] at (10.6,-2.05) {$b',U,c'$};
\draw[hp] (11.35,-2.05)--(11.9,-2.05);
\node[wvtx] at (11.9,-2.05) {}; \node[lab] at (11.9,-2.41) {$q$};
\node[lab] at (9.5,-1.5) {(Xb)};
\end{tikzpicture}
\caption{Left: the path $(r,b',U,c')$ of $G_1$. Layer $0$ is drawn on the left and layer $1$ on the right. The
short grey strokes with the same number are the two halves of an edge between the layers. Right: the two
ways (Xa) and (Xb) to put $\Lambda_h$ between $p$ and $q$, drawn schematically. The box stands for
$(b',U,c')$.}\label{fig:protected}
\end{figure}
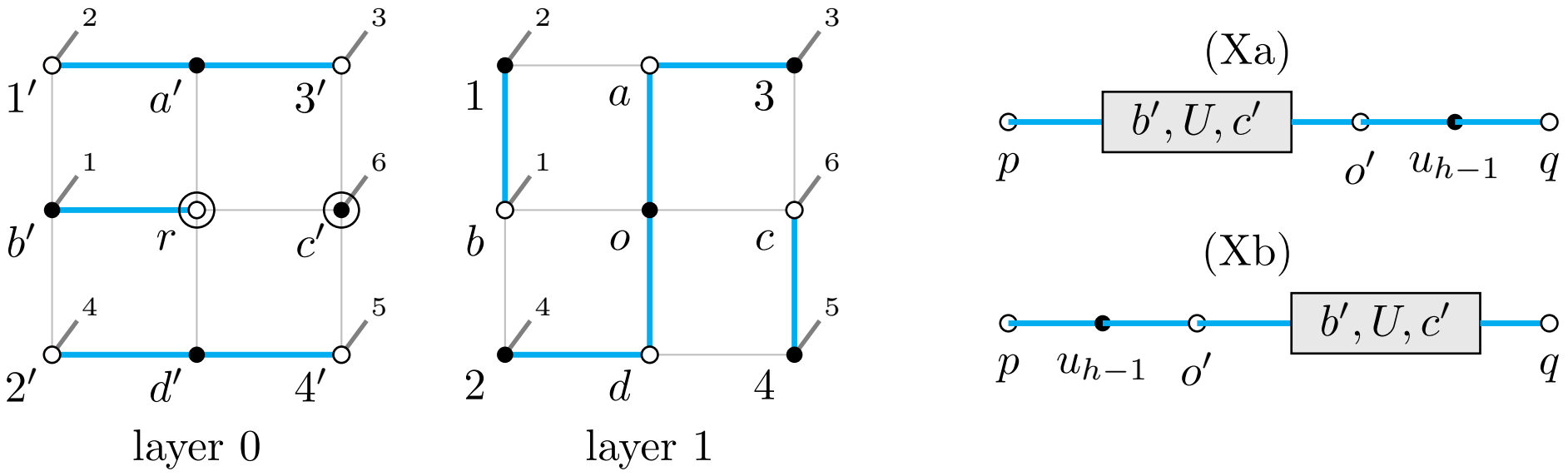

\para{The construction.} For $h=1$ we choose names in layer~$1$ and take the path $(r,b',U,c')$, where
$r=o'$. See Figure~\ref{fig:protected}. Let $h\ge2$, and let $H^-$ be a Hamiltonian path of $G_{h-1}$ with
first vertex $r$ in which $u_{h-1}$ is between two opposite neighbours $p$ and $q$ of $u_{h-1}$ in layer
$2h-3$. We choose the names in layer $2h-1$ so that $b'$ is adjacent to $p$ and $c'$ is adjacent to $q$. We
read the part of $H^-$ with the vertices $p$, $u_{h-1}$, $q$ from $p$ to $q$, and we replace it by one of
\begin{enumerate}[label=\textup{(X\alph*)},itemsep=1pt,topsep=3pt]
\item $(p,b',U,c',o',u_{h-1},q)$,
\item $(p,u_{h-1},o',b',U,c',q)$.
\end{enumerate}
The result is a Hamiltonian path of $G_h$ with first vertex $r$.

\para{Protected paths.} Let $H$ be a Hamiltonian path of $G_h$ with first vertex $r$, and let $p$ and $q$
be two opposite neighbours of $u_h$ in layer $2h-1$. We say that $H$ is \emph{protected with $p$ and $q$}
if every Hamiltonian path $K$ that is reachable from $H$ has the following two properties.
\begin{enumerate}[label=\textup{(Q\arabic*)},itemsep=1pt,topsep=3pt]
\item The vertices $p$, $u_h$ and $q$ are consecutive in $K$, in this order or in the reverse order.
\item If the last vertex of $K$ is in layer $2h-1$, then it is a corner of this layer, and it is adjacent
to the one of $p$ and $q$ that comes later in $K$.
\end{enumerate}

\begin{lemma}[Preserving the choices at the centres]\label{lem:protected}
The following two statements hold.
\begin{enumerate}[label=(\roman*),itemsep=1pt,topsep=3pt]
\item The path $(r,b',U,c')$ of $G_1$ is protected with $a$ and $d$. The first edge of every Hamiltonian
path that is reachable from it is $\{r,b'\}$ or $\{r,c'\}$.
\item Let $h\ge2$, let $H^-$ be a Hamiltonian path of $G_{h-1}$ that is protected with $p$ and $q$, and
let $H$ be the result of \textup{(Xa)} or of \textup{(Xb)} on $H^-$. Then $H$ is protected with $a$ and
$d$. For every Hamiltonian path $K$ that is reachable from $H$ there is a Hamiltonian path $K^-$ that is
reachable from $H^-$ such that every edge of $K^-$ other than $\{p,u_{h-1}\}$ and $\{u_{h-1},q\}$ is an
edge of $K$. The edges of $K$ at $u_{h-1}$ are those of $H$.
\end{enumerate}
\end{lemma}

\begin{proof}
We prove both statements together. The vertices in the colour class of $r$ are white and the others are
black, so the last vertex of every path is black. The vertices $u_1,\dots,u_h$ are black. Let $\mathcal H$
be the following set of Hamiltonian paths of $G_h$ with first vertex $r$. For $h=1$ it consists of
$(r,b',W,c')$ and $(r,c',\rev W,b')$ for $W\in\{U,V\}$. For $h\ge2$ it consists of all paths that are
obtained from a Hamiltonian path $K^-$ reachable from $H^-$ by the replacement that leads from $H^-$ to
$H$, with $U$ or with $V$ in place of $U$. Then $H\in\mathcal H$.

We show that every path that is reachable from $H$ is in $\mathcal H$ or is one of the paths in rows $2$ to
$6$ of Table~\ref{tab:local}, up to a change of the names. Let $K\in\mathcal H$, and let $\bb(z,y)$ be a
backbite on $K$ that changes $K$.

\case{1} \textit{The vertex $y$ is not in $\Lambda_h$, or $y=r$.} If $h=1$, then $y=r$ and the result is in
$\mathcal H$. Let $h\ge2$, and let $K$ be obtained from $K^-$. By \textup{(Q2)} for $H^-$, the last vertex
of $K^-$ is not $p$, $q$ or $u_{h-1}$, so it is $z$. By the names we may assume that $p$ comes before $q$ in
$K^-$. The vertex $y$ is white, so $y\ne u_{h-1}$. We have that $y\ne p$. Otherwise the backbite $\bb(z,p)$
on $K^-$ has a result with last vertex $u_{h-1}$, which contradicts \textup{(Q2)} for $H^-$. So $y$ is
followed by the same vertex in $K$ and in $K^-$. So $\bb(z,y)$ is a backbite on $K^-$. It reverses all or
nothing of the part of $K$ that was put in place of $p$, $u_{h-1}$, $q$. So the result is in $\mathcal H$.
\emph{End of Case~1.}

\case{2} \textit{The vertex $y$ is in $\Lambda_h$ and $y\ne r$.} The symmetry that exchanges the first and the
last column of the grid exchanges $b'$ and $c'$, and we exchange $p$ and $q$ with it. So we may assume that
$c'$ comes after $b'$ in $K$. If $h=1$, then $z=c'$, and $y$ is $3'$ or $4'$. Let $h\ge2$. Then $z$ is the last vertex
of $K^-$ and is adjacent to $y$, so $z$ is in layer $2h-3$. By \textup{(Q2)} for $H^-$, it is a corner of
this layer and is adjacent to $q$, which comes after $p$ in $K^-$. So $y$ is adjacent to $c'$, and it is
$3'$ or $4'$. By the symmetry that exchanges the first and the last row of the grid, we may assume that
$y=3'$. So $K=(K_0,W,E)$ with $W\in\{U,V\}$, where $K_0$ has last vertex $b'$, and $E$ has first vertex $c'$
and last vertex $z$. These are the paths in rows $1$ and $7$ of the table. For $W=U$, the backbite at $3'$
leads from row~$1$ to row~$2$. For $W=V$, it leads from row~$7$ to row~$6$.

In rows $2$ to $6$ the last vertex is a corner of the last layer of $G_h$, so it has three neighbours. One
of them is the vertex before it. So exactly two backbites change the path. One of them leads to the row
above and the other one to the row below, as the table shows. So all paths that we meet before we return to
$\mathcal H$ are in rows $2$ to $6$. \emph{End of Case~2.}

It remains to read the statements from the paths in $\mathcal H$ and in the table. In $U$, in $V$ and in
every row of the table, the vertices $a$, $o$, $d$ are consecutive. The last vertex of a path of
$\mathcal H$ is not in the last layer of $G_h$. In rows $2$ to $6$, the last vertices are $3$, $4$, $2$, $1$,
$3$, and the later one of $a$ and $d$ is $a$, $d$, $d$, $a$, $a$. These are adjacent in each case. So $H$ is
protected with $a$ and $d$. In all rows the part $K_0$ is the same, and $E$ occurs in one of the two
directions. For $h=1$ this gives the statement on the first edge. For $h\ge2$, all edges of $K$ with no
vertex in $\Lambda_h$, and the edge $\{o',u_{h-1}\}$, are in $K_0$ and $E$. So every row has them, and the
last two statements of (ii) hold.
\end{proof}

\begin{table}[ht]
\centering
\[
\begin{array}{c|l|c|c}
\text{row}&\text{path}&\text{last vertex}&\text{next backbite at}\\\hline
1&K_0,\;b\,1\,1'a'3'\,3\,a\,o\,d\,2\,2'd'4'4\,c,\;E&z&3'\\
2&K_0,\;b\,1\,1'a'3',\;\rev E,\;c\,4\,4'd'2'2\,d\,o\,a\,3&3&c\\
3&K_0,\;b\,1\,1'a'3',\;\rev E,\;c\,3\,a\,o\,d\,2\,2'd'4'4&4&d\\
4&K_0,\;b\,1\,1'a'3',\;\rev E,\;c\,3\,a\,o\,d\,4\,4'd'2'2&2&b\\
5&K_0,\;b\,2\,2'd'4'4\,d\,o\,a\,3\,c,\;E,\;3'a'1'1&1&a\\
6&K_0,\;b\,2\,2'd'4'4\,d\,o\,a\,1\,1'a'3',\;\rev E,\;c\,3&3&3'\\
7&K_0,\;b\,2\,2'd'4'4\,d\,o\,a\,1\,1'a'3'3\,c,\;E&z&
\end{array}
\]
\caption{The backbites inside $\Lambda_h$. The last column gives the backbite that leads to the next row. The
backbites in the other direction are at $3'$, $a$, $b$, $d$, $c$ and $3'$, from row $7$ up to row
$1$.}\label{tab:local}
\end{table}

\begin{proof}[Proof of Proposition~\ref{prop:tubes}(ii)]
We construct paths as above. For the names in layer~$1$ we take one of two choices, in which $b$ and $c$
are $(1,1,0)$ and $(1,1,2)$, or $(1,0,1)$ and $(1,2,1)$. For each choice fix the remaining names in the first unit and the names in all later units in advance. Then we apply (Xa) or (Xb) once for each of
$\Lambda_2,\dots,\Lambda_h$, where in each step $p$ and $q$ are the vertices $a$ and $d$ of the step before.
This gives $2\cdot2^{h-1}=2^h$ Hamiltonian paths of $G_h$ with first vertex $r$. By
Lemma~\ref{lem:protected}, all of them are protected. Let $H$ and $H_1$ be two of them, and assume that $H_1$
is reachable from $H$.

By Lemma~\ref{lem:protected}(i), in the initial unit the first edge of any reachable
path joins $r$ to $b'$ or $c'$ in layer~$0$. Each application of part~(ii)
preserves this assertion, since neither of the two excepted edges meets $r$.
The two choices give disjoint sets of neighbours of $r$. So $H$ and $H_1$ have the
same names in layer~$1$. By the same lemma every reachable path has the same
edges at $u_i$ as $H$ for $1\le i\le h-1$. If any later choice differs, let $i$
be the least index for which $H$ and $H_1$ were made with different choices for
$\Lambda_{i+1}$. Before this step the two paths are the same, with the same vertices $p$ and $q$. After it,
the edges at $u_i$ lead to $q$ and to the neighbour of $u_i$ in $\Lambda_{i+1}$ in the case of (Xa), and to
$p$ and this neighbour in the case of (Xb). Later steps do not change them. This is a contradiction. So
there is no such $i$, and $H=H_1$.

There remains one more path. In each set $\Lambda_i$ it passes through the vertices
\[
 (o',b',1',a',3',c',4',d',2',2,d,4,c,3,a,1,b,o)
\]
in this order. The vertices $o$ of $\Lambda_i$ and $o'$ of
$\Lambda_{i+1}$ are adjacent, so this is a Hamiltonian path of $G_h$ with first vertex $r$ and last vertex
$u_h$. The vertex $u_h$ is not a corner. By \textup{(Q2)}, this path is not reachable from any of the
protected paths.
\end{proof}

\section{Proofs of the three move estimates}\label{app:count}
In this appendix we prove Theorems~\ref{thm:twocount}, \ref{thm:stackcount} and~\ref{thm:basecount}. We say that a
list has a cut within $n$ moves if at most $n$ moves are needed up to and including the first one that cuts a
marked pair. A list is reachable from another within $n$ moves if there is a sequence as in
Section~\ref{sec:defs} with at most $n$ moves.

\para{Divisions.} A \emph{division} of a box $G$ into \emph{pieces} $T_1,\dots,T_k$ is one of the
following.
\begin{enumerate}[label=\textup{(D\arabic*)},itemsep=1pt,topsep=3pt]
\item $G=\B tq$ with $q\ge3$, and $T_1,\dots,T_k$ are sets of consecutive rows of $G$, in the order
of the rows, each with at least four rows. We call the pieces \emph{strips}.
\item $G=P_{2h}\bx P_m\bx P_n$ with $m,n\ge3$ and $\max(m,n)\ge4$.
The pieces are sets of consecutive layers, in the order of the layers, each
with an even number of layers. We call the pieces \emph{slabs}.
\end{enumerate}
The two \emph{faces} of a piece are its first and last rows for a strip,
and its first and last layers for a slab. They are disjoint. On the face
towards a neighbouring piece, each vertex has exactly one neighbour in
that piece and at most one neighbour in its own piece outside the face.

We use \textup{(P1$'$)} of Section~\ref{sec:stack} for both kinds of pieces,
with these faces. An excursion from a piece starts and ends at the same face, since the piece separates its two
sides. We say that \textup{(P1$'$)} costs at most $E$ moves if a cut can always
be made within $E$ moves for the lists in its statement.
If a piece has \Pone{} with cost at most $E$, then it has \textup{(P1$'$)} with cost at most $E$.

\begin{proposition}[Chains of pieces]\label{prop:chain}
There is a constant $c$ such that the following holds. Let $G$ be a box with $N$
vertices and a division into $k$ pieces. Let $E,\Gamma\ge1$ be integers.
Assume that each piece has \textup{(P1$'$)} with cost at most $E$, and that
each piece and each union of two consecutive pieces has \Ptwo{} with cost at
most $\Gamma$. Then $G$ has \Ptwo{} and $\mathsf d(G)\le c(NE+k\Gamma)$.
\end{proposition}

For an integer $q\ge3$ let $\eta=4$ if $q\ge4$ and $\eta=6$ if $q=3$. The boxes $\B jq$ with
$j\ge\eta$ have \Pone{} and \Ptwo{} by Theorems~\ref{thm:two} and~\ref{thm:three}. Let $M(q)$ be the
largest of the numbers $1$, $\mathsf e(\B jq)$ and $\mathsf d(\B jq)$ for $\eta\le j\le4\eta-2$.

\begin{proposition}[Long boxes]\label{prop:erase}
There is a constant $c$ such that $\mathsf e(\B tq)\le c\,tq\,M(q)$ and
$\mathsf d(\B tq)\le c\,tq\,M(q)$ for all integers $q\ge3$ and $t\ge\eta$.
\end{proposition}

\begin{proof}[Proof of Theorem~\ref{thm:twocount}]
Let $c$ be the constant of Proposition~\ref{prop:erase}, and let $M_0$ be the largest of the numbers
$M(q)$ with $3\le q\le14$. First we show that $M(q)\le c'q$ for all $q\ge3$, where
$c'=\max(M_0,14\,cM_0)$. This holds for $q\le14$. Let $q\ge15$ and $4\le j\le14$. The box $\B jq$ is
isomorphic to $\B qj$. By Proposition~\ref{prop:erase} for $\B qj$, its two costs are at most
$c\,qj\,M(j)\le14\,cM_0\,q$. This shows the claim. Now let $\{t,q\}$ be an allowed pair. We may
assume that $q\le t$, and then $t\ge\eta$. By Proposition~\ref{prop:erase}, the two costs of $\B tq$
are at most $cc'\,tq^2$.
\end{proof}

\begin{lemma}[Two slabs]\label{lem:twoslabs}
Let $G$ have a division into two slabs with $s$ vertices in each face.
Assume that each slab has \textup{(P1$'$)} with cost at most $\varepsilon$
and \Ptwo{} with cost at most $\delta$, where $\varepsilon,\delta\ge1$.
Then $G$ has \Ptwo{} and $\mathsf d(G)\le c\,s(\varepsilon+\delta)$
for an absolute constant $c$.
\end{lemma}

\begin{proof}[Proof of Theorem~\ref{thm:stackcount}]
Let $s=mn$ and $a=\min(m,n)$. For $h=1$ the first estimate is Theorem~\ref{thm:twocount}. Let $h\ge2$, and
consider the division of $G=P_{2h}\bx P_m\bx P_n$ into $h$ slabs of two layers each. Each induces a copy of
$\B mn$, whose costs are at most $c_1sa$ by Theorem~\ref{thm:twocount}. The union of two
consecutive slabs induces a copy of $P_4\bx P_m\bx P_n$, which has \Ptwo{} by
Lemma~\ref{lem:stack} and has cost at most $c_2s^2a$ by Lemma~\ref{lem:twoslabs}. We apply
Proposition~\ref{prop:chain} with $E=c_1sa$, $\Gamma=\max(c_1,c_2)\,s^2a$, $k=h$ and $N=2hs$. So
$\mathsf d(G)$ is at most a constant times $hs\cdot sa+h\,s^2a$.

For the second estimate we divide $\Sigma_h$ into $k$ slabs as in Section~\ref{app:threefive}. Each of them is a
copy of $\Sigma_2$ or $\Sigma_3$. By Proposition~\ref{prop:foursix}, both have \textup{(P1$'$)} and \Ptwo, so an
absolute constant $E$ bounds the costs of \textup{(P1$'$)}. The union of two consecutive slabs has \Ptwo{} by
Lemma~\ref{lem:join}. There are only four ordered pairs of slabs, so an absolute constant $\Gamma$ bounds the
costs of \Ptwo{} for a slab and for the union of two consecutive slabs. By Proposition~\ref{prop:chain}, at most
$c(30hE+k\Gamma)$ moves are needed, and $k\le h/2$.
\end{proof}

It remains to prove Propositions~\ref{prop:chain} and~\ref{prop:erase},
Lemma~\ref{lem:twoslabs} and Theorem~\ref{thm:basecount}.
We begin by counting the moves of Lemma~\ref{lem:follow}.

\subsection{The cost of following a move}\label{sub:countfollow}
We return to the setting of Section~\ref{sec:attach}. So $G$ is a bipartite graph whose vertex set
is partitioned into $A$ and $T$, and \textup{(J1)}, \textup{(J2)} and \textup{(J3)} hold for a
vertex $x$ of $A$ and a set $\mathcal W$.

\begin{lemma}[Following a move, counted]\label{lem:followcount}
Let $\omega$ be an integer such that any two paths of $\mathcal W$ are reachable from one another
by at most $\omega$ moves whose results are all in $\mathcal W$. Let $\kappa$, $\lambda$ and $\kappa_1$ be as in Lemma~\ref{lem:follow}.
\begin{enumerate}[label=(\roman*),itemsep=1pt,topsep=3pt]
\item Assume that $T$ is inserted in $\lambda$. Then the backbite of the move on $\kappa$ is a move
on $\lambda$. In case (i) of Lemma~\ref{lem:follow} its result is $\kappa_1$ with $T$ attached at
$x$, and in case (ii) it cuts a marked pair.
\item Assume that $T$ is appended in $\lambda$. In case (i) of Lemma~\ref{lem:follow}, a list that
is $\kappa_1$ with $T$ attached at $x$ is reachable from $\lambda$ within $\omega+2$ moves, and in
case (ii) the list $\lambda$ has a cut within $\omega+2$ moves. Each of these moves is a backbite
$\bb(z^\circ,y^\circ)$ such that $z^\circ$ is $x$ or the last vertex of a path of $\mathcal W$.
\end{enumerate}
\end{lemma}

\begin{proof}
Statement (i) is Case~1 of the proof of Lemma~\ref{lem:follow}. In Case~2 of that proof, at most
$\omega$ moves in $G[T]$ lead to the path $W_1$. All paths on the way are in $\mathcal W$. Then the proof
makes the backbite $\bb(y',y)$, or the backbite $\bb(p',p)$ followed by the backbite $\bb(x,y)$.
\end{proof}

\subsection{Attaching a chain at bounded cost}\label{sub:arms}
Let $G$ be a box with a division. For a piece $T$ and one of its two faces, which we call the
\emph{front}, we call the other face the \emph{rear}. If $T$ is the first or the last piece, its
rear is the row or the layer of $T$ that is farthest from the front.

\begin{lemma}[One piece]\label{lem:piece}
Let $T$ be a piece with a front, and let $r$ be a vertex of the front. Then $G[T]$ has a
Hamiltonian path $W$ with first vertex $r$ whose last vertex $u$ is in the front, such that for
every neighbour $d$ of $r$ in the front other than $u$ there is a vertex $y$ of the front for which
$\bb(u,y)$ is a backbite on $W$ that cuts the pair $\{y,d\}$.
\end{lemma}

For each piece $T$ with a front and each vertex $r$ of the front we fix such a path $W$, and we
write $\mathcal W(T,r)$ for the set that consists of $W$ and of the results of the backbites of the
lemma. So for every neighbour $d$ of $r$ in the front, some path of $\mathcal W(T,r)$ has last
vertex $d$. Any two paths of $\mathcal W(T,r)$ are reachable from one another within two moves, by way of
$W$, and all of them have the same pairs with at least one vertex outside the front.

\begin{figure}[ht]
\centering
\begin{tikzpicture}[x=1.7cm,y=1.05cm]
  \draw[gedge] (0.00,0.00)--(1.00,0.00);
  \draw[gedge] (0.00,0.00)--(0.00,-1.20);
  \draw[gedge] (0.00,0.00)--(0.50,0.45);
  \draw[gedge] (1.00,0.00)--(2.00,0.00);
  \draw[gedge] (1.00,0.00)--(1.00,-1.20);
  \draw[gedge] (1.00,0.00)--(1.50,0.45);
  \draw[gedge] (2.00,0.00)--(3.00,0.00);
  \draw[gedge] (2.00,0.00)--(2.00,-1.20);
  \draw[gedge] (2.00,0.00)--(2.50,0.45);
  \draw[gedge] (3.00,0.00)--(3.00,-1.20);
  \draw[gedge] (3.00,0.00)--(3.50,0.45);
  \draw[gedge] (0.00,-1.20)--(1.00,-1.20);
  \draw[gedge] (0.00,-1.20)--(0.00,-2.40);
  \draw[gedge] (0.00,-1.20)--(0.50,-0.75);
  \draw[gedge] (1.00,-1.20)--(2.00,-1.20);
  \draw[gedge] (1.00,-1.20)--(1.00,-2.40);
  \draw[gedge] (1.00,-1.20)--(1.50,-0.75);
  \draw[gedge] (2.00,-1.20)--(3.00,-1.20);
  \draw[gedge] (2.00,-1.20)--(2.00,-2.40);
  \draw[gedge] (2.00,-1.20)--(2.50,-0.75);
  \draw[gedge] (3.00,-1.20)--(3.00,-2.40);
  \draw[gedge] (3.00,-1.20)--(3.50,-0.75);
  \draw[gedge] (0.00,-2.40)--(1.00,-2.40);
  \draw[gedge] (0.00,-2.40)--(0.50,-1.95);
  \draw[gedge] (1.00,-2.40)--(2.00,-2.40);
  \draw[gedge] (1.00,-2.40)--(1.50,-1.95);
  \draw[gedge] (2.00,-2.40)--(3.00,-2.40);
  \draw[gedge] (2.00,-2.40)--(2.50,-1.95);
  \draw[gedge] (3.00,-2.40)--(3.50,-1.95);
  \draw[gedge] (0.50,0.45)--(1.50,0.45);
  \draw[gedge] (0.50,0.45)--(0.50,-0.75);
  \draw[gedge] (1.50,0.45)--(2.50,0.45);
  \draw[gedge] (1.50,0.45)--(1.50,-0.75);
  \draw[gedge] (2.50,0.45)--(3.50,0.45);
  \draw[gedge] (2.50,0.45)--(2.50,-0.75);
  \draw[gedge] (3.50,0.45)--(3.50,-0.75);
  \draw[gedge] (0.50,-0.75)--(1.50,-0.75);
  \draw[gedge] (0.50,-0.75)--(0.50,-1.95);
  \draw[gedge] (1.50,-0.75)--(2.50,-0.75);
  \draw[gedge] (1.50,-0.75)--(1.50,-1.95);
  \draw[gedge] (2.50,-0.75)--(3.50,-0.75);
  \draw[gedge] (2.50,-0.75)--(2.50,-1.95);
  \draw[gedge] (3.50,-0.75)--(3.50,-1.95);
  \draw[gedge] (0.50,-1.95)--(1.50,-1.95);
  \draw[gedge] (1.50,-1.95)--(2.50,-1.95);
  \draw[gedge] (2.50,-1.95)--(3.50,-1.95);
  \draw[hp] (0.00,0.00)--(0.00,-1.20)--(0.00,-2.40)--(0.50,-1.95)--(1.50,-1.95)--(2.50,-1.95)--(3.50,-1.95)--(3.50,-0.75)--(3.50,0.45)--(2.50,0.45)--(1.50,0.45)--(1.00,0.00)--(1.00,-1.20)--(1.00,-2.40)--(2.00,-2.40)--(3.00,-2.40)--(3.00,-1.20)--(3.00,0.00)--(2.00,0.00)--(2.00,-1.20)--(2.50,-0.75)--(1.50,-0.75)--(0.50,-0.75)--(0.50,0.45)--cycle;
  \node[vtx] at (0.00,0.00) {};
  \node[lab,below left=-1pt] at (0.00,0.00) {$\mathtt{a}$};
  \node[vtx] at (1.00,0.00) {};
  \node[lab,below left=-1pt] at (1.00,0.00) {$\mathtt{b}$};
  \node[vtx] at (2.00,0.00) {};
  \node[lab,below left=-1pt] at (2.00,0.00) {$\mathtt{c}$};
  \node[vtx] at (3.00,0.00) {};
  \node[lab,below left=-1pt] at (3.00,0.00) {$\mathtt{d}$};
  \node[vtx] at (0.00,-1.20) {};
  \node[lab,below left=-1pt] at (0.00,-1.20) {$\mathtt{e}$};
  \node[vtx] at (1.00,-1.20) {};
  \node[lab,below left=-1pt] at (1.00,-1.20) {$\mathtt{f}$};
  \node[vtx] at (2.00,-1.20) {};
  \node[lab,below left=-1pt] at (2.00,-1.20) {$\mathtt{g}$};
  \node[vtx] at (3.00,-1.20) {};
  \node[lab,below left=-1pt] at (3.00,-1.20) {$\mathtt{h}$};
  \node[vtx] at (0.00,-2.40) {};
  \node[lab,below left=-1pt] at (0.00,-2.40) {$\mathtt{i}$};
  \node[vtx] at (1.00,-2.40) {};
  \node[lab,below left=-1pt] at (1.00,-2.40) {$\mathtt{j}$};
  \node[vtx] at (2.00,-2.40) {};
  \node[lab,below left=-1pt] at (2.00,-2.40) {$\mathtt{k}$};
  \node[vtx] at (3.00,-2.40) {};
  \node[lab,below left=-1pt] at (3.00,-2.40) {$\mathtt{l}$};
  \node[vtx] at (0.50,0.45) {};
  \node[lab,above right=-1pt] at (0.50,0.45) {$\mathtt{A}$};
  \node[vtx] at (1.50,0.45) {};
  \node[lab,above right=-1pt] at (1.50,0.45) {$\mathtt{B}$};
  \node[vtx] at (2.50,0.45) {};
  \node[lab,above right=-1pt] at (2.50,0.45) {$\mathtt{C}$};
  \node[vtx] at (3.50,0.45) {};
  \node[lab,above right=-1pt] at (3.50,0.45) {$\mathtt{D}$};
  \node[vtx] at (0.50,-0.75) {};
  \node[lab,above right=-1pt] at (0.50,-0.75) {$\mathtt{E}$};
  \node[vtx] at (1.50,-0.75) {};
  \node[lab,above right=-1pt] at (1.50,-0.75) {$\mathtt{F}$};
  \node[vtx] at (2.50,-0.75) {};
  \node[lab,above right=-1pt] at (2.50,-0.75) {$\mathtt{G}$};
  \node[vtx] at (3.50,-0.75) {};
  \node[lab,above right=-1pt] at (3.50,-0.75) {$\mathtt{H}$};
  \node[vtx] at (0.50,-1.95) {};
  \node[lab,above right=-1pt] at (0.50,-1.95) {$\mathtt{I}$};
  \node[vtx] at (1.50,-1.95) {};
  \node[lab,above right=-1pt] at (1.50,-1.95) {$\mathtt{J}$};
  \node[vtx] at (2.50,-1.95) {};
  \node[lab,above right=-1pt] at (2.50,-1.95) {$\mathtt{K}$};
  \node[vtx] at (3.50,-1.95) {};
  \node[lab,above right=-1pt] at (3.50,-1.95) {$\mathtt{L}$};
\end{tikzpicture}
\caption{The Hamiltonian cycle of the patch $\Pi$ in the proof of Lemma~\ref{lem:piece}. Layer~$0$,
with the letters $\mathtt a$ to $\mathtt l$, is drawn in front.}\label{fig:patch2}
\end{figure}
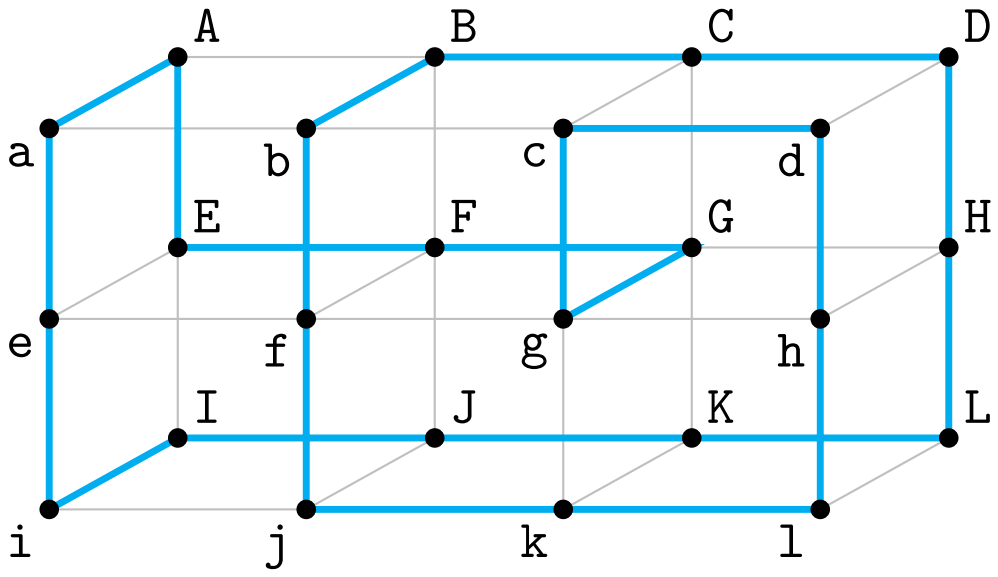

\begin{proof}
\emph{The patch.} Let $\Pi$ be the box $\B34$. We write its vertices $(0,y,z)$ as the letters
$\mathtt a$ to $\mathtt l$, in the order $\mathtt a=(0,0,0)$, $\mathtt b=(0,0,1)$, and so on, row
by row, and we write $(1,y,z)$ as the corresponding capital letter. The sequence
\[
 \mathtt{a\,e\,i\,I\,J\,K\,L\,H\,D\,C\,B\,b\,f\,j\,k\,l\,h\,d\,c\,g\,G\,F\,E\,A}
\]
is a Hamiltonian cycle of $\Pi$. See Figure~\ref{fig:patch2}. We consider two fronts of $\Pi$. The
\emph{slab front} is layer~$0$, and the \emph{strip front} is column~$3$. Let $r$ be a vertex of a
front with $y\in\{0,1\}$, and with $z\in\{0,1\}$ for the slab front. Let $u$ be the vertex obtained
from $r$ by exchanging the values $0$ and $1$ of $y$. In each of the eight cases, $\{r,u\}$ is an
edge of the cycle. Let $W_\Pi$ be the cycle without this edge, read from $r$ to $u$.
Table~\ref{tab:patch2} lists, for every neighbour $d$ of $r$ in the front other than $u$, a vertex
$y$ of the front such that $y$ is $r$ or is adjacent to $u$, and $y$ is followed by $d$ in
$W_\Pi$. So $\bb(u,y)$ is a backbite on $W_\Pi$ that cuts $\{y,d\}$.

\emph{Placing the patch.} We show that $T$ contains a copy of $\Pi$ in which the front of $\Pi$
lies in the front of $T$, the vertex $r$ is one of the vertices considered above, and all
neighbours of $r$ in the front of $T$ are in the copy. Let $T$ be a strip. Its front is a row of
$G$, and we take the four rows of $T$ nearest to the front as the columns $3,2,1,0$ of the copy and
three consecutive columns of $G$ as its rows. If $r$ is in the first or the last column of $G$, we
take the three columns at that end, in the order that makes $r$ a vertex with $y=0$. Otherwise we
take the column of $r$ and the two columns next to it, and $r$ is a vertex with $y=1$. Let $T$ be a
slab. Its front is a layer, which is a grid with $m$ rows and $n$ columns. By the map that
exchanges rows and columns we may assume that $m\ge3$ and $n\ge4$. In the two layers nearest the front, take three consecutive rows
and four consecutive columns as the rows and columns of the copy, in an order such that $r$ has
$y=0$ if it is in the first or last row and $y=1$ otherwise, and $z=0$ if it is in the first or
last column and $z=1$ otherwise. This is possible because $m\ge3$ and $n\ge4$.

\emph{From the patch to the piece.} For a strip we enlarge $\Pi$ to the whole strip.
For a slab we first enlarge it to the two layers nearest the front.
In each step the current box $\Pi'$ grows by a ladder $\Lambda$ whose vertices
are the neighbours outside $\Pi'$ of the vertices of a face $\Psi$ of $\Pi'$, where $\Psi$ is itself
a ladder that contains both layers. Assume that $\Pi'$ has a Hamiltonian path $W'$ from $r$ to $u$
with the property of the lemma. The face $\Psi$ has a corner $c_0$ that is not in the front. It is
not $r$ or $u$, it has three neighbours in $\Pi'$, and two of them are in $\Psi$. So $W'$ has an
edge $\{c_0,c_1\}$ in $\Psi$. We replace this edge by the path from $c_0$ to $c_1$ that runs
through their neighbours in $\Lambda$ and around the perimeter of $\Lambda$. This gives a
Hamiltonian path of the larger box from $r$ to $u$. The edge that was removed has a vertex outside
the front. The backbites of the lemma cut pairs inside the front, and each of them reverses a part
of the path that contains all of the new vertices or none. So the new path has the property of the
lemma.

For a thicker slab add the remaining units in order, as in the proof of
Lemma~\ref{lem:Apaths}. Each addition replaces a pair in the current rear
layer, leaving all the required pairs in the front intact.
\end{proof}

\begin{table}[ht]
\centering
\[
\begin{array}{l|c|c|l}
\text{front}&r&u&\text{neighbours $d$ of $r$ and vertices $y$ with $\bb(u,y)$ cutting $\{y,d\}$}\\\hline
\text{slab}&\mathtt{a}&\mathtt{e}&\mathtt{b}\text{ at }\mathtt{f}\\
\text{slab}&\mathtt{b}&\mathtt{f}&\mathtt{a}\text{ at }\mathtt{e},\ \mathtt{c}\text{ at }\mathtt{g}\\
\text{slab}&\mathtt{e}&\mathtt{a}&\mathtt{i}\text{ at }\mathtt{e},\ \mathtt{f}\text{ at }\mathtt{b}\\
\text{slab}&\mathtt{f}&\mathtt{b}&\mathtt{e}\text{ at }\mathtt{a},\ \mathtt{j}\text{ at }\mathtt{f},\ \mathtt{g}\text{ at }\mathtt{c}\\
\text{strip}&\mathtt{d}&\mathtt{h}&\mathtt{D}\text{ at }\mathtt{H}\\
\text{strip}&\mathtt{h}&\mathtt{d}&\mathtt{H}\text{ at }\mathtt{D},\ \mathtt{l}\text{ at }\mathtt{h}\\
\text{strip}&\mathtt{D}&\mathtt{H}&\mathtt{d}\text{ at }\mathtt{h}\\
\text{strip}&\mathtt{H}&\mathtt{D}&\mathtt{L}\text{ at }\mathtt{H},\ \mathtt{h}\text{ at }\mathtt{d}\\
\end{array}
\]
\caption{The backbites on the path $W_\Pi$ in the proof of
Lemma~\ref{lem:piece}.}\label{tab:patch2}
\end{table}

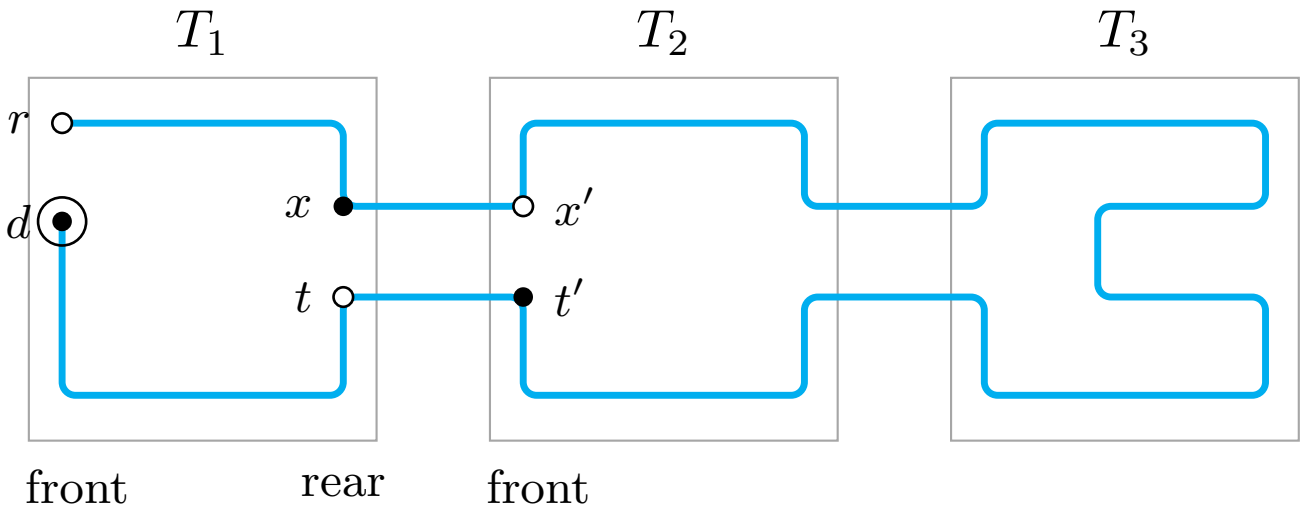
\begin{figure}[ht]
\centering
\begin{tikzpicture}[x=1cm,y=1cm]
\draw[gray!70] (0.00,0) rectangle (2.30,2.40);
\node[lab] at (1.15,2.70) {$T_1$};
\draw[gray!70] (3.05,0) rectangle (5.35,2.40);
\node[lab] at (4.20,2.70) {$T_2$};
\draw[gray!70] (6.10,0) rectangle (8.40,2.40);
\node[lab] at (7.25,2.70) {$T_3$};
\draw[hp,rounded corners=2.5pt] (0.22,2.10)--(2.08,2.10)--(2.08,1.55)--(3.27,1.55)--(3.27,2.10)--(5.13,2.10)--(5.13,1.55)--(6.32,1.55)--(6.32,2.10)--(8.18,2.10)--(8.18,1.55)--(7.07,1.55)--(7.07,0.95)--(8.18,0.95)--(8.18,0.30)--(6.32,0.30)--(6.32,0.95)--(5.13,0.95)--(5.13,0.30)--(3.27,0.30)--(3.27,0.95)--(2.08,0.95)--(2.08,0.30)--(0.22,0.30)--(0.22,1.45);
\node[wvtx] at (0.22,2.10) {};
\node[lab,left=2pt,font=\footnotesize] at (0.22,2.10) {$r$};
\node[vtx] at (0.22,1.45) {};
\node[lab,left=2pt,font=\footnotesize] at (0.22,1.45) {$d$};
\node[vtx] at (2.08,1.55) {};
\node[lab,left=2pt,font=\footnotesize] at (2.08,1.55) {$x$};
\node[wvtx] at (2.08,0.95) {};
\node[lab,left=2pt,font=\footnotesize] at (2.08,0.95) {$t$};
\node[wvtx] at (3.27,1.55) {};
\node[lab,right=2pt,font=\footnotesize] at (3.27,1.55) {$x'$};
\node[vtx] at (3.27,0.95) {};
\node[lab,right=2pt,font=\footnotesize] at (3.27,0.95) {$t'$};
\node[ring] at (0.22,1.45) {};
\node[lab,font=\footnotesize] at (0.32,-0.3) {front};
\node[lab,font=\footnotesize] at (2.08,-0.3) {rear};
\node[lab,font=\footnotesize] at (3.37,-0.3) {front};
\end{tikzpicture}
\caption{An arm on $(T_1,T_2,T_3)$ with first vertex $r$ and last vertex $d$, drawn schematically. The arm on $(T_2,T_3)$ with first vertex $x'$ and last vertex $t'$ is inserted between the consecutive vertices $x$ and $t$ of the rear of $T_1$. The words below the pieces mark the front and the rear of $T_1$ and the front of $T_2$. Vertices in the colour class of $r$ are hollow.}\label{fig:arm}
\end{figure}

\para{Arms.} Let $T_1,\dots,T_j$ be consecutive pieces, in this order or in the reverse order of
the division. For a single piece we specify which face is the front. When there is a piece
to which the arm is attached, the front faces that piece. For $j\ge2$ the front of $T_1$ is
its face away from $T_2$, and for $i\ge2$ the front of $T_i$ faces $T_{i-1}$. Let $r$ be a
vertex of the front of $T_1$. In this
subsection the vertices in the colour class of $r$ are white and the others are black. An
\emph{arm on $(T_1,\dots,T_j)$ with first vertex $r$} is a Hamiltonian path of the subgraph induced
by $T_1\cup\dots\cup T_j$ that is defined as follows. For $j=1$ it is a path of $\mathcal W(T_1,r)$.
For $j\ge2$, let $W'$ be a path of $\mathcal W(T_1,r)$, let $\{x,t\}$ be a pair of consecutive
vertices of $W'$ in the rear of $T_1$ with $x$ black, and let $x'$ and $t'$ be the neighbours of
$x$ and $t$ in $T_2$. Let $\mathcal A'$ be an arm on $(T_2,\dots,T_j)$ with first vertex $x'$ and
last vertex $t'$. Then $W'$ with $(x,t)$ replaced by $(x,\mathcal A',t)$, or with $(t,x)$ replaced
by $(t,\rev{\mathcal A'},x)$, is an arm. For $j=1$ put $\mathcal W(\mathcal A)=\mathcal W(T_1,r)$. For $j\ge2$ we write $\mathcal W(\mathcal A)$
for the set of the arms that are obtained from $\mathcal A$ by replacing $W'$ by another path of
$\mathcal W(T_1,r)$, with the same pair $\{x,t\}$ and the same $\mathcal A'$. See
Figure~\ref{fig:arm}.

\begin{lemma}[Arms]\label{lem:arms}
The following two statements hold.
\begin{enumerate}[label=(\roman*),itemsep=1pt,topsep=3pt]
\item For every neighbour $d$ of $r$ in the front of $T_1$ there is an arm on $(T_1,\dots,T_j)$
with first vertex $r$ and last vertex $d$.
\item Let $\mathcal A$ be an arm on $(T_1,\dots,T_j)$ with first vertex $r$. Then for every
neighbour $d$ of $r$ in the front of $T_1$ some arm of $\mathcal W(\mathcal A)$ has last vertex
$d$, and any two arms of $\mathcal W(\mathcal A)$ are reachable from one another by at most two moves
whose results are in $\mathcal W(\mathcal A)$.
\end{enumerate}
\end{lemma}

\begin{proof}
For $j=1$ both assertions follow from Lemma~\ref{lem:piece}. Let $j\ge2$. The paths of $\mathcal W(T_1,r)$ have the same pairs in the rear of $T_1$. Let $c_0$ be a corner of
the rear. It has three neighbours in $T_1$, and two of them are in the rear. It is not the first or
the last vertex of a path of $\mathcal W(T_1,r)$. So each of these paths has a pair $\{c_0,c_1\}$
in the rear. We let $x$ be the black one of $c_0$ and $c_1$ and $t$ the other. The vertices $x'$
and $t'$ are adjacent vertices of the front of $T_2$. By induction on $j$, there is an arm on
$(T_2,\dots,T_j)$ with first vertex $x'$ and last vertex $t'$. This shows (i), with a path $W'$
that has last vertex $d$. For (ii), the backbites of Lemma~\ref{lem:piece} are backbites on the
arm, with the same last vertex $u$ and the same cut pairs, and each of them reverses a part that
contains all of $\mathcal A'$ or none of it.
\end{proof}

Let $T_0$ be a piece next to $T_1$, at its front. Let $x_0$ be a black vertex of the
face of $T_0$ towards $T_1$, and let $x_0'$ be its neighbour in $T_1$. Let $\mathcal A$ be an arm
on $(T_1,\dots,T_j)$ with first vertex $x_0'$. Let $A$ be a set of vertices that contains $T_0$ and
is disjoint from the whole arm, and let $F$ consist of $x_0$ and of its neighbours in the face. Then
\textup{(J1)}, \textup{(J2)} and \textup{(J3)} hold for $x_0$ and $\mathcal W(\mathcal A)$ in the
graph induced by $A\cup T_1\cup\dots\cup T_j$, provided that $x_0$ has no neighbour in $A$ outside
$T_0$. By Lemma~\ref{lem:arms}(ii), the integer $\omega$ of Lemma~\ref{lem:followcount} can be
taken to be $2$. So a move is followed within four moves. When we say that an arm is
\emph{attached at $x_0$}, we mean this, with a set $\mathcal W(\mathcal A)$.

\subsection{Peeling a chain of pieces}\label{sub:chain}
We prove Proposition~\ref{prop:chain}.
Let $G$, $T_1,\dots,T_k$, $E$ and $\Gamma$ be as in the proposition. For a set $I$ of consecutive
indices, let $G_I$ be the subgraph induced by the union of the pieces $T_i$ with $i\in I$. Let $r$
be a vertex of $G$, in the piece $T_\varrho$. The vertices in the colour class of $r$ are white and
the others are black.

\begin{figure}[ht]
\centering
\begin{tikzpicture}[x=1cm,y=1cm]
\draw[gray!70] (0.00,0) rectangle (2.20,2.40);
\node[lab] at (1.10,2.70) {$T_1$};
\draw[gray!70] (2.85,0) rectangle (5.05,2.40);
\node[lab] at (3.95,2.70) {$T_2$};
\draw[gray!70] (5.70,0) rectangle (7.90,2.40);
\node[lab] at (6.80,2.70) {$T_3=T_\varrho$};
\draw[gray!70] (8.55,0) rectangle (10.75,2.40);
\node[lab] at (9.65,2.70) {$T_4$};
\draw[gray!70] (11.40,0) rectangle (13.60,2.40);
\node[lab] at (12.50,2.70) {$T_5$};
\draw[hp,rounded corners=2.5pt] (6.70,1.25)--(6.70,2.10)--(5.92,2.10)--(5.92,1.55)--(4.83,1.55)--(4.83,2.10)--(3.07,2.10)--(3.07,1.55)--(1.98,1.55)--(1.98,2.10)--(0.22,2.10)--(0.22,0.30)--(1.98,0.30)--(1.98,0.95)--(3.07,0.95)--(3.07,0.30)--(4.83,0.30)--(4.83,0.95)--(5.92,0.95)--(5.92,0.30)--(7.25,0.30)--(7.25,2.10)--(7.68,2.10)--(7.68,1.55)--(8.77,1.55)--(8.77,2.10)--(10.53,2.10)--(10.53,1.55)--(11.62,1.55)--(11.62,2.10)--(13.38,2.10)--(13.38,0.30)--(11.62,0.30)--(11.62,0.95)--(10.53,0.95)--(10.53,0.30)--(8.77,0.30)--(8.77,0.95);
\node[wvtx] at (6.70,1.25) {};
\node[lab,below=2pt,font=\footnotesize] at (6.70,1.25) {$r$};
\node[vtx] at (5.92,1.55) {};
\node[lab,right=2pt,font=\footnotesize] at (5.92,1.55) {$x_{\mathrm L}$};
\node[vtx] at (7.68,1.55) {};
\node[lab,below=2pt,font=\footnotesize] at (7.68,1.55) {$x_{\mathrm R}$};
\node[vtx] at (8.77,0.95) {}; \node[ring] at (8.77,0.95) {};
\draw[decorate,decoration={brace,amplitude=5pt,mirror}] (0.00,-0.15)--(5.05,-0.15) node[midway,below=6pt,lab,font=\footnotesize] {left arm};
\draw[decorate,decoration={brace,amplitude=5pt,mirror}] (5.70,-0.15)--(7.90,-0.15) node[midway,below=6pt,lab,font=\footnotesize] {core path $\kappa$};
\draw[decorate,decoration={brace,amplitude=5pt,mirror}] (8.55,-0.15)--(13.60,-0.15) node[midway,below=6pt,lab,font=\footnotesize] {right arm};
\end{tikzpicture}
\caption{A Hamiltonian path with first vertex $r$ that is peeled to $\{\varrho\}$, for $k=5$ and $\varrho=3$, drawn schematically. The left arm is inserted at the vertex $x_{\mathrm L}$, and the right arm is appended at the last vertex $x_{\mathrm R}$ of the core path. The last vertex of the path is circled.}\label{fig:peeled}
\end{figure}
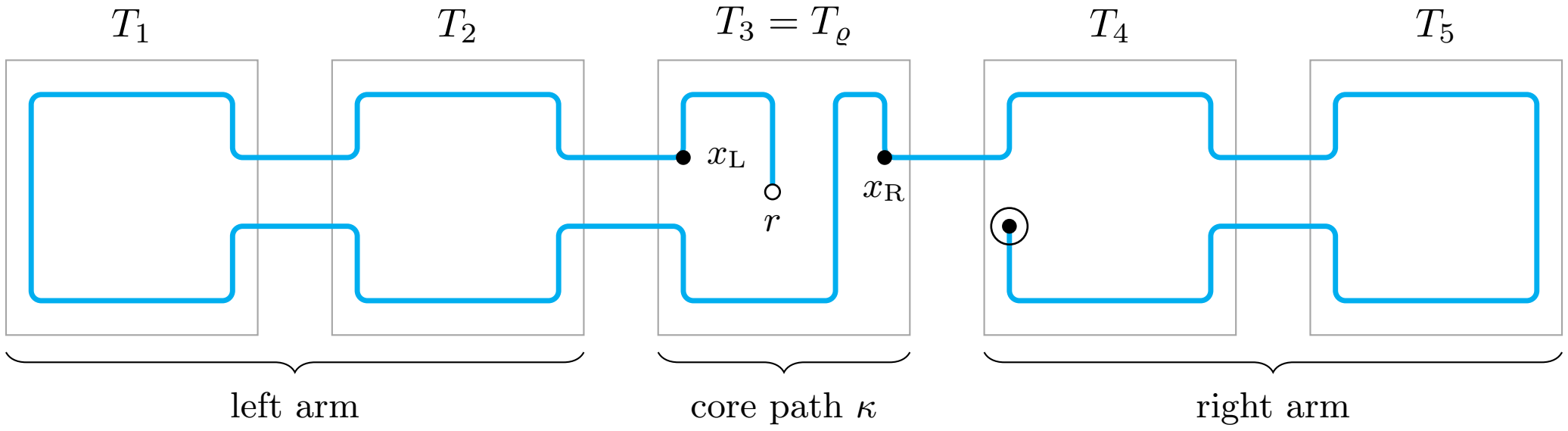

\para{Peeled forms.} Let $I$ be a set of consecutive indices with $\varrho\in I$, with least index
$\alpha$ and largest index $\beta$. A Hamiltonian path of $G$ with first vertex $r$ is \emph{peeled
to $I$} if it is a Hamiltonian path $\kappa$ of $G_I$ with first vertex $r$ to which an arm on
$(T_{\beta+1},\dots,T_k)$ is attached at a vertex of the face of $T_\beta$ towards $T_{\beta+1}$,
if $\beta<k$, and an arm on $(T_{\alpha-1},\dots,T_1)$ is attached at a vertex of the face of
$T_\alpha$ towards $T_{\alpha-1}$, if $\alpha>1$. We call $\kappa$ its \emph{core path}. The two
vertices at which the arms are attached are in different pieces or in the two faces of one piece.
So at most one of them is the last vertex of $\kappa$, and at most one arm is appended. See
Figure~\ref{fig:peeled}.

\emph{A move on the core path is followed within four moves.} Let $H$ be peeled to $I$ with core
path $\kappa$, and consider a move on $\kappa$ with result $\kappa_1$. If neither arm is appended,
the same backbite follows the move on both insertions by Lemma~\ref{lem:followcount}(i).
Assume now that one arm is appended. Consider the path without this arm, that is, $\kappa$ with the other arm
inserted, if there is one. On this path one move follows the move on $\kappa$. The last vertex of this path is
the vertex at which the omitted arm is appended. By Lemma~\ref{lem:followcount}(ii), at most four moves on $H$
follow this single move. The moves that come before it only use the appended arm and the face at which it is
attached. The faces of the two arms are disjoint, even if there is only one piece with index in $I$. So the other
arm does not change before this move. We obtain a path that is peeled to $I$ with core path $\kappa_1$ within
four moves.

\para{Peeling.} We show that every Hamiltonian path $H$ of $G$ with first vertex $r$ reaches a
path that is peeled to $\{\varrho\}$ within $4(NE+k\Gamma)$ moves. The path $H$ is peeled to
$\{1,\dots,k\}$. Assume that we have reached a path that is peeled to $I$, with core path $\kappa$,
and that $I$ has at least two indices. Let $T_i$ be the piece that contains the last vertex of
$\kappa$. Each marked pair of $\kappa|T_i$ comes from an excursion, so its two vertices are in one face of
$T_i$. If $\kappa|T_i$ has a marked pair, then it has a cut within $E$ moves by \textup{(P1$'$)}. By
Lemma~\ref{lem:restrict}, these are moves on $\kappa$, and the last of them cuts a crossing of
$\kappa$ for the partition of $G_I$ into its pieces and creates none. We make them and repeat, with
the piece that contains the new last vertex. The number of crossings is at most $N-1$ at the start,
and it never increases in what follows. So at most $N-1$ cuts of this kind are made in all.

Assume now that $\kappa|T_i$ has no marked pair. Then $\kappa$ ends with a Hamiltonian path of
$G[T_i]$, so $i\ne\varrho$. The other vertices of $G_I$ form a path, so $i$ is $\alpha$ or $\beta$.
Let $i=\beta$. The other case is symmetric. We write $\kappa=(\kappa^-,K)$, where $K$ is a
Hamiltonian path of $G[T_\beta]$. Its first vertex $e$ is adjacent to the last vertex $x$ of
$\kappa^-$, which is in $T_{\beta-1}$. So $e$ is in the face of $T_\beta$ towards $T_{\beta-1}$,
which we take as the front of $T_\beta$. The vertex $x$ is black and $e$ is white. Let $W$ be the
path that was fixed for $\mathcal W(T_\beta,e)$. The path $W$ is reachable from $K$ within
$\Gamma$ moves, and these are moves on $\kappa$. After them the core path is $(\kappa^-,W)$. Its
last vertex is in the front of $T_\beta$. So an arm on $(T_{\beta+1},\dots,T_k)$, if there is one,
is inserted between two consecutive vertices of $W$ in the rear of $T_\beta$, at the black one. So
$W$ together with this arm is an arm $\mathcal A$ on $(T_\beta,\dots,T_k)$ with first vertex $e$,
and the path that we have reached is $\kappa^-$ with $\mathcal A$ appended at $x$, and with the
other arm as before. So it is peeled to $I\setminus\{\beta\}$ with core path $\kappa^-$. The
crossings of $\kappa^-$ are crossings of $\kappa$.

Each piece is removed from $I$ at most once. So at most $(N-1)E+k\Gamma$ moves are made on core
paths, and each of them is followed within four moves.

\para{One arm.} Assume that $\varrho=1$. We show by induction on $k$ that any two paths that are
peeled to $\{1\}$ are reachable from one another within $8k\Gamma$ moves. For $k=1,2$ this holds
because $\mathsf d(G)\le\Gamma$. Let $k\ge3$, and let $H$ be peeled to $\{1\}$, with core path
$\kappa$ and with an arm $\mathcal A$ on $(T_2,\dots,T_k)$. This arm
consists of a path $W'$ of $T_2$ and of an arm $\mathcal A'$ on $(T_3,\dots,T_k)$. Then $H$ is the
Hamiltonian path $\eta$ of $G_{\{1,2\}}$ that is $\kappa$ with $W'$ attached, with $\mathcal A'$
attached at a black vertex of the face of $T_2$ towards $T_3$. Let $x^\circ$ be a black vertex of
the face of $T_1$ towards $T_2$, and let $e^\circ$ be its neighbour in $T_2$. Let $\kappa^\circ$ be
a Hamiltonian path of $G[T_1]$ with first vertex $r$ and last vertex $x^\circ$, and let $W^\circ$ be
the path fixed for $\mathcal W(T_2,e^\circ)$. The path $\kappa^\circ$ exists by
Corollary~\ref{cor:ends} for a strip and Lemma~\ref{lem:Apaths}(i)
for a slab. We choose $x^\circ$, $\kappa^\circ$ and $W^\circ$ once, for all $H$. The
path $\eta^\circ=(\kappa^\circ,W^\circ)$ is reachable from $\eta$ within $\Gamma$ moves. We follow
these moves, each within four moves. We reach a path $H^\circ$ that is $\eta^\circ$ with an arm on
$(T_3,\dots,T_k)$ attached. So $H^\circ=(\kappa^\circ,H^-)$, where $H^-$ is a Hamiltonian path of
$G_{\{2,\dots,k\}}$ with first vertex $e^\circ$ that is peeled to $\{2\}$. For two paths $H_1$ and
$H_2$ that are peeled to $\{1\}$, the paths $H_1^-$ and $H_2^-$ are reachable from one another
within $8(k-1)\Gamma$ moves, by the induction hypothesis for the pieces $T_2,\dots,T_k$. By
Lemma~\ref{lem:restrict}(i), these are moves on $(\kappa^\circ,H_1^-)$. So $H_2$ is reachable from
$H_1$ within $4\Gamma+8(k-1)\Gamma+4\Gamma$ moves. The same holds when $\varrho=k$.

\para{Two arms.} Assume that $1<\varrho<k$. A path that is peeled to $\{\varrho\}$ has a
\emph{left arm} on $(T_{\varrho-1},\dots,T_1)$, attached at a vertex $x_{\mathrm L}$, and a
\emph{right arm} on $(T_{\varrho+1},\dots,T_k)$, attached at a vertex $x_{\mathrm R}$. Let $H_1$ and
$H_2$ be two such paths.

Assume first that they have the same vertex $x_{\mathrm L}$ and that their left arms are in the
same set $\mathcal W(\mathcal A)$. For $i\in\{1,2\}$, the path $H_i$ is a Hamiltonian path $\eta_i$
of $G_{\{\varrho,\dots,k\}}$ with the left arm attached at $x_{\mathrm L}$, and $\eta_i$ is peeled
to $\{\varrho\}$ in this graph. Let $\kappa^0$ be a Hamiltonian path of $G[T_\varrho]$ with first
vertex $r$ and last vertex $x_{\mathrm L}$. Such a path exists by the same endpoint result as in the one-arm case. Let $c_0$ be a corner of the face of $T_\varrho$
towards $T_{\varrho+1}$ with $c_0\ne r$. As in the proof of Lemma~\ref{lem:arms}, the path
$\kappa^0$ has a pair $\{c_0,c_1\}$ in this face, and by Lemma~\ref{lem:arms}(i) an arm on
$(T_{\varrho+1},\dots,T_k)$ can be inserted at the black one of $c_0$ and $c_1$. Let $\eta^0$ be the
result. It is peeled to $\{\varrho\}$ in $G_{\{\varrho,\dots,k\}}$, and its last vertex is
$x_{\mathrm L}$. By the case of one arm, $\eta^0$ is reachable from $\eta_i$ within $8k\Gamma$
moves. We follow these moves, each within four moves. We reach $\eta^0$ with the left arm attached
at its last vertex. After at most one more move the arm is appended, as in the proof of
Corollary~\ref{cor:onesite}, and after at most two more moves it is a fixed arm of
$\mathcal W(\mathcal A)$. So $H_2$ is reachable from $H_1$ within $64k\Gamma+6$ moves. The same
holds for two paths with the same vertex $x_{\mathrm R}$ whose right arms are in the same set.

In general, let $\kappa_1$ be the core path of $H_1$. Let $H_3$ be $\kappa_1$ with a left arm
attached at the vertex $x_{\mathrm L}$ of $H_1$, from the set of the left arm of $H_1$, and with a
right arm attached at the vertex $x_{\mathrm R}$ of $H_2$, from the set of the right arm of $H_2$.
Such a path exists. Indeed, each of the two vertices is black, so it is not $r$. If it is not the
last vertex of $\kappa_1$, it has two neighbours on $\kappa_1$, and at most one of them is outside
its face. So an arm can be inserted there, and the two faces are disjoint. By the preceding
paragraph, $H_3$ is reachable from $H_1$ and $H_2$ is reachable from $H_3$, each within
$64k\Gamma+6$ moves.

Together with the peeling of both paths, this proves Proposition~\ref{prop:chain}.

\subsection{Bounding the cost of repeated deletions}\label{sub:erase}
We prove Proposition~\ref{prop:erase}.
Let $q\ge3$, let $\eta$ be as above, and let $d=2$ if $q\ge4$ and $d=3$ if $q=3$. Let $t\ge\eta$,
$G=\B tq$ and $M=M(q)$. We divide $G$ into strips with at least $\eta$ and at most $2\eta-1$ rows
each. This is possible because every integer that is at least $\eta$ is a sum of integers between
$\eta$ and $2\eta-1$. Each strip, and each union of two consecutive strips, induces a box $\B jq$ with
$\eta\le j\le4\eta-2$. By Proposition~\ref{prop:chain} with $E=\Gamma=M$ and $N=2tq$, there is a
constant $c_1\ge1$ such that $\mathsf d(\B tq)\le c_1\,tq\,M$. This holds for all $t\ge\eta$. There
remains the cost of \Pone.

A list with a marked pair is replaced step by step by lists of smaller boxes. We first say which steps
are allowed and how many moves on $G$ they cost.

\para{Reductions.} In this subsection an \emph{interval} is a nonempty set of consecutive rows of $G$.
We write $G_I$ for the subgraph of $G$ induced by an interval $I$, and we call the first and the last
row of $I$ the \emph{outer} rows of $I$. Let $J\subset I$ be intervals, let $\nu$ be a list of $G_I$
and let $\mu$ be a list of $G_J$ with at least one marked pair. We say that $\mu$ is a
\emph{reduction} of $\nu$ in the following two cases.
\begin{enumerate}[label=\textup{(Q\arabic*)},itemsep=2pt,topsep=3pt]
\item The last vertex of $\nu$ is in $J$, we have $\mu=\nu|J$, and no ordinary pair of $\nu$ joins a
row of $J$ to a row outside $J$.
\item After reversing the rows if necessary, $J$ is $I$ without its last $d$ rows.
Choose an end $S$ of $I$ and a vertex $e$ of $S$ as in Section~\ref{sec:prepare}, with
at least one row of $J$ before $S$. Take the corresponding $Q,C,T,v,z,P_1,P_2$.
With $G_I$ in place of $G$ and $G_J$ in place of $G'$, let $\kappa$ be a list
of $G_I[A]$ satisfying the conditions on $v$ and, when $Q$ is nonempty, on
the part $(p,Q,z)$ in Lemma~\ref{lem:prepdel}(ii).
Then $\nu$ is $\kappa$ with $T$ appended or inserted at $v$ by means of $P_1$ or $P_2$,
and $\mu=\kappa|V(G_J)$.
\end{enumerate}

\begin{lemma}[Following moves through successive reductions]\label{lem:reductions}
Let $\nu_0$ be a list of $G$ and let $\nu_0,\nu_1,\dots,\nu_m$ be lists such that $\nu_{i+1}$ is a
reduction of $\nu_i$ for $0\le i<m$.
\begin{enumerate}[label=(\roman*),itemsep=1pt,topsep=3pt]
\item Consider a move on $\nu_m$ that does not cut a marked pair, with result $\nu_m'$. Then there
are lists $\nu_0',\dots,\nu_{m-1}'$ such that $\nu_{i+1}'$ is a reduction of $\nu_i'$ for
$0\le i<m$ and such that $\nu_0'$ is reachable from $\nu_0$ within three moves.
\item If $\nu_m$ has a cut within $n$ moves, then $\nu_0$ has a cut within $3n+18m$ moves.
\end{enumerate}
\end{lemma}

\begin{proof}
For $0\le i\le m$ let $I_i$ be the interval of $\nu_i$. So $I_0\supset I_1\supset\dots\supset I_m$.

\emph{Proof of (i).} We follow the move from $\nu_{i+1}$ to $\nu_i$, for $i=m-1,\dots,0$. Consider a
move on $\nu_{i+1}$ that does not cut a marked pair, and let $z^\circ$ be the last vertex of
$\nu_{i+1}$. In case \textup{(Q1)} the same backbite is a move on $\nu_i$ by
Lemma~\ref{lem:restrict}(i), and the relation \textup{(Q1)} is kept. In case \textup{(Q2)} the same
backbite is a move on $\kappa$ by Lemma~\ref{lem:restrict}(i). It keeps the segment
$(p,Q,z)$ in one direction or the other when $Q$ is nonempty, and $v$ stays plain and
in the colour class of the last vertex. If $T$ is inserted, we make the same backbite
on $\nu_i$ by Lemma~\ref{lem:followcount}(i). If $T$ is appended, then $z^\circ=v$,
and by Lemma~\ref{lem:followcount}(ii) with $\omega=1$ at most three moves on $\nu_i$
follow the move. In this case we say that the move is \emph{expanded}. In either case
$T$ remains attached at $v$, so \textup{(Q2)} is kept.

The vertex $v$ is in an outer row of $I_{i+1}$. The last vertices of $P_1$ and $P_2$ are in the row of
$T$ next to it. So an expanded move is replaced by moves whose last vertices, before the backbite,
are in these two rows. Neither of them is an outer row of $I_i$, because $T$ has at least two rows and
$I_{i+1}$ has a row on the other side of $v$. A row of $I_i$ that is not an outer row of $I_i$ is not
an outer row of a larger interval. So these moves are not expanded again on the way to $\nu_0$. It
follows that the move on $\nu_m$ becomes at most three moves on $\nu_0$. \emph{End of proof for (i).}

\emph{Proof of (ii).} By (i), all moves on $\nu_m$ before the cut become at most $3(n-1)$ moves on
$\nu_0$. We consider the move that cuts a marked pair $\pi$ of $\nu_{i+1}$, starting with $i=m-1$. In
case \textup{(Q1)} the same move cuts a marked pair of $\nu_i$ by Lemma~\ref{lem:restrict}(ii), because
no ordinary pair of $\nu_i$ joins $I_{i+1}$ to a row outside it. In case \textup{(Q2)} we use the proof of
Lemma~\ref{lem:prepdel}(ii) for this single move. By Lemma~\ref{lem:followcount} with $\omega=1$, at most
three moves on $\nu_i$ follow the backbite on $\kappa$. If the backbite cuts a marked pair of $\kappa$, then the
last of these moves cuts a marked pair of $\nu_i$. If it cuts $\{z,f\}$, then at most one more move leads from
$Q$ to $Q^\circ$, and two further moves cut $\{e,p\}$. Thus in every case $\nu_i$ has a cut within six
moves. All of them but the last are moves on $\nu_i$ that cut no
marked pair, and by (i) they become at most $15$ moves on $\nu_0$. The last one is the move that we
consider for $i-1$. So $\nu_0$ has a cut within $3(n-1)+15m+1$ moves. \emph{End of proof for (ii).}
\end{proof}

\para{Many deletions at once.} The next lemma makes several reductions of the kind \textup{(Q2)} at
the cost of reaching one path.

\begin{lemma}[Preparing several deletions at once]\label{lem:nested}
Let $I$ be an interval and let $S$ be the last $l$ rows of $I$, where $\eta\le l<|I|$. Let $\nu$ be a
list of $G_I$ with at least one marked pair that ends with a Hamiltonian path of $G_S$. Then there are
a list $\nu'$ reachable from $\nu$ within $\mathsf d(\B lq)$ moves and a sequence of at most $l/2$
reductions from $\nu'$ to a list of $G_J$, where $J$ consists of the rows of $I$ outside $S$ and of the
first $\varsigma$ rows of $S$ for an integer $\varsigma$ with $1\le\varsigma\le d$. The ordinary pairs of the last list
with a vertex outside $S$ are ordinary pairs of $\nu$.
\end{lemma}

\begin{figure}[ht]
\centering
\begin{tikzpicture}[x=1cm,y=0.62cm]
  \fill[gray!12] (0,0) rectangle (6,-1.6);
  \draw[gray!70] (0,0) rectangle (6,-1.6); \node[lab] at (3,-0.8) {the rows of $I$ outside $S$};
  \draw[gray!70] (0,-1.6) rectangle (6,-2.6); \node[lab] at (3,-2.1) {$S^{(3)}$, with $\varsigma$ rows};
  \foreach \i/\y in {2/-2.6,1/-4.0,0/-5.4} {
    \draw[gray!70] (0,\y) rectangle (6,\y-1.4);
    \draw[hp] (0.5,\y-0.35) rectangle (4.1,\y-1.05);
    \node[lab] at (2.3,\y-0.7) {$C_{\i}$};
    \draw[hp] (0.9,\y-0.35)--(0.9,\y+0.25); \draw[hp] (1.4,\y-0.35)--(1.4,\y+0.25);
    \draw[removed] (0.9,\y-0.35)--(1.4,\y-0.35);
    \node[lab] at (5.2,\y-0.7) {$Q_{\i}$}; }
  \draw[decorate,decoration={brace,amplitude=5pt,mirror}] (6.3,-6.8)--(6.3,-1.6) node[midway,right=6pt,lab] {$S=S^{(0)}$};
  \draw[decorate,decoration={brace,amplitude=5pt}] (-0.3,-5.4)--(-0.3,-1.6) node[midway,left=6pt,lab] {$S^{(1)}$};
\end{tikzpicture}
\caption{The path $K_0$ of Lemma~\ref{lem:nested} for $a=3$, drawn schematically. Each cycle $C_i$ is
opened at one edge, drawn in orange, and is attached at a vertex of the row above it. The path
$Q_i$ is empty when $e_i$ is in $S^{(i+1)}$, and it is not empty for larger $i$.}\label{fig:nested}
\end{figure}
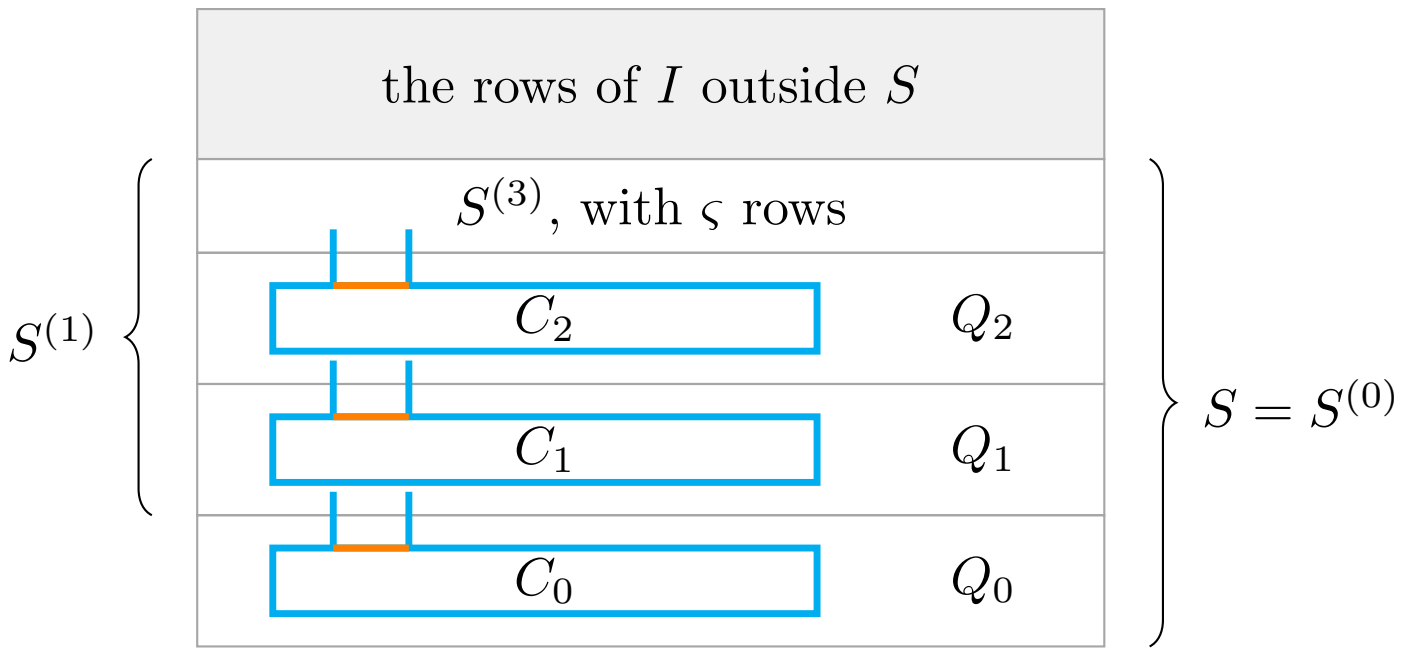

\begin{proof}
We write $l=ad+\varsigma$ with integers $a\ge1$ and $1\le\varsigma\le d$. For $0\le i\le a$ let $S^{(i)}$ be the
set of the first $l-id$ rows of $S$. We write $\nu=(\nu^-,K)$, where $K$ is the Hamiltonian path of
$G_S$, and we let $e_0$ be the first vertex of $K$. For $0\le i<a$ we apply Lemma~\ref{lem:cycle} to
the vertex $e_i$ of $S^{(i)}$ and to the last $d$ rows of $S^{(i)}$. It gives $Q_i$, $C_i$, $T_i$ and
$v_i$, and a vertex $e_{i+1}$ of $S^{(i+1)}$, which is the vertex $z$ of Section~\ref{sec:prepare}. We
may have to use a different reflection for every $i$. All vertices $e_i$ are in the same colour class.

Let $K_a$ be a Hamiltonian path of the subgraph induced by $S^{(a)}$ with first vertex $e_a$. It exists
because $S^{(a)}$ is a ladder or a box with two layers. For $i=a-1,\dots,0$ let $K_i$ be the path
$(Q_i,K_{i+1})$ with $T_i$ attached at $v_i$. This is possible. The vertex $v_i$ is black, so it is
not $e_{i+1}$. If it is not the last vertex of $K_{i+1}$, then it is in two pairs of $K_{i+1}$, and at
most one of them leads out of its row. So $T_i$ can be inserted. See Figure~\ref{fig:nested}. The path
$K_0$ is a Hamiltonian path of $G_S$ with first vertex $e_0$. So $\nu'=(\nu^-,K_0)$ is reachable from
$\nu$ within $\mathsf d(\B lq)$ moves. Let $\nu_0=\nu'$. For $0\le i<a$ let $\nu_{i+1}=(\nu^-,K_{i+1})$,
with the marks of $\nu^-$. If $Q_i$ is empty, then the pair of $e_{i+1}$ and the vertex before it has the same
status in $\nu_{i+1}$ as in $\nu_i$. Otherwise it is marked in $\nu_{i+1}$. Thus every $\nu_i$ has a marked pair, and $\nu_{i+1}$ is a reduction of $\nu_i$ of the kind
\textup{(Q2)}. To check this, $K_{i+1}$ has even order, so its last vertex has the colour
opposite to $e_{i+1}$, the colour of $v_i$. The vertex $v_i$ is plain, since it lies
in $K_{i+1}$ and is not its first vertex. If $Q_i$ is nonempty, $e_i$ is in the rows
to be deleted. It cannot be adjacent to the last vertex of $\nu^-$, which lies outside
$S$. Thus the intervening pair is marked, as is the pair with $e_{i+1}$ after deletion.
We have $a\le l/d\le l/2$. The last list is $(\nu^-,K_a)$.
\end{proof}

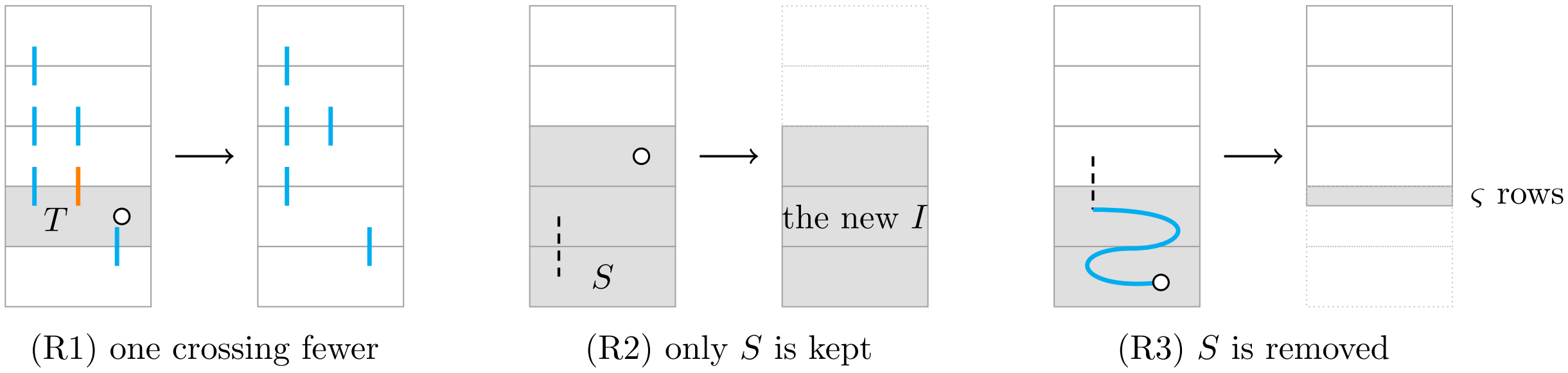
\begin{figure}[ht]
\centering
\begin{tikzpicture}[x=1cm,y=1cm]
\draw[gray!70] (0.00,0.00) rectangle (1.50,-0.62);\draw[gray!70] (0.00,-0.62) rectangle (1.50,-1.24);\draw[gray!70] (0.00,-1.24) rectangle (1.50,-1.86);\draw[gray!70,fill=gray!25] (0.00,-1.86) rectangle (1.50,-2.48);\draw[gray!70] (0.00,-2.48) rectangle (1.50,-3.10);\draw[hp] (0.30,-0.42)--(0.30,-0.82);\draw[hp] (0.30,-1.04)--(0.30,-1.44);\draw[hp] (0.30,-1.66)--(0.30,-2.06);\draw[removed] (0.75,-1.66)--(0.75,-2.06);\draw[hp] (0.75,-1.04)--(0.75,-1.44);\draw[hp] (1.15,-2.28)--(1.15,-2.68);\node[endp] at (1.2,-2.17) {}; \node[lab] at (0.52,-2.2) {$T$};\draw[->,line width=0.7pt] (1.75,-1.55)--(2.35,-1.55);\draw[gray!70] (2.60,0.00) rectangle (4.10,-0.62);\draw[gray!70] (2.60,-0.62) rectangle (4.10,-1.24);\draw[gray!70] (2.60,-1.24) rectangle (4.10,-1.86);\draw[gray!70] (2.60,-1.86) rectangle (4.10,-2.48);\draw[gray!70] (2.60,-2.48) rectangle (4.10,-3.10);\draw[hp] (2.90,-0.42)--(2.90,-0.82);\draw[hp] (2.90,-1.04)--(2.90,-1.44);\draw[hp] (2.90,-1.66)--(2.90,-2.06);\draw[hp] (3.35,-1.04)--(3.35,-1.44);\draw[hp] (3.75,-2.28)--(3.75,-2.68);\node[lab] at (2.05,-3.55) {\textup{(R1)} one crossing fewer};\begin{scope}[shift={(5.4,0)}]\draw[gray!70] (0.00,0.00) rectangle (1.50,-0.62);\draw[gray!70] (0.00,-0.62) rectangle (1.50,-1.24);\draw[gray!70,fill=gray!25] (0.00,-1.24) rectangle (1.50,-1.86);\draw[gray!70,fill=gray!25] (0.00,-1.86) rectangle (1.50,-2.48);\draw[gray!70,fill=gray!25] (0.00,-2.48) rectangle (1.50,-3.10);\draw[->,line width=0.7pt] (1.75,-1.55)--(2.35,-1.55);\draw[gray!70,fill=gray!25] (2.6,-1.24) rectangle (4.1,-1.86);\draw[gray!70,fill=gray!25] (2.6,-1.86) rectangle (4.1,-2.48);\draw[gray!70,fill=gray!25] (2.6,-2.48) rectangle (4.1,-3.10);\draw[gray!45,densely dotted] (2.6,0.00) rectangle (4.1,-0.62);\draw[gray!45,densely dotted] (2.6,-0.62) rectangle (4.1,-1.24);\node[endp] at (1.15,-1.55) {}; \draw[mk] (0.3,-2.17)--(0.3,-2.79); \node[lab] at (0.75,-2.79) {$S$}; \node[lab] at (3.35,-2.17) {the new $I$}; \node[lab] at (2.05,-3.55) {\textup{(R2)} only $S$ is kept};\end{scope}\begin{scope}[shift={(10.8,0)}]\draw[gray!70] (0.00,0.00) rectangle (1.50,-0.62);\draw[gray!70] (0.00,-0.62) rectangle (1.50,-1.24);\draw[gray!70] (0.00,-1.24) rectangle (1.50,-1.86);\draw[gray!70,fill=gray!25] (0.00,-1.86) rectangle (1.50,-2.48);\draw[gray!70,fill=gray!25] (0.00,-2.48) rectangle (1.50,-3.10);\draw[->,line width=0.7pt] (1.75,-1.55)--(2.35,-1.55);\draw[gray!70] (2.60,0.00) rectangle (4.10,-0.62);\draw[gray!70] (2.60,-0.62) rectangle (4.10,-1.24);\draw[gray!70] (2.60,-1.24) rectangle (4.10,-1.86);\draw[gray!70,fill=gray!25] (2.6,-1.86) rectangle (4.1,-2.06);\draw[gray!45,densely dotted] (2.6,-1.86) rectangle (4.1,-2.48);\draw[gray!45,densely dotted] (2.6,-2.48) rectangle (4.1,-3.10);\draw[mk] (0.4,-1.55)--(0.4,-2.1); \draw[hp] (0.4,-2.1) .. controls (1.6,-2.1) and (1.4,-2.5) .. (0.8,-2.5) .. controls (0.1,-2.5) and (0.2,-2.95) .. (1.1,-2.85); \node[endp] at (1.1,-2.85) {}; \node[lab,anchor=west] at (4.15,-1.98) {$\varsigma$ rows}; \node[lab] at (2.05,-3.55) {\textup{(R3)} $S$ is removed};\end{scope}
\end{tikzpicture}
\caption{The three rules of the procedure, drawn schematically. The rectangles are the strips of $I$, and
the hollow vertex is the last vertex of $\nu$. In \textup{(R1)} the short lines are crossings, and the
crossing in orange is cut. In \textup{(R2)} and \textup{(R3)} the set $S$ is shaded, and a marked pair is
dashed.}\label{fig:rules}
\end{figure}

\para{The procedure.} Let $\lambda$ be a list of $G$ with at least one marked pair. We keep an interval
$I$, a division of $I$ into strips with at least $\eta$ and at most $2\eta-1$ rows, and a sequence of
reductions from a list that is reachable from $\lambda$ to a list $\nu$ of $G_I$. The list $\nu$ has a
marked pair. At the start $I$ consists of all rows and $\nu=\lambda$. Moves on $\nu$ are followed as in
Lemma~\ref{lem:reductions}(i). Let $T$ be the strip that contains the last vertex of $\nu$. The
three rules below are drawn in Figure~\ref{fig:rules}.
\begin{enumerate}[label=\textup{(R\arabic*)},itemsep=2pt,topsep=3pt]
\item \emph{The list $\nu|T$ has a marked pair.} It has a cut within $M$ moves. We make the same moves
on $\nu$. If the last one cuts a marked pair of $\nu$, the procedure ends. Otherwise it cuts a crossing
of $\nu$ for the division of $I$, by Lemma~\ref{lem:restrict}(ii), and no crossing is added.
\end{enumerate}
In the other cases $\nu$ ends with a Hamiltonian path of $G_T$. Since $\nu$ has a marked pair, $T$ is
not all of $I$. Let $S$ be $T$ if $T$ is the first or the last strip. Otherwise let $e$ be the first
vertex of the Hamiltonian path of $G_T$. If the vertex before $e$ forms an ordinary pair with $e$, it
is in a strip next to $T$, and we let $S$ consist of $T$ and of all rows on the side of this strip. If
that pair is marked, we let $S$ consist of $T$ and of all rows on one side. In each case $S$ is an
interval that contains an outer row of $I$. No ordinary pair of $\nu$ joins $S$ to a row outside $S$,
except possibly the pair before $e$ when $S=T$.
\begin{enumerate}[label=\textup{(R\arabic*)},itemsep=2pt,topsep=3pt,start=2]
\item \emph{The list $\nu|S$ has a marked pair.} Then $S\ne T$, and $\nu|S$ is a reduction of $\nu$ of
the kind \textup{(Q1)}. We replace $\nu$ by $\nu|S$ and $I$ by $S$.
\item \emph{The list $\nu|S$ has no marked pair.} Then $\nu$ ends with a Hamiltonian path of $G_S$, and
$S\ne I$. The set $S$ consists of strips, so it has $l\ge\eta$ rows. By the reflection of the rows we
may assume that it consists of the last rows of $I$. We make the moves of Lemma~\ref{lem:nested} and
replace $\nu$ by the last list of the lemma and $I$ by $J$. The $\varsigma\le d$ rows of $S$ that are left are
joined to the strip next to them. If the result has at least $2\eta$ rows, we divide it into a strip
with $\eta$ rows and the rest. The rest has at least $\eta$ and at most $\eta-1+d<2\eta$ rows.
\end{enumerate}

\para{The count.} Let $X$ be the number of crossings of $\nu$ for the current division of $I$, and let
$\psi=4q|I|+X$. At the start, $\psi\le4tq+2tq=6tq$. Rule \textup{(R1)} costs at most $M$ moves on $\nu$
and, unless it ends the procedure, lowers $\psi$ by at least one. Rule \textup{(R2)} costs no move and does not raise $\psi$. Consider
rule \textup{(R3)}. It costs at most $\mathsf d(\B lq)\le c_1\,lq\,M$ moves on $\nu$. It removes
$l-\varsigma$ rows, and $l-\varsigma\ge l/2$ because $l\ge\eta\ge2d$ and $\varsigma\le d$. It adds at most one cut between two strips, so $X$
grows by at most $2q$. So $\psi$ drops by at least $4q\cdot l/2-2q\ge lq$. For each nonterminal step, the
number of moves is at most $c_1M$ times the drop of $\psi$. Each nonterminal step lowers $(|I|,X)$ lexicographically, so the
procedure ends. This happens in \textup{(R1)}. The number of moves on the lists $\nu$ is at most
$6\,c_1\,tq\,M+M$, where the last term is for the last use of \textup{(R1)}. Every reduction
removes at least one row, so at most $t$ reductions are made.

By Lemma~\ref{lem:reductions}, the list $\lambda$ has a cut within $3(6\,c_1\,tq\,M+M)+18t$ moves. This
is at most a constant times $tq\,M$, and it proves Proposition~\ref{prop:erase}.

\subsection{The cost of joining two slabs}\label{sub:twoslabs}
In this subsection we prove Lemma~\ref{lem:twoslabs}. We count the moves in the proof of Lemma~\ref{lem:join} for
layers that are grids. Let $r$ be a vertex of $G$. Let $A$ be the slab that contains $r$, and let $T$ be the other
slab. Let $F$ be the face of $A$ next to $T$, and for a vertex $u$ of $F$ let $u'$ be its neighbour in $T$. We
call the vertices in the colour class of $r$ white and the others black.

\emph{An appended path.} Let $H$ be a Hamiltonian path of $G$ with first vertex $r$. While the
restriction of the current path to the slab of its last vertex has a marked pair,
it has a cut within $\varepsilon$ moves by \textup{(P1$'$)}, since every excursion starts and ends at the face
next to the other slab. As in the peeling of Subsection~\ref{sub:chain}, these are moves on the
path, and they cut a crossing. There are at most $s$ crossings. So within $s\varepsilon$ moves we
reach a path $(\kappa,W)$, where $\kappa$ is a Hamiltonian path of $G[A]$ with first vertex $r$ and
$W$ is a Hamiltonian path of $G[T]$. Its first vertex is $x'$, where $x$ is the last vertex of
$\kappa$, and $x$ is a black vertex of $F$.

\emph{One vertex of $F$.} Let $x$ be a black vertex of $F$. We fix a Hamiltonian path $\kappa_x$ of
$G[A]$ with first vertex $r$ and last vertex $x$,
by Lemma~\ref{lem:Apaths}(i). Let $W_x$ be the path fixed for
$\mathcal W(T,x')$, with the face towards $A$ as the front of $T$. Let $\kappa$ be a Hamiltonian path of
$G[A]$ with first vertex $r$, and let $\lambda$ be $\kappa$ with $T$ attached at $x$ by means of
any Hamiltonian path of $G[T]$. We show that $(\kappa_x,W_x)$ is reachable from $\lambda$ within
$5\delta+3$ moves. The path $\kappa_x$ is reachable from $\kappa$ within $\delta$ moves, and we
follow them one by one. As long as $T$ is inserted, each move is followed by the same backbite, as
in Case~1 of the proof of Lemma~\ref{lem:follow}. When $T$ is appended for the first time, with a
path $W$, we make at most $\delta$ moves in $G[T]$ that lead from $W$ to $W_x$. From then on $T$ is
attached by means of a path of $\mathcal W(T,x')$, and each move is followed within four moves. At
the end, at most one move appends $T$, at most $\delta$ moves lead to a path of
$\mathcal W(T,x')$ if this was not done before, and at most two moves lead to $W_x$.

\emph{Two vertices of $F$.} Let $x$ and $y$ be the black vertices
of a $4$-cycle of the grid in $F$. In the proof of Lemma~\ref{lem:join}, the four moves of
Lemma~\ref{lem:twosites} lead from a path with $T$ attached at one of these vertices to a path with $T$ attached
at the other. Moves are reversible, so it does not matter which of the two vertices comes first.
By the paragraph on one vertex of $F$, the path $(\kappa_y,W_y)$ is
reachable from $(\kappa_x,W_x)$ within $10\delta+10$ moves. Any two black vertices of $F$ are
joined by a sequence of at most $s$ black vertices of $F$ in which every two consecutive ones are
the two black vertices of a $4$-cycle.

So any two Hamiltonian paths of $G$ with first vertex $r$ are reachable from one another within
$2(s\varepsilon+5\delta+3)+s(10\delta+10)$ moves.

\subsection{Eliminating extra edges within layers}\label{sub:dimcount}
In this subsection we prove Theorem~\ref{thm:basecount}.
Let $G=P_{2h}\bx\Delta$, and let $B$ be its spanning subgraph $P_{2h}\bx P_m\bx P_n$. Let $s=mn$ and
$a=\min(m,n)$, and let $N=2hs$ be the number of vertices. Let $E=\mathsf e(\B mn)$ and
$\Gamma=\mathsf d(\B mn)$. By Theorem~\ref{thm:twocount}, both are at most a constant times $sa$. We
show that every Hamiltonian path $H$ of $G$ reaches a Hamiltonian path of $B$ within
$4NE+12h\Gamma$ moves. By Theorem~\ref{thm:stackcount} for $B$, this proves the theorem.

Let $T_1,\dots,T_h$ be the slabs of two layers of $B$, and let $T_\varrho$ be the one that contains the first vertex
$r$ of $H$. We use the arms of Subsection~\ref{sub:arms} for $B$. So all arms are paths of $B$. A
Hamiltonian path of $G$ is \emph{peeled to $I$} if it is as in Subsection~\ref{sub:chain}, where the
core path $\kappa$ is now a Hamiltonian path of the subgraph of $G$ induced by the slabs $T_i$ with
$i\in I$. We call a pair of consecutive vertices of $\kappa$ \emph{extra} if it is not an edge of $B$.
Both vertices of an extra pair are in one layer. All moves on core paths below add edges of $B$.

\para{Moves on core paths.} We repeat the peeling of Subsection~\ref{sub:chain}. Let $T_i$ be the slab
that contains the last vertex of $\kappa$, and let $\mu$ be the list of $B[T_i]$ that is $\kappa|T_i$
with every extra pair marked. While $\mu$ has a marked pair, it has a cut within $E$ moves. As in the
proof of Lemma~\ref{lem:span}, these are moves on $\kappa$ that add edges of $B$ inside $T_i$, and the
last of them cuts an extra pair or a pair that joins two slabs. We do this also when $I=\{\varrho\}$.
When $\mu$ has no marked pair and $i\ne\varrho$, the slab $T_i$ is removed from $I$ as in
Subsection~\ref{sub:chain}, after at most $\Gamma$ moves. When $\mu$ has no marked pair and
$i=\varrho$, then $I=\{\varrho\}$, and $\kappa$ is a path of $B$. Then the peeled path is a
Hamiltonian path of $B$ and we stop. At the start at most $N-1$ pairs are extra or join two slabs, and
no such pair is added. So at most $(N-1)E+h\Gamma$ moves are made on core paths.

\para{Following these moves.} Let an arm $\mathcal A$ on $(T_1',\dots,T_j')$ with first vertex $x'$ be
attached at $x$, where $T_1',\dots,T_j'$ are consecutive slabs. Conditions \textup{(J1)} and
\textup{(J2)} hold for $x$ and its layer. By Lemma~\ref{lem:arms}(ii), condition \textup{(J3)} holds
for $\mathcal W(\mathcal A)$ and all neighbours $t$ of $x$ in its layer for which $\{x,t\}$ is an edge
of $B$. Consider the proof of Lemma~\ref{lem:follow} for a move that adds an edge of $B$. It uses a
vertex $t$ for which $\{x,t\}$ is not an edge of $B$ in one situation only. In this situation the arm is
appended at $x$, the pair $\{p,x\}$ of $x$ and the vertex $p$ before it is extra, and the move is at the
neighbour of $x$ outside its layer. In every other situation the move is followed within four moves, as
in Subsection~\ref{sub:chain}.

\begin{figure}[ht]
\centering
\begin{tikzpicture}[x=1cm,y=1cm]
\begin{scope}[shift={(0.00,0)}]\draw[gray!60] (0,0) rectangle (2.6,2.4); \draw[gray!60] (3.2,0) rectangle (5.4,2.4);\draw[hp] (0.3,0.5) .. controls (1.0,0.2) and (1.6,0.6) .. (2.6,0.6); \draw[hp] (2.6,0.6) .. controls (2.1,0.95) and (2.1,1.4) .. (2.6,1.75)--(3.2,1.75) .. controls (4.2,2.3) and (5.3,2.0) .. (4.9,1.5) .. controls (4.5,1.1) and (3.9,1.2) .. (3.2,1.2);\node[ring] at (3.2,1.2) {}; \node[wvtx] at (3.2,1.2) {}; \node[lab,right=3pt] at (4.75,1.0) {$\mathcal A$};\node[endp] at (0.3,0.5) {}; \node[wvtx] at (2.6,0.6) {}; \node[vtx] at (2.6,1.75) {}; \node[wvtx] at (3.2,1.75) {}; \node[vtx] at (3.2,0.6) {};\node[lab,below left=0pt] at (2.6,0.6) {$p$}; \node[lab,above left=0pt] at (2.6,1.75) {$x$}; \node[lab,above right=0pt] at (3.2,1.75) {$x'$}; \node[lab,below right=0pt] at (3.2,0.55) {$p'$};\node[lab] at (1.3,2.7) {the slabs of $I$}; \node[lab] at (4.3,2.7) {$T_1',\dots,T_j'$};\end{scope}\begin{scope}[shift={(7.20,0)}]\draw[gray!60] (0,0) rectangle (2.6,2.4); \draw[gray!60] (3.2,0) rectangle (5.4,2.4);\draw[hp] (0.3,0.5) .. controls (1.0,0.2) and (1.6,0.6) .. (2.6,0.6)  (2.6,1.75)--(3.2,1.75) .. controls (4.2,2.3) and (5.3,2.0) .. (4.9,1.3) .. controls (4.6,0.6) and (3.9,0.6) .. (3.2,0.6);\draw[removed] (2.6,0.6) .. controls (2.1,0.95) and (2.1,1.4) .. (2.6,1.75); \draw[mk] (3.2,0.6)--(2.6,0.6); \node[ring] at (3.2,0.6) {}; \node[lab] at (4.3,1.3) {$\widehat Q$};\node[endp] at (0.3,0.5) {}; \node[wvtx] at (2.6,0.6) {}; \node[vtx] at (2.6,1.75) {}; \node[wvtx] at (3.2,1.75) {}; \node[vtx] at (3.2,0.6) {};\node[lab,below left=0pt] at (2.6,0.6) {$p$}; \node[lab,above left=0pt] at (2.6,1.75) {$x$}; \node[lab,above right=0pt] at (3.2,1.75) {$x'$}; \node[lab,below right=0pt] at (3.2,0.55) {$p'$};\node[lab] at (1.3,2.7) {the slabs of $I$}; \node[lab] at (4.3,2.7) {$T_1',\dots,T_j'$};\end{scope}\draw[->,line width=0.7pt] (5.75,1.2)--(6.85,1.2);
\end{tikzpicture}
\caption{The replacement of an arm, drawn schematically. On the left, the arm $\mathcal A$ is appended at
$x$, and the pair $\{p,x\}$ is extra. On the right, the path $\widehat Q$ has taken the place of
$\mathcal A$. The backbite $\bb(p',p)$ adds the dashed edge and removes the orange edge. So $\widehat Q$ is
inserted between $x$ and $p$.}\label{fig:armq}
\end{figure}
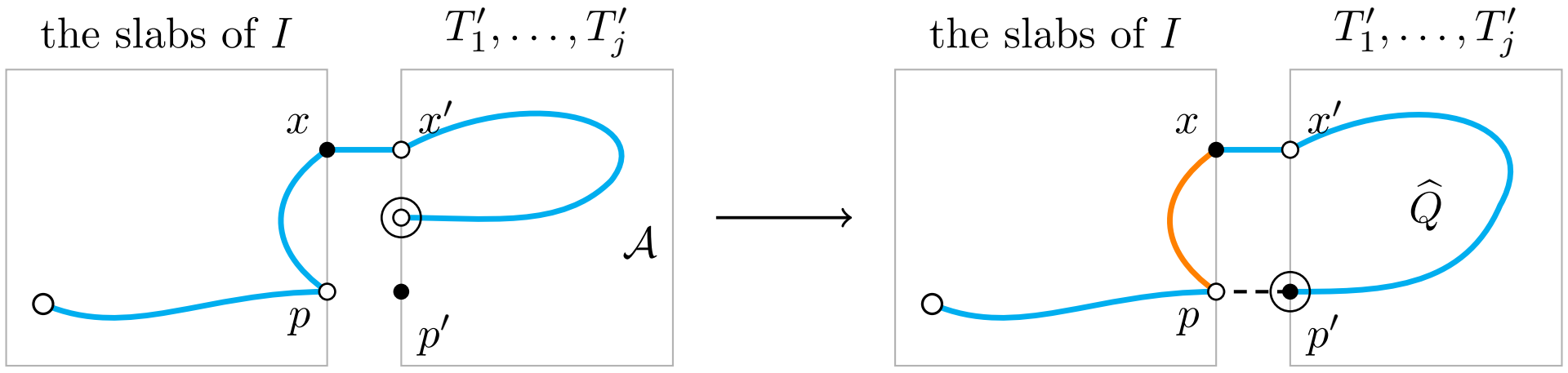

In this situation we first replace the arm. See Figure~\ref{fig:armq}. Let $p'$ be the neighbour of $p$ in $T_1'$. The vertices
$x$ and $p$ are in different colour classes, and so are $x'$ and $p'$. By Corollary~\ref{cor:ends}, the
graph $B[T_1']$ has a Hamiltonian path $Q$ with first vertex $x'$ and last vertex $p'$. It is reachable
from the path of $\mathcal A$ in $T_1'$ within $\Gamma$ moves. If $j\ge2$, then the rest of $\mathcal A$
is an arm attached at a vertex of the rear of $T_1'$, and it follows these moves within four moves
each. So we reach a path $\widehat Q$ of $B$ on the vertices of $\mathcal A$ with first vertex $x'$ and
last vertex $p'$ in place of $\mathcal A$. Then the backbite $\bb(p',p)$ inserts $\widehat Q$ between
$x$ and $p$, and the move is followed as in Case~1 of the proof of Lemma~\ref{lem:follow}. So are the
later moves, as long as $\{p,x\}$ is a pair of the core path. During these moves $\widehat Q$ takes the place of
the arm. A move that does not cut $\{p,x\}$ reverses all of $\widehat Q$ or none of it. We can do this for both
arms at the same time, since their faces are disjoint. When a move on the core path cuts $\{p,x\}$, its pivot is
$p$, since $x$ is black. This move appends $\widehat Q$ at $x$. Then we return at once from $Q$ to the path of
$\mathcal A$ in $T_1'$, again within $4\Gamma$ moves, and we have an arm again. A slab with an extra pair is not
removed from $I$, and at the end no pair is extra.

An arm is appended when it is attached for the first time, so at this time $x$ is the last vertex of the
core path and is in at most one extra pair. No extra pairs are added. So for each arm the replacement
and the return are made at most once. When a slab is removed from $I$, its vertices are in no extra
pair, so the arm that is attached at one of them is not replaced at this time. At most $h$ arms are
attached in all. So at most $4\bigl((N-1)E+h\Gamma\bigr)+8h\Gamma$ moves are made on the whole
path. This proves Theorem~\ref{thm:basecount}.

\section*{Acknowledgements}
\addcontentsline{toc}{section}{Acknowledgements}
The proofs in this paper and the programs for its computations were found and written with the help of
the AI systems Astra~6.3 of OpenAI and Claude of Anthropic. The author is responsible for the
content of the paper.

This research was supported by NSERC Discovery Grant RGPIN-2025-06291 to Neal Madras.

\end{document}